\documentclass[11pt]{amsart}
\usepackage{amsmath,amssymb,amsthm,eucal,amscd,tikz,tikz-cd,mathtools,appendix}
\usepackage{xcolor}
\usepackage{enumitem}
\usepackage[T1]{fontenc}
\usepackage{lmodern,microtype}
\usepackage{graphicx}

\definecolor{allrefcolors}{rgb}{0,0.2,0.5}
\usepackage[linktocpage=true,colorlinks=true,allcolors=allrefcolors,bookmarksopen,bookmarksdepth=3]{hyperref}
\hypersetup{
  pdftitle={Zariski descent via A-infinity-modules, with a view toward homological mirror symmetry},
  pdfauthor={Yuan Gao and Umut Varolgunes},
  pdfsubject={Explicit dg descent and degree-zero reduction of diagrams of module categories}
}
\usepackage[margin=1.25in]{geometry}

\newcommand{\K}{\mathbf{k}}
\DeclareMathOperator{\Hom}{Hom}
\DeclareMathOperator{\cone}{cone}

\newtheorem{lem}{Lemma}[section]
\newtheorem{prop}[lem]{Proposition}
\newtheorem{thm}[lem]{Theorem}
\newtheorem{cor}[lem]{Corollary}
\newtheorem{conj}[lem]{Conjecture}

\theoremstyle{definition}
\newtheorem{defn}[lem]{Definition}
\newtheorem{cons}[lem]{Construction}

\theoremstyle{remark}
\newtheorem{rem}[lem]{Remark}

\numberwithin{equation}{section}
\DeclareMathOperator{\Rect}{\mathrm{Rect}}

\author{Yuan Gao}
\address{School of Mathematics, Nanjing University, Nanjing, Jiangsu Province 210093, China}
\email{yuangao@nju.edu.cn}

\author{Umut Varolgunes}
\address{Department of Mathematics, Ko\c{c} University, \.{I}stanbul 34450, T\"{u}rkiye}
\email{varolgunesu@gmail.com}

\date{}

\begin{document}

\title[Zariski descent via $A_\infty$-modules]{Zariski descent via $A_\infty$-modules, with a view toward homological mirror symmetry}

\begin{abstract}

We formulate Zariski descent for complexes of sheaves on a scheme over a field in terms of $A_\infty$-modules.
For a Zariski open cover with affine finite intersections, we show that the derived $\infty$-category of complexes with quasi-coherent cohomology is the limit of the $\infty$-categories of $A_\infty$-modules over the coordinate rings of the intersections, taken along extension of scalars. We also show that a strict diagram of $A_\infty$-algebras with cohomology concentrated in degree zero can be replaced by the diagram of its cohomology algebras without changing this limit.
When the cohomology algebras form the restriction diagram of coordinate rings for an open cover with affine finite intersections, the limit of a homotopy coherent diagram of $A_\infty$-modules whose cohomologies are concentrated in degree zero corresponds to the quasi-coherent sheaf obtained by gluing their cohomology modules.
Analogous statements hold for perfect complexes and complexes with bounded coherent cohomology.
We illustrate how these results are used in homological mirror symmetry by an explicit computation.

\end{abstract}

\maketitle

\tableofcontents

\section{Introduction}

A quasi-coherent sheaf on a scheme can be described by sheaves on an open cover and isomorphisms on their overlaps satisfying the cocycle condition.
For complexes of sheaves, descent must also account for chain homotopies and their higher compatibility conditions.
The resulting gluing problem is expressed by a homotopy limit of the categories on the open sets and their intersections.
On an affine scheme $\operatorname{Spec}(R)$, the derived $\infty$-category of complexes with quasi-coherent cohomology is equivalent to the derived $\infty$-category of $R$-modules, obtained from complexes by inverting quasi-isomorphisms.
Restriction to an affine open subset corresponds to derived extension of scalars.

We describe this descent in terms of $A_\infty$-modules because the local data in Floer theory arise in this form.
The local algebras are endomorphism $A_\infty$-algebras, and we consider $A_\infty$-modules over them.

Several established constructions provide the foundations.
Drinfeld's dg quotient realizes localization by acyclic objects \cite{Drinfeld_quotients}, and the theory of $A_\infty$-modules provides resolutions and invariance under quasi-isomorphisms of algebras \cite{KellerAInfinity2001}.
Block--Holstein--Wei construct totalizations and twisted-complex models for descent \cite{BHW17}, while Arkhipov--{\O}rsted identify an explicit model for homotopy limits of arbitrary strict cosimplicial dg categories \cite[Proposition~4.0.2]{Arkhipov_Orsted_Ainf}.
For geometric descent, we use the unbounded descent theorem of Hall--Rydh for complexes on a ringed topos \cite{HallRydhPerfect}.

Let us now discuss the results announced in the abstract in more detail.
Throughout, $\K$ is a field, all schemes are $\K$-schemes, and all modules are right modules.
Our grading and set-theoretic conventions are collected at the end of the introduction.

\subsection*{Local module models}\label{subsec:intro-local-models}

We first specify the dg models used on the affine intersections.
For a unital associative $\K$-algebra $A$, regarded as a dg algebra concentrated in degree zero, let $\operatorname{Mod}_{\mathrm{dg}}(A)$ be the dg category of right dg $A$-modules.
Write $\operatorname{Ac}(A)$ for its full dg subcategory of acyclic modules and $\operatorname{hProj}(A)$ for its full dg subcategory of h-projective modules.
We also use the dg category $\operatorname{Mod}_{A_\infty}(A)$ of cohomologically unital right $A_\infty$-modules, with the usual complexes of all $A_\infty$-premorphisms.
Cohomological unitality means that the unit of $A$ acts as the identity on the cohomology of each module.

Keller identifies the ordinary derived category with the homotopy category of cohomologically unital $A_\infty$-modules \cite[Section~4.3, theorem~(a)]{KellerAInfinity2001}.
The following theorem specifies the dg functors between the three models used in descent and identifies their perfect objects.

\theoremstyle{plain}
\begin{thm}[Theorems~\ref{thm:hproj-localization} and \ref{thm:hproj-ainf}, Corollary~\ref{cor:local-perfect-comparison}]\label{thm:a}
Let $A$ be a unital associative $\K$-algebra.
The canonical dg functors
\[
q\colon\operatorname{hProj}(A)\longrightarrow\operatorname{Mod}_{\mathrm{dg}}(A)/\operatorname{Ac}(A),
\qquad
I_A\colon\operatorname{hProj}(A)\longrightarrow\operatorname{Mod}_{A_\infty}(A)
\]
are quasi-equivalences.
Moreover, $I_A$ restricts to a quasi-equivalence
\[
\operatorname{Perf}(A)\xrightarrow{\simeq}\operatorname{Perf}_{A_\infty}(A),
\]
where $\operatorname{Perf}(A)\subseteq\operatorname{hProj}(A)$ and $\operatorname{Perf}_{A_\infty}(A)\subseteq\operatorname{Mod}_{A_\infty}(A)$ are the full dg subcategories whose objects are compact in the corresponding derived $\infty$-categories.
\end{thm}

Here $q$ is the restriction of the dg quotient functor to h-projective modules, and $I_A$ regards a dg module as an $A_\infty$-module.

\begin{rem}
For an associative algebra $A$, $\operatorname{Perf}(A)$ may equivalently be modeled by bounded complexes of finitely generated projective right $A$-modules.
\end{rem}

\subsection*{Descent from affine intersections}\label{subsec:intro-geometric-descent}

Let $X$ be a scheme.
We write $\mathrm{QCoh}(X)$ for the dg quotient of the dg category of unbounded complexes of $\mathcal O_X$-modules with quasi-coherent cohomology sheaves by its full dg subcategory of acyclic complexes.
The full dg subcategory $\mathrm{Perf}(X)$ consists of objects locally quasi-isomorphic to bounded complexes of finite-rank locally free $\mathcal O_X$-modules.
If $X$ is locally Noetherian, $\mathrm{Coh}(X)$ denotes the full dg subcategory of complexes with bounded coherent cohomology.
Their dg nerves are denoted by $\mathrm{QCoh}_\infty(X)$, $\mathrm{Perf}_\infty(X)$, and $\mathrm{Coh}_\infty(X)$, respectively.

For a set-indexed Zariski open cover $\{U_i\}_{i\in I}$, put
\[
U_{\mathbf i}=U_{i_0}\cap\cdots\cap U_{i_n},
\qquad
U_n=\coprod_{\mathbf i\in I^{n+1}}U_{\mathbf i}.
\]
All ordered tuples, including repetitions, occur in the \v{C}ech nerve $U_\bullet$.
Restriction on the intersections gives the strict cosimplicial dg category
\[
\mathcal G^n=\prod_{\mathbf i\in I^{n+1}}\mathrm{QCoh}(U_{\mathbf i}).
\]
Its totalization consists of local complexes with gluing maps and higher homotopies.
The restriction dg functor $r\colon\mathrm{QCoh}(X)\to\operatorname{Tot}(\mathcal G^\bullet)$ is defined in \eqref{eq:qcoh-restriction-totalization}.

To express the local categories in terms of modules, assume now that every finite intersection $U_{\mathbf i}$ is affine, and set
\[
R_{\mathbf i}=\Gamma(U_{\mathbf i},\mathcal O_{U_{\mathbf i}}),
\qquad
\mathcal H^n=\prod_{\mathbf i\in I^{n+1}}\operatorname{hProj}(R_{\mathbf i}).
\]
The assumption on intersections holds for an affine open cover of a scheme with affine diagonal, in particular for an affine open cover of a separated scheme.
On h-projective modules, ordinary tensor product computes derived extension of scalars.
Along the restriction maps of the coordinate rings, these functors form the pseudo-cosimplicial dg category $\mathcal H^\bullet$.
The composition isomorphisms are the normalized tensor associators of Definition~\ref{def:hproj-cech-diagram}, and the identity transitions are strict.
Let $\mathcal H_\infty^\bullet$ be the associated diagram of $\infty$-categories, with value $N_{\mathrm{dg}}(\mathcal H^n)$ at $[n]$, and write
\[
\operatorname{Mod}_\infty(R)=N_{\mathrm{dg}}(\operatorname{Mod}_{A_\infty}(R)),
\qquad
\operatorname{Perf}_\infty(R)=N_{\mathrm{dg}}(\operatorname{Perf}_{A_\infty}(R)).
\]
Sheafification on the affine intersections and its compatibility with restriction define a pseudonatural map $s^\bullet\colon\mathcal H^\bullet\to\mathcal G^\bullet$, whose totalization is the dg functor
\[
\operatorname{Tot}(s^\bullet)\colon\operatorname{Tot}(\mathcal H^\bullet)\longrightarrow\operatorname{Tot}(\mathcal G^\bullet)
\]
of \eqref{eq:qcoh-totalization-comparison}.
The next theorem identifies the limit of the local module categories with $\mathrm{QCoh}_\infty(X)$.

\begin{thm}[Theorem~\ref{thm:qcoh-local-model} and Corollary~\ref{cor:qcoh-heart-descent}]\label{thm:b}
Let $\{U_i\}_{i\in I}$ be a set-indexed Zariski open cover of $X$ with affine finite intersections.
The functors $r$ and $\operatorname{Tot}(s^\bullet)$ give a zigzag of dg quasi-equivalences
\[
\mathrm{QCoh}(X)
\xrightarrow[\;r\;]{\;\simeq\;}\operatorname{Tot}(\mathcal G^\bullet)
\xleftarrow[\;\operatorname{Tot}(s^\bullet)\;]{\;\simeq\;}\operatorname{Tot}(\mathcal H^\bullet),
\]
which induces an equivalence of presentable stable $\infty$-categories
\[
\mathrm{QCoh}_\infty(X)
\simeq N_{\mathrm{dg}}\!\left(\operatorname{Tot}(\mathcal H^\bullet)\right).
\]

Furthermore, there are equivalences of presentable stable $\infty$-categories
\[
\begin{aligned}
N_{\mathrm{dg}}\!\left(\operatorname{Tot}(\mathcal H^\bullet)\right)\simeq\lim_{N(\Delta)}\mathcal H_\infty^\bullet \simeq\lim_{[n]\in\Delta}\prod_{\mathbf i\in I^{n+1}}\operatorname{Mod}_\infty(R_{\mathbf i}).
\end{aligned}
\]

The combined equivalence \(
\mathrm{QCoh}_\infty(X)
\simeq \lim_{[n]\in\Delta}\prod_{\mathbf i\in I^{n+1}}\operatorname{Mod}_\infty(R_{\mathbf i})
\) is $t$-exact for the standard $t$-structure on $\mathrm{QCoh}_\infty(X)$ and the pointwise $t$-structure on the limit.
It induces an equivalence of hearts
\[
\mathrm{QCoh}_\infty(X)^\heartsuit
\simeq\lim_{[n]\in\Delta}\prod_{\mathbf i\in I^{n+1}}N\!\left(\operatorname{Mod}(R_{\mathbf i})\right),
\]
where the left hand side is nothing but the ordinary category of quasi-coherent sheaves.
\end{thm}

Theorems~\ref{thm:a} and~\ref{thm:b}, together with the locality of perfectness \cite[Tag~08CN]{stacks-project}, give the following consequence.

\begin{cor}[Corollary~\ref{cor:perf-descent}]\label{cor-perf-descent}
Under the hypotheses of Theorem~\ref{thm:b}, there are equivalences of small idempotent-complete stable $\infty$-categories
\[
\begin{aligned}
\mathrm{Perf}_\infty(X)
&\simeq\lim_{[n]\in\Delta}\prod_{\mathbf i\in I^{n+1}}\operatorname{Perf}_\infty(R_{\mathbf i})\\
&\simeq\lim_{[n]\in\Delta}\prod_{\mathbf i\in I^{n+1}}N_{\mathrm{dg}}\!\left(\operatorname{Perf}(R_{\mathbf i})\right).
\end{aligned}
\]
\end{cor}

A finite subcover combines the local cohomological bounds into a uniform bound on the glued object, giving the following coherent version of Theorem~\ref{thm:b}.

\begin{cor}[Theorem~\ref{thm:coh-descent} and Corollary~\ref{cor:coherent-heart-descent}]\label{cor-coh-descent}
Under the hypotheses of Theorem~\ref{thm:b}, assume additionally that $X$ is locally Noetherian and that the cover admits a finite subcover.
Let $\mathcal H_{\mathrm{coh}}^n\subseteq\mathcal H^n$ be the full dg subcategory of tuples whose components have bounded finitely generated cohomology, and put $\mathcal G_{\mathrm{coh}}^n=\prod_{\mathbf i\in I^{n+1}}\mathrm{Coh}(U_{\mathbf i})$.
The functors $r$ and $\operatorname{Tot}(s^\bullet)$ restrict to a zigzag of dg quasi-equivalences
\[
\mathrm{Coh}(X)
\xrightarrow[\;r\;]{\;\simeq\;}\operatorname{Tot}(\mathcal G_{\mathrm{coh}}^\bullet)
\xleftarrow[\;\operatorname{Tot}(s^\bullet)\;]{\;\simeq\;}\operatorname{Tot}(\mathcal H_{\mathrm{coh}}^\bullet).
\]
There are equivalences of stable $\infty$-categories
\[
\begin{aligned}
\mathrm{Coh}_\infty(X)
&\simeq N_{\mathrm{dg}}\!\left(\operatorname{Tot}(\mathcal H_{\mathrm{coh}}^\bullet)\right)\\
&\simeq\lim_{[n]\in\Delta}\prod_{\mathbf i\in I^{n+1}}N_{\mathrm{dg}}\!\left(\operatorname{Mod}_{A_\infty}^{\mathrm{coh}}(R_{\mathbf i})\right).
\end{aligned}
\]
These equivalences are $t$-exact and induce an equivalence of hearts
\[
\mathrm{Coh}_\infty(X)^\heartsuit
\simeq\lim_{[n]\in\Delta}\prod_{\mathbf i\in I^{n+1}}N\!\left(\operatorname{Mod}^{\mathrm{fg}}(R_{\mathbf i})\right).
\]
Here $\operatorname{Mod}_{A_\infty}^{\mathrm{coh}}(R)$ is the full dg subcategory on modules with bounded finitely generated cohomology, and $\operatorname{Mod}^{\mathrm{fg}}(R)$ is the ordinary category of finitely generated modules.
The heart is the ordinary category of coherent sheaves on $X$.
For locally Noetherian $X$, the displayed equivalence of hearts holds for every set-indexed Zariski open cover with affine finite intersections (Corollary~\ref{cor:coherent-heart-descent}).
\end{cor}

\subsection*{Reduction to degree-zero cohomology}\label{subsec:intro-degree-zero}

The local algebras in an application may be $A_\infty$-algebras whose cohomology is concentrated in degree zero.
We call them \emph{cohomologically discrete}.
To use the degree-zero cohomology algebras in descent, we must also compare the transition morphisms.
Good truncation gives a natural zigzag of objectwise quasi-isomorphisms between a strict diagram $A_\bullet$ of such algebras and its degree-zero cohomology diagram $H^0(A_\bullet)$ (Lemma~\ref{lem:strict-zigzag}).

We write $\mathsf{Alg}_{A_\infty}$ for the ordinary category of uncurved strictly unital $A_\infty$-algebras and strictly unital $A_\infty$-morphisms.
A strict diagram in this category satisfies the identity and composition laws as equalities.
Its transition morphisms may have nonzero higher components.
For an $A_\infty$-algebra $A$, let $\operatorname{Mod}_\infty(A)$ be the dg nerve of the category $\operatorname{Mod}_{A_\infty}(A)$ of cohomologically unital right modules with all premorphisms.
For a strict diagram $A_\bullet\colon J\to\mathsf{Alg}_{A_\infty}$ indexed by a small category $J$, with each $A_i$ cohomologically discrete, the left adjoints to restriction of scalars form the covariant diagram $\operatorname{Mod}_\infty(A_\bullet)\colon N(J)\to\mathsf{Cat}_\infty$ constructed in Subsections~\ref{subsec:compatible-families} and~\ref{subsec:degree-zero-reduction}.

\begin{defn}\label{def:intro-compatible-family}
Let $J$ be a small category, let $A_\bullet\colon J\to\mathsf{Alg}_{A_\infty}$ be a strict cohomologically discrete diagram, and set
\[
\mathcal M(A_\bullet):=\lim_{N(J)}\operatorname{Mod}_\infty(A_\bullet).
\]
Equation~\eqref{eq:limit-cocartesian-sections} identifies $\mathcal M(A_\bullet)$ with the $\infty$-category of compatible families of right $A_\bullet$-modules in Definition~\ref{def:compatible-family}.
For $E\in\mathcal M(A_\bullet)$, write $E_i:=\operatorname{ev}_i(E)$.
Put $R_\bullet=H^0(A_\bullet)$, so that $R_i=H^0(A_i)$.
If every $R_i$ is right Noetherian, write $\mathcal M^{\mathrm{coh}}(A_\bullet)$ for the full subcategory spanned by the families $E$ for which the cohomology of each $E_i$ is bounded and every $H^q(E_i)$ is finitely generated over $R_i$.
The cohomological bound may depend on $i$.
\end{defn}

A compatible module family is \emph{vertexwise discrete} when each underlying module complex has cohomology concentrated in degree zero; Definition~\ref{def:vertexwise-discrete} gives the general formulation.
Suppose that each transition $R_i\to R_j$ makes $R_j$ flat as a left $R_i$-module.
Then derived extension of scalars along $R_i\to R_j$ is $t$-exact.
On the hearts it is ordinary extension of scalars, $M\mapsto M\otimes_{R_i}R_j$.
These functors form the diagram
\[
\operatorname{Mod}^{\heartsuit}(R_\bullet)\colon N(J)\longrightarrow\mathsf{Cat}_\infty,
\qquad
i\longmapsto N(\operatorname{Mod}(R_i)).
\]

\begin{thm}[Theorem~\ref{thm:ordinary-reduction}, Proposition~\ref{prop:flat-module-limit-heart}, and Corollary~\ref{cor:coherent-reduction}]\label{thm:c}
Let $J$ be a small category, and let $A_\bullet\colon J\to\mathsf{Alg}_{A_\infty}$ be a strict diagram of cohomologically discrete $A_\infty$-algebras.
Put $R_\bullet=H^0(A_\bullet)$, so that $R_i=H^0(A_i)$.
There is an equivalence of presentable stable $\infty$-categories
\[
\mathcal M(A_\bullet)\simeq\mathcal M(R_\bullet).
\]
If every transition homomorphism $R_i\to R_j$ makes $R_j$ flat as a left $R_i$-module, both sides carry pointwise $t$-structures characterized by the cohomology of the underlying module complexes, and this equivalence is $t$-exact.
For these $t$-structures, the heart consists precisely of the vertexwise discrete compatible families, and there is a canonical equivalence
\[
\mathcal M(A_\bullet)^\heartsuit\simeq\lim_{N(J)}\operatorname{Mod}^{\heartsuit}(R_\bullet).
\]
Under this flatness hypothesis, if every $R_i$ is right Noetherian, the first equivalence restricts to the coherent subcategories and identifies their hearts with the compatible families of finitely generated right $R_i$-modules.
\end{thm}

When the degree-zero cohomology diagram is the restriction diagram of coordinate rings for an open cover with affine finite intersections, combining Theorems~\ref{thm:b} and \ref{thm:c} identifies compatible families of modules with complexes of sheaves.
The corresponding statements for perfect and bounded coherent complexes use Corollaries~\ref{cor-perf-descent} and~\ref{cor-coh-descent}.
The category $\Delta_I$ indexes the ordered intersections, with objects $([n],\mathbf i)$ for $\mathbf i\in I^{n+1}$ and arrows as in Remark~\ref{rem:cech-indexing}.
We write the value of a diagram at $([n],\mathbf i)$ with subscript $\mathbf i$.

\begin{cor}[Corollaries~\ref{cor:geometric-module-reduction} and~\ref{cor:perf-descent-commutative}]\label{cor-thm-c}
Let $\{U_i\}_{i\in I}$ be a set-indexed Zariski open cover of $X$ whose finite intersections are affine.
Let $A_\bullet\colon\Delta_I\to\mathsf{Alg}_{A_\infty}$ be a strict cohomologically discrete diagram equipped with an isomorphism
\[
H^0(A_\bullet)\cong R_\bullet
\]
to the restriction diagram $R_{\mathbf i}=\Gamma(U_{\mathbf i},\mathcal O_{U_{\mathbf i}})$.
There is a $t$-exact equivalence
\[
\mathcal M(A_\bullet)\simeq\mathrm{QCoh}_\infty(X).
\]
On hearts, it sends a vertexwise discrete compatible family $E$ to the quasi-coherent sheaf obtained by gluing the modules $H^0(E_{\mathbf i})$ with their extension-of-scalars identifications.
There is also an equivalence of stable $\infty$-categories
\[
\mathcal P(A_\bullet)\simeq\mathrm{Perf}_\infty(X),
\]
where $\mathcal P(A_\bullet)\subseteq\mathcal M(A_\bullet)$ is the full subcategory of the families whose components $E_{\mathbf i}$ are perfect, that is, lie in the thick subcategory of $\operatorname{Mod}_\infty(A_{\mathbf i})$ generated by the regular module.
If $X$ is locally Noetherian and the cover admits a finite subcover, the first equivalence restricts to a $t$-exact equivalence
\[
\mathcal M^{\mathrm{coh}}(A_\bullet)\simeq\mathrm{Coh}_\infty(X).
\]
For locally Noetherian $X$, the sheaf corresponding to a vertexwise discrete family is coherent exactly when every $H^0(E_i)$ is finitely generated over $R_i$.
\end{cor}

\subsection*{Totalization of \texorpdfstring{$A_\infty$}{A-infinity}-categories}\label{subsec:intro-totalization}

Section~\ref{sec-A-side} applies the preceding results to categories of $A_\infty$-modules.
The modules over each local $A_\infty$-algebra form a dg category.
Theorem~\ref{thm:d} gives a totalization construction for pseudo-cosimplicial $A_\infty$-categories, where the local higher operations enter both the descent equations and the operations on morphisms.
We assume here that every transition functor is strict, and impose the compatibility condition below on the isomorphisms identifying successive transitions.

Let $\mathsf{A_\infty Cat}_{\mathrm{str},\K}$ denote the ordinary category of small, uncurved, strictly unital $A_\infty$-categories over $\K$ and \emph{strict, strictly unital} functors.
Write $\mathsf{Cat}_{A_\infty,\K}$ for its $\infty$-categorical localization at quasi-equivalences in the sense of \cite[Definition~1.3.4.1]{Lurie_HA}, and $[C]$ for the image of $C$.

\begin{thm}[Proposition~\ref{prop:associativity}, Theorem~\ref{thm:quasi_iso}, and Theorem~\ref{thm:ainf-totalization-limit}]\label{thm:d}
Let $C^\bullet$ be a normalized pseudo-cosimplicial diagram of small, uncurved, strictly unital $A_\infty$-categories over $\K$.
For each map $\sigma\colon[m]\to[n]$ in $\Delta$, assume that the transition functor $\sigma_*\colon C^m\to C^n$ is strictly unital and strict, meaning that $(\sigma_*)^d=0$ for $d\geq2$.
Suppose that the composition isomorphisms
\[
\Phi_{\tau,\sigma}\colon\tau_*\sigma_*\Longrightarrow(\tau\sigma)_*
\]
have closed degree-zero components with two-sided inverses under $\mu^2$, and that
\[
\mu^d(a_d,\ldots,c,\ldots,a_1)=0\qquad(d\geq3)
\]
whenever $c$ is a component of some $\Phi_{\tau,\sigma}$, as in Definition~\ref{defn:pseudo_cosimplicial}.
Then the descent data of Definition~\ref{def:tot}, satisfying \eqref{eq:ainf-tot-MC}, and the operations~\eqref{eq:tot-insertion} define a strictly unital $A_\infty$-category $\operatorname{Tot}(C^\bullet)$ with
\[
\Hom^m_{\operatorname{Tot}(C^\bullet)}((X,x),(Y,y))
=\prod_{n\geq0}\Hom_{C^n}^{m-n}(L_nX,R_nY),
\]
where $(X,x)$ and $(Y,y)$ are objects with their descent data, and $L_n,R_n$ are the first and last vertex functors of \eqref{eq:boundary-functors}.
Every higher operation is a finite sum in each cosimplicial degree.
The evaluation cone of Definition~\ref{def:evaluation-cone}, whose component at $[n]$ is represented by $(X,x)\mapsto L_nX$, induces an equivalence
\[
[\operatorname{Tot}(C^\bullet)]
\simeq\lim_{[n]\in\Delta}[C^n]
\quad\text{in }\mathsf{Cat}_{A_\infty,\K}.
\]
Here $[n]\mapsto[C^n]$ denotes the diagram associated to $C^\bullet$ in Theorem~\ref{thm:ainf-totalization-limit}.
When the local categories are dg, the displayed vanishing condition is automatic and this construction recovers dg totalization.
\end{thm}

We prove the homotopy-limit property by reduction to dg categories.
Using Horel's operadic rectification \cite[Section~3]{Horel2015}, we obtain a natural zigzag of quasi-equivalences between an $A_\infty$-category and a dg category, with both arrows surjective on objects and on morphism complexes in every degree.
We show that totalization preserves levelwise quasi-equivalences with these properties, and then apply the dg totalization theorem of Arkhipov--{\O}rsted \cite[Proposition~4.0.2]{Arkhipov_Orsted_Ainf}.
The description of totalization as an end of categories of simplex diagrams identifies the limit cone.
Appendix~\ref{section:holim} treats the dg specialization and identifies the restriction and sheafification functors used in descent.
The rest of the paper uses only the dg homotopy-limit theorem (Theorem~\ref{thm:bhw-tot}), including the Floer-theoretic application in Section~\ref{sec-A-side}, where we glue the dg categories of modules over the wrapped Fukaya categories.
Remark~\ref{rem:intro-cech-supports} compares this totalization with the \v{C}ech construction for Fukaya categories with supports.
For compact subsets of a closed symplectic manifold, Abouzaid--Groman--Varolgunes construct $A_\infty$-categories over the Novikov ring with a common set of objects.
The restriction functors are strict, act as the identity on objects, and compose strictly \cite[Theorem~1.2]{AGVFukayaSupports2026}.
For a weakly involutive cover, the descent theorem \cite[Theorem~1.4]{AGVFukayaSupports2026} identifies the category of the union with a \v{C}ech $A_\infty$-category; its counterpart for dg categories is the \v{C}ech subcategory of Subsection~\ref{subsec:cech-subcategory}, a full subcategory of the totalization and hence of the homotopy limit.

\begin{rem}\label{rem:intro-cech-supports}
The descent theorem of \cite{AGVFukayaSupports2026} involves no units, whereas the comparison with Subsection~\ref{subsec:cech-subcategory} does.
The \v{C}ech $A_\infty$-category has the common objects as its objects; its morphism complexes are the \v{C}ech complexes of the morphism complexes of the categories of the intersections, hence homotopy limits of these complexes.
The $A_\infty$-operations on the \v{C}ech category are induced by the operations of the categories on the intersections \cite[Subsection~8.1]{AGVFukayaSupports2026}.
For $A_\infty$-categories with this fixed set of objects, strict functors that are the identity on objects, and quasi-isomorphisms on morphism complexes as weak equivalences, homotopy limits are computed on morphism complexes by the operadic argument of \cite[Remarks~2.8 and~2.11]{Varolgunes_descent}, using normalized simplex cochains.
In this setting the \v{C}ech $A_\infty$-category is therefore the homotopy limit of the categories of the intersections.
This identification holds over a commutative ground ring and does not require units.
The totalization of Theorem~\ref{thm:d}, by contrast, is the homotopy limit with respect to quasi-equivalences, and its objects carry descent data whose first component represents an isomorphism in $H^0(C^1)$, so it presupposes units.
In Subsection~\ref{subsec:cech-subcategory}, a common object $X$ becomes an object of the totalization through the descent data $(\operatorname{id}_X,0,0,\ldots)$, and the \v{C}ech complexes are the morphism complexes between such objects because composition with $\operatorname{id}_X$ produces the two outer cofaces of the differential.
For dg categories, the homotopy limit for a fixed set of objects is thus the full subcategory, on the common objects, of the homotopy limit with respect to quasi-equivalences.
\end{rem}

\subsection*{An illustration in homological mirror symmetry}\label{subsec:intro-hms}

Our motivation comes from Floer theory.
We present an application in which the local categories are the categories of modules over the wrapped Fukaya categories of the pieces of a cover of a Weinstein manifold, and the local algebras are the endomorphism $A_\infty$-algebras of a reference Lagrangian.
Wrapped descent, stated as Conjecture~\ref{conj:wrapped-descent}, is a statement about these categories of modules, rather than about the wrapped Fukaya categories themselves: it expresses the category of modules over the wrapped Fukaya category of a Weinstein manifold, and likewise the category of perfect modules, as a homotopy limit over a Poisson commuting cover.
If the restrictions of the reference Lagrangian split-generate the wrapped Fukaya categories of the pieces, then the local categories are equivalent to the categories of modules over the local algebras.
When, in addition, these algebras are cohomologically discrete and their degree-zero cohomology diagram is the restriction diagram of coordinate rings for an open cover with affine finite intersections (see Remark~\ref{rem:restriction-open-immersion} for context), Theorems~\ref{thm:b} and~\ref{thm:c} identify the homotopy limit of the local categories with a category of sheaves.
When an object's local Floer cohomology is concentrated in degree zero, Corollary~\ref{cor-thm-c} identifies its image with the quasi-coherent sheaf obtained by gluing those cohomology modules.

In Section~\ref{sec-A-side}, we illustrate this in the simplest almost toric example whose mirror is not affine.
Let $M$ be the Weinstein four-manifold carrying an almost toric fibration over the plane with two nodal fibers whose invariant lines coincide.
We cover it by two pieces $K_1$ and $K_2$, each containing one nodal fiber; see Figure~\ref{fig:two-node-cover}.
The mirror of $M$ is the smooth surface $X=U_1\cup U_2$ obtained by gluing two copies of $\{xy\neq1\}\subset\mathbb A^2_\K$ along the complements of the lines $x=0$, by $(x,y)\mapsto(x^{-1},x^2y)$.
The surface $X$ is the complement of the curve $\{xy=1\}$ in the total space of $\mathcal O_{\mathbb P^1}(-2)$ \cite[Theorem~3.1]{Chan_An}.
The zero section $i\colon E\hookrightarrow X$ is isomorphic to $\mathbb P^1_\K$ and is the only complete curve in $X$.
Let $L\subset M$ be the reference section chosen in Subsection~\ref{subsec:two-node-setup}, and let $S\subset M$ be the Lagrangian sphere over the segment joining the two nodes, chosen disjoint from $L$.

Write $L_1,L_2,L_{12}$ for the restrictions of $L$ to the two pieces and their intersection.
Each $L_\nu$ split-generates the corresponding wrapped Fukaya category.
The endomorphism $A_\infty$-algebras of these sections are cohomologically discrete, and their degree-zero cohomology rings form the coordinate-ring diagram of $U_1$, $U_2$, and $U_1\cap U_2$.
For the pieces containing a node, we use results of Pomerleano \cite{Pomerleano_intrinsic} and of Pascaleff \cite{Pascaleff_binodal,Pascaleff_logCY}.
Evaluation on $L_\nu$ identifies the local module category with the category of modules over the endomorphism algebra of $L_\nu$.
These equivalences are compatible with restriction to the intersection.
Wrapped descent for the cover $\{K_1,K_2\}$ (Theorem~\ref{thm:two-node-descent}) and Corollary~\ref{cor-thm-c} now give an equivalence
\[
\Phi\colon\operatorname{Mod}_\infty(\mathcal W(M))\xrightarrow{\;\simeq\;}\mathrm{QCoh}_\infty(X)
\]
carrying the Yoneda module $\mathcal Y_L$ of $L$ to $\mathcal O_X$ (Proposition~\ref{prop:two-node-hms}).

Let $S_{12}$ be the restriction of $S$ to the intersection.
We grade $S$ so that $HW^*(L_{12},S_{12})$ is concentrated in degree zero.
Theorem~\ref{thm:sphere-mirror} computes the local Floer cohomology modules on the two charts and shows that their generators on the overlap differ by the transition function of $\mathcal O_E(-1)$.
Gluing these modules by Corollary~\ref{cor-thm-c} gives
\[
\Phi(\mathcal Y_S)\simeq i_*\mathcal O_E(-1).
\]
Hacking and Keating identify a matching sphere with $i_*\mathcal O_E(-1)$ under their mirror equivalence \cite[Proposition~5.2(1)]{HK_weinstein}.
In the $A_1$ case, Chan's SYZ transform gives $\mathcal O_E(-1)$ on the exceptional curve for a path of winding number one \cite[Theorem~4.1]{Chan_An}.

\subsection*{Relation to other work}\label{subsec:intro-related}

The $\infty$-categorical descent statement underlying Theorem~\ref{thm:b} follows from Hall--Rydh's unbounded descent theorem \cite[Lemma~1.6]{HallRydhPerfect}; it restricts to perfect complexes because perfectness is local.
Theorems~\ref{thm:a} and~\ref{thm:b} specify the dg models, the functors $r$ and $\operatorname{Tot}(s^\bullet)$, and the coherent identification of the local transitions with left adjoints of restriction.
Degree-zero reduction can likewise be approached through module categories over $E_1$-algebras \cite{Lurie_HA}.
Theorem~\ref{thm:c} gives a direct argument for strict diagrams of $A_\infty$-algebras and $A_\infty$-morphisms, keeping the module dg categories and restriction functors that arise in Floer theory.

Conjecture~\ref{conj:wrapped-descent} is a version of the statements of Morimura--Sibilla--Zhou \cite[Corollary~4.12]{MSZ_intersection} and Pascaleff \cite[Theorems~1.1 and~1.2]{Pascaleff_zariski} with a slightly different geometric condition, which is easier to state and might be easier to check in examples.
For a Weinstein manifold $W$ glued from $W_1$ and $W_2$ under the hypotheses of \cite[Corollary~4.12]{MSZ_intersection}, Morimura--Sibilla--Zhou identify the module category of $\mathcal W(W)$ with the fiber product
\[
\operatorname{Mod}_\infty(\mathcal W(W_1))\times_{\operatorname{Mod}_\infty(\mathcal W(W_1\cap W_2))}\operatorname{Mod}_\infty(\mathcal W(W_2))
\]
along Viterbo restriction.
They assume that no Reeb chord connects the ideal boundary of $W$ in $W_1\setminus W_2$ with that in $W_2\setminus W_1$; if the cocores of the critical handles of $W$ are properly embedded, which is a generic condition \cite[Section~1.3]{GPS_sectorial}, those not in $W_1$ are then orthogonal to those not in $W_2$ \cite[Lemma~4.10]{MSZ_intersection}.
When the complementary cobordism is Weinstein, Viterbo restriction to $W_i$ is the quotient by the cocores not in $W_i$ \cite[Proposition~11.2]{GPS_sectorial}. A lemma on quotients by mutually orthogonal subcategories \cite[Lemma~4.9]{MSZ_intersection} gives the fiber product.
Pascaleff passes to compact objects, that is, to perfect modules, and proves the fiber-product statement for open Riemann surfaces and, for covers adapted to an almost toric fibration, for exact log Calabi--Yau surfaces.
This argument applies to the cover of our example and gives Theorem~\ref{thm:two-node-descent}.

For log Calabi--Yau surfaces with maximal boundary and distinguished complex structure, homological mirror symmetry was proved by Hacking and Keating \cite{HK_logCY}: using a Lefschetz fibration on the mirror Weinstein four-manifold, they identify its wrapped Fukaya category with the derived category of coherent sheaves on the interior of the surface.
Pascaleff gives another proof of this equivalence, by Zariski descent \cite[Theorem~1.2]{Pascaleff_zariski}, and it is the proof closest to the point of view of this paper.

\subsection*{Structure of the paper}\label{subsec:paper-structure}

Section~\ref{sec-local-model} proves the local module equivalences.
Section~\ref{sec-descent} proves Zariski descent for complexes with quasi-coherent cohomology in the form of Theorem~\ref{thm:b}: it constructs the dg functors $r$ and $\operatorname{Tot}(s^\bullet)$, shows that they are quasi-equivalences, and restricts them to perfect and to bounded coherent complexes.
Section~\ref{sec-descent-reduction} proves degree-zero reduction and identifies the hearts under flatness.
Section~\ref{sec-A-side} constructs the mirror functor and computes the image of the Lagrangian sphere.
Appendix~\ref{sec:pseudo-tot} constructs the totalization of pseudo-cosimplicial $A_\infty$-categories and proves its limit property.
Appendix~\ref{section:holim} identifies the dg descent functors, and Appendix~\ref{section:dgnerveconservative} supplies the dg-nerve criteria used in those identifications.

\subsection*{Conventions}\label{subsec:conventions}

We use cohomological grading, with $(M[n])^q=M^{q+n}$ and $d_{M[n]}=(-1)^n d_M$.
For $A_\infty$-algebras, categories, functors, and right modules, we use Seidel's conventions \cite[Sections~1a, 1b, and~1j]{Seidel_Picard-Lefschetz}.
The inputs of $\mu^d$ are ordered as $a_d,\ldots,a_1$, its degree is $2-d$, and $\|a\|=|a|-1$ denotes reduced degree; a functor component $F^d$ has degree $1-d$.
Right-module operations $\mu_M^{r+1}(m,a_r,\ldots,a_1)$ have degree $1-r$.
For a dg category $\mathcal C$, the ordinary differential and composition are related to its $A_\infty$ operations by
\begin{equation}\label{eq:seidel-dg-convention}
d_{\mathcal C}a=(-1)^{|a|}\mu_{\mathcal C}^1(a),
\qquad b\circ a=(-1)^{|a|}\mu_{\mathcal C}^2(b,a).
\end{equation}
Thus a strict unit satisfies $\mu^2(a,e)=a$ and $\mu^2(e,a)=(-1)^{|a|}a$, as in \cite[Section~2a]{Seidel_Picard-Lefschetz}.
The bar-coordinate dictionaries for modules, premorphisms, and algebras are given in \eqref{eq:module-suspension}, \eqref{eq:premorphism-suspension}, and \eqref{eq:algebra-suspension}; dg differentials and compositions retain their ordinary meaning throughout.
For a homomorphism $A\to B$, extension of scalars is written $-\otimes_A B$.

Fix Grothendieck universes $\mathbb U\in\mathbb V$.
Schemes, algebras, and indexing categories are $\mathbb U$-small.
The module and sheaf categories use $\mathbb U$-small objects and are regarded as $\mathbb V$-small categories; presentability refers to $\mathbb U$.
We form the Dwyer--Kan model category of dg categories and the localization $\mathsf{Cat}_{A_\infty,\K}$ in $\mathbb V$.
We enlarge the ambient universe further when needed.
For diagrams of perfect objects, we use the full subcategories in $\mathbb V$.
After localization these subcategories admit $\mathbb U$-small models.

A \emph{dg quasi-equivalence} is a dg functor that induces quasi-isomorphisms on all morphism complexes and an essentially surjective functor on the homotopy categories $H^0$; we use the term \emph{quasi-equivalence} in the same sense for $A_\infty$-functors.
The notation $\mathcal C\simeq_{\mathrm{DK}}\mathcal D$ means an equivalence in the localization of dg categories at quasi-equivalences, represented by a zigzag of dg quasi-equivalences.
Pretriangulated dg categories, and dg categories admitting shifts, are defined in Definition~\ref{def:pretriangulated}.

We index $t$-structures cohomologically.
For a category $\mathcal C$ equipped with one of the standard derived $t$-structures or the induced pointwise $t$-structures used here, $\mathcal C_{\leq0}$ and $\mathcal C_{\geq0}$ denote the full subcategories of objects whose cohomology objects vanish in positive degrees and in negative degrees, respectively.
Thus $\mathcal C_{\leq0}$ is the subcategory denoted $\mathcal C_{\geq0}$ in the homological convention of \cite[Section~1.2.1]{Lurie_HA}.
The \emph{standard} $t$-structures on derived $\infty$-categories of modules and of sheaves are defined in this way by the cohomology modules and the cohomology sheaves of the underlying complexes.

\begin{rem}\label{rem:cech-indexing}
In the geometric statements, $I$ indexes the open cover and $U_\bullet$ denotes its ordered \v{C}ech nerve.
The \v{C}ech limits use the full simplex category $\Delta$.
The category $\Delta_I$ indexes individual intersections.
Its objects are pairs $([n],\mathbf i)$ with $\mathbf i\in I^{n+1}$.
For $\sigma\colon[m]\to[n]$, the arrow over $\sigma$ with target $([n],\mathbf i)$ has source $([m],\mathbf i\circ\sigma)$.
Write $\pi\colon\Delta_I\to\Delta$ for the projection.
When the intersections are affine, restriction of coordinate rings gives the diagram
\[
R_\bullet\colon\Delta_I\longrightarrow\mathsf{Alg}_\K,
\qquad
([n],\mathbf i)\longmapsto R_{\mathbf i}=\Gamma(U_{\mathbf i},\mathcal O_{U_{\mathbf i}}),
\]
where $\mathsf{Alg}_\K$ is the category of unital associative $\K$-algebras and unital homomorphisms.

For a finite cover with affine finite intersections, each $U_n$ is affine and
\[
R_n=\Gamma(U_n,\mathcal O_{U_n})=\prod_{\mathbf i\in I^{n+1}}R_{\mathbf i}.
\]
Remark~\ref{rem:finite-cover-products} describes the corresponding module-category diagrams over $\Delta$.
For any index set $I$, Lemma~\ref{lem:cech-indexing-comparison} computes the right Kan extension of a diagram $F\colon N(\Delta_I)\to\mathsf{Cat}_\infty$ along $N(\pi)$ by taking the product over all tuples at each \v{C}ech level.
The limit of this cosimplicial diagram is equivalent to $\lim_{N(\Delta_I)}F$.
For a diagram indexed by the nonempty finite subsets of $I$, pullback along $([n],\mathbf i)\mapsto\{i_0,\ldots,i_n\}$ preserves its limit.
This last comparison relates the indexing for wrapped descent in Section~\ref{sec-A-side} to the ordered \v{C}ech nerve.
\end{rem}

\subsection*{Acknowledgments} We thank Bertrand Toën for a useful email correspondence. U.V. was supported by T\"{U}B\.{I}TAK grants no. 124F451 and 225N333.

We developed the main ideas of this work and prepared the original manuscript. We used ChatGPT Astra and Claude Fable primarily to assist with revising and polishing the exposition, and also to help develop some arguments and identify and check relevant references. We reviewed and revised the resulting material, determined the final content, and take full responsibility for the manuscript.

\section{Modules and dg localization}\label{sec-local-model}

Let $A$ be a unital associative algebra over the field $\K$, regarded as a dg algebra concentrated in degree zero.
In this section, we prove that the dg functors $q$ and $I_A$ in Theorem~\ref{thm:a} are quasi-equivalences.
Bar rectification supplies h-projective representatives; quasi-full faithfulness of $q$ follows from Drinfeld's description of the quotient, and that of $I_A$ from its adjunction with rectification.
All modules in this section are right modules.

\subsection{Differential graded modules and \texorpdfstring{$A_\infty$}{A-infinity}-modules}\label{subsec:dg-ainfty-modules}

Write $\operatorname{Mod}_{\mathrm{dg}}(A)$ for the dg category of unbounded unital dg $A$-modules.
For $P,Q\in\operatorname{Mod}_{\mathrm{dg}}(A)$, its morphism complex $\Hom_A(P,Q)$ consists of homogeneous right $A$-linear maps, with differential
\[
\partial(f)=d_Qf-(-1)^{|f|}fd_P.
\]
A dg module is \emph{acyclic} if its underlying complex has zero cohomology; these modules form a full dg subcategory $\operatorname{Ac}(A)$.
A closed degree-zero map $f\colon P\to Q$ is a quasi-isomorphism precisely when its mapping cone $\cone(f)$ is acyclic.

\begin{defn}\label{def:hprojective}
A dg $A$-module $P$ is \emph{h-projective} if $\Hom_A(P,N)$ is acyclic for every $N\in\operatorname{Ac}(A)$.
Write $\operatorname{hProj}(A)$ for the full dg subcategory of such modules.
\end{defn}

Since $\Hom_A(P,-)$ commutes with mapping cones, this condition is equivalent to requiring it to preserve quasi-isomorphisms.
In Corollary~\ref{cor:inclusion-fully-faithful}, we apply the following lemma to the rectification counit for an h-projective module.

\begin{lem}\label{lem:hproj-qiso}
A quasi-isomorphism $f\colon P\to Q$ between h-projective dg $A$-modules is a chain homotopy equivalence.
\end{lem}
\begin{proof}
The module $\cone(f)$ is acyclic and h-projective, since h-projective modules are closed under shifts and cones.
Hence $\Hom_A(\cone(f),\cone(f))$ is acyclic, so the identity of $\cone(f)$ is null-homotopic.
The cone triangle then makes $f$ invertible in $H^0(\operatorname{Mod}_{\mathrm{dg}}(A))$, which is exactly the assertion.
\end{proof}

We use Seidel's convention for right $A_\infty$-modules \cite[Section~1j]{Seidel_Picard-Lefschetz}, with the module input first and the algebra inputs indexed from right to left:
\[
\mu_M^{r+1}\colon M\otimes A^{\otimes r}\longrightarrow M,
\qquad |\mu_M^{r+1}|=1-r,
\qquad r\geq0.
\]
The underlying complex has differential $d_M(m)=(-1)^{|m|}\mu_M^1(m)$.
Since $A$ is concentrated in degree zero, $\mu_M^2$ induces a right $A$-action on $H^*(M)$; we call $M$ \emph{cohomologically unital} when
\[
H^*(\mu_M^2(-,1_A))=\operatorname{id}_{H^*(M)}.
\]
Let $\operatorname{Mod}_{A_\infty}(A)$ denote the dg category of these modules with all premorphisms.
We use the bar coordinates specified in Subsection~\ref{subsec:local-comparison} for its morphism complexes; their differential and composition are \eqref{eq:ainf-morphism-differential} and \eqref{eq:premorphism-composition}.
In these coordinates, the identity premorphism is $(\operatorname{id}_M,0,0,\ldots)$.

A unital dg module $M$ defines an $A_\infty$-module by
\[
\mu_M^1(m)=(-1)^{|m|}d_Mm,
\qquad \mu_M^2(m,a)=ma,
\qquad \mu_M^{r+1}=0\quad(r\geq2).
\]
This gives the dg functor
\begin{equation}\label{eq:functor-I}
I_A\colon\operatorname{Mod}_{\mathrm{dg}}(A)\longrightarrow\operatorname{Mod}_{A_\infty}(A),
\end{equation}
which sends a homogeneous $A$-linear map $f$ to the bar premorphism $(f,0,0,\ldots)$.
We will show that its restriction to $\operatorname{hProj}(A)$ is a quasi-equivalence.

\subsection{Dg quotients}\label{subsec:dg-quotients}

Localization at quasi-isomorphisms can be expressed by making acyclic modules contractible.
We first recall the quotient construction for a general full dg subcategory, keeping the explicit presentation that will later be used to define sheafification and restriction on the quotients.

\begin{defn}
An object $X$ of a dg category $\mathcal C$ is \emph{contractible} if there is an endomorphism $h$ of degree $-1$ with $dh=\operatorname{id}_X$.
\end{defn}

For a full dg subcategory $\mathcal N\subset\mathcal C$, we use Drinfeld's explicit quotient $\mathcal C/\mathcal N$, obtained by freely adjoining a contracting homotopy for each object of $\mathcal N$ \cite[Section~3.1 and Theorem~3.4]{Drinfeld_quotients}.
The homotopical flatness hypothesis of that theorem is automatic over the field $\K$.

\begin{cons}
Let $\mathcal C$ be a small dg category over $\K$, and let $\mathcal N\subset\mathcal C$ be full.
Set $\operatorname{Ob}(\mathcal Q)=\operatorname{Ob}(\mathcal C)$ and adjoin an endomorphism $\epsilon_Z$ of degree $-1$ for every $Z\in\operatorname{Ob}(\mathcal N)$.
The graded morphism spaces are
\begin{equation}\label{eq:drinfeld-graded-hom}
\begin{aligned}
\Hom_{\mathcal Q}(X,Y)
={}&\bigoplus_{n\geq0}\ 
\bigoplus_{Z_1,\ldots,Z_n\in\operatorname{Ob}(\mathcal N)}
\Hom_{\mathcal C}(Z_n,Z_{n+1})\otimes_\K
\\
&\qquad\bigotimes_{i=n,\ldots,1}
(\K\epsilon_{Z_i}\otimes_\K\Hom_{\mathcal C}(Z_{i-1},Z_i)),
\end{aligned}
\end{equation}
where $Z_0=X$, $Z_{n+1}=Y$, and the factors indexed by $i$ are ordered from $n$ down to $1$.
The summand for $n=0$ is $\Hom_{\mathcal C}(X,Y)$.
Repeated objects and identity morphisms are allowed.
For homogeneous $f_i\in\Hom_{\mathcal C}(Z_i,Z_{i+1})$, write
\[
[f_n|\cdots|f_0]_{Z_1,\ldots,Z_n}
=f_n\otimes\epsilon_{Z_n}\otimes f_{n-1}\otimes\cdots\otimes\epsilon_{Z_1}\otimes f_0.
\]
This notation introduces no additional suspension, so
\begin{equation}\label{eq:drinfeld-word-degree}
|[f_n|\cdots|f_0]_{Z_1,\ldots,Z_n}|=\sum_{i=0}^n|f_i|-n.
\end{equation}

Composition concatenates two words and composes the adjacent morphisms at their junction:
\begin{equation}\label{eq:drinfeld-composition}
\begin{aligned}
&[g_m|\cdots|g_0]_{W_1,\ldots,W_m}\circ[f_n|\cdots|f_0]_{Z_1,\ldots,Z_n}
\\
&\qquad=[g_m|\cdots|g_1|g_0\circ f_n|f_{n-1}|\cdots|f_0]_{Z_1,\ldots,Z_n,W_1,\ldots,W_m}.
\end{aligned}
\end{equation}
No factors are permuted, so this formula carries no extra Koszul sign.
The length-zero element $\operatorname{id}_X$ is the identity at $X$.

Extend the differential of $\mathcal C$ by $d\epsilon_Z=\operatorname{id}_Z$ and the convention
\[
d(v\circ u)=dv\circ u+(-1)^{|v|}v\circ du.
\]
In coordinates, this gives
\begin{equation}\label{eq:drinfeld-differential}
\begin{aligned}
&d[f_n|\cdots|f_0]_{Z_1,\ldots,Z_n}
\\
&\quad=\sum_{i=0}^n
(-1)^{\sum_{k=i+1}^n|f_k|-n+i}
[f_n|\cdots|d_{\mathcal C}f_i|\cdots|f_0]_{Z_1,\ldots,Z_n}
\\
&\qquad+\sum_{j=1}^n
(-1)^{\sum_{k=j}^n|f_k|-n+j}
[f_n|\cdots|f_j\circ f_{j-1}|\cdots|f_0]_{Z_1,\ldots,\widehat{Z_j},\ldots,Z_n}.
\end{aligned}
\end{equation}
The first sum differentiates one original morphism; the second removes one $\epsilon_{Z_j}$ and composes its neighbors.
Throughout these formulas, empty lists are omitted and empty sums are zero.
In particular, the length-zero formulas recover the differential and composition of $\mathcal C$.
The adjoined generator itself is
\[
\epsilon_Z=[\operatorname{id}_Z|\operatorname{id}_Z]_Z.
\]
Let $\pi\colon\mathcal C\to\mathcal Q$ be the identity on objects and the inclusion of the length-zero summands on morphisms.
\end{cons}

\begin{prop}\label{prop:drinfeld-dg-structure}
The morphism spaces~\eqref{eq:drinfeld-graded-hom}, composition~\eqref{eq:drinfeld-composition}, and differential~\eqref{eq:drinfeld-differential} define a dg category $\mathcal Q$, and the inclusion of length-zero words defines a dg functor $\pi\colon\mathcal C\to\mathcal Q$.
Its differential satisfies
\begin{equation}\label{eq:drinfeld-leibniz}
d^2=0,
\qquad d(v\circ u)=dv\circ u+(-1)^{|v|}v\circ du,
\end{equation}
and $d\epsilon_Z=\operatorname{id}_Z$ for every $Z\in\operatorname{Ob}(\mathcal N)$.
\end{prop}
\begin{proof}
These formulas give Drinfeld's free-extension construction \cite[Section~3.1]{Drinfeld_quotients}.
The exponents in \eqref{eq:drinfeld-differential} are the total degrees of the factors to the left of the differentiated factor, so the differential is the prescribed derivation.
Its square is again a derivation, and it vanishes on the morphisms of $\mathcal C$ and on each $\epsilon_Z$, hence on every word.
The length-zero inclusion $\pi$ is a dg functor.
\end{proof}

For modules, write
\[
q_A\colon\operatorname{Mod}_{\mathrm{dg}}(A)\longrightarrow
\operatorname{Mod}_{\mathrm{dg}}(A)/\operatorname{Ac}(A)
\]
for the quotient projection, and write $q$ for its restriction to $\operatorname{hProj}(A)$.
Both $\operatorname{Mod}_{\mathrm{dg}}(A)$ and $\operatorname{Ac}(A)$ are pretriangulated, and a closed degree-zero map is a quasi-isomorphism exactly when its cone is acyclic.
Drinfeld's theorem identifies the homotopy category of this dg quotient with the corresponding Verdier quotient \cite[Theorem~3.4]{Drinfeld_quotients}:
\begin{equation}\label{eq:dg-quotient-derived-category}
H^0\!\left(\operatorname{Mod}_{\mathrm{dg}}(A)/\operatorname{Ac}(A)\right)
\simeq
H^0\!\left(\operatorname{Mod}_{\mathrm{dg}}(A)\right)/H^0\!\left(\operatorname{Ac}(A)\right)
=D(A),
\end{equation}
where $D(A)$ is the unbounded derived category of right $A$-modules.

\subsection{Bar rectification and localization by acyclic modules}\label{subsec:local-comparison}

We construct h-projective representatives by bar rectification and use them to compare $A_\infty$-modules with the dg quotient.

Let $sA=A[1]$, so $|[a]|=-1$ for $a\in A$, and let $T^c(sA)=\bigoplus_{n\geq0}(sA)^{\otimes n}$ be the tensor coalgebra.
Write $m[a_n|\cdots|a_1]$ for $m\otimes[a_n]\otimes\cdots\otimes[a_1]$.
For homogeneous $m$, define the suspended operations by
\begin{equation}\label{eq:module-suspension}
b_r^M\colon M\otimes(sA)^{\otimes r}\longrightarrow M,
\qquad
b_r^M(m[a_r|\cdots|a_1])=(-1)^{|m|}\mu_M^{r+1}(m,a_r,\ldots,a_1).
\end{equation}
Each $b_r^M$ has degree one, with $b_0^M=d_M$.
The algebra bar coderivation has the single nonzero component $b_2^A([a_2|a_1])=-[a_2a_1]$.
On $M\otimes T^c(sA)$, the bar differential is
\begin{equation}\label{eq:module-bar-differential}
\begin{aligned}
\mathbf b_M(m[a_n|\cdots|a_1])
={}&\sum_{r=0}^n b_r^M(m[a_n|\cdots|a_{n-r+1}])[a_{n-r}|\cdots|a_1]
\\
&+\sum_{i=1}^{n-1}(-1)^{|m|+n-i}m[a_n|\cdots|a_{i+1}a_i|\cdots|a_1].
\end{aligned}
\end{equation}
An empty string is omitted, including the first string when $r=0$ and the second when $r=n$.
The module identities say that $\mathbf b_M^2=0$.
Projecting to bar length zero gives the equivalent identities
\begin{equation}\label{eq:module-bar-relations}
\begin{aligned}
0={}&\sum_{r=0}^{\ell}
b_{\ell-r}^M\bigl(b_r^M(m[a_\ell|\cdots|a_{\ell-r+1}])[a_{\ell-r}|\cdots|a_1]\bigr)
\\
&+\sum_{i=1}^{\ell-1}(-1)^{|m|+\ell-i}
b_{\ell-1}^M(m[a_\ell|\cdots|a_{i+1}a_i|\cdots|a_1]),
\qquad\ell\geq0.
\end{aligned}
\end{equation}

A premorphism $t$ of degree $d$ in Seidel's notation has components
$t^{r+1}\colon M\otimes A^{\otimes r}\to N$ of degree $d-r$.
We write $F=(F_r)_{r\geq0}$ for its bar coordinates, defined by
\begin{equation}\label{eq:premorphism-suspension}
F_r(m[a_r|\cdots|a_1])=(-1)^{|m|}t^{r+1}(m,a_r,\ldots,a_1).
\end{equation}
Thus the morphism space in these coordinates is
\[
\Hom_{A_\infty}^d(M,N)
=\prod_{r\geq0}\Hom_\K^d(M\otimes(sA)^{\otimes r},N).
\]
We use these coordinates for premorphisms throughout the paper.
The lift to the bar construction is
\begin{equation}\label{eq:premorphism-lift}
\widehat F(m[a_n|\cdots|a_1])
=\sum_{r=0}^nF_r(m[a_n|\cdots|a_{n-r+1}])[a_{n-r}|\cdots|a_1].
\end{equation}
The commutator $\mathbf b_N\widehat F-(-1)^d\widehat F\mathbf b_M$ is again the lift of a premorphism.
Its length-zero component defines the dg differential:
\begin{equation}\label{eq:ainf-morphism-differential}
\begin{aligned}
(\partial F)_n(m[a_n|\cdots|a_1])
={}&\sum_{r=0}^n b_{n-r}^N\bigl(F_r(m[a_n|\cdots|a_{n-r+1}])[a_{n-r}|\cdots|a_1]\bigr)
\\
&-(-1)^d\sum_{r=0}^n F_{n-r}\bigl(b_r^M(m[a_n|\cdots|a_{n-r+1}])[a_{n-r}|\cdots|a_1]\bigr)
\\
&-\sum_{i=1}^{n-1}(-1)^{d+|m|+n-i}
F_{n-1}(m[a_n|\cdots|a_{i+1}a_i|\cdots|a_1]).
\end{aligned}
\end{equation}
Composition is obtained from composition of lifts:
\begin{equation}\label{eq:premorphism-composition}
(G\circ F)_n(m[a_n|\cdots|a_1])
=\sum_{r=0}^nG_{n-r}\bigl(F_r(m[a_n|\cdots|a_{n-r+1}])[a_{n-r}|\cdots|a_1]\bigr).
\end{equation}
Under \eqref{eq:premorphism-suspension}, these are the ordinary dg operations associated with Seidel's module-category operations:
\[
\partial t=(-1)^{|t|}\mu^1_{\operatorname{Mod}}(t),
\qquad
u\circ t=(-1)^{|t|}\mu^2_{\operatorname{Mod}}(u,t).
\]
Seidel's identity $t^1(m)=(-1)^{|m|}m$ therefore has bar components $F_0=\operatorname{id}_M$ and $F_r=0$ for $r>0$.

To check the commutator formula, consider a pair $a_{i+1},a_i$ in the remaining string $a_{n-r},\ldots,a_1$.
For $i<n-r$, the terms multiplying this pair cancel because
\[
(-1)^{|m|-r+d+(n-r)-i}=(-1)^{d+|m|+n-i}.
\]
The remaining terms give \eqref{eq:ainf-morphism-differential}, so
\[
\widehat{\partial F}=\mathbf b_N\widehat F-(-1)^d\widehat F\mathbf b_M,
\qquad
\widehat{G\circ F}=\widehat G\widehat F.
\]
These identities imply $\partial^2=0$ and the dg Leibniz rule.
Every evaluation on a word of length $n$ uses only finitely many components.
For a dg module $Q$, the suspended operations are
\[
b_0^{I_A(Q)}=d_Q,
\qquad
b_1^{I_A(Q)}(q[a])=(-1)^{|q|}qa,
\qquad
b_r^{I_A(Q)}=0\quad(r\geq2).
\]
We now adjoin the final $A$-factor.
Its action contributes one additional term to the bar differential.

\begin{cons}\label{cons:rectification}
For a right $A_\infty$-module $M$, set
\begin{equation}\label{rect}
\Rect_A(M)=\bigoplus_{n\geq0}M\otimes(sA)^{\otimes n}\otimes A.
\end{equation}
An elementary tensor is written $m[a_n|\cdots|a_1]a$ and has degree $|m|-n$.
The right action is multiplication on the final factor:
\[
(m[a_n|\cdots|a_1]a)a'=m[a_n|\cdots|a_1](aa').
\]
Define its differential by
\begin{equation}\label{eq:rectification-differential}
\begin{aligned}
D_M(m[a_n|\cdots|a_1]a)
={}&\sum_{r=0}^n(-1)^{|m|}\mu_M^{r+1}(m,a_n,\ldots,a_{n-r+1})[a_{n-r}|\cdots|a_1]a
\\
&+\sum_{i=1}^{n-1}(-1)^{|m|+n-i}m[a_n|\cdots|a_{i+1}a_i|\cdots|a_1]a
\\
&+(-1)^{|m|-n}m[a_n|\cdots|a_2](a_1a),
\end{aligned}
\end{equation}
where the last line is present only for $n\geq1$.
For a homogeneous premorphism $F\colon M\to N$, put
\begin{equation}\label{eq:rectification-morphism}
\Rect_A(F)(m[a_n|\cdots|a_1]a)
=\sum_{r=0}^nF_r(m[a_n|\cdots|a_{n-r+1}])[a_{n-r}|\cdots|a_1]a.
\end{equation}
\end{cons}

\begin{lem}\label{lem:rect-dg-functor}
The assignments \eqref{rect} and \eqref{eq:rectification-morphism}, with differential \eqref{eq:rectification-differential}, define a dg functor
\[
\Rect_A\colon\operatorname{Mod}_{A_\infty}(A)\longrightarrow\operatorname{Mod}_{\mathrm{dg}}(A).
\]
\end{lem}
\begin{proof}
The action in Construction~\ref{cons:rectification} is unital, and every term of \eqref{eq:rectification-differential} is right $A$-linear.
Write $\tau_M$ for the last line of \eqref{eq:rectification-differential}.
By \eqref{eq:module-bar-differential}, we have
\[
D_M=\mathbf b_M\otimes\operatorname{id}_A+\tau_M.
\]
The first summand squares to zero by \eqref{eq:module-bar-relations}.
In the remaining terms of $D_M^2$, those involving $b_r^M$ for $r<n$ cancel in pairs with coefficients $(-1)^{|m|-n}$ and $(-1)^{|m|+1-n}$.
The terms multiplying a pair $a_{i+1},a_i$ with $i>1$ similarly cancel with coefficients $(-1)^i$ and $(-1)^{i+1}$.
For $n\geq2$, the two terms left over are
\[
m[a_n|\cdots|a_3]((a_2a_1)a)
-m[a_n|\cdots|a_3](a_2(a_1a)),
\]
which cancel by associativity; for $n<2$, they are absent.
Thus $D_M^2=0$.

Let $F\colon M\to N$ be a homogeneous premorphism of degree $d$.
Equations \eqref{eq:premorphism-lift} and \eqref{eq:rectification-morphism} show that $\Rect_A(F)$ is right $A$-linear of degree $d$ and that
\[
\Rect_A(F)=\widehat F\otimes\operatorname{id}_A.
\]
The summand indexed by $r<n$ in $\tau_N(\widehat F\otimes\operatorname{id}_A)$ has sign
\[
(-1)^{(|m|-r+d)-(n-r)}=(-1)^d(-1)^{|m|-n}.
\]
The term $r=n$ has bar length zero and is killed by $\tau_N$.
Hence
\[
\tau_N(\widehat F\otimes\operatorname{id}_A)
=(-1)^d(\widehat F\otimes\operatorname{id}_A)\tau_M.
\]
Using \eqref{eq:ainf-morphism-differential} and \eqref{eq:premorphism-lift}, we obtain
\[
\begin{aligned}
D_N\Rect_A(F)-(-1)^d\Rect_A(F)D_M
&=\bigl(\mathbf b_N\widehat F-(-1)^d\widehat F\mathbf b_M\bigr)
  \otimes\operatorname{id}_A\\
&=\widehat{\partial F}\otimes\operatorname{id}_A\\
&=\Rect_A(\partial F).
\end{aligned}
\]

Equations~\eqref{eq:premorphism-lift} and~\eqref{eq:premorphism-composition} show that lifts preserve composition and identity premorphisms.
Tensoring these identities with $\operatorname{id}_A$ and using \eqref{eq:rectification-morphism} proves the same assertions for $\Rect_A$.
Thus $\Rect_A$ is a dg functor.
\end{proof}

The filtration by bar length makes rectification useful for localization.
Its successive quotients are complexes of vector spaces tensored with the regular right module $A_A$, and their morphism complexes with acyclic targets are acyclic.

\begin{prop}\label{prop:rect-hproj}
For every $M\in\operatorname{Mod}_{A_\infty}(A)$, the module $\Rect_A(M)$ is h-projective.
Its bar-length filtration is exhaustive, consists of dg submodules, and is split on underlying graded modules, with
\[
\begin{aligned}
F_{-1}\Rect_A(M)&=0,\\
F_n\Rect_A(M)&=\bigoplus_{0\leq r\leq n}M\otimes(sA)^{\otimes r}\otimes A,\\
\operatorname{gr}_n^F\Rect_A(M)&=(M,d_M)\otimes(sA)^{\otimes n}\otimes A.
\end{aligned}
\]
\end{prop}
\begin{proof}
Only the term $b_0^M=d_M$ preserves bar length; all other terms of $D_M$ lower it.
This proves the filtration assertions.
For an acyclic dg module $N$, put
\[
K_n=\Hom_A(F_n\Rect_A(M),N),
\qquad V_n=(M,d_M)\otimes(sA)^{\otimes n},
\qquad K_{-1}=0.
\]
The graded splittings and tensor--Hom adjunction give short exact sequences of complexes
\[
0\longrightarrow\Hom_\K(V_n,N)\longrightarrow K_n\xrightarrow{r_n}K_{n-1}\longrightarrow0.
\]
Since $\K$ is a field, the underlying acyclic complex of $N$ has a $\K$-linear contraction $h_N$.
Postcomposition by $h_N$ contracts $\Hom_\K(V_n,N)$, since
\[
\partial(h_Nf)+h_N\partial(f)=(d_Nh_N+h_Nd_N)f=f.
\]
Induction shows that every $K_n$ is acyclic.

Since the restriction maps $r_n$ are degreewise surjective, the complex
\[
\Hom_A(\Rect_A(M),N)=\varprojlim_nK_n
\]
is acyclic by \cite[Tag~0AAT]{stacks-project}.
\end{proof}

We next establish the dg adjunction $\Rect_A\dashv I_A$.
For an $A_\infty$-module $M$ and a dg module $Q$, a homogeneous $A$-linear map $\Rect_A(M)\to Q$ is determined by its values on the tensors whose final factor is $1_A$, and these values are precisely the components of an $A_\infty$-premorphism from $M$ to $I_A(Q)$.

\begin{lem}\label{lem:rect-adjunction}
There is a dg adjunction $\Rect_A\dashv I_A$ given by the isomorphism of complexes
\begin{equation}\label{eq:rectification-adjunction}
\begin{aligned}
\Phi_{M,Q}&\colon\Hom_A(\Rect_A(M),Q)\xrightarrow{\ \cong\ }\Hom_{A_\infty}(M,I_A(Q)),\\
\Phi_{M,Q}(g)_n(m[a_n|\cdots|a_1])&=g(m[a_n|\cdots|a_1]1).
\end{aligned}
\end{equation}
Its unit $\eta_M\colon M\to I_A(\Rect_A(M))$ and counit $\epsilon_Q\colon\Rect_A(I_A(Q))\to Q$ are
\begin{equation}\label{eq:rectification-unit-counit}
\begin{aligned}
(\eta_M)_n(m[a_n|\cdots|a_1])&=m[a_n|\cdots|a_1]1,\\
\epsilon_Q(q[a_n|\cdots|a_1]a)&=
\begin{cases}
qa,&n=0,\\
0,&n>0.
\end{cases}
\end{aligned}
\end{equation}
\end{lem}
\begin{proof}
The inverse graded map is
\[
\Phi_{M,Q}^{-1}(F)(m[a_n|\cdots|a_1]a)=F_n(m[a_n|\cdots|a_1])a.
\]
For $|g|=d$, substituting the operations of $I_A(Q)$ into \eqref{eq:ainf-morphism-differential} gives
\[
\begin{aligned}
(\partial\Phi_{M,Q}(g))_n(m[a_n|\cdots|a_1])
={}&d_Qg(m[a_n|\cdots|a_1]1)
\\
&-(-1)^dg((\mathbf b_M(m[a_n|\cdots|a_1]))1)
\\
&+(-1)^{d+|m|-n+1}g(m[a_n|\cdots|a_2]a_1),
\end{aligned}
\]
with the last term omitted for $n=0$.
This is $\Phi_{M,Q}(d_Qg-(-1)^dgD_M)_n$, so $\Phi_{M,Q}$ is an isomorphism of complexes.
Naturality in $M$ follows from \eqref{eq:rectification-morphism} and \eqref{eq:premorphism-composition}, and naturality in $Q$ is compatibility with postcomposition.
Evaluating $\Phi$ and its inverse on identity morphisms gives the stated unit and counit, with triangle identities
\[
\epsilon_{\Rect_A(M)}\Rect_A(\eta_M)=\operatorname{id}_{\Rect_A(M)},
\qquad
I_A(\epsilon_Q)\eta_{I_A(Q)}=\operatorname{id}_{I_A(Q)}.
\]
\end{proof}

It remains to show that rectification preserves the cohomology of the module.
The following calculation also explains the cohomological unit condition: it identifies the composite on $M$ with the action of $1_A$.
The formulas make sense for any right $A_\infty$-module, before imposing that condition.

\begin{lem}\label{lem:rect-unit-qiso}
For any right $A_\infty$-module $M$, let $\iota_M\colon M\to\Rect_A(M)$ be the map $m\mapsto m[]1$.
The map $\iota_M$ is a chain map, and there are a $\K$-linear chain map $\rho_M\colon\Rect_A(M)\to M$ and an endomorphism $h_M$, of degree $-1$, of the underlying graded vector space of $\Rect_A(M)$, given by
\begin{equation}\label{eq:rectification-comparison-maps}
\begin{aligned}
\iota_M(m)&=m[]1,\\
\rho_M(m[a_n|\cdots|a_1]a)
&=(-1)^{|m|-n}b_{n+1}^M(m[a_n|\cdots|a_1|a]),\\
h_M(m[a_n|\cdots|a_1]a)
&=(-1)^{|m|-n}m[a_n|\cdots|a_1|a]1.
\end{aligned}
\end{equation}
They satisfy
\begin{equation}\label{eq:rectification-comparison-identities}
D_Mh_M+h_MD_M=\iota_M\rho_M-\operatorname{id}_{\Rect_A(M)},
\qquad
\rho_M\iota_M=\mu_M^2(-,1_A).
\end{equation}
Consequently, $\iota_M$ is a quasi-isomorphism exactly when $M$ is cohomologically unital.
For $M\in\operatorname{Mod}_{A_\infty}(A)$, it is the zeroth component $(\eta_M)_0$ of the adjunction unit in \eqref{eq:rectification-unit-counit}.
For a unital dg module $Q$, one has $\rho_{I_A(Q)}=\epsilon_Q$ for the counit in the same equation, so $\epsilon_Q$ is a quasi-isomorphism.
\end{lem}
\begin{proof}
The length-zero formula for $D_M$ makes $\iota_M$ a chain map.
Let $\operatorname{pr}_M\colon M\otimes T^c(sA)\to M$ be projection to length zero.
For $w=m[a_n|\cdots|a_1]a$, the module identities give
\[
(d_M\rho_M-\rho_MD_M)(w)
=(-1)^{|m|-n}\operatorname{pr}_M\mathbf b_M^2(m[a_n|\cdots|a_1|a])=0.
\]
Thus $\rho_M$ is also a chain map; in the unsuspended operations, it is
\[
\rho_M(m[a_n|\cdots|a_1]a)
=(-1)^n\mu_M^{n+2}(m,a_n,\ldots,a_1,a).
\]

To compute $D_Mh_M+h_MD_M$, the terms involving $b_r^M$ for $0\leq r\leq n$ cancel with coefficients $(-1)^{|m|-n}$ and $(-1)^{|m|+1-n}$.
The terms multiplying two adjacent original bar inputs cancel with coefficients $(-1)^i$ and $(-1)^{i+1}$.
For $n\geq1$, multiplication of $a_1$ with the appended $a$ cancels the term obtained by first applying the last term of $D_M$.
What remains is
\[
(-1)^{|m|-n}b_{n+1}^M(m[a_n|\cdots|a_1|a])[]1
-m[a_n|\cdots|a_1]a,
\]
which is the first identity in \eqref{eq:rectification-comparison-identities}.
The second follows by evaluating $\rho_M$ on $m[]1$.

On cohomology, the two identities become
\[
H^*(\iota_M)H^*(\rho_M)=\operatorname{id},
\qquad
H^*(\rho_M)H^*(\iota_M)=H^*(\mu_M^2(-,1_A)).
\]
If $M$ is cohomologically unital, these maps are inverse isomorphisms.
Conversely, if $H^*(\iota_M)$ is invertible, the first identity makes $H^*(\rho_M)$ its inverse, and the second gives cohomological unitality.
For $I_A(Q)$, the formula for $\rho$ reduces to the right action in length zero and vanishes in positive length, which is exactly $\epsilon_Q$.
\end{proof}

We identify $\operatorname{hProj}(A)$ with the dg quotient using orthogonality to acyclic modules and the rectification counit.

\begin{thm}\label{thm:hproj-localization}
The restriction of the quotient projection is a dg quasi-equivalence
\[
q\colon\operatorname{hProj}(A)\longrightarrow\operatorname{Mod}_{\mathrm{dg}}(A)/\operatorname{Ac}(A).
\]
Thus $\operatorname{hProj}(A)$ is a dg model of localization at quasi-isomorphisms with $\mathbb U$-small morphism complexes.
\end{thm}
\begin{proof}
Write $\mathcal Q=\operatorname{Mod}_{\mathrm{dg}}(A)/\operatorname{Ac}(A)$.
An h-projective module $P$ lies in the left orthogonal of $H^0(\operatorname{Ac}(A))$ in $H^0(\operatorname{Mod}_{\mathrm{dg}}(A))$.
The dual of \cite[Section~12.4]{Drinfeld_quotients}, together with the Verdier-quotient identification~\eqref{eq:dg-quotient-derived-category}, shows that the canonical maps
\[
H^j\Hom_A(P,N)\longrightarrow H^j\Hom_{\mathcal Q}(P,N)
\]
are isomorphisms for every dg module $N$ and every $j\in\mathbb Z$, by applying the quotient statement to $N[j]$.
Thus the map on morphism complexes induced by the quotient projection is a quasi-isomorphism, and $q$ is quasi-fully faithful.

For essential surjectivity, take a dg module $M$ and set
\[
P_M=\Rect_A(I_A(M)),
\qquad f=\epsilon_M\colon P_M\to M.
\]
Proposition~\ref{prop:rect-hproj} and Lemma~\ref{lem:rect-unit-qiso} show that $P_M$ is h-projective and $f$ is a quasi-isomorphism.
The Verdier-quotient identification~\eqref{eq:dg-quotient-derived-category} makes $q_A(f)$ invertible in $H^0(\mathcal Q)$.
Thus $M$ is isomorphic to $q(P_M)$ in $H^0(\mathcal Q)$, proving essential surjectivity.
\end{proof}

\subsection{Equivalence with \texorpdfstring{$A_\infty$}{A-infinity}-modules}\label{subsec:ainfty-module-equivalence}

To prove quasi-full faithfulness of $I_A$ on $\operatorname{hProj}(A)$, we use the adjunction~\eqref{eq:rectification-adjunction} to identify its maps on morphism complexes with precomposition by the counit.

\begin{cor}\label{cor:inclusion-fully-faithful}
For $P\in\operatorname{hProj}(A)$ and $Q\in\operatorname{Mod}_{\mathrm{dg}}(A)$, the map
\[
(I_A)_{P,Q}\colon\Hom_A(P,Q)\longrightarrow\Hom_{A_\infty}(I_A(P),I_A(Q))
\]
is a quasi-isomorphism.
\end{cor}
\begin{proof}
Under the dg adjunction, this map is
\[
\epsilon_P^*\colon\Hom_A(P,Q)\longrightarrow\Hom_A(\Rect_A(I_A(P)),Q),
\qquad f\longmapsto f\epsilon_P,
\]
because $\Phi_{I_A(P),Q}(f\epsilon_P)=(f,0,0,\ldots)$.
The counit $\epsilon_P$ is a quasi-isomorphism between h-projective modules by Proposition~\ref{prop:rect-hproj} and Lemma~\ref{lem:rect-unit-qiso}.
Lemma~\ref{lem:hproj-qiso} makes it a homotopy equivalence, so precomposition with it is a homotopy equivalence of complexes.
\end{proof}

To prove essential surjectivity of $I_A$ on $H^0$, we use the following criterion for $A_\infty$-modules: over a field, a closed degree-zero premorphism is a homotopy equivalence whenever its zeroth component is a quasi-isomorphism \cite[Section~4.2]{KellerAInfinity2001}.
Here a homotopy equivalence means a morphism invertible in $H^0(\operatorname{Mod}_{A_\infty}(A))$.
By Lemma~\ref{lem:rect-unit-qiso}, the unit $\eta_M$ satisfies this criterion.

\begin{thm}\label{thm:hproj-ainf}
The dg functors
\[
I_A\colon\operatorname{hProj}(A)\longrightarrow\operatorname{Mod}_{A_\infty}(A),
\qquad
\Rect_A\colon\operatorname{Mod}_{A_\infty}(A)\longrightarrow\operatorname{hProj}(A)
\]
are mutually quasi-inverse quasi-equivalences.
The unit and restricted counit of $\Rect_A\dashv I_A$ have components $\eta_M$ and $\epsilon_P$ given by \eqref{eq:rectification-unit-counit}, and these components are homotopy equivalences for all $M\in\operatorname{Mod}_{A_\infty}(A)$ and $P\in\operatorname{hProj}(A)$.
Moreover, the unit induces an isomorphism of right $A$-modules
\begin{equation}\label{eq:rectification-cohomology-isomorphism}
H^*((\eta_M)_0)\colon H^*(M)\xrightarrow{\;\cong\;}H^*(\Rect_A(M)).
\end{equation}
\end{thm}
\begin{proof}
Corollary~\ref{cor:inclusion-fully-faithful} gives quasi-full faithfulness of $I_A$.
The unit $\eta_M\colon M\to I_A(\Rect_A(M))$ is a homotopy equivalence by the criterion above, so $I_A$ is also essentially surjective on $H^0$.
For an h-projective module $P$, the counit $\epsilon_P$ is a homotopy equivalence by the proof of that corollary.

To see the effect of $\Rect_A$ on morphism complexes, the adjunction identifies its map on a homogeneous premorphism $F\colon M\to N$ with
\[
\Phi_{M,\Rect_A(N)}(\Rect_A(F))=\eta_N\circ F.
\]
Postcomposition with $\eta_N$ is a homotopy equivalence of complexes, so $\Rect_A$ is quasi-fully faithful.
The counit gives essential surjectivity, and the unit, counit, and triangle identities exhibit the two functors as quasi-inverse.
Finally, the arity-one identity for $\partial\eta_M=0$ says that $(\eta_M)_0$ intertwines the $A$-actions up to chain homotopy.
Its cohomology isomorphism is therefore $A$-linear.
\end{proof}

The equivalences just proved supply the composite dg functor used in descent.

\begin{cor}\label{thm:mainthm}
The composite
\begin{equation}\label{eq:rectification-quotient-quasi-equivalence}
\Psi_A=q\Rect_A\colon\operatorname{Mod}_{A_\infty}(A)\longrightarrow\operatorname{Mod}_{\mathrm{dg}}(A)/\operatorname{Ac}(A)
\end{equation}
is a dg quasi-equivalence.
\end{cor}
\begin{proof}
Apply Theorems~\ref{thm:hproj-localization} and \ref{thm:hproj-ainf}.
\end{proof}

Passing to dg nerves gives the module $\infty$-category used in the rest of the paper:
\begin{equation}\label{eq:module-infinity-model}
\operatorname{Mod}_\infty(A):=N_{\mathrm{dg}}\bigl(\operatorname{Mod}_{A_\infty}(A)\bigr).
\end{equation}
Theorems~\ref{thm:hproj-localization} and~\ref{thm:hproj-ainf} identify it with the dg nerves of $\operatorname{hProj}(A)$ and of the quotient by acyclic modules.
For every dg module $M$, the counit $\epsilon_M\colon\Rect_A I_A(M)\to M$ of \eqref{eq:rectification-unit-counit} is a quasi-isomorphism with h-projective source, by Proposition~\ref{prop:rect-hproj} and Lemma~\ref{lem:rect-unit-qiso}.
Hence, for every h-projective module $P$, composition with $\epsilon_M$ is a quasi-isomorphism from $\Hom_A(P,\Rect_AI_A(M))$ to $\Hom_A(P,M)$.
Thus $N_{\mathrm{dg}}(\Rect_AI_A)$ is right adjoint to the inclusion of $N_{\mathrm{dg}}(\operatorname{hProj}(A))$ into $N_{\mathrm{dg}}(\operatorname{Mod}_{\mathrm{dg}}(A))$, with counit induced by $\epsilon$; see \cite[Remark~1.3.1.12]{Lurie_HA} and the dual of \cite[Proposition~5.2.2.8]{Lurie_HTT}.
Naturality of the counit and Lemma~\ref{lem:hproj-qiso} show that a morphism of dg modules is carried to an equivalence by this right adjoint precisely when it is a quasi-isomorphism; the restricted counit is a homotopy equivalence as well.
By \cite[Proposition~5.2.7.12]{Lurie_HTT}, applied to the opposite categories, the functor
\begin{equation}\label{eq:hproj-localization-functor}
N_{\mathrm{dg}}(\Rect_AI_A)\colon
N_{\mathrm{dg}}\bigl(\operatorname{Mod}_{\mathrm{dg}}(A)\bigr)
\longrightarrow
N_{\mathrm{dg}}\bigl(\operatorname{hProj}(A)\bigr)
\end{equation}
therefore exhibits its target as the localization of $N_{\mathrm{dg}}(\operatorname{Mod}_{\mathrm{dg}}(A))$ at quasi-isomorphisms, in the sense of \cite[Definition~1.3.4.1]{Lurie_HA}.
This localization is the unbounded derived $\infty$-category of right $A$-modules \cite[Propositions~1.3.5.13--1.3.5.15]{Lurie_HA}.
Consequently, $\operatorname{Mod}_\infty(A)$ is stable and presentable \cite[Propositions~1.3.5.9 and~1.3.5.21]{Lurie_HA}.
Writing $h\mathcal C$ for the homotopy category of an $\infty$-category, we obtain
\[
h\operatorname{Mod}_\infty(A)
\cong H^0\bigl(\operatorname{Mod}_{A_\infty}(A)\bigr)
\simeq D(A).
\]

As in Theorem~\ref{thm:a}, let $\operatorname{Perf}(A)\subseteq\operatorname{hProj}(A)$ and $\operatorname{Perf}_{A_\infty}(A)\subseteq\operatorname{Mod}_{A_\infty}(A)$ be the full dg subcategories corresponding to compact objects of these derived $\infty$-categories.
Their homotopy categories are the thick subcategories generated by the regular module $A_A$ and its image $I_A(A_A)$, respectively \cite[Corollary~3.7]{Keller_dg}.
This description of perfectness depends on the represented derived object, so it applies in particular to the bar rectifications above.

\begin{cor}\label{cor:local-perfect-comparison}
The restrictions
\[
I_A\colon\operatorname{Perf}(A)\longrightarrow\operatorname{Perf}_{A_\infty}(A),
\qquad
\Rect_A\colon\operatorname{Perf}_{A_\infty}(A)\longrightarrow\operatorname{Perf}(A)
\]
are mutually quasi-inverse dg quasi-equivalences.
\end{cor}
\begin{proof}
The equivalence of derived $\infty$-categories induced by $I_A$ preserves and reflects compact objects, as does its inverse induced by $\Rect_A$.
The unit and counit with components $\eta_M$ and $\epsilon_P$ in \eqref{eq:rectification-unit-counit} therefore restrict to the indicated full subcategories.
\end{proof}

\section{Descent for complexes of sheaves}\label{sec-descent}

We now use the dg quasi-equivalences $\Psi_A$ of \eqref{eq:rectification-quotient-quasi-equivalence} to describe complexes of sheaves by compatible families of modules on an open cover.
We first record the facts about categorical limits used in the construction, and then treat the quasi-coherent, perfect, and bounded coherent cases.

\subsection{Compatible families and their limits}\label{subsec:compatible-families}

We will construct coherent diagrams of module categories by passing from restriction of scalars to its left adjoints.
Straightening and unstraightening provide the composition data for these diagrams and describe their limits.
For a small simplicial set $K$, a covariant diagram $F\colon K\to\mathsf{Cat}_\infty$ is classified by a coCartesian fibration over $K$, and a contravariant diagram is classified by a Cartesian fibration.
Transport along the distinguished edges gives the transition functors and their coherences; we use the conventions of \cite[Definitions~2.4.1.1 and 2.4.2.1, Theorem~3.2.0.1]{Lurie_HTT}.

Let $p\colon\mathcal E\to\mathcal C$ be a Cartesian fibration whose transition along an edge $\alpha\colon i\to j$ is $\alpha^*\colon\mathcal E_j\to\mathcal E_i$.
By \cite[Corollary~5.2.2.5]{Lurie_HTT}, $p$ is also coCartesian if and only if every $\alpha^*$ admits a left adjoint $\alpha_!\colon\mathcal E_i\to\mathcal E_j$.
CoCartesian transport then gives the covariant diagram with transitions $\alpha_!$.
The same construction carries equivalences of restriction diagrams to equivalences of their left-adjoint diagrams.

\begin{lem}\label{lem:comparison-left-adjoint-diagrams}
Let $J$ be a small category, and let $T\colon\mathcal C_\bullet\to\mathcal D_\bullet$ be an equivalence of diagrams $N(J)^{\mathrm{op}}\to\mathsf{Cat}_\infty$ whose transitions admit left adjoints.
Then $T$ induces an equivalence of the covariant left-adjoint diagrams, with transition equivalences
\begin{equation}\label{eq:mate-equivalence}
T_j\alpha_!^{\mathcal C}\simeq\alpha_!^{\mathcal D}T_i
\qquad(\alpha\colon i\to j).
\end{equation}
\end{lem}
\begin{proof}
Cartesian unstraightening takes $T$ to an equivalence of Cartesian fibrations over $N(J)$ by \cite[Proposition~3.3.1.5]{Lurie_HTT}.
These fibrations are coCartesian as well because every transition admits a left adjoint.
An equivalence over the base preserves coCartesian edges by their mapping-space universal property.
CoCartesian straightening therefore gives the required equivalence of covariant diagrams, including the mate equivalences \eqref{eq:mate-equivalence} and their composition coherences.
\end{proof}

For a diagram $F\colon N(J)^{\mathrm{op}}\to\mathsf{Cat}_\infty$ whose transitions admit left adjoints, we call the covariant diagram obtained in this way its \emph{left-adjoint diagram} and denote it by $F_!\colon N(J)\to\mathsf{Cat}_\infty$.
It is compatible with a change of indexing category.

\begin{rem}[Change of indexing category]\label{rem:index-base-change}
Let $\varphi\colon J'\to J$ be a functor between small categories, and let $F\colon N(J)^{\mathrm{op}}\to\mathsf{Cat}_\infty$ be a diagram whose transitions admit left adjoints.
Unstraightening is compatible with base change along $N(\varphi)$ \cite[Section~3.2.1]{Lurie_HTT}, and the pullback of a fibration that is both Cartesian and coCartesian has the same two properties, with the pulled-back Cartesian and coCartesian edges.
Hence the left-adjoint diagram of $F\circ N(\varphi)^{\mathrm{op}}$ is canonically equivalent to $F_!\circ N(\varphi)$.
\end{rem}

The diagrams of $\infty$-categories in this paper arise in two ways: as dg nerves of strict diagrams of dg categories, and as left-adjoint diagrams of such nerves.
The next lemma compares the two descriptions.
Let $\mathcal C_\bullet$ be a strict covariant diagram of dg categories indexed by $J$, with transition dg functors $\alpha_!\colon\mathcal C_i\to\mathcal C_j$ for $\alpha\colon i\to j$, and let $\mathcal D_\bullet$ be a strict contravariant diagram, with transition dg functors $\alpha^*\colon\mathcal D_j\to\mathcal D_i$.
A \emph{mate datum} from $\mathcal C_\bullet$ to $\mathcal D_\bullet$ consists of dg functors $\Gamma_i\colon\mathcal C_i\to\mathcal D_i$ and closed degree-zero dg-natural transformations
\[
\theta_\alpha\colon\Gamma_i\Longrightarrow\alpha^*\Gamma_j\alpha_!
\qquad(\alpha\colon i\to j)
\]
such that $\theta_{\mathrm{id}}=\mathrm{id}$ and, for every composable pair $i\xrightarrow{\alpha}j\xrightarrow{\beta}k$,
\begin{equation}\label{eq:mate-cocycle}
\theta_{\beta\alpha}=(\alpha^*\theta_\beta\alpha_!)\circ\theta_\alpha.
\end{equation}

\begin{lem}\label{lem:strict-mate}
Let $(\Gamma,\theta)$ be a mate datum from $\mathcal C_\bullet$ to $\mathcal D_\bullet$.
Assume that every $N_{\mathrm{dg}}(\Gamma_i)$ is an equivalence and that, for every $\alpha\colon i\to j$, every $X\in\mathcal C_i$, and every $Z\in\mathcal D_j$, the chain map
\begin{equation}\label{eq:mate-unit-condition}
\Hom_{\mathcal D_j}(\Gamma_j\alpha_!X,Z)\longrightarrow\Hom_{\mathcal D_i}(\Gamma_iX,\alpha^*Z),
\qquad h\longmapsto\alpha^*(h)\circ\theta_{\alpha,X},
\end{equation}
is a quasi-isomorphism.
Then every $N_{\mathrm{dg}}(\alpha^*)$ admits a left adjoint, and the functors $N_{\mathrm{dg}}(\Gamma_i)$ are the components of an equivalence
\[
N_{\mathrm{dg}}(\mathcal C_\bullet)\xrightarrow{\;\simeq\;}N_{\mathrm{dg}}(\mathcal D_\bullet)_!
\quad\text{in }\operatorname{Fun}(N(J),\mathsf{Cat}_\infty)
\]
from the nerve of $\mathcal C_\bullet$ to the left-adjoint diagram of the nerve of $\mathcal D_\bullet$.
\end{lem}
\begin{proof}
Let $p\colon\mathcal E_{\mathcal C}\to N(J)$ and $q\colon\mathcal E^{\mathcal D}\to N(J)$ be the relative nerve of the covariant diagram and the dual relative nerve of the contravariant diagram, respectively.
They are the associated coCartesian and Cartesian fibrations \cite[Definition~3.2.5.2 and Proposition~3.2.5.21]{Lurie_HTT}.
For a simplex $j_0\to\cdots\to j_n$ and a subset $S\subseteq[n]$ with at least two elements, write $m=\min S$, $t=\max S$, and $\alpha_{mt}\colon j_m\to j_t$ for the composite.
The source simplex has objects $X_a\in\mathcal C_{j_a}$ and coordinates $f_S\in\Hom_{\mathcal C_{j_t}}^{2-|S|}((\alpha_{mt})_!X_m,X_t)$.
Using the dg-nerve coordinates of \cite[Construction~1.3.1.6]{Lurie_HA}, define $\Psi\colon\mathcal E_{\mathcal C}\to\mathcal E^{\mathcal D}$ on objects and on every coordinate by
\[
X_a\longmapsto\Gamma_{j_a}X_a,
\qquad
f_S\longmapsto\Psi_{\alpha_{mt}}(f_S)
=\alpha_{mt}^*\Gamma_{j_t}(f_S)\circ\theta_{\alpha_{mt},X_m}.
\]
Closed dg-naturality makes this assignment commute with differentials and vertex-omission terms.
For composable $\alpha\colon i\to j$, $\beta\colon j\to k$ and homogeneous $f\colon\alpha_!X\to Y$, $g\colon\beta_!Y\to Z$, naturality and \eqref{eq:mate-cocycle} give
\begin{equation}\label{eq:mate-covariant-composite}
\Psi_{\beta\alpha}(g\circ\beta_!f)
=\alpha^*(\Psi_\beta(g))\circ\Psi_\alpha(f).
\end{equation}
Thus $\Psi$ preserves the dg-nerve equations and face maps; it preserves degeneracies because $\theta_{\mathrm{id}}=\mathrm{id}$.
Its restriction to the fiber over $i$ is $N_{\mathrm{dg}}(\Gamma_i)$.

An edge $(Y_0,Y_1,g)$ of $\mathcal E^{\mathcal D}$ over $\alpha\colon i\to j$ is $q$-coCartesian exactly when, for every $Z\in\mathcal D_j$, the map
\begin{equation}\label{eq:mate-cocartesian-criterion}
\Hom_{\mathcal D_j}(Y_1,Z)\longrightarrow\Hom_{\mathcal D_i}(Y_0,\alpha^*Z),
\qquad h\longmapsto\alpha^*(h)\circ g,
\end{equation}
induces an equivalence of mapping spaces.
Indeed, the dual of \cite[Proposition~2.4.4.3]{Lurie_HTT} gives this criterion over $\Delta^1$, and \cite[Corollary~5.2.2.4]{Lurie_HTT} makes local coCartesian edges coCartesian because $q$ is Cartesian.
Hypothesis~\eqref{eq:mate-unit-condition} therefore makes the images of the canonical edges $(X,\alpha_!X,\mathrm{id})$ coCartesian.
Every $p$-coCartesian edge is such an edge followed by an equivalence in a fiber, so $\Psi$ preserves coCartesian edges.
Essential surjectivity of the fiber functors supplies coCartesian lifts from every object of $\mathcal E^{\mathcal D}$; hence $q$ is also coCartesian.
Its covariant straightening is the left-adjoint diagram by \cite[Corollary~5.2.2.5]{Lurie_HTT}.
Since $\Psi$ is a fiberwise equivalence, the dual of \cite[Proposition~3.3.1.5]{Lurie_HTT} gives the asserted equivalence of diagrams.
\end{proof}

For a diagram $F\colon K\to\mathsf{Cat}_\infty$ classified by a coCartesian fibration $p_F\colon\mathcal E_F\to K$, the dual form of \cite[Corollary~3.3.3.2]{Lurie_HTT} gives
\begin{equation}\label{eq:limit-cocartesian-sections}
\lim_KF\simeq\operatorname{Sect}^{\operatorname{cocart}}_K(\mathcal E_F),
\end{equation}
where the right-hand side is the full subcategory of $\operatorname{Fun}_{/K}(K,\mathcal E_F)$ on sections carrying every edge to a $p_F$-coCartesian edge.
Dually, Cartesian sections compute the limit of a contravariant diagram classified by a Cartesian fibration.

\begin{defn}\label{def:compatible-family}
A coCartesian section of $p_F$ is a \emph{compatible family}.
For a vertex $k$, write $E_k=\operatorname{ev}_k(E)$ for the value of a family $E$.
When $K=N(J)$, a compatible family consists of objects $E_i$, equivalences $F(\alpha)E_i\simeq E_j$ for $\alpha\colon i\to j$, and the higher homotopies encoded by the simplices of the section.
\end{defn}

An object of a stable $\infty$-category with a specified $t$-structure is \emph{discrete} if it lies in the heart.
We will impose this condition on the individual values of a compatible family.

\begin{defn}\label{def:vertexwise-discrete}
Let $F\colon K\to\mathsf{Cat}_\infty$ be a diagram of stable $\infty$-categories with a specified $t$-structure on each $F(k)$.
An object $E\in\lim_KF$ is \emph{vertexwise discrete} if $E_k\in F(k)^\heartsuit$ for every vertex $k$.
More generally, when each $F(k)$ is a full stable subcategory of a stable $\infty$-category $\mathcal M(k)$ with a specified $t$-structure, the same term means that $E_k\in\mathcal M(k)^\heartsuit$ for every $k$.
\end{defn}

Conditions on the individual values of a family can be imposed by selecting full subcategories that the transitions preserve.
The following observation will let us restrict descent to quasi-coherent, perfect, and coherent objects.

\begin{lem}\label{lem:limit-full-subdiagrams}
Let $G\to F$ be a morphism of $K$-diagrams in $\mathsf{Cat}_\infty$ that identifies each $G(k)$ with a full subcategory of $F(k)$, preserved by the transition functors.
Then $\lim_KG\to\lim_KF$ is fully faithful, and its essential image consists of the objects whose value at every vertex $k$ belongs, up to equivalence, to $G(k)$.
\end{lem}
\begin{proof}
For two objects of $\lim_KG$, the maps between their pointwise mapping-space diagrams are equivalences because each $G(k)\to F(k)$ is fully faithful.
Taking limits of these diagrams proves full faithfulness.
Under \eqref{eq:limit-cocartesian-sections}, a compatible family whose values lie in the selected subcategories is a coCartesian section of the corresponding full subfibration.
This gives the asserted essential image.
\end{proof}

When the transition functors are $t$-exact, truncation also preserves compatible families.
It therefore defines a $t$-structure on the limit whose heart consists precisely of the vertexwise-discrete objects.

\begin{prop}\label{prop:pointwise-limit-t-structure} Let $K$ be a small $\infty$-category. 
Let $F\colon K\to\mathsf{Cat}_\infty$ be a diagram of stable $\infty$-categories equipped with $t$-structures, and assume that every transition functor is exact and $t$-exact.
Set $\mathcal C=\lim_KF$ and define
\begin{equation}\label{eq:pointwise-limit-t-structure}
\begin{aligned}
\mathcal C_{\leq0}
&=\{E\in\mathcal C\mid E_k\in F(k)_{\leq0}\text{ for every vertex }k\},\\
\mathcal C_{\geq0}
&=\{E\in\mathcal C\mid E_k\in F(k)_{\geq0}\text{ for every vertex }k\}.
\end{aligned}
\end{equation}
Then $(\mathcal C_{\leq0},\mathcal C_{\geq0})$ is a $t$-structure on $\mathcal C$, every evaluation functor is $t$-exact, and truncations are computed pointwise.
Moreover, restriction of the transition functors to the hearts gives a diagram $F^\heartsuit$ and a canonical equivalence
\[
\mathcal C^\heartsuit\simeq\lim_KF^\heartsuit.
\]
\end{prop}
\begin{proof}
The category $\mathcal C$ is stable by \cite[Theorem~1.1.4.4]{Lurie_HA}, and its finite limits and finite colimits are computed pointwise.
If $X\in\mathcal C_{\leq0}$ and $Y\in\mathcal C_{\geq1}$, every space $\operatorname{Map}_{F(k)}(X_k,Y_k)$ is contractible, so their limit $\operatorname{Map}_{\mathcal C}(X,Y)$ is contractible.
To construct truncations, let $p_F\colon\mathcal E_F\to K$ be the coCartesian fibration classifying $F$, and let $\mathcal E_{\leq0}\subseteq\mathcal E_F$ be the full subcategory spanned by the objects of the subcategories $F(k)_{\leq0}$.
Since the transition functors are $t$-exact, the restriction of $p_F$ to $\mathcal E_{\leq0}$ is a coCartesian fibration, and the inclusion $\mathcal E_{\leq0}\subseteq\mathcal E_F$ preserves coCartesian edges.
On each fiber, the inclusion $F(k)_{\leq0}\subseteq F(k)$ has the right adjoint $\tau_{\leq0}$.
By the dual form of the criterion for relative adjunctions \cite[Proposition~7.3.2.6]{Lurie_HA}, the inclusion therefore admits a right adjoint $\tau_{\leq0}\colon\mathcal E_F\to\mathcal E_{\leq0}$ relative to $K$, which restricts to the truncation functor on every fiber.
It carries a coCartesian edge $E_k\to F(\alpha)E_k$ to an edge corresponding to the canonical map $F(\alpha)\tau_{\leq0}E_k\to\tau_{\leq0}F(\alpha)E_k$, which is an equivalence because $F(\alpha)$ is $t$-exact.
Thus $\tau_{\leq0}$ preserves coCartesian edges.
For a coCartesian section $E$, the composite $\tau_{\leq0}\circ E$ is therefore a coCartesian section, and the counit of the relative adjunction gives a map $\tau_{\leq0}E\to E$ in $\mathcal C$.
Its cofiber is computed pointwise, so it is a compatible family with values $\tau_{\geq1}E_k$.
The resulting fiber sequence $\tau_{\leq0}E\to E\to\tau_{\geq1}E$ in $\mathcal C$ has its outer terms in $\mathcal C_{\leq0}$ and $\mathcal C_{\geq1}$, and verifies the truncation axiom.
The shift axioms hold pointwise as well, and the definitions make every evaluation functor $t$-exact.
Finally, Lemma~\ref{lem:limit-full-subdiagrams}, applied to the diagram of hearts, gives the displayed equivalence.
\end{proof}

We will express descent using individual intersections, products over each \v{C}ech level, and nonempty finite subsets of the index set.
The following lemma identifies the corresponding limits.
Let $I$ be a set, and use the category $\Delta_I$ and projection $\pi\colon\Delta_I\to\Delta$ of Remark~\ref{rem:cech-indexing}.

\begin{lem}\label{lem:cech-indexing-comparison}
For a diagram $F\colon N(\Delta_I)\to\mathsf{Cat}_\infty$, its right Kan extension along $N(\pi)$ has values
\[
\bigl(\operatorname{Ran}_{N(\pi)}F\bigr)([n])
\simeq\prod_{\mathbf i\in I^{n+1}}F([n],\mathbf i).
\]
For $\sigma\colon[m]\to[n]$, the $\mathbf i$-component of its transition selects the $\mathbf i\circ\sigma$-component and applies $F$ to the corresponding arrow of $\Delta_I$.
There is a natural equivalence
\begin{equation}\label{eq:cech-product-limit}
\lim_{N(\Delta_I)}F
\simeq\lim_{[n]\in\Delta}\prod_{\mathbf i\in I^{n+1}}F([n],\mathbf i).
\end{equation}
Let $\mathcal P_{\mathrm{fin}}^+(I)$ be the poset of nonempty finite subsets of $I$, ordered by inclusion.
The functor
\[
\kappa\colon\Delta_I\longrightarrow\mathcal P_{\mathrm{fin}}^+(I),
\qquad
([n],\mathbf i)\longmapsto\{i_0,\ldots,i_n\},
\]
is initial.
Consequently, every diagram $V\colon N(\mathcal P_{\mathrm{fin}}^+(I))\to\mathsf{Cat}_\infty$ satisfies
\[
\lim_{N(\mathcal P_{\mathrm{fin}}^+(I))}V
\simeq\lim_{[n]\in\Delta}\prod_{\mathbf i\in I^{n+1}}V(\{i_0,\ldots,i_n\}),
\]
where the diagram on the right is $\operatorname{Ran}_{N(\pi)}(V\circ N(\kappa))$.
\end{lem}
\begin{proof}
An object of $([n]\downarrow\pi)$ consists of a tuple $([m],\mathbf j)$ and an order-preserving map $\sigma\colon[n]\to[m]$.
There is a unique morphism to this object from the discrete fiber of $\pi$ over $[n]$, with source $([n],\mathbf j\circ\sigma)$.
The inclusion of that fiber is therefore initial by \cite[Theorem~4.1.3.1, dual form]{Lurie_HTT}.
The pointwise formula for right Kan extension gives the stated product, and its transition formula follows from the arrows of $\Delta_I$.
Taking the limit after right Kan extension is right adjoint to the constant-diagram functor on $N(\Delta_I)$, which proves \eqref{eq:cech-product-limit}.

For a nonempty finite subset $S\subseteq I$, the category $(\kappa\downarrow S)$ consists of the tuples with entries in $S$.
Choose $s\in S$ and define an endofunctor by appending $s$ to each tuple.
On an arrow $\sigma\colon[m]\to[n]$, extend $\sigma$ by sending the new last vertex to the new last vertex.
The inclusions of the original vertices and of the last vertex give natural transformations from the identity functor and the constant functor with value $([0],s)$ to this endofunctor.
Hence $(\kappa\downarrow S)$ has contractible nerve, and the same initiality criterion shows that $\kappa$ is initial.
Applying \eqref{eq:cech-product-limit} to $V\circ N(\kappa)$ proves the final assertion.
\end{proof}

\subsection{Quasi-coherent sheaves and their local models}\label{subsec:affine-local-models}

For an affine scheme $X=\mathrm{Spec}(R)$, degreewise sheafification identifies the dg module localization of Subsection~\ref{subsec:dg-quotients} with $\mathrm{QCoh}(X)$ up to dg quasi-equivalence.
We first establish this statement and then study its compatibility with extension of scalars.
Recall that $\mathrm{QCoh}(X)$ is the dg quotient of the dg category of unbounded complexes of $\mathcal O_X$-modules with quasi-coherent cohomology by its full dg subcategory of acyclic complexes.

For a commutative $\K$-algebra $R$ and an $R$-module $V$, write $\widetilde V$ for the associated quasi-coherent sheaf on $\mathrm{Spec}(R)$.
For a dg $R$-module $P$, write $\widetilde P$ for its degreewise sheafification, with $(\widetilde P)^q=\widetilde{P^q}$ and differential induced by $d_P$.
Sheafifying the components of homogeneous module maps makes this construction a dg functor.

\begin{lem}\label{lem:qcoh-affine}
Let $R$ be a commutative $\K$-algebra.
The quotient projection and degreewise sheafification induce dg quasi-equivalences
\begin{equation}\label{eq:affine-sheafification-equivalences}
\operatorname{hProj}(R)
\xrightarrow{\;q_R\;}
\operatorname{Mod}_{\mathrm{dg}}(R)/\operatorname{Ac}(R)
\xrightarrow{\;\widetilde{(-)}\;}
\mathrm{QCoh}(\mathrm{Spec}(R)),
\end{equation}
where $q_R$ denotes the restriction of the quotient projection.
\end{lem}
\begin{proof}
The first functor is a quasi-equivalence by Theorem~\ref{thm:hproj-localization}.
Affine sheafification is exact and satisfies $\mathcal H^q(\widetilde P)\cong\widetilde{H^q(P)}$, so it preserves acyclic complexes and induces the second dg functor by sending $\epsilon_Z$ to $\epsilon_{\widetilde Z}$.
By \cite[Tag~06Z0]{stacks-project}, its induced functor on $H^0$ is an equivalence.
Both quotients are pretriangulated and sheafification preserves shifts, so $H^q\Hom(P,Q)\cong H^0\Hom(P,Q[q])$ upgrades full faithfulness to quasi-isomorphisms on all morphism complexes.
This proves the second quasi-equivalence.
\end{proof}

For each algebra $A$, Corollary~\ref{thm:mainthm} gives the dg quasi-equivalence $\Psi_A$ in \eqref{eq:rectification-quotient-quasi-equivalence} from $A_\infty$-modules to the dg quotient by acyclic modules.
To use these functors in descent, we must identify restriction and extension of scalars in the two models by natural equivalences compatible with composition of algebra homomorphisms.
We construct these equivalences after taking dg nerves, writing
\[
\mathcal D_\infty(A)
=
N_{\mathrm{dg}}\!\left(
\operatorname{Mod}_{\mathrm{dg}}(A)/\operatorname{Ac}(A)
\right).
\]
For a homomorphism $f\colon A\to B$ of unital associative $\K$-algebras, restriction of scalars preserves acyclic modules and induces a dg functor between the quotients by sending each formal contraction $\epsilon_Z$ to $\epsilon_{\operatorname{Res}_fZ}$.
Its dg nerve defines a functor
\[
\operatorname{Res}_{f,\infty}\colon
\mathcal D_\infty(B)\longrightarrow\mathcal D_\infty(A).
\]
The following lemma shows that $\operatorname{Res}_{f,\infty}$ admits a left adjoint, which we call extension of scalars and denote by
\[
-\otimes_A^{\mathbf L}B\colon
\mathcal D_\infty(A)\longrightarrow\mathcal D_\infty(B),
\]
and identifies this functor with ordinary tensor product on h-projective modules.

\begin{lem}\label{lem:hproj-base-change}
For $f\colon A\to B$ as above, ordinary extension of scalars defines a dg functor
\[
-\otimes_A B\colon
\operatorname{hProj}(A)\longrightarrow\operatorname{hProj}(B)
\]
that preserves perfect modules.
The functor $\operatorname{Res}_{f,\infty}$ admits a left adjoint $-\otimes_A^{\mathbf L}B$, and there is an equivalence
\begin{equation}\label{eq:hproj-base-change-comparison}
\bigl(-\otimes_A^{\mathbf L}B\bigr)\circ N_{\mathrm{dg}}(q_A)
\simeq
N_{\mathrm{dg}}(q_B)\circ N_{\mathrm{dg}}(-\otimes_A B)
\end{equation}
of functors from $N_{\mathrm{dg}}(\operatorname{hProj}(A))$ to $\mathcal D_\infty(B)$.
In this formula, the quotient projections $q_A$ and $q_B$ are restricted to the h-projective subcategories.

If $B$ is flat as a left $A$-module, ordinary tensor product preserves acyclic complexes and quasi-isomorphisms, and every right dg $A$-module $M$ has natural isomorphisms
\begin{equation}\label{eq:flat-base-change-cohomology}
H^q(M)\otimes_A B\xrightarrow{\;\sim\;}H^q(M\otimes_A B)
\qquad(q\in\mathbb Z).
\end{equation}
\end{lem}
\begin{proof}
For $P\in\operatorname{hProj}(A)$ and a dg $B$-module $N$, tensor--Hom adjunction gives
\[
\Hom_B(P\otimes_A B,N)\cong\Hom_A(P,\operatorname{Res}_fN).
\]
Restriction preserves the underlying complex, so the right-hand side is acyclic when $N$ is acyclic; hence $P\otimes_A B$ is h-projective.
Tensor product commutes with shifts and cones, preserves retracts on homotopy categories, and sends $A_A$ to $B_B$, so it preserves perfect modules.

The adjunction unit is $j_P\colon P\to\operatorname{Res}_f(P\otimes_A B)$, $p\mapsto p\otimes1_B$.
By the proof of Theorem~\ref{thm:hproj-localization}, quotient projection induces a quasi-isomorphism on morphism complexes with h-projective source and arbitrary target.
Applied to $P$ and $P\otimes_A B$, this identifies tensor--Hom adjunction with the quasi-isomorphism
\begin{equation}\label{eq:hproj-base-change-unit}
\begin{aligned}
\Hom_{\operatorname{Mod}_{\mathrm{dg}}(B)/\operatorname{Ac}(B)}(q_B(P\otimes_A B),Q)
&\longrightarrow
\Hom_{\operatorname{Mod}_{\mathrm{dg}}(A)/\operatorname{Ac}(A)}(q_AP,\operatorname{Res}_fQ),\\
h&\longmapsto\operatorname{Res}_f(h)\circ q_A(j_P)
\end{aligned}
\end{equation}
for every dg $B$-module $Q$.
It induces an equivalence of mapping spaces by \cite[Remark~1.3.1.12]{Lurie_HA}.
Transporting along the equivalence $N_{\mathrm{dg}}(q_A)$, the dg-natural maps $q_A(j_P)$ give a unit transformation, so \cite[Definition~5.2.2.7 and Proposition~5.2.2.8]{Lurie_HTT} yields the adjunction and the comparison~\eqref{eq:hproj-base-change-comparison}.
Finally, if $B$ is flat as a left $A$-module, degreewise tensor product is exact and gives \eqref{eq:flat-base-change-cohomology}, hence preserves acyclic complexes and quasi-isomorphisms.
\end{proof}

We now use rectification to extend scalars on the dg category of $A_\infty$-modules.
Restriction is already defined directly: the dg functor
\[
f^*\colon\operatorname{Mod}_{A_\infty}(B)\longrightarrow\operatorname{Mod}_{A_\infty}(A)
\]
substitutes $f(a_i)$ for every algebra input in the operations $b_r^M$ and premorphisms $F_r$.
It preserves the underlying complex and cohomological unitality, and satisfies
\[
(gf)^*=f^*g^*,
\qquad
(\operatorname{id}_A)^*=\operatorname{id}.
\]

\begin{defn}\label{def:ainfinitybasedchange}
For a homomorphism $f\colon A\to B$, extension of scalars by rectification is the dg functor
\[
\begin{aligned}
f_!&\colon\operatorname{Mod}_{A_\infty}(A)\longrightarrow\operatorname{Mod}_{A_\infty}(B),\\
f_!&=I_B\circ(-\otimes_A B)\circ\Rect_A.
\end{aligned}
\]
Its object map is
\begin{equation}\label{eq:ainfinitybasedchange-objects}
f_!(M)=I_B(\Rect_A(M)\otimes_A B),
\end{equation}
and its value on a homogeneous premorphism $F\colon M\to M'$ is
\begin{equation}\label{eq:ainfinitybasedchange-morphisms}
f_!(F)=I_B(\Rect_A(F)\otimes_A\operatorname{id}_B),
\end{equation}
where $\Rect_A(F)$ is given by \eqref{eq:rectification-morphism}.
\end{defn}

The adjunction with restriction holds on the module $\infty$-categories defined in \eqref{eq:module-infinity-model}.
The next lemma proves this adjunction and gives the equivalence~\eqref{eq:rectified-extension-hproj-comparison} relating extension of scalars by rectification to ordinary tensor product on h-projective modules.

\begin{lem}\label{lem:ainfinitybasedchange_dg}
For $f\colon A\to B$, the induced functors satisfy
\[
N_{\mathrm{dg}}(f_!)\dashv N_{\mathrm{dg}}(f^*)
\]
between $\operatorname{Mod}_\infty(A)$ and $\operatorname{Mod}_\infty(B)$.
There is an equivalence
\begin{equation}\label{eq:rectified-extension-hproj-comparison}
N_{\mathrm{dg}}(f_!)\circ N_{\mathrm{dg}}(I_A)
\simeq
N_{\mathrm{dg}}(I_B)\circ N_{\mathrm{dg}}(-\otimes_A B)
\end{equation}
of functors from $N_{\mathrm{dg}}(\operatorname{hProj}(A))$ to $\operatorname{Mod}_\infty(B)$.
\end{lem}
\begin{proof}
By Proposition~\ref{prop:rect-hproj} and Lemma~\ref{lem:hproj-base-change}, the dg functor $L_f=(-\otimes_A B)\circ\Rect_A$ takes values in $\operatorname{hProj}(B)$ and satisfies $f_!=I_BL_f$.
For $M\in\operatorname{Mod}_{A_\infty}(A)$ and $Q\in\operatorname{hProj}(B)$, tensor--Hom adjunction and \eqref{eq:rectification-adjunction} give dg-natural isomorphisms
\[
\begin{aligned}
\Hom_B(L_fM,Q)
&\cong\Hom_A(\Rect_A(M),\operatorname{Res}_fQ)\\
&\cong\Hom_{A_\infty}(M,f^*I_BQ),
\end{aligned}
\]
using $I_A\operatorname{Res}_f=f^*I_B$.
The unit is $I_A(j_M)\circ\eta_M$, where $\eta_M$ is the rectification unit and $j_M\colon\Rect_A(M)\to\operatorname{Res}_fL_f(M)$ sends $x$ to $x\otimes1_B$.
By \cite[Remark~1.3.1.12]{Lurie_HA} and \cite[Definition~5.2.2.7 and Proposition~5.2.2.8]{Lurie_HTT}, these maps induce $N_{\mathrm{dg}}(L_f)\dashv N_{\mathrm{dg}}(f^*I_B)$.
Transport along the equivalence $N_{\mathrm{dg}}(I_B)$ of Theorem~\ref{thm:hproj-ainf} gives the asserted adjunction.

For $P\in\operatorname{hProj}(A)$, the rectification counit gives the dg-natural map
\[
f_!I_A(P)=I_B\bigl(\Rect_A(I_AP)\otimes_A B\bigr)
\xrightarrow{\ I_B(\epsilon_P\otimes_A\operatorname{id}_B)\ }
I_B(P\otimes_A B).
\]
Since $\epsilon_P$ is a homotopy equivalence by Theorem~\ref{thm:hproj-ainf} and tensor product preserves chain homotopies, this map induces \eqref{eq:rectified-extension-hproj-comparison}.
\end{proof}

For descent, the transition functors must belong to a coherent diagram.
We obtain this diagram by assembling the restriction functors using their strict composition laws and then passing to left adjoints.
Let $J$ be a small category and $A_\bullet\colon J\to\mathsf{Alg}_\K$ a diagram of unital associative $\K$-algebras, with $f_\alpha=A_\bullet(\alpha)\colon A_i\to A_j$ for $\alpha\colon i\to j$.
Restriction defines the strict functor
\[
\begin{aligned}
\mathcal R_{A_\bullet}&\colon J^{\mathrm{op}}\longrightarrow\widehat{\mathsf{dgCat}}_\K,\\
\mathcal R_{A_\bullet}(i)&=\operatorname{Mod}_{A_\infty}(A_i),\\
\mathcal R_{A_\bullet}(\alpha^{\mathrm{op}})&=f_\alpha^*\colon\operatorname{Mod}_{A_\infty}(A_j)\longrightarrow\operatorname{Mod}_{A_\infty}(A_i),
\end{aligned}
\]
where $\widehat{\mathsf{dgCat}}_\K$ is the ordinary category of dg categories and dg functors in the ambient universe fixed by \hyperref[subsec:conventions]{the conventions in the introduction}.
Applying the dg nerve objectwise gives the diagram
\[
N_{\mathrm{dg}}(\mathcal R_{A_\bullet})\colon N(J)^{\mathrm{op}}\longrightarrow\mathsf{Cat}_\infty.
\]
The transitions admit left adjoints by Lemma~\ref{lem:ainfinitybasedchange_dg}, so its classifying Cartesian fibration is also coCartesian by \cite[Corollary~5.2.2.5]{Lurie_HTT}.
The corresponding covariant straightening defines
\begin{equation}\label{eq:module-extension-diagram}
\begin{aligned}
\operatorname{Mod}_\infty(A_\bullet)&\colon N(J)\longrightarrow\mathsf{Cat}_\infty,\\
\operatorname{Mod}_\infty(A_\bullet)(i)&=\operatorname{Mod}_\infty(A_i),\\
\operatorname{Mod}_\infty(A_\bullet)(\alpha)&\simeq N_{\mathrm{dg}}((f_\alpha)_!).
\end{aligned}
\end{equation}

We next assemble the dg nerves of the functors $\Psi_{A_i}$ into an equivalence between the diagram~\eqref{eq:module-extension-diagram} and the diagram of extension-of-scalars functors on the dg nerves of the quotients.
Write $\mathcal D_\infty(A_\bullet)$ for the covariant diagram of extension-of-scalars functors obtained from the restriction functors $\operatorname{Res}_{f_\alpha,\infty}$ by coCartesian straightening.

\begin{prop}\label{prop:composition}
The dg quasi-equivalences $\Psi_{A_i}$ of \eqref{eq:rectification-quotient-quasi-equivalence} induce an equivalence
\[
\Psi_\bullet\colon\operatorname{Mod}_\infty(A_\bullet)\xrightarrow{\;\simeq\;}\mathcal D_\infty(A_\bullet)
\quad\text{in }\operatorname{Fun}(N(J),\mathsf{Cat}_\infty),
\]
whose component at $i$ is equivalent to $N_{\mathrm{dg}}(\Psi_{A_i})=N_{\mathrm{dg}}(q_{A_i}\Rect_{A_i})$.
\end{prop}
\begin{proof}
Let $W_A$ be the quasi-isomorphisms in $N_{\mathrm{dg}}(\operatorname{Mod}_{\mathrm{dg}}(A))$.
Both $N_{\mathrm{dg}}(I_A)$ and $N_{\mathrm{dg}}(q_A)$ carry the morphisms in $W_A$ to equivalences, by the criterion recalled before Theorem~\ref{thm:hproj-ainf} and by \eqref{eq:dg-quotient-derived-category}.
The rectification counit is a quasi-isomorphism and therefore gives natural equivalences
\[
\begin{aligned}
N_{\mathrm{dg}}(I_A)
&\simeq N_{\mathrm{dg}}\bigl(I_A|_{\operatorname{hProj}(A)}\bigr)\circ N_{\mathrm{dg}}(\Rect_AI_A),\\
N_{\mathrm{dg}}(q_A)
&\simeq N_{\mathrm{dg}}\bigl(q_A|_{\operatorname{hProj}(A)}\bigr)\circ N_{\mathrm{dg}}(\Rect_AI_A).
\end{aligned}
\]
The first factors on the right are equivalences by Theorems~\ref{thm:hproj-ainf} and~\ref{thm:hproj-localization}, and \eqref{eq:hproj-localization-functor} is a localization at $W_A$.
Thus both $N_{\mathrm{dg}}(I_A)$ and $N_{\mathrm{dg}}(q_A)$ exhibit their targets as localizations at $W_A$.

Restriction preserves quasi-isomorphisms and satisfies the strict identities
\[
I_{A_i}\operatorname{Res}_{f_\alpha}=f_\alpha^*I_{A_j},
\qquad
q_{A_i}\operatorname{Res}_{f_\alpha}=\operatorname{Res}_{f_\alpha}q_{A_j}.
\]
These give two objectwise localizations of the same contravariant diagram in $\mathsf{WCat}_\infty$ \cite[Construction~4.1.7.1]{Lurie_HA}.
Localization is left adjoint to the inclusion of $\mathsf{Cat}_\infty$ into $\mathsf{WCat}_\infty$ \cite[Proposition~4.1.7.2]{Lurie_HA}; applying this adjunction in diagram categories identifies the two target diagrams.
The component $e_i$ of the resulting equivalence is characterized by $e_iN_{\mathrm{dg}}(I_{A_i})\simeq N_{\mathrm{dg}}(q_{A_i})$.
The counit also gives
\[
N_{\mathrm{dg}}(\Psi_{A_i})N_{\mathrm{dg}}(I_{A_i})
=N_{\mathrm{dg}}(q_{A_i}\Rect_{A_i}I_{A_i})
\simeq N_{\mathrm{dg}}(q_{A_i}),
\]
so $e_i\simeq N_{\mathrm{dg}}(\Psi_{A_i})$.
Lemma~\ref{lem:comparison-left-adjoint-diagrams} then gives the asserted equivalence of covariant left-adjoint diagrams.
\end{proof}

\begin{rem}\label{rem:rectification-restriction-comparison}
The compatibility of the functors $\Psi_{A_i}$ with restriction of scalars can be made explicit.
For $f\colon A\to B$ and $M\in\operatorname{Mod}_{A_\infty}(B)$, define
\begin{equation}\label{eq:rectification-restriction-comparison}
\begin{aligned}
c_{f,M}\colon\Rect_A(f^*M)&\longrightarrow\operatorname{Res}_f\Rect_B(M),\\
m[a_n|\cdots|a_1]a&\longmapsto m[f(a_n)|\cdots|f(a_1)]f(a).
\end{aligned}
\end{equation}
Equations~\eqref{eq:rectification-differential} and \eqref{eq:rectification-morphism}, together with multiplicativity of $f$, show that $c_{f,M}$ is a dg-natural chain map.
On underlying complexes, $c_{f,M}\iota_{f^*M}=\iota_M$, so Lemma~\ref{lem:rect-unit-qiso} implies that $c_{f,M}$ is a quasi-isomorphism.
For $A\xrightarrow f B\xrightarrow g C$ and $M\in\operatorname{Mod}_{A_\infty}(C)$, the formula gives
\[
c_{gf,M}
=
\operatorname{Res}_f(c_{g,M})\circ c_{f,g^*M},
\qquad
c_{\operatorname{id}_C,M}=\operatorname{id}.
\]
\end{rem}

When $J=\Delta$, the covariant diagram $\operatorname{Mod}_\infty(A_\bullet)$ also has an explicit model by tensor products of h-projective modules.
Let $A_\bullet\colon\Delta\to\mathsf{Alg}_\K$ be a cosimplicial algebra, and write $\sigma\colon A_m\to A_n$ also for the homomorphism induced by $\sigma\colon[m]\to[n]$.
Define $\sigma_!\colon\operatorname{hProj}(A_m)\to\operatorname{hProj}(A_n)$ to be the identity if $\sigma=\operatorname{id}$ and $-\otimes_{A_m}A_n$ otherwise.
For $[m]\xrightarrow{\sigma}[n]\xrightarrow{\tau}[p]$, let $\Phi_{\tau,\sigma}\colon\tau_!\sigma_!\xrightarrow{\sim}(\tau\sigma)_!$ be the identity if $\sigma$ or $\tau$ is an identity, and otherwise the map
\begin{equation}\label{eq:hproj-tensor-associator}
(x\otimes b)\otimes c\longmapsto
\begin{cases}
x\otimes\tau(b)c,&\tau\sigma\ne\operatorname{id},\\
x\,\tau(b)c,&\tau\sigma=\operatorname{id}.
\end{cases}
\end{equation}
By Lemma~\ref{lem:hproj-base-change} and the pentagon and unit identities for tensor products, these data define a normalized pseudo-cosimplicial dg category $\operatorname{hProj}(A_\bullet)$ in the sense of Definition~\ref{defn:pseudo_cosimplicial}, and the perfect modules form a full pseudo-cosimplicial subcategory $\operatorname{Perf}(A_\bullet)$.
Let $\operatorname{hProj}(A_\bullet)_\infty$ and $\operatorname{Perf}(A_\bullet)_\infty$ be the associated diagrams $N(\Delta)\to\mathsf{Cat}_\infty$ of Proposition~\ref{prop:pseudo-totalization-limit}.
Write $\operatorname{Perf}_\infty(A_\bullet)$ for the full subdiagram of $\operatorname{Mod}_\infty(A_\bullet)$ on the perfect modules; the transitions preserve it because $N_{\mathrm{dg}}((f_\alpha)_!)$ carries $A_i$ to an object equivalent to $A_j$.

\begin{prop}\label{prop:hproj-tensor-diagram}
For a cosimplicial algebra $A_\bullet$, there is an equivalence
\[
\operatorname{hProj}(A_\bullet)_\infty\xrightarrow{\;\simeq\;}\operatorname{Mod}_\infty(A_\bullet)
\quad\text{in }\operatorname{Fun}(N(\Delta),\mathsf{Cat}_\infty)
\]
whose component at $[n]$ is equivalent to $N_{\mathrm{dg}}(I_{A_n})$.
It restricts to an equivalence $\operatorname{Perf}(A_\bullet)_\infty\simeq\operatorname{Perf}_\infty(A_\bullet)$.
Consequently,
\begin{equation}\label{eq:hproj-tensor-totalization}
\begin{aligned}
N_{\mathrm{dg}}\bigl(\operatorname{Tot}(\operatorname{hProj}(A_\bullet))\bigr)&\simeq\lim_{N(\Delta)}\operatorname{Mod}_\infty(A_\bullet),\\
N_{\mathrm{dg}}\bigl(\operatorname{Tot}(\operatorname{Perf}(A_\bullet))\bigr)&\simeq\lim_{N(\Delta)}\operatorname{Perf}_\infty(A_\bullet).
\end{aligned}
\end{equation}
\end{prop}
\begin{proof}
Let $St^\bullet=St(\operatorname{hProj}(A))^\bullet$ be the strict cosimplicial dg category of Construction~\ref{cons:strictification}.
By definition, $\operatorname{hProj}(A_\bullet)_\infty$ is obtained from $N_{\mathrm{dg}}(St^\bullet)$ by transport along the equivalences $N_{\mathrm{dg}}(j_n)$.
Let $\mathcal D_n=\operatorname{Mod}_{\mathrm{dg}}(A_n)/\operatorname{Ac}(A_n)$, with restriction of scalars as transitions.
We define a mate datum from $St^\bullet$ to $\mathcal D_\bullet$.
An object of $St^n$ is a triple $(m,\sigma,P)$ with $\sigma\colon[m]\to[n]$ and $P\in\operatorname{hProj}(A_m)$, and its morphisms are those of the modules $\sigma_!P$.
Put $\Gamma_n(m,\sigma,P)=q_{A_n}(\sigma_!P)$, with the evident action on morphisms, so that $\Gamma_n=q_{A_n}e_n$ for the functor $e_n$ of \eqref{eq:strictification-functors}.
For $\rho\colon[n]\to[q]$, let $\theta_\rho$ at $(m,\sigma,P)$ be the image under quotient projection of the composite
\[
\sigma_!P\xrightarrow{\;j\;}\operatorname{Res}_\rho(\rho_!\sigma_!P)
\xrightarrow{\;\operatorname{Res}_\rho(\Phi_{\rho,\sigma})\;}\operatorname{Res}_\rho\bigl((\rho\sigma)_!P\bigr),
\]
where $j$ is the unit $y\mapsto y\otimes1$ if $\rho\neq\operatorname{id}$, and the identity otherwise.
Naturality of the unit and the transition formula~\eqref{eq:strictification-action} show that $\theta_\rho$ is a dg-natural transformation from $\Gamma_n$ to $\operatorname{Res}_\rho\Gamma_q\rho_\#$.
The cocycle condition~\eqref{eq:mate-cocycle} follows from the pentagon identity~\eqref{eq:pentagon}, the naturality of the unit, and the compatibility of the normalized units with composition.
For nonidentity $\lambda$ and $\rho$, formula~\eqref{eq:hproj-tensor-associator} sends $(y\otimes1)\otimes1$ to $y\otimes1$ when $\lambda\rho\neq\operatorname{id}$ and to $y$ when $\lambda\rho=\operatorname{id}$; if either map is an identity, this compatibility is the unit normalization.

Each $N_{\mathrm{dg}}(\Gamma_n)$ is an equivalence by Lemma~\ref{prop:strictification} and Theorem~\ref{thm:hproj-localization}.
Since $\Phi_{\rho,\sigma}$ is an isomorphism of dg modules, the map~\eqref{eq:mate-unit-condition} for $(m,\sigma,P)$ is identified with the map~\eqref{eq:hproj-base-change-unit} for the h-projective module $\sigma_!P$, and it is therefore a quasi-isomorphism.
Lemma~\ref{lem:strict-mate} gives an equivalence $N_{\mathrm{dg}}(St^\bullet)\simeq\mathcal D_\infty(A_\bullet)$ with components $N_{\mathrm{dg}}(q_{A_n}e_n)$.
Transport along $N_{\mathrm{dg}}(j_n)$ and composition with the inverse of the equivalence $\Psi_\bullet$ of Proposition~\ref{prop:composition} give the first assertion.
The component at $[n]$ is the composite of $N_{\mathrm{dg}}(q)$ with a quasi-inverse of $N_{\mathrm{dg}}(\Psi_{A_n})$, which is equivalent to $N_{\mathrm{dg}}(I_{A_n})$ by Theorem~\ref{thm:hproj-ainf}.
These components identify the perfect objects by Corollary~\ref{cor:local-perfect-comparison}, which gives the second assertion.
Finally, \eqref{eq:hproj-tensor-totalization} follows from Proposition~\ref{prop:pseudo-totalization-limit}\textup{(i)}, applied to $\operatorname{hProj}(A_\bullet)$ and $\operatorname{Perf}(A_\bullet)$.
\end{proof}

Assume now that the algebras $A_i$ are commutative, and put $X_i=\mathrm{Spec}(A_i)$ and $u_\alpha=\mathrm{Spec}(f_\alpha)\colon X_j\to X_i$ for $\alpha\colon i\to j$.
Write $\mathrm{QCoh}_\infty(X_\bullet)\colon N(J)\to\mathsf{Cat}_\infty$ for the diagram obtained by transporting $\mathcal D_\infty(A_\bullet)$ along the dg nerves of the sheafification quasi-equivalences $\widetilde{(-)}$ in \eqref{eq:affine-sheafification-equivalences}.
By construction, its transition along $\alpha$ is left adjoint to the functor corresponding to restriction of scalars along $f_\alpha$, that is, to derived pushforward $\mathbf R(u_\alpha)_*$ along the affine morphism $u_\alpha$. On complexes of quasi-coherent sheaves it is computed by termwise pushforward \cite[Tags~01I9 and~0G9R]{stacks-project}.
It is therefore derived pullback along $u_\alpha$, and the canonical affine isomorphisms
\[
u_\alpha^*\widetilde P
\cong
\widetilde{P\otimes_{A_i}A_j},
\qquad P\in\operatorname{hProj}(A_i),
\]
compute it on h-projective modules; see \cite[Tag~08DW]{stacks-project}.
The composition coherences of $\mathrm{QCoh}_\infty(X_\bullet)$ are those determined by restriction of scalars.
When the morphisms $u_\alpha$ are inclusions of affine open subschemes of a fixed scheme, Proposition~\ref{prop:restriction-diagram} below identifies $\mathrm{QCoh}_\infty(X_\bullet)$ with the dg nerve of the strict diagram of restriction functors.

For a commutative $\K$-algebra $A$, put $\Theta_A=N_{\mathrm{dg}}(\widetilde{(-)}\circ\Psi_A)$, so that $\Theta_A(M)=\widetilde{\Rect_A(M)}$.
Proposition~\ref{prop:composition}, the cohomology isomorphism \eqref{eq:rectification-cohomology-isomorphism} induced by the rectification unit, exactness of sheafification, and the flat base-change formula~\eqref{eq:flat-base-change-cohomology} give the following consequence.

\begin{prop}\label{prop:tensorproduct}
The functors $\Theta_{A_i}$ define an equivalence
\[
\Theta_\bullet\colon
\operatorname{Mod}_\infty(A_\bullet)
\xrightarrow{\;\simeq\;}
\mathrm{QCoh}_\infty(X_\bullet)
\quad\text{in }\operatorname{Fun}(N(J),\mathsf{Cat}_\infty).
\]
For $M\in\operatorname{Mod}_\infty(A_i)$, there are natural isomorphisms
\begin{equation}\label{eq:affine-sheafification-cohomology}
\mathcal H^q(\Theta_{A_i}M)
\cong
\widetilde{H^q(M)}
\qquad(q\in\mathbb Z),
\end{equation}
and hence each $\Theta_{A_i}$ is $t$-exact for the standard $t$-structures.
If $u_\alpha$ is flat, the sheaf transition is induced by ordinary pullback on the dg quotients, and the transitions along $\alpha$ in both diagrams are $t$-exact.
\end{prop}

\subsection{Ordered quasi-coherent descent}\label{subsec:ordered-qcoh-descent}

Fix a set-indexed Zariski open cover $\{U_i\}_{i\in I}$ of $X$, with the notation $U_{\mathbf i}$, $U_n$, and $\mathcal G^n$ of the introduction and the indexing convention of Remark~\ref{rem:cech-indexing}.
For $\sigma\colon[m]\to[n]$ in $\Delta$, the map $u_\sigma\colon U_n\to U_m$ restricts to the inclusion $U_{\mathbf i}\hookrightarrow U_{\mathbf i\circ\sigma}$ on each component.
Thus $u_\sigma$ is flat and its pullback is exact.
Using strictly composable restriction functors for nested opens, define
\[
\bigl(\mathcal G(\sigma)E\bigr)_{\mathbf i}
=E_{\mathbf i\circ\sigma}|_{U_{\mathbf i}}.
\]
On quotient morphisms, restriction sends $\epsilon_Z$ to $\epsilon_{Z|_{U_{\mathbf i}}}$, so these functors satisfy the cosimplicial identities strictly.
Empty intersections contribute zero categories.

We use the explicit totalization $\operatorname{Tot}(\mathcal G^\bullet)$ of Definition~\ref{def:tot}, with dg differential and composition as in Remark~\ref{rem:tot-dg-specialization}.
Its objects record local complexes together with descent morphisms and higher homotopies satisfying \eqref{eq:tot-MC}, with the length-one descent component representing an isomorphism in $H^0$.
Since $\mathcal G^\bullet$ is strict, this totalization is also denoted $\operatorname{Tot}_{st}(\mathcal G^\bullet)$.
Proposition~\ref{prop:pseudo-totalization-limit}\textup{(i)} identifies its dg nerve with the limit in $\mathsf{Cat}_\infty$:
\[
N_{\mathrm{dg}}\!\left(\operatorname{Tot}(\mathcal G^\bullet)\right)
\simeq\lim_{[n]\in\Delta}N_{\mathrm{dg}}(\mathcal G^n),
\]
compatibly with the evaluation cone.

Restriction to the intersections gives dg functors $\mathrm{QCoh}(X)\to\mathcal G^n$ that commute strictly with all transitions of $\mathcal G^\bullet$.
They form a strict augmentation, so the construction of $a_{\mathrm{Tot}}$ in \eqref{eq:augmentation-totalization-functor} gives a dg functor
\begin{equation}\label{eq:qcoh-restriction-totalization}
r\colon\mathrm{QCoh}(X)\longrightarrow\operatorname{Tot}(\mathcal G^\bullet).
\end{equation}
For a complex $E$, the underlying object of $r(E)$ is $(E|_{U_i})_{i\in I}$, its first descent map is $(\operatorname{id}_{E|_{U_i\cap U_j}})_{i,j}$, and all higher descent maps vanish.
For a homogeneous quotient morphism $a$, the functor is given by
\[
r(a)_0=(a|_{U_i})_{i\in I},
\qquad
r(a)_n=0\quad(n\geq1).
\]
By Lemma~\ref{lem:augmentation-totalization}, the functor $r$ represents the map to the homotopy limit determined by the restriction augmentation, and its composite with the evaluation functor \eqref{eq:evaluation-cone-functor} is restriction to $U_n$.
Unbounded descent now shows that $r$ is a dg quasi-equivalence.

\begin{prop}\label{prop:qcohdescentinfinity}
For any set-indexed Zariski open cover, the restriction dg functor $r$ of \eqref{eq:qcoh-restriction-totalization} is a dg quasi-equivalence and induces equivalences
\begin{equation}\label{eq:qcoh-geometric-descent}
\begin{aligned}
\mathrm{QCoh}_\infty(X)
&\simeq N_{\mathrm{dg}}\!\left(\operatorname{Tot}(\mathcal G^\bullet)\right)\\
&\simeq\lim_{[n]\in\Delta}\mathrm{QCoh}_\infty(U_n),
\end{aligned}
\end{equation}
whose composite is restriction to the \v{C}ech nerve.
\end{prop}
\begin{proof}
For a scheme $W$, let $\operatorname{hInj}_{\mathrm{qc}}(W)$ be the dg category of h-injective complexes of $\mathcal O_W$-modules with quasi-coherent cohomology.
Its inclusion into complexes followed by quotient projection is a dg quasi-equivalence to $\mathrm{QCoh}(W)$: h-injective resolutions give essential surjectivity, and \cite[Tags~079P and 070I]{stacks-project}, applied to all shifts, identify the cohomology of the morphism complexes.
By \cite[Proposition~1.3.5.15]{Lurie_HA}, its nerve is the full subcategory of the unbounded derived $\infty$-category on objects with quasi-coherent cohomology.
These comparisons commute with open restriction, which preserves h-injectives by \cite[Tag~08BS]{stacks-project}, and with disjoint unions componentwise.

Apply \cite[Lemma~1.6]{HallRydhPerfect} in the ringed Zariski topos of $X$.
Restriction is exact and quasi-coherence is local \cite[Tag~01BE]{stacks-project}, so Lemma~\ref{lem:limit-full-subdiagrams} restricts the resulting unbounded descent equivalence to
\[
\mathrm{QCoh}_\infty(X)
\xrightarrow{\;\simeq\;}
\lim_{[n]\in\Delta}\mathrm{QCoh}_\infty(U_n)
\simeq\lim_{[n]\in\Delta}N_{\mathrm{dg}}(\mathcal G^n),
\]
where the last equivalence is restriction to the components of $U_n$.
Proposition~\ref{prop:pseudo-totalization-limit}\textup{(i)} identifies the last limit with the nerve of $\operatorname{Tot}(\mathcal G^\bullet)$ compatibly with the evaluation cone.
By the same proposition and Lemma~\ref{lem:augmentation-totalization}, $N_{\mathrm{dg}}(r)$ corresponds to the restriction cone and is therefore an equivalence.
The source dg quotient has shifts inherited from complexes; hence Theorem~\ref{thm:conservativity_pretriangulated} makes $r$ a dg quasi-equivalence.
\end{proof}

We next construct the affine sheafification dg functor between totalizations in \eqref{eq:qcoh-totalization-comparison}.
For this construction, assume that every finite intersection $U_{\mathbf i}$ is affine.
This condition holds for an affine open cover of a scheme with affine diagonal, in particular of a separated scheme \cite[Tag~0BDX]{stacks-project}.
Use the ring diagram $R_\bullet\colon\Delta_I\to\mathsf{Alg}_\K$ of Remark~\ref{rem:cech-indexing}, and write
\[
f_{\sigma,\mathbf i}\colon R_{\mathbf i\circ\sigma}\longrightarrow R_{\mathbf i}
\]
for its restriction homomorphisms, with $R_{\mathbf i}=0$ when $U_{\mathbf i}$ is empty.
These homomorphisms are flat because they correspond to open immersions between affine schemes.

Ordinary extension of scalars on the categories $\mathcal H^n$ from the introduction gives the following normalized diagram.
The identity transitions satisfy the normalization convention in Definition~\ref{defn:pseudo_cosimplicial}.

\begin{defn}\label{def:hproj-cech-diagram}
For $\sigma\colon[m]\to[n]$, define $\sigma_!\colon\mathcal H^m\to\mathcal H^n$ by
\[
(\sigma_!P)_{\mathbf i}
=\begin{cases}
P_{\mathbf i},&\sigma=\operatorname{id}_{[m]},\\
P_{\mathbf i\circ\sigma}\otimes_{R_{\mathbf i\circ\sigma}}R_{\mathbf i},
&\sigma\ne\operatorname{id}_{[m]},
\end{cases}
\]
with the corresponding identity or tensor map on morphisms.
The composition isomorphisms $\Phi_{\tau,\sigma}\colon\tau_!\sigma_!\xrightarrow{\sim}(\tau\sigma)_!$ are the tensor associators transported through the multiplication unitors $P\otimes_RR\xrightarrow{\sim}P$.
Explicitly, $\Phi_{\tau,\sigma}=\operatorname{id}$ if either map is an identity.
For nonidentity maps $[m]\xrightarrow{\sigma}[n]\xrightarrow{\tau}[p]$, its component at $\mathbf i\in I^{p+1}$ is
\[
(x\otimes b)\otimes c\longmapsto
\begin{cases}
x\otimes f_{\tau,\mathbf i}(b)c,&\tau\sigma\ne\operatorname{id}_{[m]},\\
x\,f_{\tau,\mathbf i}(b)c,&\tau\sigma=\operatorname{id}_{[m]},
\end{cases}
\]
where $x\in P_{\mathbf i\circ\tau\circ\sigma}$, $b\in R_{\mathbf i\circ\tau}$, and $c\in R_{\mathbf i}$.
These data define the normalized pseudo-cosimplicial dg category $\mathcal H^\bullet$.
\end{defn}

Lemma~\ref{lem:hproj-base-change} ensures that the transitions preserve h-projectivity, and the tensor pentagon and unit identities give the required coherence.
The second branch accounts for nonidentity maps in $\Delta$ whose composite is an identity.
Let $\mathcal H_\infty^\bullet\colon N(\Delta)\to\mathsf{Cat}_\infty$ be the diagram associated to $\mathcal H^\bullet$ in Proposition~\ref{prop:pseudo-totalization-limit}.
Its value at $[n]$ is $N_{\mathrm{dg}}(\mathcal H^n)$.

Applying \eqref{eq:module-extension-diagram} to $R_\bullet$ and taking right Kan extension along $N(\pi)$ gives the homotopy-coherent diagram of module categories
\begin{equation}\label{eq:cech-component-module-diagram}
[n]\longmapsto\prod_{\mathbf i\in I^{n+1}}\operatorname{Mod}_\infty(R_{\mathbf i}).
\end{equation}
By Lemma~\ref{lem:cech-indexing-comparison}, its transition along $\sigma$ selects the $\mathbf i\circ\sigma$-component and extends scalars along $f_{\sigma,\mathbf i}$.

The diagram \eqref{eq:cech-component-module-diagram} is defined through restriction of scalars, whereas $\mathcal G^\bullet$ is a strict diagram of restriction functors of sheaves.
To compare them, put $\mathcal G_{\mathbf i}=\mathrm{QCoh}(U_{\mathbf i})$ for an object $([n],\mathbf i)$ of $\Delta_I$.
Restriction to smaller open subsets makes $\mathcal G_\bullet$ a strict diagram of dg categories indexed by $\Delta_I$, and $\mathcal G^n=\prod_{\mathbf i\in I^{n+1}}\mathcal G_{\mathbf i}$.

\begin{prop}\label{prop:restriction-diagram}
Suppose that every finite intersection $U_{\mathbf i}$ is affine.
There is an equivalence
\[
N_{\mathrm{dg}}(\mathcal G_\bullet)\xrightarrow{\;\simeq\;}\operatorname{Mod}_\infty(R_\bullet)
\quad\text{in }\operatorname{Fun}(N(\Delta_I),\mathsf{Cat}_\infty)
\]
whose component at $\mathbf i$ is quasi-inverse to $\Theta_{R_{\mathbf i}}$.
Right Kan extension along $N(\pi)$ gives an equivalence between $N_{\mathrm{dg}}(\mathcal G^\bullet)$ and the diagram \eqref{eq:cech-component-module-diagram} in $\operatorname{Fun}(N(\Delta),\mathsf{Cat}_\infty)$.
\end{prop}
\begin{proof}
By the proof of Proposition~\ref{prop:qcohdescentinfinity}, the dg categories $\mathcal C_{\mathbf i}=\operatorname{hInj}_{\mathrm{qc}}(U_{\mathbf i})$ form a strict restriction diagram, and quotient projection gives a strictly natural family of dg quasi-equivalences $\mathcal C_{\mathbf i}\to\mathcal G_{\mathbf i}$.
Thus $N_{\mathrm{dg}}(\mathcal C_\bullet)\simeq N_{\mathrm{dg}}(\mathcal G_\bullet)$.

Let $\mathcal D_{\mathbf i}=\operatorname{Mod}_{\mathrm{dg}}(R_{\mathbf i})/\operatorname{Ac}(R_{\mathbf i})$, with restriction of scalars as transitions.
This is a strict contravariant diagram indexed by $\Delta_I$, and the left-adjoint diagram of its nerve is $\mathcal D_\infty(R_\bullet)$.
We define a mate datum from $\mathcal C_\bullet$ to $\mathcal D_\bullet$.
Let $\Gamma_{\mathbf i}\colon\mathcal C_{\mathbf i}\to\mathcal D_{\mathbf i}$ be the functor of global sections $\mathcal I\mapsto\Gamma(U_{\mathbf i},\mathcal I)$, followed by quotient projection.
For the arrow $\alpha$ of $\Delta_I$ from $([m],\mathbf i\circ\sigma)$ to $([n],\mathbf i)$, let
\[
\theta_{\alpha,\mathcal I}\colon\Gamma(U_{\mathbf i\circ\sigma},\mathcal I)\longrightarrow
\operatorname{Res}_{f_{\sigma,\mathbf i}}\Gamma(U_{\mathbf i},\mathcal I|_{U_{\mathbf i}})
\]
be the restriction map of sections.
Restriction maps are natural and compose strictly, so $(\Gamma,\theta)$ satisfies \eqref{eq:mate-cocycle}.

Since $U_{\mathbf i}$ is affine and global sections of h-injective complexes compute derived global sections, $H^0(\Gamma_{\mathbf i})$ is the equivalence from the derived category of complexes with quasi-coherent cohomology on $U_{\mathbf i}$ to $D(R_{\mathbf i})$ that is quasi-inverse to sheafification \cite[Tag~06Z0]{stacks-project}.
In particular, the cohomology of $\Gamma(U_{\mathbf i},\mathcal I)$ is $\Gamma(U_{\mathbf i},\mathcal H^q(\mathcal I))$, and the counit $\widetilde{\Gamma(U_{\mathbf i},\mathcal I)}\to\mathcal I$ is a dg-natural quasi-isomorphism.
Both dg categories admit shifts, which $\Gamma_{\mathbf i}$ preserves, so $\Gamma_{\mathbf i}$ is a dg quasi-equivalence, as in the proof of Lemma~\ref{lem:qcoh-affine}.
By the counit, its nerve is quasi-inverse to that of the sheafification functor in \eqref{eq:affine-sheafification-equivalences}, under the equivalence $N_{\mathrm{dg}}(\mathcal C_{\mathbf i})\simeq N_{\mathrm{dg}}(\mathcal G_{\mathbf i})$.

It remains to verify \eqref{eq:mate-unit-condition}.
Write $f=f_{\sigma,\mathbf i}$, $M=\Gamma(U_{\mathbf i\circ\sigma},\mathcal I)$, and $N=\Gamma(U_{\mathbf i},\mathcal I|_{U_{\mathbf i}})$.
Since the sheaves $\mathcal H^q(\mathcal I)$ are quasi-coherent and $f$ is flat, the map $M\otimes_{R_{\mathbf i\circ\sigma}}R_{\mathbf i}\to N$ adjoint to $\theta_{\alpha,\mathcal I}$ is a quasi-isomorphism, by \eqref{eq:flat-base-change-cohomology} and \cite[Tag~01I9]{stacks-project}.
Choose a quasi-isomorphism $\varpi\colon P\to M$ from an h-projective module, and let $\varphi\colon P\otimes_{R_{\mathbf i\circ\sigma}}R_{\mathbf i}\to N$ be the induced quasi-isomorphism.
Then $\theta_{\alpha,\mathcal I}\circ\varpi=\operatorname{Res}_f(\varphi)\circ j_P$, where $j_P$ is the unit used in Lemma~\ref{lem:hproj-base-change}.
Composition with the isomorphisms $q(\varpi)$ and $q(\varphi)$ of the homotopy categories of the quotients therefore identifies the map \eqref{eq:mate-unit-condition} with the map \eqref{eq:hproj-base-change-unit} for $P$, up to quasi-isomorphisms of the morphism complexes.
The latter is a quasi-isomorphism, and hence so is \eqref{eq:mate-unit-condition}.

Lemma~\ref{lem:strict-mate} now gives an equivalence $N_{\mathrm{dg}}(\mathcal C_\bullet)\simeq\mathcal D_\infty(R_\bullet)$ with components $N_{\mathrm{dg}}(\Gamma_{\mathbf i})$.
Composing it with the equivalence $N_{\mathrm{dg}}(\mathcal G_\bullet)\simeq N_{\mathrm{dg}}(\mathcal C_\bullet)$ above and with the inverse of the equivalence $\Psi_\bullet$ of Proposition~\ref{prop:composition} gives the first assertion.
For the second, the projections $\mathcal G^n\to\mathcal G_{\mathbf i}$ commute strictly with the transition functors.
By the product formula of Lemma~\ref{lem:cech-indexing-comparison}, they exhibit $N_{\mathrm{dg}}(\mathcal G^\bullet)$ as the right Kan extension of $N_{\mathrm{dg}}(\mathcal G_\bullet)$ along $N(\pi)$, and \eqref{eq:cech-component-module-diagram} is the right Kan extension of $\operatorname{Mod}_\infty(R_\bullet)$ by definition.
\end{proof}

Affine sheafification defines dg functors
\[
s_n\colon\mathcal H^n\longrightarrow\mathcal G^n,
\qquad
P\longmapsto\left(\widetilde{P_{\mathbf i}}\right)_{\mathbf i\in I^{n+1}}.
\]
They are quasi-equivalences by Lemma~\ref{lem:qcoh-affine}, since products of quasi-isomorphisms of complexes of vector spaces remain quasi-isomorphisms and essential surjectivity is checked componentwise.
The affine pullback isomorphisms used in Proposition~\ref{prop:tensorproduct} give invertible dg-natural transformations
\[
\eta_\sigma\colon\mathcal G(\sigma)s_m\xrightarrow{\;\sim\;}s_n\sigma_!,
\qquad
\eta_{\operatorname{id}}=\operatorname{id}.
\]
For nonidentity $\sigma$, their components are the canonical maps
\[
\left(\widetilde{P_{\mathbf i\circ\sigma}}\right)|_{U_{\mathbf i}}
\xrightarrow{\;\sim\;}
\widetilde{P_{\mathbf i\circ\sigma}\otimes_{R_{\mathbf i\circ\sigma}}R_{\mathbf i}}.
\]
The transformations $\eta_\sigma$ are compatible with the composition isomorphisms $\Phi_{\tau,\sigma}$ through the identity
\begin{equation}\label{eq:cech-sheafification-coherence}
\eta_{\tau\sigma,P}
=s_p(\Phi_{\tau,\sigma,P})\circ\eta_{\tau,\sigma_!P}\circ\mathcal G(\tau)(\eta_{\sigma,P}).
\end{equation}

Equation~\eqref{eq:cech-sheafification-coherence} is the coherence identity~\eqref{eq:pseudonatural-coherence} for the functors $s_n$ and transformations $\eta_\sigma$, since $\mathcal G^\bullet$ is strict.
They therefore define a normalized pseudonatural map $s^\bullet\colon\mathcal H^\bullet\to\mathcal G^\bullet$.
Proposition~\ref{prop:pseudo-totalization-limit}\textup{(iii)} gives its totalization as a dg functor
\begin{equation}\label{eq:qcoh-totalization-comparison}
\operatorname{Tot}(s^\bullet)\colon
\operatorname{Tot}(\mathcal H^\bullet)
\longrightarrow\operatorname{Tot}(\mathcal G^\bullet).
\end{equation}
For an object $(P,x)$, write $\operatorname{Tot}(s^\bullet)(P,x)=(s_0P,t)$.
The descent components and the image of a homogeneous morphism $\alpha\colon(P,x)\to(Q,y)$ are given by
\begin{equation}\label{eq:qcoh-sheafification-cochains}
\begin{aligned}
t_n&=\eta_{r_n,P}^{-1}\circ s_n(x_n)\circ\eta_{\ell_n,P}
&& (n\geq1),\\
\bigl(\operatorname{Tot}(s^\bullet)(\alpha)\bigr)_n&=\eta_{r_n,Q}^{-1}\circ s_n(\alpha_n)\circ\eta_{\ell_n,P}
&& (n\geq0),
\end{aligned}
\end{equation}
as in \eqref{eq:pseudonatural-totalization-map}.

\begin{thm}\label{thm:qcoh-local-model}
If every finite intersection $U_{\mathbf i}$ is affine, the dg functors $r$ and $\operatorname{Tot}(s^\bullet)$ of \eqref{eq:qcoh-restriction-totalization} and \eqref{eq:qcoh-totalization-comparison} give a zigzag of dg quasi-equivalences
\[
\mathrm{QCoh}(X)
\xrightarrow[\;r\;]{\;\simeq\;}\operatorname{Tot}(\mathcal G^\bullet)
\xleftarrow[\;\operatorname{Tot}(s^\bullet)\;]{\;\simeq\;}\operatorname{Tot}(\mathcal H^\bullet).
\]
They induce equivalences of presentable stable $\infty$-categories
\begin{equation}\label{eq:qcoh-affine-descent}
\begin{aligned}
\mathrm{QCoh}_\infty(X)
&\simeq N_{\mathrm{dg}}\!\left(\operatorname{Tot}(\mathcal H^\bullet)\right)\\
&\simeq\lim_{N(\Delta)}\mathcal H_\infty^\bullet\\
&\simeq\lim_{[n]\in\Delta}\prod_{\mathbf i\in I^{n+1}}\operatorname{Mod}_\infty(R_{\mathbf i}),
\end{aligned}
\end{equation}
where the last diagram is \eqref{eq:cech-component-module-diagram}.
By Lemma~\ref{lem:cech-indexing-comparison}, the last limit is $\lim_{N(\Delta_I)}\operatorname{Mod}_\infty(R_\bullet)$, and the composite equivalence
\begin{equation}\label{eq:qcoh-affine-descent-cone}
\mathrm{QCoh}_\infty(X)\xrightarrow{\;\simeq\;}\lim_{N(\Delta_I)}\operatorname{Mod}_\infty(R_\bullet)
\end{equation}
is compatible with the limit cones: its composite with evaluation at $\mathbf i$ is naturally equivalent to restriction to $U_{\mathbf i}$ followed by a quasi-inverse of $\Theta_{R_{\mathbf i}}$.
\end{thm}
\begin{proof}
Proposition~\ref{prop:qcohdescentinfinity} proves the assertion for $r$.
Since each $s_n$ is a dg quasi-equivalence, Proposition~\ref{prop:pseudo-totalization-limit}\textup{(iii)} shows that $\operatorname{Tot}(s^\bullet)$ is a dg quasi-equivalence.
Proposition~\ref{prop:pseudo-totalization-limit}\textup{(i)} identifies $N_{\mathrm{dg}}(\operatorname{Tot}(\mathcal H^\bullet))$ with $\lim_{N(\Delta)}\mathcal H_\infty^\bullet$.
By Proposition~\ref{prop:qcohdescentinfinity}, restriction identifies $\mathrm{QCoh}_\infty(X)$ with $\lim_{N(\Delta)}N_{\mathrm{dg}}(\mathcal G^\bullet)$, and Proposition~\ref{prop:restriction-diagram} identifies the diagram $N_{\mathrm{dg}}(\mathcal G^\bullet)$ with the diagram of module categories in \eqref{eq:cech-component-module-diagram}.
Taking limits gives the remaining equivalence.
The compatibility with the limit cones follows from the description of the components in Proposition~\ref{prop:restriction-diagram}, because the first identification is induced by the restriction cone.
The local module categories are stable and presentable, and their transitions are exact and preserve colimits, so their limit is stable and presentable by \cite[Theorem~1.1.4.4]{Lurie_HA} and \cite[Proposition~5.5.3.13]{Lurie_HTT}.
\end{proof}

The pointwise $t$-structures of Proposition~\ref{prop:pointwise-limit-t-structure} describe the cohomology of these descent data.
We transport them to the nerves of the totalizations through Proposition~\ref{prop:pseudo-totalization-limit}.

\begin{cor}\label{cor:qcoh-heart-descent}
For any set-indexed Zariski open cover, the equivalences \eqref{eq:qcoh-geometric-descent} are $t$-exact for the standard and pointwise standard $t$-structures and induce
\[
\mathrm{QCoh}_\infty(X)^\heartsuit
\simeq\lim_{[n]\in\Delta}\mathrm{QCoh}_\infty(U_n)^\heartsuit.
\]
When every $U_{\mathbf i}$ is affine, the equivalences \eqref{eq:qcoh-affine-descent} are also $t$-exact and induce
\[
\mathrm{QCoh}_\infty(X)^\heartsuit
\simeq\lim_{[n]\in\Delta}\prod_{\mathbf i\in I^{n+1}}N\!\left(\operatorname{Mod}(R_{\mathbf i})\right).
\]
The last diagram has component selection and ordinary extension of scalars as transitions.
A quasi-coherent sheaf $\mathcal F$ corresponds to the modules $\Gamma(U_{\mathbf i},\mathcal F|_{U_{\mathbf i}})$ with their restriction identifications.
\end{cor}
\begin{proof}
Restriction to opens is exact and jointly detects vanishing of cohomology sheaves, so geometric descent identifies the standard $t$-structure with the pointwise one.
On affine intersections, Proposition~\ref{prop:tensorproduct} shows that the equivalences $\Theta_{R_{\mathbf i}}$ are $t$-exact.
The extension-of-scalars transition functors are also $t$-exact because the maps $f_{\sigma,\mathbf i}$ are flat.
Proposition~\ref{prop:pointwise-limit-t-structure} now identifies the hearts.
The hearts of the categories $\operatorname{Mod}_\infty(R_{\mathbf i})$ are the nerves of the ordinary module categories, and the diagram of hearts is the left-adjoint diagram of these nerves under restriction of scalars, which is $t$-exact.
For ordinary categories, the left adjoints are the functors of ordinary extension of scalars, with the composition isomorphisms determined by the universal property of the tensor product.
The affine sheaf--module correspondence \cite[Tag~01IB]{stacks-project} then gives the stated description of $\mathcal F$.
\end{proof}

Perfectness is local on $X$ \cite[Tag~08CN]{stacks-project}, so descent also restricts to the full subdiagram $\mathcal G_{\mathrm{perf}}^\bullet$ with terms
\[
\mathcal G_{\mathrm{perf}}^n
=\prod_{\mathbf i\in I^{n+1}}\mathrm{Perf}(U_{\mathbf i})\subseteq\mathcal G^n
\]
and transition functors given by restriction.
For affine intersections, put
\[
\mathcal H_{\mathrm{perf}}^n
=\prod_{\mathbf i\in I^{n+1}}\operatorname{Perf}(R_{\mathbf i})\subseteq\mathcal H^n.
\]
These subcategories are preserved by extension of scalars by Lemma~\ref{lem:hproj-base-change}.

\begin{cor}\label{cor:perf-descent}
For any set-indexed Zariski open cover, restriction gives a dg quasi-equivalence
\[
r\colon\mathrm{Perf}(X)\xrightarrow{\;\simeq\;}\operatorname{Tot}(\mathcal G_{\mathrm{perf}}^\bullet)
\]
and an equivalence
\[
\mathrm{Perf}_\infty(X)\simeq\lim_{[n]\in\Delta}\mathrm{Perf}_\infty(U_n).
\]
If every $U_{\mathbf i}$ is affine, the affine sheafification dg functor $\operatorname{Tot}(s^\bullet)$ of \eqref{eq:qcoh-totalization-comparison} restricts to give
\[
\mathrm{Perf}(X)
\xrightarrow[\;r\;]{\;\simeq\;}\operatorname{Tot}(\mathcal G_{\mathrm{perf}}^\bullet)
\xleftarrow[\;\operatorname{Tot}(s^\bullet)\;]{\;\simeq\;}\operatorname{Tot}(\mathcal H_{\mathrm{perf}}^\bullet)
\]
as a zigzag of dg quasi-equivalences, inducing
\[
\mathrm{Perf}_\infty(X)
\simeq\lim_{[n]\in\Delta}\prod_{\mathbf i\in I^{n+1}}\operatorname{Perf}_\infty(R_{\mathbf i}).
\]
\end{cor}
\begin{proof}
Proposition~\ref{prop:qcohdescentinfinity} and Corollary~\ref{cor:tot-full-sub} make the restricted $r$ quasi-fully faithful.
Every object of $\operatorname{Tot}(\mathcal G_{\mathrm{perf}}^\bullet)$ descends to a complex $E\in\mathrm{QCoh}(X)$ whose restrictions $E|_{U_i}$ are perfect.
Locality then places $E$ in $\mathrm{Perf}(X)$, proving essential surjectivity.
Perfectness is also checked componentwise on disjoint unions, giving the geometric limit formula.
On affine intersections, sheafification preserves and reflects perfectness by \cite[Tag~08EB]{stacks-project}.
Thus the affine sheafification dg functors $s_n$, their compatibility isomorphisms $\eta_\sigma$, and the construction of $\operatorname{Tot}(s^\bullet)$ restrict to the perfect subcategories, and the proof of Theorem~\ref{thm:qcoh-local-model} applies.
Corollary~\ref{cor:local-perfect-comparison} identifies the corresponding $A_\infty$-module subdiagram, giving the final equivalence.
\end{proof}

\subsection{Bounded coherent complexes}\label{subsec:bounded-coherent-complexes}

We use the notation of Subsection~\ref{subsec:ordered-qcoh-descent} and assume that $X$ is locally Noetherian.
The cover is arbitrary unless stated otherwise.
Coherence of cohomology sheaves can be checked locally; to obtain an object of $\mathrm{Coh}(X)$, we must also find a single finite interval outside which the cohomology vanishes on all of $X$.

\begin{defn}\label{def:coherentmodules}
For a Noetherian commutative $\K$-algebra $A$, let $\operatorname{Mod}_{A_\infty}^{\mathrm{coh}}(A)$ be the full dg subcategory of $\operatorname{Mod}_{A_\infty}(A)$ consisting of modules $M$ such that $H^q(M)=0$ outside a finite interval and $H^q(M)$ is finitely generated over $A$ for every $q$.
We call these modules \emph{coherent} and write
\[
\operatorname{Mod}_\infty^{\mathrm{coh}}(A)
=N_{\mathrm{dg}}\!\left(\operatorname{Mod}_{A_\infty}^{\mathrm{coh}}(A)\right).
\]
\end{defn}

The cohomology formula~\eqref{eq:affine-sheafification-cohomology} and the affine criterion for coherence \cite[Tag~01XZ]{stacks-project} show that $\Theta_A$ identifies $\operatorname{Mod}_\infty^{\mathrm{coh}}(A)$ with $\mathrm{Coh}_\infty(\mathrm{Spec}(A))$.

\begin{prop}\label{prop:coh-flat-pullback}
For a flat homomorphism $f\colon A\to B$ of Noetherian commutative $\K$-algebras, the functor $f_!$ restricts to a dg functor
\[
f_!\colon
\operatorname{Mod}_{A_\infty}^{\mathrm{coh}}(A)
\longrightarrow
\operatorname{Mod}_{A_\infty}^{\mathrm{coh}}(B).
\]
The induced functor on dg nerves is $t$-exact for the restricted standard $t$-structures.
\end{prop}
\begin{proof}
The definition~\eqref{eq:ainfinitybasedchange-objects}, the rectification isomorphism~\eqref{eq:rectification-cohomology-isomorphism}, and \eqref{eq:flat-base-change-cohomology} give $H^q(f_!M)\cong H^q(M)\otimes_A B$.
Extension of scalars preserves finite generation, and this formula shows that every cohomological bound for $M$ also holds for $f_!M$.
Thus $f_!$ sends coherent modules to coherent modules.
Standard truncations preserve bounded finitely generated cohomology, so the standard $t$-structures restrict to the coherent subcategories; the same formula proves $t$-exactness.
\end{proof}

Suppose that the algebras $A_i$ in Proposition~\ref{prop:tensorproduct} are Noetherian and the maps $f_\alpha$ are flat.
The transition functors then preserve the coherent full subcategories, and each $\Theta_{A_i}$ identifies the corresponding module and sheaf subcategories.
Hence $\Theta_\bullet$ restricts to an equivalence of diagrams
\begin{equation}\label{eq:coh-diagram}
\operatorname{Mod}_\infty^{\mathrm{coh}}(A_\bullet)
\xrightarrow{\;\simeq\;}
\mathrm{Coh}_\infty(X_\bullet)
\quad\text{in }\operatorname{Fun}(N(J),\mathsf{Cat}_\infty).
\end{equation}

For the chosen cover, put
\[
\mathcal G_{\mathrm{coh}}^n
=\prod_{\mathbf i\in I^{n+1}}\mathrm{Coh}(U_{\mathbf i})
\subseteq\mathcal G^n.
\]
When every finite intersection is affine, let $\mathcal H_{\mathrm{coh}}^n\subseteq\mathcal H^n$ be the full dg subcategory of tuples whose components have bounded finitely generated cohomology over $R_{\mathbf i}$.
In both definitions, the cohomological bounds may depend on $\mathbf i$.
Restriction to opens preserves coherent cohomology and all cohomological bounds.
The module transitions preserve the corresponding conditions by flatness and Lemma~\ref{lem:hproj-base-change}.
Thus the categories $\mathcal G_{\mathrm{coh}}^n$ form a strict cosimplicial dg diagram $\mathcal G_{\mathrm{coh}}^\bullet$ under restriction.
In the affine case, the categories $\mathcal H_{\mathrm{coh}}^n$ form a normalized pseudo-cosimplicial dg diagram $\mathcal H_{\mathrm{coh}}^\bullet$ with the restrictions of the composition isomorphisms $\Phi_{\tau,\sigma}$ from Definition~\ref{def:hproj-cech-diagram}.

\begin{thm}\label{thm:coh-descent}
Let $X$ be a locally Noetherian scheme, and let $\{U_i\}_{i\in I}$ be a set-indexed Zariski open cover admitting a finite subcover.
The restriction dg functor $r$ of \eqref{eq:qcoh-restriction-totalization} restricts to a dg quasi-equivalence
\[
r\colon\mathrm{Coh}(X)
\xrightarrow{\;\simeq\;}
\operatorname{Tot}(\mathcal G_{\mathrm{coh}}^\bullet)
\]
and induces equivalences
\begin{equation}\label{eq:coh-geometric-descent}
\begin{aligned}
\mathrm{Coh}_\infty(X)
&\simeq N_{\mathrm{dg}}\!\left(\operatorname{Tot}(\mathcal G_{\mathrm{coh}}^\bullet)\right)\\
&\simeq\lim_{[n]\in\Delta}
\prod_{\mathbf i\in I^{n+1}}\mathrm{Coh}_\infty(U_{\mathbf i}).
\end{aligned}
\end{equation}
If, in addition, every $U_{\mathbf i}$ is affine, the functor $\operatorname{Tot}(s^\bullet)$ of \eqref{eq:qcoh-totalization-comparison} also restricts to a dg quasi-equivalence, giving the zigzag
\[
\mathrm{Coh}(X)
\xrightarrow[\;r\;]{\;\simeq\;}
\operatorname{Tot}(\mathcal G_{\mathrm{coh}}^\bullet)
\xleftarrow[\;\operatorname{Tot}(s^\bullet)\;]{\;\simeq\;}
\operatorname{Tot}(\mathcal H_{\mathrm{coh}}^\bullet).
\]
Together with the affine equivalences $\Theta_{R_{\mathbf i}}$, these functors induce
\begin{equation}\label{eq:coh-affine-descent}
\begin{aligned}
\mathrm{Coh}_\infty(X)
&\simeq N_{\mathrm{dg}}\!\left(\operatorname{Tot}(\mathcal H_{\mathrm{coh}}^\bullet)\right)\\
&\simeq
\lim_{[n]\in\Delta}
\prod_{\mathbf i\in I^{n+1}}
\operatorname{Mod}_\infty^{\mathrm{coh}}(R_{\mathbf i}),
\end{aligned}
\end{equation}
where the diagram on the right is the full subdiagram of \eqref{eq:cech-component-module-diagram} on coherent modules.
\end{thm}
\begin{proof}
Proposition~\ref{prop:qcohdescentinfinity} and Corollary~\ref{cor:tot-full-sub} make the restricted functor $r$ quasi-fully faithful.
For $F\in\operatorname{Tot}(\mathcal G_{\mathrm{coh}}^\bullet)$, quasi-coherent descent supplies $E\in\mathrm{QCoh}(X)$ with $r(E)\cong F$ in $H^0(\operatorname{Tot}(\mathcal G^\bullet))$.
Each $E|_{U_i}$ has bounded coherent cohomology, and coherence is local \cite[Tag~01XZ]{stacks-project}.
If $X\ne\varnothing$, choose a finite subcover $I_0\subseteq I$ and bounds $[a_i,b_i]$ for $E|_{U_i}$, $i\in I_0$.
Outside
\[
\left[\min_{i\in I_0}a_i,\ \max_{i\in I_0}b_i\right],
\]
the cohomology sheaves vanish on this subcover and hence on $X$.
Thus $E$ is bounded coherent; the empty-scheme case is immediate.
This proves essential surjectivity, and Proposition~\ref{prop:pseudo-totalization-limit}\textup{(i)} gives the geometric limit formula.

For affine intersections, Lemma~\ref{lem:qcoh-affine} and \cite[Tag~01XZ]{stacks-project} show that $s_n$ preserves and reflects the coherent subcategories.
Thus the dg quasi-equivalences $s_n$ and their compatibility isomorphisms $\eta_\sigma$ restrict to a pseudonatural map of coherent diagrams.
Proposition~\ref{prop:pseudo-totalization-limit}\textup{(iii)} makes its totalization, the restriction of $\operatorname{Tot}(s^\bullet)$, a dg quasi-equivalence.
The equivalence of Proposition~\ref{prop:restriction-diagram} also restricts to coherent objects, since each $\Theta_{R_{\mathbf i}}$ identifies the corresponding module and sheaf subcategories.
Taking right Kan extension along $N(\pi)$ and applying Lemma~\ref{lem:cech-indexing-comparison} gives the affine limit formula.
\end{proof}

\begin{cor}\label{cor:coherent-heart-descent}
Let $X$ be a locally Noetherian scheme.
For a set-indexed Zariski open cover admitting a finite subcover, the equivalences in \eqref{eq:coh-geometric-descent} and, when the intersections are affine, the equivalences in \eqref{eq:coh-affine-descent} are $t$-exact.
Here the sheaf categories carry the restricted standard $t$-structures, the limits carry the pointwise $t$-structures, and the $t$-structures on the totalization nerves are transported from these limits.

For an arbitrary set-indexed Zariski open cover of $X$, restriction induces an equivalence
\[
\mathrm{Coh}_\infty(X)^\heartsuit
\simeq
\lim_{[n]\in\Delta}
\prod_{\mathbf i\in I^{n+1}}
\mathrm{Coh}_\infty(U_{\mathbf i})^\heartsuit.
\]
If every $U_{\mathbf i}$ is affine, there is also an equivalence
\[
\mathrm{Coh}_\infty(X)^\heartsuit
\simeq
\lim_{[n]\in\Delta}
\prod_{\mathbf i\in I^{n+1}}
N\!\left(\operatorname{Mod}^{\mathrm{fg}}(R_{\mathbf i})\right).
\]
Here $\operatorname{Mod}^{\mathrm{fg}}(A)$ denotes the category of finitely generated right $A$-modules, and the last diagram has component selection and ordinary extension of scalars as transitions, as in Corollary~\ref{cor:qcoh-heart-descent}.
The heart $\mathrm{Coh}_\infty(X)^\heartsuit$ is the nerve of the category of coherent sheaves on $X$.
\end{cor}
\begin{proof}
Standard truncations preserve bounded coherent cohomology, so the coherent categories inherit the standard $t$-structures, with coherent sheaves as their hearts.
The equivalences for covers admitting a finite subcover are $t$-exact by Corollary~\ref{cor:qcoh-heart-descent}.
For an arbitrary cover, Lemma~\ref{lem:limit-full-subdiagrams} restricts quasi-coherent heart descent to compatible families of coherent sheaves.
Locality of coherence \cite[Tag~01XZ]{stacks-project} identifies these families with coherent sheaves on $X$.
Their cohomology is concentrated in degree zero, so the bound is uniform without a finite-subcover assumption.
On affine intersections, the affine criterion for coherence in the same tag identifies the hearts with finitely generated modules, and Corollary~\ref{cor:qcoh-heart-descent} identifies their transitions with ordinary extension of scalars.
\end{proof}

\begin{rem}[Finite covers]\label{rem:finite-cover-products}
Let $X$ be a scheme with a finite Zariski open cover whose finite intersections are affine, and let $R_n$ be the rings of Remark~\ref{rem:cech-indexing}; they form a cosimplicial algebra $R_\bullet\colon\Delta\to\mathsf{Alg}_\K$.
Finite-product decomposition gives dg equivalences
\[
\operatorname{hProj}(R_n)\simeq\mathcal H^n,
\qquad
\operatorname{Perf}(R_n)\simeq\mathcal H_{\mathrm{perf}}^n,
\qquad
P\longmapsto\bigl(P\otimes_{R_n}R_{\mathbf i}\bigr)_{\mathbf i\in I^{n+1}},
\]
compatible with extension of scalars along $u_\sigma^\#\colon R_m\to R_n$ and with the normalized tensor associators and multiplication unitors of Definition~\ref{def:hproj-cech-diagram} and of \eqref{eq:hproj-tensor-associator}, through the canonical isomorphisms of iterated tensor products.
With these isomorphisms, they form a normalized pseudonatural map $\operatorname{hProj}(R_\bullet)\to\mathcal H^\bullet$ whose components are dg equivalences.
The strict map of strictifications constructed in the proof of Proposition~\ref{prop:pseudo-totalization-limit}\textup{(iii)} is then a levelwise quasi-equivalence, so the associated diagrams $\operatorname{hProj}(R_\bullet)_\infty$ and $\mathcal H_\infty^\bullet$ are equivalent, and Proposition~\ref{prop:hproj-tensor-diagram} identifies them with $\operatorname{Mod}_\infty(R_\bullet)$.
Thus the products of module categories in Theorem~\ref{thm:qcoh-local-model} and Corollary~\ref{cor:perf-descent} may be replaced by $\operatorname{Mod}_\infty(R_n)$ and $\operatorname{Perf}_\infty(R_n)$, respectively.
The corresponding products in the heart description of Corollary~\ref{cor:qcoh-heart-descent} become $N(\operatorname{Mod}(R_n))$.

If $X$ is locally Noetherian, bounded finitely generated cohomology over $R_n$ is equivalent to that condition on every component: finitely many componentwise bounds have a common finite enlargement.
The module-category limits in Theorem~\ref{thm:coh-descent} and Corollary~\ref{cor:coherent-heart-descent} may therefore be written using $\operatorname{Mod}_\infty^{\mathrm{coh}}(R_n)$ and $N(\operatorname{Mod}^{\mathrm{fg}}(R_n))$.
All these reformulations are indexed by $\Delta$.
\end{rem}

\begin{rem}
For an arbitrary cover, consider the full dg subcategory of $\mathrm{QCoh}(X)$ consisting of complexes with coherent cohomology whose restriction to each $U_i$ has bounded cohomology.
The proof of Theorem~\ref{thm:coh-descent}, with the global boundedness step omitted, shows that $r$ induces a dg quasi-equivalence from this subcategory to $\operatorname{Tot}(\mathcal G_{\mathrm{coh}}^\bullet)$.
If each $U_i$ is quasi-compact, this subcategory consists precisely of complexes with locally bounded coherent cohomology, by the finite-subcover argument in the proof of Theorem~\ref{thm:coh-descent}.
Under this equivalence, $\mathrm{Coh}(X)$ corresponds to the descent data whose components over the opens $U_i$ have cohomology in a common finite interval.
For example, on $X=\coprod_{i\geq0}\mathrm{Spec}(\K)$, the objects $\K[i]$ on the components give compatible bounded coherent complexes, but the descended complex has nonzero cohomology in arbitrarily negative degrees.
\end{rem}

\section{Degree-zero reduction and module descent}\label{sec-descent-reduction}

In this section, we prove Theorem~\ref{thm:c} by using good truncation to construct a zigzag of quasi-isomorphisms between a strict cohomologically discrete diagram of $A_\infty$-algebras and its degree-zero cohomology diagram.
Restriction of scalars along these quasi-isomorphisms induces equivalences between the associated diagrams of module categories.
We use the module models of Subsection~\ref{subsec:ainfty-module-equivalence} and the constructions of Subsection~\ref{subsec:compatible-families} to obtain equivalences between the diagrams whose transitions are extension-of-scalars functors, and then take their limits.
Under the flatness hypothesis, we describe the hearts of these limits by ordinary module gluing data.
The geometric descent results of Subsections~\ref{subsec:ordered-qcoh-descent} and~\ref{subsec:bounded-coherent-complexes} then yield Corollary~\ref{cor-thm-c}.

\subsection{Reduction to degree-zero cohomology algebras}\label{subsec:degree-zero-reduction}

We first recall modules over an $A_\infty$-algebra and restriction along $A_\infty$-morphisms, using the same bar coordinates as in Subsection~\ref{subsec:local-comparison}.
Let $A$ be an object of $\mathsf{Alg}_{A_\infty}$, with Seidel operations $\mu_A^n$ of degree $2-n$.
For homogeneous inputs, put $\|a_i\|=|a_i|-1$.
Its bar coderivation $b^A$ on the tensor coalgebra $T^c(sA)=\bigoplus_{n\geq0}(sA)^{\otimes n}$ is determined by
\begin{equation}\label{eq:algebra-suspension}
b_n^A([a_n|\cdots|a_1])
=(-1)^{1+\sum_{i=1}^n\|a_i\|}
[\mu_A^n(a_n,\ldots,a_1)],
\qquad n\geq1.
\end{equation}
The $A_\infty$-identities are equivalent to $(b^A)^2=0$.
Here $d_A(a)=(-1)^{|a|}\mu_A^1(a)$ is the differential of the underlying complex, and the product on $H^*(A)$ is
\[
[a_2]\,[a_1]=(-1)^{|a_1|}[\mu_A^2(a_2,a_1)].
\]
For a dg algebra, \eqref{eq:algebra-suspension} gives $b_1^A([a])=[d_Aa]$ and $b_2^A([a_2|a_1])=(-1)^{|a_2|+1}[a_2a_1]$.
In particular, the ordinary-algebra specialization is $b_2^A([a_2|a_1])=-[a_2a_1]$, as in \eqref{eq:module-bar-differential}.

An $A_\infty$-morphism $f\colon A\to B$ has components $f^n\colon A^{\otimes n}\to B$ of degree $1-n$.
Its suspended components $\bar f_n\colon(sA)^{\otimes n}\to sB$ have degree zero and are defined by
\[
\bar f_n([a_n|\cdots|a_1])=[f^n(a_n,\ldots,a_1)].
\]
They determine the coalgebra map $\widehat f\colon T^c(sA)\to T^c(sB)$ with $b^B\widehat f=\widehat f b^A$, explicitly
\[
\widehat f([a_n|\cdots|a_1])
=\sum_{\substack{s\geq0\\0=i_0<\cdots<i_s=n}}
\bigl[f^{i_s-i_{s-1}}(a_n,\ldots,a_{i_{s-1}+1})|\cdots|
f^{i_1}(a_{i_1},\ldots,a_1)\bigr].
\]
The empty partition contributes the empty word when $n=0$.
Composition of $A_\infty$-morphisms is composition of these coalgebra maps.

A right $A_\infty$-module $M$ has operations $\mu_M^{r+1}$ of degree $1-r$, with bar components $b_r^M$ given by \eqref{eq:module-suspension}.
The module identities are equivalent to the square-zero condition for
\begin{equation}\label{eq:ainf-algebra-module-bar}
\begin{aligned}
\mathbf b_M(m[a_n|\cdots|a_1])
={}&\sum_{r=0}^n b_r^M(m[a_n|\cdots|a_{n-r+1}])[a_{n-r}|\cdots|a_1]
\\
&+(-1)^{|m|}m\,b^A([a_n|\cdots|a_1])
\end{aligned}
\end{equation}
on $M\otimes T^c(sA)$.
This specializes to \eqref{eq:module-bar-differential} for an ordinary algebra.
The underlying differential is $d_M(m)=b_0^M(m)=(-1)^{|m|}\mu_M^1(m)$.
Premorphisms have the coordinates \eqref{eq:premorphism-suspension}, lifts \eqref{eq:premorphism-lift}, and composition \eqref{eq:premorphism-composition}; their differential is the graded commutator with the module coderivations in \eqref{eq:ainf-algebra-module-bar}.
The right $H^*(A)$-action on $H^*(M)$ is
\[
[m]\,[a]=(-1)^{|a|}[\mu_M^2(m,a)],
\]
and $M$ is \emph{cohomologically unital} if this action is unital.
We write $\operatorname{Mod}_{A_\infty}(A)$ for the dg category of cohomologically unital right modules and all premorphisms, and $\operatorname{Mod}_\infty(A)$ for its dg nerve.

For $f\colon A\to B$, restriction preserves the underlying complex of a $B$-module $M$.
Its operations and its action on a premorphism $F$ are
\begin{equation}\label{eq:ainf-algebra-restriction}
\begin{aligned}
b_r^{f^*M}(m[a_r|\cdots|a_1])
={}&\sum_{\substack{s\geq0\\0=i_0<\cdots<i_s=r}}
b_s^M\bigl(m[f^{i_s-i_{s-1}}(a_r,\ldots,a_{i_{s-1}+1})|\cdots|
f^{i_1}(a_{i_1},\ldots,a_1)]\bigr),\\
(f^*F)_r(m[a_r|\cdots|a_1])
={}&\sum_{\substack{s\geq0\\0=i_0<\cdots<i_s=r}}
F_s\bigl(m[f^{i_s-i_{s-1}}(a_r,\ldots,a_{i_{s-1}+1})|\cdots|
f^{i_1}(a_{i_1},\ldots,a_1)]\bigr).
\end{aligned}
\end{equation}
For $r=0$, the empty partition gives $b_0^M$ and $F_0$, respectively.
The coalgebra equation $b^B\widehat f=\widehat f b^A$ implies
\[
(\operatorname{id}_M\otimes\widehat f)\mathbf b_{f^*M}
=\mathbf b_M(\operatorname{id}_M\otimes\widehat f),
\qquad
(\operatorname{id}_N\otimes\widehat f)\widehat{f^*F}
=\widehat F(\operatorname{id}_M\otimes\widehat f).
\]
Together with composition of coalgebra maps, these identities make restriction a dg functor preserving cohomological unitality and give
\[
(gf)^*=f^*g^*,
\qquad
(\operatorname{id}_A)^*=\operatorname{id}.
\]
For ordinary algebras and homomorphisms, these are the definitions of Subsections~\ref{subsec:dg-ainfty-modules} and~\ref{subsec:affine-local-models}.

Let $J$ be a small category, and let $A_\bullet\colon J\to\mathsf{Alg}_{A_\infty}$ be a strict diagram satisfying $H^q(A_i)=0$ for every object $i\in J$ and every $q\neq0$.
For each object $i$, put $R_i=H^0(A_i)$, and for each morphism $\alpha\colon i\to j$ in $J$, let $R(\alpha)=H^0(A(\alpha)^1)\colon R_i\to R_j$.
These homomorphisms define the diagram of ordinary algebras $R_\bullet=H^0(A_\bullet)$.
The transition morphisms $A(\alpha)$ may have higher components.
Restriction along $A(\alpha)$ gives the dg functor $A(\alpha)^*\colon\operatorname{Mod}_{A_\infty}(A_j)\to\operatorname{Mod}_{A_\infty}(A_i)$ of \eqref{eq:ainf-algebra-restriction}.
By the strict functoriality of restriction, these dg functors are the transitions of a strict diagram indexed by $J^{\mathrm{op}}$.
After taking dg nerves, we use the construction of Subsection~\ref{subsec:compatible-families} to assemble the left adjoints of the restriction functors into the covariant diagram whose limit is $\mathcal M(A_\bullet)$ in Definition~\ref{def:intro-compatible-family}.
We establish the existence of these left adjoints in the proof of Theorem~\ref{thm:ordinary-reduction} below, by transporting the adjunctions for ordinary algebras.
Write $\operatorname{Perf}_\infty(A_i)$ for the thick subcategory of $\operatorname{Mod}_\infty(A_i)$ generated by the regular module $A_i$.
The same proof shows that the left adjoints preserve these subcategories.
Their restrictions therefore give a diagram of categories of perfect modules, whose limit we denote by
\[
\mathcal P(A_\bullet)=\lim_{N(J)}\operatorname{Perf}_\infty(A_\bullet).
\]
By Lemma~\ref{lem:limit-full-subdiagrams}, this is the full subcategory of $\mathcal M(A_\bullet)$ consisting of families with perfect components.

We apply good truncation to each underlying complex $(A_i,d_{A_i})$.

\begin{defn}[Good truncation; {\cite[Tag~0118]{stacks-project}}]\label{def:good-truncation}
Let $(V,d)$ be a cochain complex over $\K$.
Its \emph{good truncation in degree zero} is the subcomplex $\tau_{\leq0}V\subseteq V$ defined by
\[
(\tau_{\leq0}V)^q=
\begin{cases}
V^q,&q<0,\\
Z^0(V),&q=0,\\
0,&q>0,
\end{cases}
\qquad
Z^0(V)=\ker(d\colon V^0\to V^1).
\]
The differential is induced by $d$.
\end{defn}

The following degree argument makes truncation functorial on the algebra diagram.

\begin{lem}\label{lem:strict-zigzag}
Restricting the operations and transition morphisms of $A_\bullet$ to the complexes $\tau_{\leq0}A_i$ defines a strict diagram $\tau_{\leq0}A_\bullet\colon J\to\mathsf{Alg}_{A_\infty}$.
Inclusion and projection give natural transformations
\begin{equation}\label{eq:truncation-zigzag}
A_\bullet\xleftarrow{\;\iota\;}\tau_{\leq0}A_\bullet\xrightarrow{\;p\;}R_\bullet.
\end{equation}
The maps $\iota_i$ and $p_i$ are $A_\infty$-quasi-isomorphisms with no higher components.
For every morphism $\alpha\colon i\to j$ in $J$, the diagram
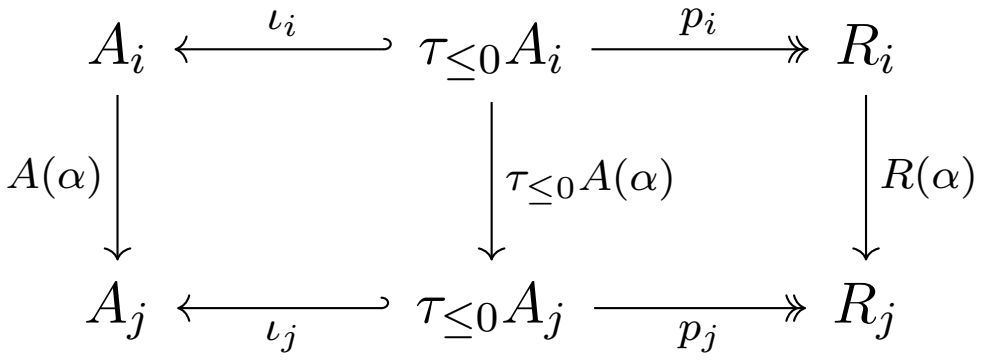
\begin{equation}\label{eq:strict-zigzag}
\begin{tikzcd}[column sep=large, row sep=large]
A_i \arrow[d, "A(\alpha)"'] & \tau_{\leq0}A_i \arrow[l, hook', "\iota_i"'] \arrow[r, twoheadrightarrow, "p_i"] \arrow[d, "\tau_{\leq0}A(\alpha)"] & R_i \arrow[d, "R(\alpha)"] \\
A_j & \tau_{\leq0}A_j \arrow[l, hook', "\iota_j"] \arrow[r, twoheadrightarrow, "p_j"'] & R_j
\end{tikzcd}
\end{equation}
commutes in $\mathsf{Alg}_{A_\infty}$.
\end{lem}
\begin{proof}
Since $\mu_A^n$ has degree $2-n$, every operation with $n\geq3$ takes nonpositive-degree inputs to negative degree.
On the truncation, the binary operation can have degree-zero output only on two degree-zero cycles, whose product is again a cycle.
Thus all operations preserve the truncation, and their restrictions satisfy the $A_\infty$-relations with the same strict unit.

Fix a morphism $\alpha\colon i\to j$ in $J$ and write $f=A(\alpha)$.
The chain map $f^1$ preserves the truncations, and each $f^n$ with $n\geq2$ takes their inputs to negative degree because it has degree $1-n$.
Restricting all components defines $\tau_{\leq0}f$.
The substitution formula for composition restricts term by term, so truncation preserves composition and identities as equalities, and the inclusions commute with the transition morphisms.

Define $(p_i)^1$ to be the quotient $Z^0(A_i)\to H^0(A_i)$ in degree zero and zero in negative degrees, and set $(p_i)^n=0$ for $n\geq2$.
The map $(p_i)^1$ kills boundaries, preserves the binary operation and the unit, and kills every higher operation by degree.
These properties verify the identities for a strict $A_\infty$-morphism.
For the transition $f=A(\alpha)$, the arity-one components satisfy
\[
(p_j)^1(\tau_{\leq0}f)^1=H^0(f^1)(p_i)^1.
\]
Every higher component of both $p_j\circ\tau_{\leq0}f$ and $R(\alpha)\circ p_i$ vanishes by degree.
Thus the diagram \eqref{eq:strict-zigzag} commutes.
Finally, cohomological discreteness makes both $\iota_i$ and $p_i$ quasi-isomorphisms.
\end{proof}

Restriction of scalars along $\iota$ and $p$ in \eqref{eq:truncation-zigzag} gives a zigzag of natural transformations between contravariant diagrams of module dg categories.
We show that the component functors of these transformations are dg quasi-equivalences by using invariance of $A_\infty$-modules under quasi-isomorphisms.
For a strictly unital $A_\infty$-quasi-isomorphism $f\colon A\to B$, restriction $f^*$ induces an equivalence on the homotopy categories of modules \cite[Sections~4.2 and~6.2]{KellerAInfinity2001}.
For a $B$-module $M$, the action on $H^*(f^*M)$ is obtained from the action on $H^*(M)$ by restriction along the unital isomorphism $H^*(f^1)$.
Thus $M$ is cohomologically unital if and only if $f^*M$ is, so this equivalence restricts to the module categories used here.
Since restriction commutes with shifts, its full faithfulness on $H^0$ gives isomorphisms on every cohomology group of each morphism complex, as in the shift argument of Subsection~\ref{subsec:pretriangulated-conservativity}.
Hence $f^*$ is a dg quasi-equivalence.

\begin{thm}\label{thm:ordinary-reduction}
Let $J$ be a small category, let $A_\bullet\colon J\to\mathsf{Alg}_{A_\infty}$ be a strict cohomologically discrete diagram, and put $R_\bullet=H^0(A_\bullet)$.
The natural transformations $\iota$ and $p$ in \eqref{eq:truncation-zigzag} induce equivalences
\begin{equation}\label{eq:ordinary-reduction-equivalences}
\mathcal M(A_\bullet)\simeq\mathcal M(R_\bullet),
\qquad
\mathcal P(A_\bullet)\simeq\mathcal P(R_\bullet).
\end{equation}
The first is an equivalence of presentable stable $\infty$-categories; the second is an equivalence of small idempotent-complete stable $\infty$-categories.
If $E\in\mathcal M(A_\bullet)$ corresponds to $F\in\mathcal M(R_\bullet)$ under the first equivalence, then there are natural isomorphisms of right $R_i$-modules
\begin{equation}\label{eq:ordinary-reduction-cohomology}
H^q(E_i)\cong H^q(F_i)
\qquad(i\in J,\ q\in\mathbb Z).
\end{equation}
\end{thm}
\begin{proof}
The strict commutativity of \eqref{eq:strict-zigzag} makes the restriction functors $\iota_i^*$ and $p_i^*$ the components of natural transformations between the contravariant diagrams of module dg categories.
These component functors are dg quasi-equivalences by the preceding argument.
Applying the dg nerve objectwise therefore gives equivalences of the contravariant diagrams.
By Subsection~\ref{subsec:ainfty-module-equivalence}, each $\operatorname{Mod}_\infty(R_i)$ is stable and presentable.
The equivalent $\infty$-categories $\operatorname{Mod}_\infty(A_i)$ and $\operatorname{Mod}_\infty(\tau_{\leq0}A_i)$ therefore have the same properties.

Lemma~\ref{lem:ainfinitybasedchange_dg} supplies left adjoints to the restriction functors associated with $R_\bullet$.
Transporting these adjunctions across the equivalences of contravariant diagrams supplies left adjoints to the restriction functors associated with $A_\bullet$ and $\tau_{\leq0}A_\bullet$.
CoCartesian straightening assembles these left adjoints into covariant diagrams of module categories, as in Subsection~\ref{subsec:compatible-families}.
Lemma~\ref{lem:comparison-left-adjoint-diagrams} then gives equivalences between these diagrams, including their composition coherences.
Taking the limits of these covariant diagrams gives the asserted equivalence $\mathcal M(A_\bullet)\simeq\mathcal M(R_\bullet)$.
Each diagram takes values in stable presentable $\infty$-categories and has colimit-preserving transition functors, so its limit is stable and presentable \cite[Theorem~1.1.4.4]{Lurie_HA} and \cite[Proposition~5.5.3.13]{Lurie_HTT}.

For any component $f\colon C\to D$ of $\iota$ or $p$, the strict module morphism $C_C\to f^*(D_D)$ with sole bar component $f^1$ is a quasi-isomorphism.
Thus the equivalences induced by restriction identify the regular modules and their thick closures.
Since equivalences preserve compact objects, each of these thick subcategories is the full subcategory of compact objects in the corresponding module $\infty$-category, by the description for ordinary algebras in Subsection~\ref{subsec:ainfty-module-equivalence}.
Along each morphism $\alpha\colon i\to j$, ordinary extension of scalars sends $R_i$ to $R_j$.
The transported left adjoints are exact and send $A_i$ to $A_j$, so they preserve perfect modules.
The equivalences of covariant diagrams therefore restrict to equivalences between the diagrams of categories of perfect modules.
Taking their limits gives the asserted equivalence $\mathcal P(A_\bullet)\simeq\mathcal P(R_\bullet)$.
These limits remain small, stable, and idempotent-complete.

Finally, $\iota_i^*$ and $p_i^*$ preserve underlying module complexes, and $H^0(\iota_i)$ and $H^0(p_i)$ identify the degree-zero cohomology algebras of all three terms with $R_i$.
This proves the asserted compatibility with cohomology as right $R_i$-modules.
\end{proof}

When $J=\Delta$, we also obtain a dg totalization model for the limit of the diagram $\operatorname{Perf}_\infty(A_\bullet)$:
\begin{equation}\label{eq:perfect-totalization-reduction}
\mathcal P(A_\bullet)
\simeq\mathcal P(R_\bullet)
\simeq N_{\mathrm{dg}}\!\left(\operatorname{Tot}(\operatorname{Perf}(R_\bullet))\right).
\end{equation}
Here $\operatorname{Perf}(R_\bullet)$ is the normalized pseudo-cosimplicial dg category with terms $\operatorname{Perf}(R_n)\subseteq\operatorname{hProj}(R_n)$, tensor-product transitions, and the composition isomorphisms \eqref{eq:hproj-tensor-associator}.
After applying the dg nerve, the normalized mate datum of Proposition~\ref{prop:hproj-tensor-diagram} identifies this diagram with the extension-of-scalars diagram $\operatorname{Perf}_\infty(R_\bullet)$, giving the second equivalence in \eqref{eq:perfect-totalization-reduction}.
The same proposition gives $\mathcal M(R_\bullet)\simeq N_{\mathrm{dg}}(\operatorname{Tot}(\operatorname{hProj}(R_\bullet)))$.

\subsection{Flat base change and the induced \texorpdfstring{$t$}{t}-structures}\label{subsec:flat-module-hearts}

Assume now that every transition $R(\alpha)\colon R_i\to R_j$ makes $R_j$ flat as a left $R_i$-module.
We use the dg-module models of Proposition~\ref{prop:composition} to compute extension of scalars.
Lemma~\ref{lem:hproj-base-change} represents the derived functor on h-projective modules by ordinary tensor product, whose cohomology is given by \eqref{eq:flat-base-change-cohomology}.
Thus the transitions of $\operatorname{Mod}_\infty(R_\bullet)$ are $t$-exact for the standard $t$-structures and restrict on the hearts to ordinary extension of scalars.
As in the introduction, we write $\operatorname{Mod}^{\heartsuit}(R_\bullet)$ for the resulting diagram of nerves of ordinary module categories.

\begin{prop}\label{prop:flat-module-limit-heart}
Let $A_\bullet\colon J\to\mathsf{Alg}_{A_\infty}$ be a strict cohomologically discrete diagram, and put $R_\bullet=H^0(A_\bullet)$.
Suppose that every transition $R_i\to R_j$ makes $R_j$ flat as a left $R_i$-module.
Each $\operatorname{Mod}_\infty(A_i)$ carries the $t$-structure characterized by
\[
\begin{aligned}
\operatorname{Mod}_\infty(A_i)_{\leq0}
&=\{M\mid H^q(M)=0\text{ for }q>0\},\\
\operatorname{Mod}_\infty(A_i)_{\geq0}
&=\{M\mid H^q(M)=0\text{ for }q<0\}.
\end{aligned}
\]
The extension-of-scalars transitions over both $A_\bullet$ and $R_\bullet$ are $t$-exact.
The limits $\mathcal M(A_\bullet)$ and $\mathcal M(R_\bullet)$ carry the pointwise $t$-structures characterized by \eqref{eq:pointwise-limit-t-structure}.
The equivalence $\mathcal M(A_\bullet)\simeq\mathcal M(R_\bullet)$ in \eqref{eq:ordinary-reduction-equivalences} is $t$-exact and induces
\[
\mathcal M(A_\bullet)^\heartsuit
\simeq\mathcal M(R_\bullet)^\heartsuit
\simeq\lim_{N(J)}\operatorname{Mod}^{\heartsuit}(R_\bullet).
\]
In each of these two limits, the heart consists precisely of the vertexwise discrete families.
For $E\in\mathcal M(A_\bullet)^\heartsuit$, the corresponding ordinary module family has component $H^0(E_i)$ at $i$.
\end{prop}
\begin{proof}
Transport the standard $t$-structures on $\operatorname{Mod}_\infty(R_i)$ through the equivalences induced by $\iota_i^*$ and $p_i^*$.
These equivalences preserve the cohomology of underlying complexes, which gives the displayed characterization.
The equivalences of covariant diagrams constructed in the proof of Theorem~\ref{thm:ordinary-reduction} identify the extension-of-scalars functors over $A_\bullet$ with those over $R_\bullet$.
The flat base-change formula~\eqref{eq:flat-base-change-cohomology} therefore implies that the former are $t$-exact for the transported $t$-structures.
Proposition~\ref{prop:pointwise-limit-t-structure} now supplies the pointwise $t$-structures and identifies their hearts.
Since the equivalence $\mathcal M(A_\bullet)\simeq\mathcal M(R_\bullet)$ preserves the cohomology of each component, it is $t$-exact and sends a family in the heart to its degree-zero cohomology modules.
\end{proof}

Under these equivalences, an object of $\mathcal M(A_\bullet)^\heartsuit$ is represented by right $R_i$-modules $M_i$ and isomorphisms
\[
\theta_\alpha\colon M_i\otimes_{R_i}R_j\xrightarrow{\;\cong\;}M_j
\qquad(\alpha\colon i\to j).
\]
The map $\theta_{\operatorname{id}_i}$ is the action isomorphism $M_i\otimes_{R_i}R_i\cong M_i$.
For each composable pair $i\xrightarrow{\alpha}j\xrightarrow{\beta}k$, the cocycle condition is
\[
\theta_\beta\circ(\theta_\alpha\otimes_{R_j}\operatorname{id}_{R_k})
=\theta_{\beta\circ\alpha},
\]
where the sources are identified by the canonical tensor associator.
Morphisms are componentwise module maps commuting with these isomorphisms.
Since mapping spaces in the hearts are discrete, the unit and cocycle equations determine the higher compatibility data.
Indeed, restriction of scalars is $t$-exact, so the diagram of hearts is the left-adjoint diagram of the nerves of the ordinary module categories under restriction of scalars.
The fibration classifying the latter is the nerve of the Grothendieck construction of a strict diagram of ordinary categories.
A coCartesian section of it is a family of modules $M_i$ with $R_i$-linear maps $M_i\to\operatorname{Res}_{R(\alpha)}M_j$, compatible with composition in $J$, whose adjoints $\theta_\alpha$ are isomorphisms; this compatibility is the cocycle condition above.

These maps can be read off from a compatible family over $A_\bullet$.
By the construction of Subsection~\ref{subsec:compatible-families}, the fibration over $N(J)$ that classifies the diagram $\operatorname{Mod}_\infty(A_\bullet)$ is the one associated with the strict diagram of restriction functors $A(\alpha)^*$, whose simplices are described in the proof of Lemma~\ref{lem:strict-mate}.
By \eqref{eq:limit-cocartesian-sections}, an object $E$ of $\mathcal M(A_\bullet)$ is a coCartesian section of this fibration.
It consists of the modules $E_i$, of closed premorphisms $e_\alpha\colon E_i\to A(\alpha)^*E_j$ of degree zero, one for each morphism $\alpha\colon i\to j$ of $J$, and of higher homotopies.
We call the premorphisms $e_\alpha$ the \emph{edges} of $E$.
The linear component of $e_\alpha$ is a chain map, and it induces an $R_i$-linear map $H^0(e_\alpha)$ from $H^0(E_i)$ to the restriction of $H^0(E_j)$ along $R(\alpha)$.
The equivalences of Theorem~\ref{thm:ordinary-reduction} are induced by the dg functors $\iota_i^*$ and $p_i^*$, which commute strictly with restriction and preserve the underlying module complexes and linear components of premorphisms.
They therefore act on sections vertex by vertex and edge by edge, and an equivalence between two sections induces isomorphisms between their cohomology modules that commute with the maps induced by the edges.
Hence, for $E$ in the heart, the corresponding family of ordinary modules is
\begin{equation}\label{eq:heart-edges}
M_i=H^0(E_i),
\qquad
H^0(e_\alpha)\colon H^0(E_i)\longrightarrow\operatorname{Res}_{R(\alpha)}H^0(E_j),
\end{equation}
and the isomorphisms $\theta_\alpha$ are the adjoints of the maps $H^0(e_\alpha)$.

If every $R_i$ is right Noetherian, the cohomology isomorphisms~\eqref{eq:ordinary-reduction-cohomology} imply that the equivalence $\mathcal M(A_\bullet)\simeq\mathcal M(R_\bullet)$ in \eqref{eq:ordinary-reduction-equivalences} preserves the coherent conditions of Definition~\ref{def:intro-compatible-family}.
As in that definition, the cohomological bound may depend on the vertex.

\begin{cor}\label{cor:coherent-reduction}
Under the hypotheses of Proposition~\ref{prop:flat-module-limit-heart}, suppose that every $R_i$ is right Noetherian.
The subcategories $\mathcal M^{\mathrm{coh}}(A_\bullet)$ and $\mathcal M^{\mathrm{coh}}(R_\bullet)$ are stable and closed under pointwise truncation.
The equivalence $\mathcal M(A_\bullet)\simeq\mathcal M(R_\bullet)$ in \eqref{eq:ordinary-reduction-equivalences} restricts to a $t$-exact equivalence
\[
\mathcal M^{\mathrm{coh}}(A_\bullet)
\simeq\mathcal M^{\mathrm{coh}}(R_\bullet)
\]
and identifies their hearts with
\[
\lim_{N(J)}N\!\left(\operatorname{Mod}^{\mathrm{fg}}(R_i)\right),
\]
where $\operatorname{Mod}^{\mathrm{fg}}(R_i)$ is the category of finitely generated right $R_i$-modules, with ordinary extension of scalars as transitions.
\end{cor}
\begin{proof}
Right Noetherianity makes complexes with bounded, finitely generated cohomology stable under cones and truncations, and the flat base-change formula~\eqref{eq:flat-base-change-cohomology} shows that the transition functors preserve these conditions.
The cohomology isomorphisms~\eqref{eq:ordinary-reduction-cohomology} transport these full subcategories across the equivalences used in Theorem~\ref{thm:ordinary-reduction}.
Their limits are stable and closed under the pointwise truncations of Proposition~\ref{prop:flat-module-limit-heart}, and the restricted equivalence is $t$-exact.
Applying Lemma~\ref{lem:limit-full-subdiagrams} to the finitely generated subcategories of the hearts gives the asserted heart.
\end{proof}

\subsection{Geometric descent}\label{subsec:geometric-descent}

When $R_\bullet$ is the coordinate-ring diagram of the affine intersections of an open cover, we can combine degree-zero reduction with the descent results of Section~\ref{sec-descent}.
The flatness needed for the heart description is automatic because the transition homomorphisms come from open immersions.

\begin{cor}\label{cor:geometric-module-reduction}
Let $\{U_i\}_{i\in I}$ be a set-indexed Zariski open cover of $X$ whose finite intersections are affine, and let
\[
R_\bullet\colon\Delta_I\longrightarrow\mathsf{Alg}_\K,
\qquad R_{\mathbf i}=\Gamma(U_{\mathbf i},\mathcal O_{U_{\mathbf i}}),
\]
be the restriction diagram of Remark~\ref{rem:cech-indexing}.
Suppose that a strict cohomologically discrete diagram $A_\bullet\colon\Delta_I\to\mathsf{Alg}_{A_\infty}$ is equipped with an isomorphism of algebra diagrams $H^0(A_\bullet)\cong R_\bullet$.
There are $t$-exact equivalences
\[
\mathcal M(A_\bullet)
\simeq\mathcal M(R_\bullet)
\simeq\mathrm{QCoh}_\infty(X).
\]
For $E\in\mathcal M(A_\bullet)^\heartsuit$, put $M_{\mathbf i}=H^0(E_{\mathbf i})$.
The image of $E$ under the composite equivalence is the quasi-coherent sheaf $\mathcal F$ obtained by gluing the sheaves $\widetilde{M_{\mathbf i}}$ with their extension-of-scalars identifications, so that
\[
\mathcal F|_{U_{\mathbf i}}\cong\widetilde{M_{\mathbf i}}.
\]
These isomorphisms identify the restriction maps of $\mathcal F$ between the open sets $U_{\mathbf i}$ with the maps $H^0(e_\alpha)$ of \eqref{eq:heart-edges}.
If $X$ is locally Noetherian and the cover admits a finite subcover, the composite equivalence restricts to a $t$-exact equivalence
\[
\mathcal M^{\mathrm{coh}}(A_\bullet)\simeq\mathrm{Coh}_\infty(X).
\]
For locally Noetherian $X$, the sheaf $\mathcal F$ is coherent exactly when $M_i=H^0(E_i)$ is finitely generated over $R_i$ for every $i\in I$.
\end{cor}
\begin{proof}
The coordinate-ring homomorphisms are flat because they come from open immersions.
Theorem~\ref{thm:ordinary-reduction} and Proposition~\ref{prop:flat-module-limit-heart}, combined with the indexing comparison of Lemma~\ref{lem:cech-indexing-comparison} and Theorem~\ref{thm:qcoh-local-model}, give the asserted equivalences.
Corollary~\ref{cor:qcoh-heart-descent} supplies $t$-exactness and, together with \eqref{eq:heart-edges}, identifies the resulting sheaf $\mathcal F$ and its restriction maps.

If $X$ is locally Noetherian, Corollary~\ref{cor:coherent-reduction} and Lemma~\ref{lem:cech-indexing-comparison} identify coherent module families with the limit of the diagram in Theorem~\ref{thm:coh-descent}.
When the cover admits a finite subcover, that theorem and Corollary~\ref{cor:coherent-heart-descent} give the asserted $t$-exact equivalence with $\mathrm{Coh}_\infty(X)$.
Corollary~\ref{cor:coherent-heart-descent} also gives the finite-generation criterion for sheaves on an arbitrary cover.
\end{proof}

The equivalence $\mathcal P(A_\bullet)\simeq\mathcal P(R_\bullet)$ in \eqref{eq:ordinary-reduction-equivalences} combines with descent for perfect complexes as follows.

\begin{cor}\label{cor:perf-descent-commutative}
For the cover and algebra diagram of Corollary~\ref{cor:geometric-module-reduction}, there is an equivalence of stable $\infty$-categories
\[
\mathcal P(A_\bullet)\simeq\mathrm{Perf}_\infty(X).
\]
\end{cor}
\begin{proof}
Theorem~\ref{thm:ordinary-reduction} identifies $\mathcal P(A_\bullet)$ with $\mathcal P(R_\bullet)$.
Equation~\eqref{eq:cech-product-limit} and Corollary~\ref{cor:perf-descent} identify the latter with $\mathrm{Perf}_\infty(X)$.
\end{proof}

For a finite cover, the conclusions of Corollaries~\ref{cor:geometric-module-reduction} and~\ref{cor:perf-descent-commutative} also hold, with indexing category $\Delta$, for a strict cohomologically discrete diagram $A_\bullet\colon\Delta\to\mathsf{Alg}_{A_\infty}$ whose degree-zero cohomology is the cosimplicial ring diagram $R_\bullet$ of Remark~\ref{rem:cech-indexing}.
Apply Theorem~\ref{thm:ordinary-reduction} and the finite-product identifications in Remark~\ref{rem:finite-cover-products}.
Equation~\eqref{eq:perfect-totalization-reduction} identifies $\mathcal P(A_\bullet)$ with the dg nerve of the corresponding totalization.

\section{Application to homological mirror symmetry}\label{sec-A-side}

In this section, we illustrate how the results of Sections~\ref{sec-descent} and~\ref{sec-descent-reduction} are used in homological mirror symmetry, in an example in which every step can be made explicit.
Let $M$ be the Weinstein four-manifold carrying an almost toric fibration over the plane with two nodal fibers whose invariant lines coincide, and let $S\subset M$ be the Lagrangian sphere lying over the segment between the two nodes.
The mirror of $M$ is a smooth surface $X$ that contains a single complete curve $i\colon E\hookrightarrow X$, isomorphic to $\mathbb P^1$.
We compute the object of $\mathrm{QCoh}_\infty(X)$ corresponding to $S$: it is $i_*\mathcal O_E(-1)$.

Neither the mirror equivalence nor this answer is new.
The equivalence is a case of the theorem of Hacking and Keating \cite{HK_logCY}; see \cite[Theorem~1.10]{Varolgunes_affine} for the formulation in terms of almost toric fibrations.
Pascaleff proves the same theorem by Zariski descent \cite[Theorem~1.2]{Pascaleff_zariski}: he glues the equivalence from local equivalences over a cover adapted to the almost toric fibration, which is how we construct it below.
Under their mirror equivalence, Hacking and Keating identify an embedded Lagrangian matching sphere with $i_*\mathcal O_E(-1)$ in \cite[Proposition~5.2(1)]{HK_weinstein}.

Our purpose is to show how the techniques of this paper produce such a computation from local information.
Wrapped descent expresses the category of modules over the wrapped Fukaya category of $M$ as a limit of the categories of modules over the wrapped Fukaya categories of the pieces of a cover.
For general covers, it is Conjecture~\ref{conj:wrapped-descent} below; for the cover that we use, it is Theorem~\ref{thm:two-node-descent}, and only this case enters the computation.
A reference Lagrangian whose restrictions split-generate the wrapped Fukaya categories of the pieces identifies this diagram of categories with the diagram of the categories of modules over the endomorphism algebras of these restrictions, and the diagram of these algebras is cohomologically discrete.
Theorem~\ref{thm:ordinary-reduction} passes to its diagram of cohomology rings, which are the coordinate rings of an affine open cover of $X$, and Theorem~\ref{thm:qcoh-local-model} identifies the limit with $\mathrm{QCoh}_\infty(X)$.
Finally, Corollary~\ref{cor:geometric-module-reduction} describes the image of an object whose local Floer cohomology is concentrated in degree zero: it is the sheaf obtained by gluing its local Floer cohomology modules along the maps induced by Viterbo restriction.

Subsections~\ref{subsec:wrapped-descent}--\ref{subsec:two-node-hms} contain the setup: the descent statement, the example, and the mirror functor.
The computation of the image of $S$, which is the point of the section, is carried out in Subsection~\ref{subsec:two-chart-calculation}.
The Liouville form of the example is constructed in Subsection~\ref{subsec:two-node-liouville}.

\subsection{Covariant descent for the wrapped Fukaya category}\label{subsec:wrapped-descent}

We begin with our conventions for modules over $A_\infty$-categories; see \cite[Chapter~I]{Seidel_Picard-Lefschetz} for the basic definitions.
All $A_\infty$-categories in this section are small, $\mathbb Z$-graded, and defined over $\K$, and we use strictly unital models.
For such a category $\mathcal A$, let $\operatorname{Mod}_{A_\infty}(\mathcal A)$ be the dg category of cohomologically unital right $A_\infty$-modules over $\mathcal A$ with all premorphisms.
It is defined as in Subsection~\ref{subsec:degree-zero-reduction}, with the algebra inputs of the structure maps replaced by composable chains of morphisms of $\mathcal A$.
Among its objects are the Yoneda modules $\mathcal Y_X=\hom_{\mathcal A}(-,X)$.
Put
\[
\operatorname{Mod}_\infty(\mathcal A)=N_{\mathrm{dg}}\bigl(\operatorname{Mod}_{A_\infty}(\mathcal A)\bigr),
\]
and let $\operatorname{Perf}_\infty(\mathcal A)\subseteq\operatorname{Mod}_\infty(\mathcal A)$ be the smallest full stable subcategory that contains the Yoneda modules and is closed under retracts.
We use the following standard facts.
The $\infty$-category $\operatorname{Mod}_\infty(\mathcal A)$ is stable and presentable, and its limits and colimits are computed on the underlying complexes $N(X)$ of a module $N$.
The Yoneda lemma gives a natural quasi-isomorphism from the mapping complex $\hom(\mathcal Y_X,N)$ to $N(X)$.
For an $A_\infty$-algebra $A$, regarded as an $A_\infty$-category with one object, these are the categories $\operatorname{Mod}_\infty(A)$ and $\operatorname{Perf}_\infty(A)$ of Subsection~\ref{subsec:degree-zero-reduction}.

A strictly unital $A_\infty$-functor $\rho\colon\mathcal A\to\mathcal B$ induces the dg functor $\rho^*\colon\operatorname{Mod}_{A_\infty}(\mathcal B)\to\operatorname{Mod}_{A_\infty}(\mathcal A)$ of restriction along $\rho$, defined as in \eqref{eq:ainf-algebra-restriction}, and $(\rho'\rho)^*=\rho^*\rho'^*$.
The functor $N_{\mathrm{dg}}(\rho^*)$ preserves limits and colimits, so it admits a left adjoint
\[
\rho_!\colon\operatorname{Mod}_\infty(\mathcal A)\longrightarrow\operatorname{Mod}_\infty(\mathcal B)
\]
by the adjoint functor theorem \cite[Corollary~5.5.2.9]{Lurie_HTT}.
By the Yoneda lemma, $\rho_!\mathcal Y_X\simeq\mathcal Y_{\rho X}$, so $\rho_!$ restricts to a functor $\operatorname{Perf}_\infty(\mathcal A)\to\operatorname{Perf}_\infty(\mathcal B)$.
We call $\rho_!$ the functor \emph{induced} by $\rho$.

Now let $(M,\lambda)$ be a complete Weinstein manifold of finite type equipped with a grading structure, with symplectic form $\omega=d\lambda$ and Liouville vector field $Z$, so that $\iota_Z\omega=\lambda$.
Let $K_1,\ldots,K_N\subset M$ be compact codimension-zero submanifolds with corners whose boundary faces meet transversely.
Assume that
\begin{enumerate}[label=\textup{(\alph*)}]
\item the subsets $K_1,\ldots,K_N$ are Poisson commuting \cite{Varolgunes_descent}: there are a smooth map $F\colon M\to\mathbb R^k$ whose components Poisson commute and compact subsets $P_1,\ldots,P_N\subset\mathbb R^k$ such that $K_i=F^{-1}(P_i)$ for every $i$;
\item the vector field $Z$ points strictly outward along every boundary face of every $K_i$;
\item the skeleton of $Z$ is contained in the union of the interiors of the subsets $K_i$.
\end{enumerate}
For a nonempty subset $I\subseteq\{1,\ldots,N\}$, put $K_I=\bigcap_{i\in I}K_i$.
When $K_I$ is nonempty, its \emph{completion} $K_I^c$ is obtained by smoothing the corners of $K_I$ near its boundary, keeping $Z$ strictly outward pointing, and attaching the positive half of the symplectization of the resulting boundary.
It is a complete Liouville manifold of finite type, and different smoothings give the same completion up to the flow of $Z$.
We equip $K_I^c$ with the grading structure induced from $M$. Let $\mathcal W(K_I^c)$ be its wrapped Fukaya category, and let $\mathcal W(M)$ be that of $M$; for an empty intersection we use the zero category.
These categories are related by Viterbo restriction, in the framework of \cite[Section~11.1]{GPS_sectorial} and \cite[Section~2.5]{Sylvan_Viterbo}; compare \cite{Abouzaid-Seidel_viterbo}.
We use the Viterbo restriction functor on twisted complexes, represented by stop removal in partially wrapped Fukaya categories of $M\times\mathbb C_{\operatorname{Re}\geq0}$.
We recall the construction in the form that we use, in which the restriction functors for all the pieces are obtained at once.

Let $\mathfrak c_0\subset M$ be the skeleton of $Z$, and let $\mathfrak c_I\subseteq K_I$ be the set of points whose forward orbit under the flow of $Z$ stays in $K_I$; it is the skeleton of $K_I^c$.
These sets are compact, and $\mathfrak c_{I'}\subseteq\mathfrak c_I\subseteq\mathfrak c_0$ for $I\subseteq I'$.
We regard them as stops of $M\times\mathbb C_{\operatorname{Re}\geq0}$, placed in the copy of $M$ over the point at infinity of the positive real axis, and we let
\[
\mathcal W_0=\mathcal W\bigl(M\times\mathbb C_{\operatorname{Re}\geq0},\mathfrak c_0\bigr),
\qquad
\mathcal W_I=\mathcal W\bigl(M\times\mathbb C_{\operatorname{Re}\geq0},\mathfrak c_I\bigr)
\]
be the corresponding partially wrapped Fukaya categories; for an empty intersection, $\mathfrak c_I$ is empty and $\mathcal W_I$ is quasi-equivalent to zero.
Removing a part of a stop induces a functor between such categories.
The stop removal functors from $\mathcal W_0$ to $\mathcal W_I$ and from $\mathcal W_I$ to $\mathcal W_{I'}$, for $I\subseteq I'$, are strict, in the sense that their components of order at least two vanish, and strictly unital, and they are strictly compatible with composition \cite[Sections~2.3 and~2.4]{GPS_sectorial}.
Stabilization followed by pushforward embeds $\mathcal W(M)$ into $\mathcal W_0$ and $\mathcal W(K_I^c)$ into $\mathcal W_I$, fully faithfully on cohomology, and the images generate because $M$ and $K_I^c$ are Weinstein \cite[Section~11.1]{GPS_sectorial}.
These embeddings therefore induce equivalences
\begin{equation}\label{eq:stopped-models}
\operatorname{Mod}_\infty(\mathcal W(M))\simeq\operatorname{Mod}_\infty(\mathcal W_0),
\qquad
\operatorname{Mod}_\infty(\mathcal W(K_I^c))\simeq\operatorname{Mod}_\infty(\mathcal W_I),
\end{equation}
which restrict to equivalences between the categories of perfect modules, and Viterbo restriction is stop removal, transported along these equivalences.

The dg categories $\operatorname{Mod}_{A_\infty}(\mathcal W_0)$ and $\operatorname{Mod}_{A_\infty}(\mathcal W_I)$, with the restriction functors along stop removal, form a strict contravariant diagram.
It is indexed by the poset $\mathcal P_{\mathrm{fin}}^+(\{1,\ldots,N\})$ of nonempty subsets of $\{1,\ldots,N\}$, ordered by inclusion, with an initial vertex $0$ added.
The left-adjoint diagram of its nerve, in the sense of Subsection~\ref{subsec:compatible-families}, consists of the functors induced by stop removal: these form a diagram of the stable $\infty$-categories $\operatorname{Mod}_\infty(\mathcal W_I)$, indexed by $\mathcal P_{\mathrm{fin}}^+(\{1,\ldots,N\})$, and a cone from $\operatorname{Mod}_\infty(\mathcal W_0)$, and they preserve perfect modules.
Under the equivalences \eqref{eq:stopped-models}, we obtain diagrams of the categories $\operatorname{Mod}_\infty(\mathcal W(K_I^c))$ and $\operatorname{Perf}_\infty(\mathcal W(K_I^c))$, together with cones from $\operatorname{Mod}_\infty(\mathcal W(M))$ and from $\operatorname{Perf}_\infty(\mathcal W(M))$, whose functors are induced by Viterbo restriction.
Wrapped descent is the statement that these cones are limit cones; it concerns the categories of modules and of perfect modules, rather than the wrapped Fukaya categories themselves. We call this descent \emph{covariant} or \emph{wrapped} to distinguish it from sectorial descent \cite[Theorem~1.35]{GPS_sectorial}, which expresses the wrapped Fukaya category itself as a homotopy colimit of the wrapped Fukaya categories of the pieces of a Weinstein sectorial covering and of their intersections.

\begin{conj}[Wrapped descent]\label{conj:wrapped-descent}
In the situation above, Viterbo restriction induces equivalences of stable $\infty$-categories
\[
\operatorname{Perf}_\infty(\mathcal W(M))\xrightarrow{\;\simeq\;}\lim_{I}\operatorname{Perf}_\infty(\mathcal W(K_I^c)),
\qquad
\operatorname{Mod}_\infty(\mathcal W(M))\xrightarrow{\;\simeq\;}\lim_{I}\operatorname{Mod}_\infty(\mathcal W(K_I^c)),
\]
where the limits are taken over $I\in\mathcal P_{\mathrm{fin}}^+(\{1,\ldots,N\})$.
\end{conj}

We plan to prove Conjecture~\ref{conj:wrapped-descent} in a separate paper.
One strategy is to combine the Viterbo restriction functors with descent for Floer complexes with supports, which is proved in the closed setting in \cite[Theorem~1.4]{AGVFukayaSupports2026}.
We call a Lagrangian brane in $M$ \emph{conical} if it is invariant under the flow of $Z$, that is, if $\lambda$ vanishes on it; the cocores of the critical handles of $M$ are of this kind when they are properly embedded.
For conical branes, which then generate the wrapped Fukaya category \cite[Theorem~1.13]{GPS_sectorial}, the Floer complexes of $M$ supported on $K_I$ are to be identified with wrapped Floer complexes in $K_I^c$, in the same way as the symplectic cohomology of $M$ with support on $K_I$ is identified with the symplectic cohomology of $K_I^c$ by the locality isomorphism of \cite[Appendix~A.1]{Sun-Uljarevic-Varolgunes_bigfiber}.
In the language of Subsection~\ref{subsec:cech-subcategory}, descent for the supported complexes says that the natural maps from the morphism complexes between global branes to the \v{C}ech total complexes of Proposition~\ref{prop:cechfullyfaithful} are quasi-isomorphisms; the corresponding principle for symplectic cohomology is developed in \cite{Varolgunes_descent}.
This would give full faithfulness on the Yoneda modules $\mathcal Y_L$ of
the generating conical branes $L$. Their images have perfect components
and hence are compact in the limit, since the intersection poset is finite
and filtered colimits of spectra commute with finite limits.
As these Yoneda modules compactly generate
$\operatorname{Mod}_\infty(\mathcal W(M))$ and the comparison functor
preserves colimits, full faithfulness would follow for all modules and
hence also for perfect modules.
Essential surjectivity requires an extra argument, which relies on generation by cocores.
For the cover used below, the conjecture holds by work of Morimura--Sibilla--Zhou and Pascaleff; this is Theorem~\ref{thm:two-node-descent}, and it is the only case that we use.

We also use a description of Viterbo restriction, which is available for a restricted class of Lagrangians that includes the conical ones (the locality statement in the previous paragraph also extends to this class).
Let $I$ be a nonempty subset such that $K_I$ is nonempty.
We say that an exact Lagrangian brane $T\subset M$, closed as a subset, is \emph{adapted to} $K_I$ if $\lambda|_T$ admits a primitive that vanishes on two collars of $T$: on a neighborhood of $T\cap\partial K_I$ in $T$, and on the complement of a compact subset of $T$.
In particular, $\lambda$ vanishes on $T$ in these two regions, so that $T$ is tangent to $Z$ there.
For such a brane, $T\cap K_I$ extends to the Lagrangian $T_I\subset K_I^c$ obtained by attaching the cylindrical end over $T\cap\partial K_I$.
We call $T_I$ the \emph{completed restriction} of $T$.
A brane $T$ that is adapted to $K_I$ is strongly exact in the sense of \cite[Section~2.6]{Sylvan_Viterbo}.
By the comparison in that section, Viterbo restriction agrees on such branes with the restriction functor of Abouzaid and Seidel \cite{Abouzaid-Seidel_viterbo}, which on objects intersects a Lagrangian with the subdomain and completes it; compare \cite[Section~1.10]{GPS_sectorial}.
In particular, Viterbo restriction sends $T$ to $T_I$, with the induced brane structure.
The same description applies to Viterbo restriction from $K_I^c$ to $K_{I'}^c$ and to branes in $K_I^c$ that are adapted to $K_{I'}$.
We do not use any description of the restriction of a brane outside this class.

For $N=2$, the indexing poset consists of $\{1\}$, $\{2\}$, and $\{1,2\}$, and the limits in Conjecture~\ref{conj:wrapped-descent} are fiber products, so that the conjecture asserts that
\begin{equation}\label{eq:wrapped-descent-two}
\operatorname{Mod}_\infty(\mathcal W(M))\simeq
\operatorname{Mod}_\infty(\mathcal W(K_1^c))\times_{\operatorname{Mod}_\infty(\mathcal W(K_{12}^c))}\operatorname{Mod}_\infty(\mathcal W(K_2^c)),
\end{equation}
and similarly for perfect modules, where $K_{12}=K_1\cap K_2$.
The nerve of this poset is the union of two edges with a common vertex.
A diagram of $\infty$-categories of this shape is therefore determined, up to equivalence, by its two transition functors, each up to natural equivalence, and no higher coherence data enter.
The cone from $\operatorname{Mod}_\infty(\mathcal W(M))$ consists of the functors induced by Viterbo restriction to $K_1^c$, $K_2^c$, and $K_{12}^c$, and of natural equivalences that express the compatibility of Viterbo restriction with composition.
This is the case that we use.

\subsection{The two-node manifold and its mirror}\label{subsec:two-node-setup}

\begin{figure}[htbp]
\centering
\begin{tikzpicture}[scale=0.95]
  \draw[dashed] (-1,0) -- (-2.5,0);
  \draw[dashed] (1,0) -- (2.5,0);
  \draw[very thick,gray] (-1,0) -- (1,0);
  \draw[thick] (-1.08,-0.08) -- (-0.92,0.08);
  \draw[thick] (-1.08,0.08) -- (-0.92,-0.08);
  \draw[thick] (0.92,-0.08) -- (1.08,0.08);
  \draw[thick] (0.92,0.08) -- (1.08,-0.08);
  \fill (0,0) circle (1.5pt);
  \node[above=3pt] at (0,0) {$p$};
  \node[below=3pt] at (-1,0) {$b_1$};
  \node[below=3pt] at (1,0) {$b_2$};
  \node[above=2pt] at (0.5,0) {$\sigma$};
  \node at (0,-0.95) {Base diagram};
  \begin{scope}[xshift=6cm]
    \draw[dashed] (-1,0) -- (-2.5,0);
    \draw[dashed] (1,0) -- (2.5,0);
    \draw (-0.5,0) ellipse (0.75 and 0.4);
    \draw (0.5,0) ellipse (0.75 and 0.4);
    \draw[thick] (-1.08,-0.08) -- (-0.92,0.08);
    \draw[thick] (-1.08,0.08) -- (-0.92,-0.08);
    \draw[thick] (0.92,-0.08) -- (1.08,0.08);
    \draw[thick] (0.92,0.08) -- (1.08,-0.08);
    \fill (0,0) circle (1.5pt);
    \node at (-0.65,0.65) {$P_1$};
    \node at (0.65,0.65) {$P_2$};
    \node at (0,-0.95) {The cover};
  \end{scope}
\end{tikzpicture}
\caption{The base of the almost toric fibration $\pi_B\colon M\to B$. Left: the two nodes $b_1,b_2$, the dashed branch cuts, and the segment $\sigma$ under the Lagrangian sphere $S$. Right: the regions $P_i=\pi_B(K_i)$ of the cover.}\label{fig:two-node-cover}
\end{figure}
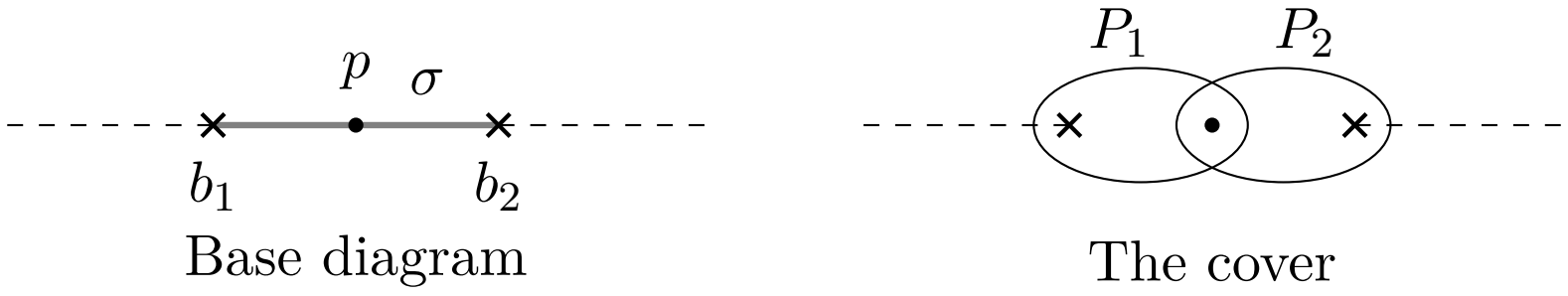

Let $\pi_B\colon M\to B=\mathbb R^2$ be the almost toric fibration with exactly two singular fibers, each with a single node, lying over the points
\[
b_1=(-1,0),\qquad b_2=(1,0),
\]
and such that the monodromy-invariant line through each of $b_1$ and $b_2$ is the horizontal axis; see Figure~\ref{fig:two-node-cover}.
In the terminology of \cite[Section~1.1]{Varolgunes_affine}, $M$ is the Liouville manifold of the rational ray diagram consisting of the two rays spanned by $(-1,0)$ and $(1,0)$, each with multiplicity one.
Any such $M$ is constructed as in \cite[Section~7.1]{Groman-Varolgunes_locality}: over the complement $B\setminus\{b_1,b_2\}$, it is the quotient of the cotangent bundle of this complement by the lattice of integral covectors of its integral affine structure, a Lagrangian torus fibration with a zero section, and over a neighborhood of each of $b_1$ and $b_2$ a local model with a single node is glued in so that a chosen Lagrangian section of the local model \cite[Section~3.1]{Castano-Matessi-Solomon_symmetries}, \cite[Lemma 5.25]{Pomerleano_intrinsic} agrees with the zero section.
Let $\omega$ be the symplectic form of $M$, let $(p_1,p_2,\theta_1,\theta_2)$ be the action--angle coordinates of this construction over the complement of the branch cuts, and let $D_0,D_1,D_2\subset B$ be small, pairwise disjoint closed disks centered at the origin $p$ and at $b_1$ and $b_2$.
The form
\[
\lambda_0=p_1\,d\theta_1+p_2\,d\theta_2
\]
is a primitive of $\omega$ over the complement of the two nodal fibers, and its Liouville vector field $Z_0$ lifts the Euler vector field of $B$ centered at $p$.

\begin{lem}\label{lem:two-node-liouville}
There are a function $\zeta$ on $M$ with support in $\pi_B^{-1}(D_0)$ and a primitive $\lambda$ of $\omega$ on $M$ that agrees with $\lambda_0+d\zeta$ outside $\pi_B^{-1}(D_1\cup D_2)$, such that $(M,\lambda)$ is a complete Weinstein manifold of finite type.
\end{lem}

We prove the lemma in Subsection~\ref{subsec:two-node-liouville}.
From now on, $\lambda$ and $\zeta$ are as in the lemma, and $Z$ is the Liouville vector field of $\lambda$; it agrees with $Z_0$ outside $\pi_B^{-1}(D_0\cup D_1\cup D_2)$.
We grade $M$ so that the regular fibers of $\pi_B$ have vanishing Maslov class.
The action coordinate $p_2$ is invariant under the monodromy around both nodes, so it is a global function on $M$; it generates a circle action whose fixed points are the two nodes.

\subsubsection*{The cover}
Let $P_1,P_2\subset B$ be compact regions with smooth boundaries that meet transversely, strictly star-shaped with respect to $p$, such that $D_0$ lies in the interior of $P_1\cap P_2$ and, for $i\in\{1,2\}$, the disk $D_i$ lies in the interior of $P_i$ and is disjoint from $P_j$ for $j\neq i$.
Put
\[
K_i=\pi_B^{-1}(P_i)\quad(i=1,2),
\qquad
K_{12}=K_1\cap K_2=\pi_B^{-1}(P_1\cap P_2).
\]
The components of $\pi_B$ Poisson commute, so the subsets $K_1$ and $K_2$ are Poisson commuting.
The vector field $Z$ points strictly outward along their boundaries because the regions $P_i$ are strictly star-shaped. Every critical point constructed in Subsection~\ref{subsec:two-node-liouville} lies in the interior of some $K_i$. This interior is invariant under negative Liouville flow, so it contains the whole stable manifold of each critical point it contains. The union of these stable manifolds is the skeleton.
Thus the cover $\{K_1,K_2\}$ satisfies conditions \textup{(a)}--\textup{(c)} of Subsection~\ref{subsec:wrapped-descent}.
The region $P_1\cap P_2$ contains no node, so $K_{12}^c$ is the cotangent bundle $T^*T^2$ of a regular fiber, with the Liouville form $\lambda_0+d\zeta$; here $\lambda_0$ is the canonical Liouville form, and $\zeta$ has compact support.
Each $K_i^c$ is the almost toric manifold with a single node, the Liouville manifold of a ray diagram with one ray of multiplicity one.
We denote it by $M_{\mathrm{nod}}$ and identify it with the standard nodal model
\[
M_{\mathrm{nod}}=\{(z,a,b)\in\mathbb C^\times\times\mathbb C^2:ab=1+z\},
\]
with the exact symplectic structure and grading of \cite[Section~5.2.1]{Pomerleano_intrinsic}.

\begin{thm}[Wrapped descent for the cover $\{K_1,K_2\}$]\label{thm:two-node-descent}
Conjecture~\ref{conj:wrapped-descent} holds for the cover $\{K_1,K_2\}$ of $M$: the functors induced by Viterbo restriction give the equivalence \eqref{eq:wrapped-descent-two} and the corresponding equivalence for perfect modules.
\end{thm}
\begin{proof}
For perfect modules, the corresponding statement is proved by Pascaleff for exact log Calabi--Yau surfaces presented by an almost toric diagram, with a Weinstein structure and a cover whose pieces lie over neighborhoods of the rays of the diagram \cite[Theorem~1.2(3)]{Pascaleff_zariski}; for $M$, the rays are spanned by $(-1,0)$ and $(1,0)$, and the pieces correspond to $K_1^c$ and $K_2^c$.
His argument, which is that of Morimura--Sibilla--Zhou \cite[Corollary~4.12]{MSZ_intersection}, applies to the Liouville form $\lambda$ and to the cover $\{K_1,K_2\}$, and it gives the statement for all modules as well; we recall it.
Let $P'\subset B$ be a strictly star-shaped region with smooth boundary whose interior contains $P_1\cup P_2$, so that $M$ is the completion of $\pi_B^{-1}(P')$.
Each of the domains $K_1$, $K_2$, and $K_{12}$ with its corners rounded is Weinstein, and so is its complementary cobordism in $\pi_B^{-1}(P')$: the vector field $Z$ is gradient-like for a Morse function on $M$, by the proof of Lemma~\ref{lem:two-node-liouville}, and it is transverse to the two boundaries of the cobordism, so this function can be modified near them to a function that is constant on each of them and for which $Z$ is still gradient-like.
The zeros of $Z$ outside $K_{12}$ are the two nodes, which have index two, and the cocore of the node over $b_i$ is its Lagrangian tail over the ray from $b_i$ that points away from $p$, a properly embedded Lagrangian plane.
Hence Viterbo restriction from $M$ to $K_i^c$ is the quotient by the cocore of the other node, and Viterbo restriction to $K_{12}^c$ is the quotient by both cocores \cite[Proposition~11.2]{GPS_sectorial}.
On the boundary of $\pi_B^{-1}(P')$, the Liouville form is $\lambda_0$, so the Reeb flow preserves every fiber of $\pi_B$, whereas the two cocores meet this boundary in two different fibers.
Thus no Reeb chord connects them; since they are also disjoint, their wrapped Floer cohomology vanishes in both directions, as in \cite[Lemma~4.10]{MSZ_intersection}.
The functors induced on modules are therefore the quotients of $\operatorname{Mod}_\infty(\mathcal W(M))$ by two mutually orthogonal subcategories and by the subcategory that they generate, and such quotients form a fiber product \cite[Lemma~4.9]{MSZ_intersection}.
This is the equivalence \eqref{eq:wrapped-descent-two}.
It restricts to the equivalence for perfect modules, because an object of the fiber product is compact when its two components are \cite[Lemma~2.3]{Pascaleff_zariski}.
\end{proof}

\subsubsection*{The reference section and the sphere}
Let $L\subset M$ be the section obtained by gluing the lifted positive-real locus from \cite[Lemma 5.25]{Pomerleano_intrinsic} to the zero section. Thus $\theta_1=\theta_2=0$ on $L$ outside $\pi_B^{-1}(D_1\cup D_2)$.
Every section of $\pi_B$ meets each nodal fiber in a smooth point, because the differential of $\pi_B$ vanishes at the nodes.
The form $\lambda_0$ vanishes on $L$ outside $\pi_B^{-1}(D_1\cup D_2)$, so the restriction of $\lambda$ to this part of $L$ is the differential of the restriction of $\zeta$.
The complement of two disks in the plane is connected, so $\lambda|_L$ has a unique primitive that agrees with $\zeta$ outside $\pi_B^{-1}(D_1\cup D_2)$, and we use this primitive.

Let $\sigma=[b_1,b_2]\subset B$ be the segment joining the two nodes, and let $S\subset M$ be a Lagrangian sphere fibering over $\sigma$: it contains the two nodes, and its intersection with the fiber over an interior point of $\sigma$ is an orbit of the circle action generated by $p_2$, a circle in the class of the vanishing cycle.
Such spheres correspond to arcs joining the images of the two nodes in the symplectic reduction of $\{p_2=0\}$ by this circle action, which is a cylinder fibering over the horizontal axis.
The section $L$ traces a curve in this cylinder that is disjoint from the images of the nodes, and we choose the arc in the complement of this curve.
Thus $S$ is disjoint from $L$.
Over the part of $\sigma$ outside $D_1\cup D_2$, the sphere is $\{p_2=0,\ \theta_1=c\}$, where $c$ is a function of $p_1$.
We choose $c$ to be constant over a neighborhood of $P_1\cap P_2$, so that $\lambda_0$ vanishes on $S$ there.
This part of $S$ is connected, and we use the primitive of $\lambda|_S$ that agrees with $\zeta$ on it.
We equip $L$ and $S$ with gradings and with their unique spin structures.

The boundaries of $K_1$, $K_2$, and $K_{12}$ lie over the boundaries of $P_1$ and $P_2$, which are disjoint from $D_0\cup D_1\cup D_2$ and meet $\sigma$ inside $P_1\cap P_2$.
The function $\zeta$ vanishes outside $\pi_B^{-1}(D_0)$, so the primitives chosen above vanish near these boundaries, and the primitive on $L$ vanishes outside a compact set.
Hence $L$ and $S$, with these primitives, are adapted to $K_1$, $K_2$, and $K_{12}$ in the sense of Subsection~\ref{subsec:wrapped-descent}.
We denote their completed restrictions by
\[
L_i,\ S_i\subset K_i^c=M_{\mathrm{nod}}\quad(i=1,2),
\qquad
L_{12},\ S_{12}\subset K_{12}^c=T^*T^2.
\]
The Lagrangians $L_i$ and $L_{12}$ are sections of the corresponding fibrations; in particular, $L_{12}$ is a cotangent fiber.
The Lagrangian $S_i$ is a plane fibering over the ray from $b_i$ through $p$, a \emph{visible tail} of the node.
The Lagrangian $S_{12}=\{p_2=0,\ \theta_1=c\}$ is the conormal bundle of the circle $\{\theta_1=c\}$ in the zero section $T^2$ of $T^*T^2$; this circle is an orbit of the circle action, and it does not contain the base point of the cotangent fiber $L_{12}$, because $S$ is disjoint from $L$.
For the same reason, $L_i$ and $S_i$ are adapted to $K_{12}\subset K_i^c$, and their completed restrictions to $K_{12}^c$ are $L_{12}$ and $S_{12}$.

\subsubsection*{The mirror surface}
Consider the rings
\[
R_i=\K[x_i,y_i,u^{\pm1}]/(x_iy_i-u-1)\quad(i=1,2),
\qquad R=\K[v^{\pm1},u^{\pm1}],
\]
with the homomorphisms
\begin{equation}\label{eq:two-chart-ring-maps}
\begin{aligned}
R_1\longrightarrow R:&\quad x_1\longmapsto v,
&y_1\longmapsto (u+1)v^{-1},\qquad u\longmapsto u,\\
R_2\longrightarrow R:&\quad x_2\longmapsto v^{-1},
&y_2\longmapsto (u+1)v,\qquad u\longmapsto u.
\end{aligned}
\end{equation}
Each identifies $R$ with $R_i[x_i^{-1}]$.
The smooth affine surfaces
\[
U_i=\operatorname{Spec}(R_i),\qquad
R_i\cong\K[x_i,y_i,(x_iy_i-1)^{-1}],
\]
therefore glue along the principal open subsets $U_{12}=\operatorname{Spec}(R)$ to a smooth surface $X=U_1\cup U_2$.
On $U_{12}$ one has $x_2=x_1^{-1}$ and $y_2=x_1^2y_1$, so $X$ is the complement of the curve $\{x_1y_1=1\}$ in the total space of the line bundle $\mathcal O_{\mathbb P^1}(-2)$.
This is the $A_1$ case of Chan's mirror construction \cite[Theorem~3.1]{Chan_An}.
The function $u=x_iy_i-1$ is a global unit on $X$, and $y_1$ and $y_2$ extend to global functions on $X$.
The curves $V(y_i)\subset U_i$ glue to the zero section
\[
i\colon E\hookrightarrow X,
\]
a closed curve isomorphic to $\mathbb P^1_\K$ with affine coordinate $x_1=x_2^{-1}$, and $u=-1$ on $E$.
For the cover $\{U_1,U_2\}$ of $X$, with index set $I=\{1,2\}$, the coordinate rings of the finite intersections are $R_1$, $R_2$, and $R$.
We write $U_\nu$ and $R_\nu$ for $\nu\in\{1,2,12\}$, with $R_{12}=R$, and we identify $\{1,2,12\}$ with the poset $\mathcal P_{\mathrm{fin}}^+(I)$.

The surface $X$ is the mirror of $M$: in the terminology of \cite[Section~1.1]{Varolgunes_affine}, it is the base change to $\K$ of the mirror of the ray diagram of $M$.
It is obtained from the toric surface $\mathbb P^1\times\mathbb P^1$, with coordinates $(v,u)$, by blowing up the point $u=-1$ on each of the boundary divisors $\{v=0\}$ and $\{v=\infty\}$ and removing the proper transform of the toric boundary.
The curve $E$ is the proper transform of the fiber $\{u=-1\}$, and the curves $V(x_i)\subset U_i$ are the two exceptional curves with their boundary points removed.

\subsubsection*{Local inputs}
For $\nu\in\{1,2,12\}$ and objects $T,T'$ of $\mathcal W(K_\nu^c)$, we write $HW^*(T,T')$ for the cohomology of the morphism complex from $T$ to $T'$.
Wrapped Fukaya categories and the Viterbo restriction functors between them are defined over $\mathbb Z$ \cite[Section~2.2]{GPS_sectorial}, and those that we use are obtained from them by extension of scalars to $\K$.
We write $HW^*(T,T')_{\mathbb Z}$ for the corresponding group over $\mathbb Z$, and we call the elements in the image of the natural map $HW^*(T,T')_{\mathbb Z}\to HW^*(T,T')$ \emph{integral}.
Products of integral elements are integral, and the maps induced by Viterbo restriction preserve integral elements.
When $HW^*(T,T')_{\mathbb Z}$ is a free abelian group, $HW^*(T,T')$ is obtained from it by extension of scalars, by the universal coefficient theorem, and a basis of the former maps to a basis of the latter.
We say that an object $T$ of an $A_\infty$-category $\mathcal A$ \emph{split-generates} $\mathcal A$ if every Yoneda module lies in the smallest full stable subcategory of $\operatorname{Mod}_\infty(\mathcal A)$ that contains $\mathcal Y_T$ and is closed under retracts.
By the definition of $\operatorname{Perf}_\infty(\mathcal A)$, this holds if and only if this subcategory is $\operatorname{Perf}_\infty(\mathcal A)$.
The Floer-theoretic inputs of the computation, besides Theorem~\ref{thm:two-node-descent}, are the following facts about the three pieces.

\begin{prop}[Local inputs]\label{prop:two-node-local-input}
Let $\nu\in\{1,2,12\}$ and $i\in\{1,2\}$.
\begin{enumerate}[label=\textup{(\roman*)}]
\item The object $L_\nu$ split-generates $\mathcal W(K_\nu^c)$, and the graded algebra $HW^*(L_\nu,L_\nu)$ is concentrated in degree zero.
\item There are isomorphisms of $\K$-algebras $HW^0(L_\nu,L_\nu)\cong R_\nu$ under which the homomorphisms
\[
HW^0(L_i,L_i)\longrightarrow HW^0(L_{12},L_{12})
\]
induced by Viterbo restriction are the localization maps \eqref{eq:two-chart-ring-maps}.
The identification $HW^0(L_{12},L_{12})\cong\K[\pi_1(T^2)]$ with the group algebra of the zero section of $K_{12}^c=T^*T^2$ can be chosen so that $u$ and $v$ correspond to a basis $s,t$ of $\pi_1(T^2)$.
Here $s$ is the class of an orbit of the circle action generated by $p_2$, with one of its two orientations.
\item The graded right $R$-module $HW^*(L_{12},S_{12})$ is concentrated in a single degree, in which it is isomorphic to $R/(u-\varepsilon)$ for some $\varepsilon\in\{1,-1\}$.
\end{enumerate}
\end{prop}
\begin{proof}
The cotangent fiber $L_{12}$ generates $\mathcal W(T^*T^2)$, and its endomorphism algebra is quasi-isomorphic over $\mathbb Z$ to the chains on the based loop space of $T^2$ \cite[Theorem~1.1]{Abouzaid_fibre}.
Each component of this loop space is contractible. Thus $HW^*(L_{12},L_{12})_{\mathbb Z}$ is the group ring $\mathbb Z[\pi_1(T^2)]$ in degree zero.

For $i=1,2$, our choice of gluing identifies $L_i$ with the lift of the positive real locus in the nodal model.
By \cite[Lemma~5.25]{Pomerleano_intrinsic}, $L_i$ is a homological section, so the closed--open map identifies $SH^0(M_{\mathrm{nod}})$ with $HW^*(L_i,L_i)$, which is therefore concentrated in degree zero.
The nodal model is the complement of a smooth conic in $\mathbb C^2$, and its degree-zero symplectic cohomology ring is isomorphic to $R_i$ \cite[Section~7.2]{Pascaleff_logCY}, using the wrapped Floer computation of \cite[Theorem~1.2]{Pascaleff_binodal}.
In characteristic zero this is also the case $n=2$ of \cite[Proposition~5.30]{Pomerleano_intrinsic}.
Since $R_i$ is smooth, $L_i$ split-generates $\mathcal W(M_{\mathrm{nod}})$ by \cite[Corollary~5.19]{Pomerleano_intrinsic}. This proves \textup{(i)}.

For \textup{(ii)}, let $\ell_i$ be the Lagrangian tail over the ray from $b_i$ pointing away from $p$.
Deleting $\ell_j$, for $j\ne i$, gives a one-node model $N_i$, and deleting both tails gives a cotangent torus chart $U\subset N_i$ \cite[Proposition~6.6 and the proof of Proposition~10.3]{Groman-Varolgunes_closed}.
We compute the Viterbo restriction $r_i\colon SH^0(N_i)\to SH^0(U)$ using the auxiliary domains
\[
 K_i'=\pi_B^{-1}(P_i'),\qquad
 P_{12}'=P_1'\cap P_2',\qquad K_{12}'=\pi_B^{-1}(P_{12}')
\]
of Figure~\ref{fig:nodal-restriction-charts}.
Rounding these domains gives Liouville domains with completions $N_i$ and $U$, respectively. The identification with intrinsic symplectic cohomology is compatible with restriction \cite[Lemma~4.22 and Theorem~4.23]{Groman-Varolgunes_closed}.

Let $\Lambda$ be the Novikov field over $\K$, and write $SH^0_X(K;\Lambda)$ for degree-zero symplectic cohomology with support in $K\subset X$.
To each integral affine edge of $P_i'$ or $P_{12}'$ we associate a class in the symplectic cohomology supported on the preimage of the polygon, in $SH^0_{N_i}(K_i';\Lambda)$ or $SH^0_U(K_{12}';\Lambda)$, respectively.
\begin{enumerate}[label=\textup{(\arabic*)},leftmargin=*]
\item For the rectangle $P_{12}'$, use the dense inclusion
\[
 SH^0(U;\K)\otimes_{\K}\Lambda
 =\Lambda[\pi_1(T^2)]\hookrightarrow SH^0_U(K_{12}';\Lambda)
\]
of \cite[Proposition~5.2 and Theorem~5.6]{Groman-Varolgunes_closed}.
An edge gives the image of the group-ring monomial of its primitive outward conormal.
Let $s,t\in\pi_1(T^2)$ be the windings at the top and right edges. They form a basis, and $s$ is the class of an oriented $p_2$-orbit. Denote the corresponding elements of $SH^0(U;\K)$ by $\widetilde u=z^s$ and $\widetilde v=z^t$, and their images by $u$ and $v$. The top, right, bottom, and left edges thus give $u,v,u^{-1},v^{-1}$, respectively.
\item On each $P_i'$, the top and bottom edge classes are the images of the Seidel element of the $p_2$ circle action and its inverse. On the rectangle the action is translation in the class $s$, so these images restrict to $u$ and $u^{-1}$. We use the same notation for the Seidel elements in each piece, writing $\widetilde u^{\pm1}$ for the ordinary classes and $u^{\pm1}$ for their images with support.
\item For either transverse edge of $P_i'$, the choice of acceleration data and the action estimate in \cite[Proposition~8.5 and Section~8.1]{Groman-Varolgunes_closed} give a degree-zero orbit cocycle $\gamma$. The underlying orbit family maximizes action among orbits in its ambient homology class, with strictly smaller action for every other winding. With the orientation used in that computation, the action rescaling of \cite[(22)]{Groman-Varolgunes_closed} sends $\gamma$ to $T^{\mathcal A_H(\gamma)}\gamma$, where $\mathcal A_H(\gamma)$ is its Hamiltonian action. Denote the resulting class in $SH^0_{N_i}(K_i';\Lambda)$ by $x_i$ for the edge on the side of the other node, and by $y_i$ for the opposite edge. Denote the corresponding ordinary classes of the unweighted cocycles by $\widetilde x_i,\widetilde y_i\in SH^0(N_i;\K)$.
\end{enumerate}

\begin{figure}[htbp]
\centering
\begin{tikzpicture}[
  x=1cm, y=1cm, >=stealth, line cap=round, line join=round,
  chart boundary/.style={draw=nodalRed, line width=0.9pt},
  nodal arrow/.style={->, draw=nodalRed, line width=1.05pt},
  torus arrow/.style={->, draw=torusBlue, line width=1.05pt},
  branch cut/.style={draw=nodalRed, line width=0.9pt, dash pattern=on 0.5pt off 2.4pt},
  hatch/.style={draw=goldHatch, line width=0.8pt}
]
  \definecolor{nodalRed}{RGB}{155,51,43}
  \definecolor{torusBlue}{RGB}{26,77,136}
  \definecolor{goldHatch}{RGB}{234,183,103}
  \definecolor{leftFill}{RGB}{255,241,166}

  \def\leftRegion{%
    (-3.05,0) -- (-3.05,1.33) -- (0.72,1.33)
    -- (0.72,-1.30) -- (-1.78,-1.30) -- cycle}
  \fill[leftFill] \leftRegion;
  \begin{scope}
    \clip[xscale=-1] \leftRegion;
    \foreach \x in {-3.5,-3.27,...,3.4}
      \draw[hatch] (\x,-1.35) -- ++(2.8,2.8);
  \end{scope}
  \draw[chart boundary] \leftRegion;
  \draw[chart boundary,xscale=-1] \leftRegion;

  \draw[black!38,line width=0.45pt] (-2.06,0) -- (2.06,0);
  \foreach \side in {-1,1} {
    \draw[branch cut] ({2.06*\side},0) -- ({3.85*\side},0);
    \begin{scope}[shift={({2.06*\side},0)}]
      \draw[nodalRed,line width=1.1pt] (-0.064,-0.064) -- (0.064,0.064)
        (-0.064,0.064) -- (0.064,-0.064);
    \end{scope}
  }
  \node[above=2pt,inner sep=0.8pt] at (-2.06,0) {$b_1$};
  \node[above=2pt,inner sep=0.8pt,fill=white] at (2.06,0) {$b_2$};
  \fill (0,0) circle[radius=1.1pt];
  \node[above=2pt,inner sep=0.7pt,fill=leftFill] at (0,0) {$p$};

  \draw[nodal arrow] (-0.72,-0.40) -- (-1.78,-0.40)
    node[midway,below=2pt,text=nodalRed] {$x_2$};
  \draw[nodal arrow] (0.72,-0.40) -- (1.78,-0.40)
    node[midway,below=3pt,inner sep=1pt,fill=white,text=nodalRed] {$x_1$};
  \draw[nodal arrow] (-3.05,0.78) -- (-4.04,0.78)
    node[above=2pt,text=nodalRed] {$y_1$};
  \draw[nodal arrow] (3.05,0.78) -- (4.04,0.78)
    node[above=2pt,text=nodalRed] {$y_2$};

  \draw[torus arrow] (-0.72,0.54) -- (-1.78,0.54)
    node[midway,above=2pt,text=torusBlue] {$v^{-1}$};
  \draw[torus arrow] (0.72,0.54) -- (1.78,0.54)
    node[midway,above=3pt,inner sep=1pt,fill=white,text=torusBlue] {$v$};
  \draw[torus arrow] (0,1.33) -- (0,2.02)
    node[above=1pt,text=torusBlue] {$u$};
  \draw[torus arrow] (0,-1.30) -- (0,-1.99)
    node[below=1pt,text=torusBlue] {$u^{-1}$};

  \filldraw[fill=leftFill,draw=black!35,line width=0.35pt]
    (-3.05,1.79) rectangle ++(0.46,0.25);
  \node[anchor=west,inner sep=0pt] at (-2.47,1.915) {$P_1'=\pi_B(K_1')$};
  \begin{scope}[shift={(1.21,1.79)}]
    \begin{scope}
      \clip (0,0) rectangle (0.46,0.25);
      \foreach \x in {-0.24,-0.10,0.04,0.18,0.32}
        \draw[hatch] (\x,0) -- ++(0.26,0.26);
    \end{scope}
    \draw[black!35,line width=0.35pt] (0,0) rectangle (0.46,0.25);
  \end{scope}
  \node[anchor=west,inner sep=0pt] at (1.79,1.915) {$P_2'=\pi_B(K_2')$};
\end{tikzpicture}
\caption{The auxiliary quadrilaterals $P_i'=\pi_B(K_i')$ and their rectangular overlap $P_{12}'$.
The dotted rays are the projections of the two Lagrangian tails and serve as branch cuts.
The blue arrows label the winding monomials on $P_{12}'$.
The red arrows label the classes $x_i$ and $y_i$ of the inner and outer transverse edges of $P_i'$.
Each outer edge appears bent where it crosses the cut.}
\label{fig:nodal-restriction-charts}
\end{figure}
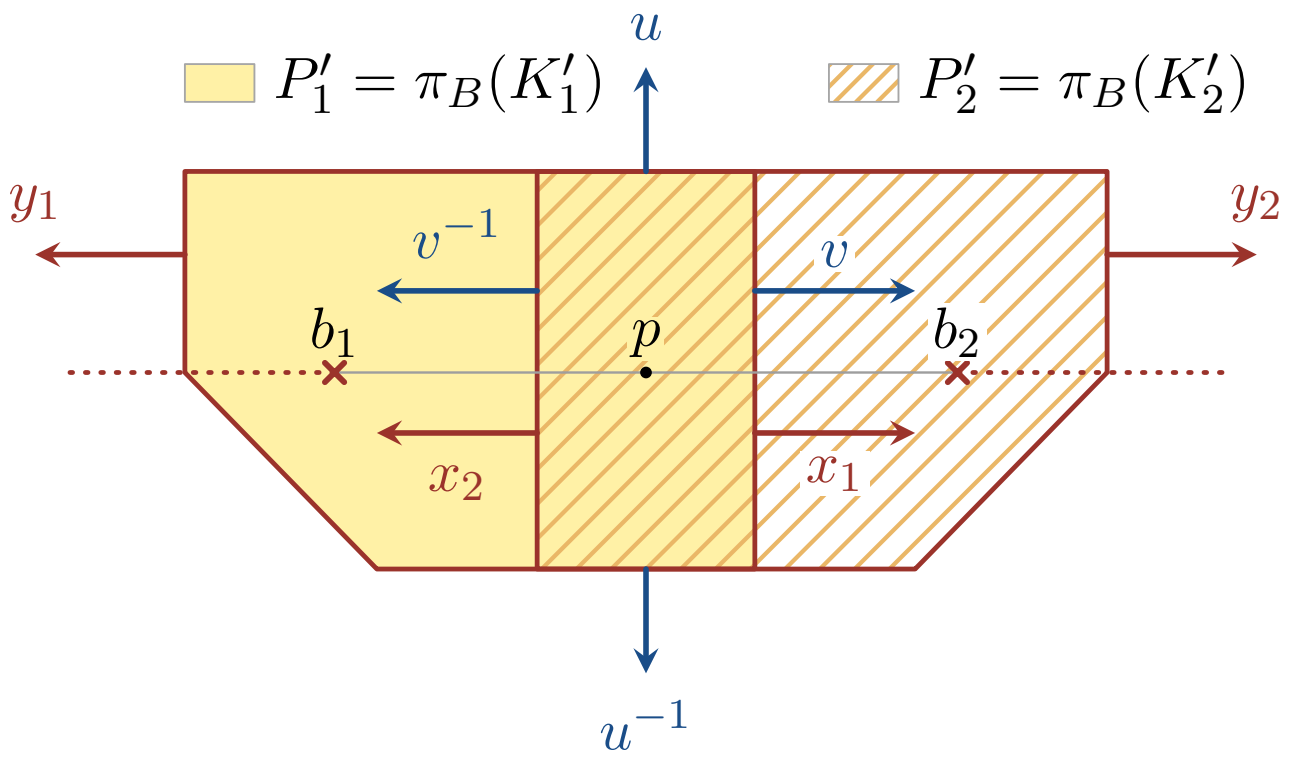

The proof of \cite[Theorem~1.7]{Groman-Varolgunes_closed} gives $x_i y_i=1+u$ and identifies the restrictions of $x_1$ and $x_2$ to the rectangle with $v$ and $v^{-1}$, respectively. The coefficient comparison in \cite[(44) and Corollary~8.6]{Groman-Varolgunes_closed} gives the factor $1+u$ over $\K$, since $u$ is the same Seidel element in both charts. The restrictions of $y_1$ and $y_2$ follow by dividing $1+u$ by these units.

To recover the ordinary Viterbo map, consider the commutative diagram
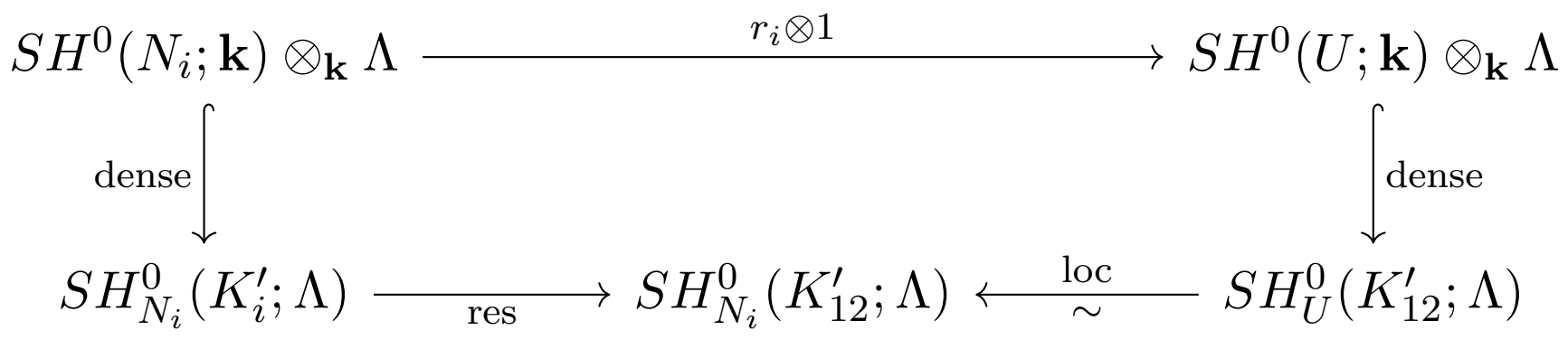
\[
\begin{tikzcd}[column sep=large,row sep=large]
 SH^0(N_i;\K)\otimes_{\K}\Lambda
   \arrow[rr,"r_i\otimes 1"] \arrow[d,hook,"\mathrm{dense}"']
 && SH^0(U;\K)\otimes_{\K}\Lambda \arrow[d,hook,"\mathrm{dense}"] \\
 SH^0_{N_i}(K_i';\Lambda) \arrow[r,"\mathrm{res}"']
 & SH^0_{N_i}(K_{12}';\Lambda)
 & SH^0_U(K_{12}';\Lambda) \arrow[l,"\mathrm{loc}"',"\sim"]
\end{tikzcd}
\]
The lower left arrow restricts the support. The locality isomorphism for $U\hookrightarrow N_i$ keeps the support fixed \cite[Theorem~6.3 and Proposition~6.7]{Groman-Varolgunes_closed}. The vertical maps are given on orbit representatives by the action rescaling in \textup{(3)}, which commutes with continuation \cite[(22) and Lemma~4.22]{Groman-Varolgunes_closed}.
The left vertical map sends $\widetilde x_i,\widetilde y_i,\widetilde u^{\pm1}$, tensored with $1$, to $x_i,y_i,u^{\pm1}$. These classes topologically generate the supported algebra of $K_i'$ \cite[proof of Proposition~3.15]{Groman-Varolgunes_closed}. On the right, $\widetilde u,\widetilde v$ map to the winding monomials $u,v$ of the rectangle. Since both vertical maps are injective, the product and restrictions computed in the bottom row give the identities over $\K$
\[
\begin{aligned}
 \widetilde x_i\widetilde y_i &= 1+\widetilde u, & r_i(\widetilde u)&=\widetilde u,\\
 r_1(\widetilde x_1)&=\widetilde v, & r_1(\widetilde y_1)&=(1+\widetilde u)\widetilde v^{-1},\\
 r_2(\widetilde x_2)&=\widetilde v^{-1}, & r_2(\widetilde y_2)&=(1+\widetilde u)\widetilde v.
\end{aligned}
\]

For the action filtration on $SH^0(N_i;\K)$, the leading terms of $\widetilde x_i,\widetilde y_i,\widetilde u^{\pm1}$ generate the associated graded algebra.
Induction on the filtration degree therefore shows that these classes generate $SH^0(N_i;\K)$ (cf.~\cite[proof of Proposition~5.30]{Pomerleano_intrinsic}). The resulting surjection $R_i\to SH^0(N_i;\K)$ is injective as well, since its composite with $r_i$ is the localization $R_i\hookrightarrow R_i[x_i^{-1}]$ in \eqref{eq:two-chart-ring-maps}.

Finally, the closed--open maps for the homological sections $L_i$ and $L_{12}$ identify $SH^0(N_i)$ and $SH^0(U)$ with $HW^0(L_i,L_i)$ and $HW^0(L_{12},L_{12})$, respectively. By naturality under Viterbo restriction \cite[Section~6.14 and Theorem~9.8]{Ritter_TQFT}, these isomorphisms carry $r_i$ to the required map on wrapped Floer cohomology. Under the resulting identification with $R$, the integral winding classes $\widetilde u,\widetilde v$ correspond to the variables $u,v$ and to the basis $s,t$ for the cotangent fiber.

For \textup{(iii)}, take the quadratic Hamiltonian of the product flat metric on $T^2$.
Write $q$ for the base point of $L_{12}$ and $C=\{\theta_1=c\}$ for the circle whose conormal is $S_{12}$.
The chords from $L_{12}$ to $S_{12}$ are the geodesics from $q$ to $C$ that meet $C$ orthogonally.
From a fixed lift of $q$ to $\mathbb R^2$ there is exactly one perpendicular segment to each lift of $C$.
This gives one chord $\gamma_k$ in each relative path class, indexed by $k\in\mathbb Z$.
The energy Hessian on vector fields along such a segment with $V(0)=0$ and $V(1)$ tangent to the lifted line is $\int_0^1|\dot V|^2\,dt$. It has zero kernel and index zero, so the chords are nondegenerate and have the same degree.
Their differential vanishes. Choose a generator of each integral orientation line and denote its class again by $\gamma_k$.

The right action of the group ring respects concatenation of path classes.
The stabilizer of each class is the image of $\pi_1(C)$ in $\pi_1(T^2)$, namely $\langle s\rangle$, and $t$ shifts the classes by one step.
Both act invertibly over $\mathbb Z$. Thus $u$ acts on each $\mathbb Z\gamma_k$ by a sign, and $v$ carries $\gamma_k$ to a generator of the adjacent summand.
Since $u$ commutes with $v$, the sign is a single $\varepsilon\in\{1,-1\}$ for all $k$.
The elements $\gamma_0 v^m$, $m\in\mathbb Z$, form an integral basis. After extension of scalars, $1\mapsto\gamma_0$ therefore identifies $R/(u-\varepsilon)$ with the module in its unique nonzero degree.
\end{proof}
\begin{rem}[Restriction maps as open immersions]\label{rem:restriction-open-immersion}
In Proposition~\ref{prop:two-node-local-input}\textup{(ii)}, the restriction maps between the endomorphism algebras are localizations of commutative rings.
This is part of the wall-crossing formula, but it also reflects a general property of Viterbo restriction.
The localization theorem for Viterbo restriction, due to Sylvan and to Ganatra--Pardon--Shende, and Pomerleano's generation by a homological section together imply that the restriction maps between the endomorphism rings of such sections induce open immersions of affine schemes.
Let $W$ be a complete Weinstein manifold of finite type equipped with a grading structure, and let $W'$ be the completion of a Weinstein subdomain of $W$ whose complementary cobordism is Weinstein, with the induced grading structure.
Viterbo restriction from $\mathcal W(W)$ to $\mathcal W(W')$ is then a localization, the quotient by the cocores of the critical handles of the cobordism, which we assume to be properly embedded \cite[Proposition~11.2]{GPS_sectorial}, \cite[Section~1.2]{Sylvan_Viterbo}.
Let $L$ be an object of $\mathcal W(W)$, and let $L'$ be an object of $\mathcal W(W')$ that represents its restriction.
Suppose that $L$ and $L'$ split-generate, and that $HW^*(L,L)$ and $HW^*(L',L')$ are commutative rings concentrated in degree zero; we denote these rings by $A$ and $A'$.
This is the case when $W$ and $W'$ are affine log Calabi--Yau varieties with smooth degree-zero symplectic cohomology rings and $L$ and $L'$ are homological sections in the sense of Pomerleano, that is, objects for which the closed--open map from $SH^0$ to their wrapped Floer cohomology is an isomorphism; such an object split-generates \cite[Corollary~5.19]{Pomerleano_intrinsic}.
By Lemma~\ref{lem:split-generator-modules} below, modules over the two wrapped categories are modules over the endomorphism algebras of $L$ and of $L'$, and these algebras are quasi-isomorphic to $A$ and to $A'$, because their cohomology is concentrated in degree zero; compare Subsection~\ref{subsec:degree-zero-reduction}.
Since Viterbo restriction carries $L$ to $L'$, the functor that it induces on modules corresponds to extension of scalars along the restriction map $\varphi\colon A\to A'$, and the cocores correspond to perfect complexes $\mathcal T_1,\ldots,\mathcal T_r$ over $A$.
Hence extension of scalars along $\varphi$ is the quotient of the derived category of $A$ by the localizing subcategory generated by $\mathcal T_1,\ldots,\mathcal T_r$; its right adjoint, restriction of scalars, is fully faithful, and its essential image consists of the complexes $N$ with $\mathbf R\operatorname{Hom}_A(\mathcal T_j,N)=0$ for every $j$ \cite[Proposition~4.6(ii)]{Drinfeld_quotients}.
Let $\Sigma\subseteq\operatorname{Spec}(A)$ be the union of the supports of the complexes $\mathcal T_j$, a closed subset.
If $f\in A$ vanishes on $\Sigma$, then $N=A[f^{-1}]$ is such a complex, so $\varphi$ becomes an isomorphism after $f$ is inverted; and $A'\otimes^{\mathbf L}_A\mathcal T_j=0$ for every $j$, so the image of $\operatorname{Spec}(A')$ in $\operatorname{Spec}(A)$ is disjoint from $\Sigma$.
Thus $\varphi$ identifies $\operatorname{Spec}(A')$ with the open subscheme of $\operatorname{Spec}(A)$ complementary to $\Sigma$.
In particular, $\varphi$ is flat, as the statements of Theorem~\ref{thm:c} on $t$-structures and hearts require.
It is the localization $A\to A[f^{-1}]$ at a single element exactly when $\Sigma$ is the zero locus of $f$; this is always the case when $A$ is a Noetherian unique factorization domain, because $\Sigma$ then has pure codimension one \cite[Tag~0BCV]{stacks-project} and prime ideals of height one are principal.

For the restriction maps of Proposition~\ref{prop:two-node-local-input}\textup{(ii)}, we have $W=M_{\mathrm{nod}}=K_i^c$, $W'=T^*T^2=K_{12}^c$, $L=L_i$, and $L'=L_{12}$, and the hypotheses on $L$ and $L'$ hold by \textup{(i)} and \textup{(ii)}.
To exhibit $K_{12}^c$ as the completion of a subdomain of the required kind, round the corners of $K_{12}$ inward and flow the rounded domain for a short negative time along $Z$.
The resulting domain $K'_{12}$ lies in $\operatorname{int}K_i$, and extending its Liouville collar identifies its completion with $K_{12}^c$.
The complementary cobordism $K_i\setminus\operatorname{int}K'_{12}$ is Weinstein, by the argument in the proof of Theorem~\ref{thm:two-node-descent}.
The only zero of $Z$ in the cobordism is the node, and the cocore of the node is its Lagrangian tail over the ray that points away from $p$, a properly embedded Lagrangian plane.
The ring $R_i$ is a Noetherian unique factorization domain, so the general property alone shows that $\varphi$ is a localization at a single element; by \textup{(ii)}, the set $\Sigma$ is the curve $V(x_i)$.
\end{rem}

\subsection{The mirror functor}\label{subsec:two-node-hms}

We now assemble the mirror functor from the local inputs.
The existence of an equivalence between the categories of perfect objects in the next proposition is known \cite{HK_logCY,Varolgunes_affine}, and Pascaleff constructs it by descent for a cover of the present kind \cite[Theorem~1.2]{Pascaleff_zariski}.
We give the construction by descent in full because the computation of Subsection~\ref{subsec:two-chart-calculation} uses the resulting description of the functor in terms of local Floer cohomology.
The reference section $L$ is used from the beginning: the three local equivalences are the functors $N\mapsto N(L_\nu)$ defined by its restrictions $L_\nu$, and they are glued by the identifications of these restrictions over $K_{12}^c$ that the global object $L$ provides.
Consequently, the structure sheaf of $X$ corresponds to $L$ by construction.

We work in the model of Subsection~\ref{subsec:wrapped-descent} for the cover $\{K_1,K_2\}$.
Let $\mathcal W_0$ and $\mathcal W_\nu$, for $\nu\in\{1,2,12\}$, be the partially wrapped Fukaya categories of $M\times\mathbb C_{\operatorname{Re}\geq0}$ defined there, whose stops are the skeleta of $M$ and of the three pieces.
They are not the wrapped Fukaya categories $\mathcal W(M)$ and $\mathcal W(K_\nu^c)$, but they have the same categories of modules, by \eqref{eq:stopped-models}.
The stop removal functors between them form a strictly commutative square of strict and strictly unital $A_\infty$-functors
\begin{equation}\label{eq:two-node-strict-square}
\begin{tikzcd}[column sep=large]
\mathcal W_0 \arrow[r, "r_1"] \arrow[d, "r_2"'] & \mathcal W_1 \arrow[d, "\rho_1"]\\
\mathcal W_2 \arrow[r, "\rho_2"'] & \mathcal W_{12},
\end{tikzcd}
\qquad
r_{12}:=\rho_1r_1=\rho_2r_2,
\end{equation}
and under the equivalences \eqref{eq:stopped-models} the diagram and the cone of Theorem~\ref{thm:two-node-descent} consist, by construction, of the functors induced by $\rho_1$, $\rho_2$ and by $r_1$, $r_2$, $r_{12}$.
A Lagrangian brane in $M$ or in $K_\nu^c$ defines an object of $\mathcal W(M)$ or of $\mathcal W(K_\nu^c)$, and we use the same symbol for an object of $\mathcal W_0$ or of $\mathcal W_\nu$ that represents its image under the embeddings of Subsection~\ref{subsec:wrapped-descent}.
For an object $T$ of $\mathcal W_0$, put $T_\nu=r_\nu(T)$.
By \eqref{eq:two-node-strict-square},
\begin{equation}\label{eq:two-node-strict-objects}
\rho_1(T_1)=\rho_2(T_2)=T_{12}
\end{equation}
as objects of $\mathcal W_{12}$.
When $T$ is a brane adapted to $K_\nu$, the object $T_\nu$ represents its completed restriction, by the description of Viterbo restriction on objects in Subsection~\ref{subsec:wrapped-descent}.
In particular, the objects $r_\nu(L)$ and $r_\nu(S)$ represent the Lagrangians $L_\nu$ and $S_\nu$ of Subsection~\ref{subsec:two-node-setup}, and from now on $L_\nu$ and $S_\nu$ denote these objects of $\mathcal W_\nu$.
For objects $T,T'$ of $\mathcal W_\nu$, we again write $HW^*(T,T')$ for the cohomology of the morphism complex from $T$ to $T'$; for objects that represent branes in $K_\nu^c$, it is their wrapped Floer cohomology in $K_\nu^c$, because the embedding of $\mathcal W(K_\nu^c)$ into $\mathcal W_\nu$ is fully faithful on cohomology.
Likewise, the object $L_\nu$ split-generates $\mathcal W_\nu$, by Proposition~\ref{prop:two-node-local-input}\textup{(i)} and \eqref{eq:stopped-models}.
Let
\[
A_\nu=\hom_{\mathcal W_\nu}(L_\nu,L_\nu)
\]
be the endomorphism $A_\infty$-algebras, and let $f_i\colon A_i\to A_{12}$ be the restriction of $\rho_i$ to these algebras, which is defined because $\rho_i(L_i)=L_{12}$.
The algebras $A_\nu$ and the homomorphisms $f_1,f_2$ form a strict diagram
\[
A_\bullet\colon\mathcal P_{\mathrm{fin}}^+(I)\longrightarrow\mathsf{Alg}_{A_\infty}.
\]
By Proposition~\ref{prop:two-node-local-input}, this diagram is cohomologically discrete, and $H^0(A_\bullet)$ is isomorphic to the diagram $R_\bullet\colon\nu\mapsto R_\nu$ of coordinate rings of the cover $\{U_1,U_2\}$ of $X$.

The passage from the categories $\mathcal W_\nu$ to modules over these algebras is the following standard fact.

\begin{lem}\label{lem:split-generator-modules}
Let $\mathcal A$ be a strictly unital $A_\infty$-category, let $L$ be an object that split-generates $\mathcal A$, and let $j\colon A\to\mathcal A$ be the inclusion of its endomorphism $A_\infty$-algebra $A=\hom_{\mathcal A}(L,L)$, regarded as a full subcategory.
Then restriction along $j$ is an equivalence
\[
N_{\mathrm{dg}}(j^*)\colon\operatorname{Mod}_\infty(\mathcal A)\xrightarrow{\;\simeq\;}\operatorname{Mod}_\infty(A),
\qquad
N\longmapsto N(L),
\]
which carries $\mathcal Y_L$ to the regular module $A$ and restricts to an equivalence $\operatorname{Perf}_\infty(\mathcal A)\simeq\operatorname{Perf}_\infty(A)$.
\end{lem}
\begin{proof}
The module $j^*\mathcal Y_L$ is the regular module by definition.
Let $j_!$ be the left adjoint of $N_{\mathrm{dg}}(j^*)$.
By the Yoneda lemma, $j_!A\simeq\mathcal Y_L$, and under this identification the unit $A\to j^*j_!A=A$ corresponds to the identity of $\mathcal Y_L$, so it is an equivalence.
Both $j_!$ and $N_{\mathrm{dg}}(j^*)$ are exact and preserve colimits, and the regular module generates $\operatorname{Mod}_\infty(A)$ under shifts and colimits.
Hence the unit is an equivalence on every object, and $j_!$ is fully faithful.
If $j^*N\simeq0$, then the mapping complex from $\mathcal Y_L$ to $N$ is acyclic.
Since $L$ split-generates, the same holds for every Yoneda module $\mathcal Y_X$, so $N(X)$ is acyclic for every $X$, and $N\simeq0$.
Thus $N_{\mathrm{dg}}(j^*)$ is conservative, and a conservative right adjoint of a fully faithful functor is an equivalence.
Finally, $j_!$ carries the thick subcategory generated by $A$, which is $\operatorname{Perf}_\infty(A)$, onto the thick subcategory generated by $\mathcal Y_L$, which is $\operatorname{Perf}_\infty(\mathcal A)$ because $L$ split-generates.
\end{proof}

\begin{prop}[The mirror functor]\label{prop:two-node-hms}
There is an equivalence of presentable stable $\infty$-categories
\[
\Phi\colon\operatorname{Mod}_\infty(\mathcal W(M))\xrightarrow{\;\simeq\;}\mathrm{QCoh}_\infty(X)
\]
with the following properties.
\begin{enumerate}[label=\textup{(\alph*)}]
\item It restricts to an equivalence $\operatorname{Perf}_\infty(\mathcal W(M))\simeq\mathrm{Perf}_\infty(X)$, and $\mathrm{Perf}_\infty(X)=\mathrm{Coh}_\infty(X)$ because $X$ is regular.
\item $\Phi(\mathcal Y_L)\simeq\mathcal O_X$.
\item Let $N$ be an object of $\operatorname{Mod}_\infty(\mathcal W(M))$, and let $N_\nu$ be its image under Viterbo restriction to $K_\nu^c$, for $\nu\in\{1,2,12\}$.
There are isomorphisms of quasi-coherent sheaves on $U_\nu$
\begin{equation}\label{eq:two-node-local-cohomology}
\mathcal H^q(\Phi(N))|_{U_\nu}\cong\widetilde{H^q(N_\nu(L_\nu))}
\qquad(q\in\mathbb Z),
\end{equation}
natural in $N$, where $H^q(N_\nu(L_\nu))$ is regarded as a module over $H^0(A_\nu)\cong R_\nu$.
If $N$ is the Yoneda module of an object $T$ of $\mathcal W(M)$, then $H^q(N_\nu(L_\nu))=HW^q(L_\nu,T_\nu)$, with the module structure given by the product in wrapped Floer cohomology.
\item Let $T$ be an object of $\mathcal W(M)$ such that $HW^*(L_i,T_i)$ is concentrated in degree zero for $i=1,2$.
Then $\Phi(\mathcal Y_T)$ is equivalent to the quasi-coherent sheaf whose module of sections over $U_\nu$ is $HW^0(L_\nu,T_\nu)$, for $\nu\in\{1,2,12\}$, and whose restriction maps from $U_i$ to $U_{12}$ are the maps
\[
HW^0(L_i,T_i)\longrightarrow HW^0(L_{12},T_{12})
\]
induced by Viterbo restriction.
\end{enumerate}
\end{prop}
\begin{proof}
We identify $\operatorname{Mod}_\infty(\mathcal W(M))$ with $\operatorname{Mod}_\infty(\mathcal W_0)$, and $\operatorname{Perf}_\infty(\mathcal W(M))$ with $\operatorname{Perf}_\infty(\mathcal W_0)$, by \eqref{eq:stopped-models}.
By Theorem~\ref{thm:two-node-descent}, the cone formed by the functors $(r_\nu)_!$ identifies $\operatorname{Mod}_\infty(\mathcal W(M))$ with the limit of the diagram
\begin{equation}\label{eq:two-node-wrapped-cospan}
\operatorname{Mod}_\infty(\mathcal W_1)\xrightarrow{\;(\rho_1)_!\;}\operatorname{Mod}_\infty(\mathcal W_{12})\xleftarrow{\;(\rho_2)_!\;}\operatorname{Mod}_\infty(\mathcal W_2),
\end{equation}
and $\operatorname{Perf}_\infty(\mathcal W(M))$ with the limit of its full subdiagram of perfect modules.

\emph{Step 1: endomorphism algebras.}
Let $j_\nu\colon A_\nu\to\mathcal W_\nu$ be the inclusions of the endomorphism algebras.
Since $\rho_i(L_i)=L_{12}$, we have $\rho_ij_i=j_{12}f_i$ as $A_\infty$-functors, and therefore
\[
j_i^*\rho_i^*=f_i^*j_{12}^*\qquad(i=1,2).
\]
Thus the functors $j_\nu^*$ form a strict natural transformation from the contravariant diagram of dg categories $\operatorname{Mod}_{A_\infty}(\mathcal W_\nu)$, with transitions $\rho_i^*$, to the contravariant diagram of the dg categories $\operatorname{Mod}_{A_\infty}(A_\nu)$, with transitions $f_i^*$.
By Proposition~\ref{prop:two-node-local-input}\textup{(i)} and Lemma~\ref{lem:split-generator-modules}, its components induce equivalences on dg nerves.
The transitions of the first diagram have the left adjoints $(\rho_i)_!$, and \eqref{eq:two-node-wrapped-cospan} is the left-adjoint diagram of its nerve, because a diagram of this shape is determined by its two transition functors.
Lemma~\ref{lem:comparison-left-adjoint-diagrams} therefore gives an equivalence between \eqref{eq:two-node-wrapped-cospan} and the diagram $\operatorname{Mod}_\infty(A_\bullet)$ of Subsection~\ref{subsec:degree-zero-reduction}, with components $N_{\mathrm{dg}}(j_\nu^*)$.
It restricts to an equivalence between the full subdiagrams of perfect modules.
Taking limits, we obtain
\begin{equation}\label{eq:two-node-step-one}
\operatorname{Mod}_\infty(\mathcal W(M))\simeq\mathcal M(A_\bullet),
\qquad
\operatorname{Perf}_\infty(\mathcal W(M))\simeq\mathcal P(A_\bullet).
\end{equation}

\emph{Step 2: Yoneda modules.}
Let $T$ be an object of $\mathcal W_0$.
We claim that the first equivalence in \eqref{eq:two-node-step-one} carries $\mathcal Y_T$ to the compatible family whose components are the $A_\infty$-modules
\begin{equation}\label{eq:two-node-yoneda-family}
E^T_\nu=\hom_{\mathcal W_\nu}(L_\nu,T_\nu)\qquad(\nu\in\{1,2,12\})
\end{equation}
over $A_\nu$, and whose edges, in the sense of Subsection~\ref{subsec:flat-module-hearts}, are the maps $E^T_i\to f_i^*E^T_{12}$ given by the functors $\rho_i$.
For $T=L$, the modules \eqref{eq:two-node-yoneda-family} are the regular modules $A_\nu$, and the edges are the homomorphisms $f_i$, regarded as maps of $A_i$-modules from $A_i$ to $f_i^*A_{12}$.

To prove the claim, add a vertex $0$ to the indexing poset, as an initial object.
By the construction in Subsection~\ref{subsec:wrapped-descent}, the cone and the diagram of Theorem~\ref{thm:two-node-descent} together form the left-adjoint diagram of the nerve of the strict contravariant diagram of the dg categories $\operatorname{Mod}_{A_\infty}(\mathcal W_\nu)$, for $\nu\in\{0,1,2,12\}$, whose transitions are the restriction functors along the functors in \eqref{eq:two-node-strict-square}.
We use the description of its classifying fibration in the proof of Lemma~\ref{lem:strict-mate}.
For a strict and strictly unital $A_\infty$-functor $\rho\colon\mathcal A\to\mathcal B$ and an object $Y$ of $\mathcal A$, the action of $\rho$ on morphism complexes is a closed morphism of modules $\mathcal Y_Y\to\rho^*\mathcal Y_{\rho Y}$ of degree zero, with no higher components, and these morphisms are compatible with the composition of such functors.
Hence the Yoneda modules of $T$ and of the objects $T_\nu$, with these morphisms as edges and with zero higher simplex coordinates, form a section of the fibration.
Its edges are coCartesian: under the natural Yoneda quasi-isomorphisms, the map \eqref{eq:mate-cocartesian-criterion} for the edge $\mathcal Y_Y\to\rho^*\mathcal Y_{\rho Y}$ and a module $Z$ corresponds to the identity of $Z(\rho Y)$; hence it is a quasi-isomorphism.
The functor from the fiber over the initial vertex to the limit over the remaining vertices sends an object to the restriction of a coCartesian section through it.
Thus the image of $\mathcal Y_T$ in the limit of \eqref{eq:two-node-wrapped-cospan} is the family of the modules $\mathcal Y_{T_\nu}$, with the edges given by $\rho_1$ and $\rho_2$.
The equivalence of Step~1 applies the dg functors $j_\nu^*$ to this family, which gives the claim.

\emph{Step 3: reduction to sheaves.}
Let $\kappa\colon\Delta_I\to\mathcal P_{\mathrm{fin}}^+(I)$ be the functor of Lemma~\ref{lem:cech-indexing-comparison}.
The composite $A_\bullet\circ\kappa$ is a strict cohomologically discrete diagram indexed by $\Delta_I$, and $H^0(A_\bullet\circ\kappa)\cong R_\bullet\circ\kappa$ is the restriction diagram of the cover $\{U_1,U_2\}$ in Remark~\ref{rem:cech-indexing}.
By Remark~\ref{rem:index-base-change}, the diagram $\operatorname{Mod}_\infty(A_\bullet\circ\kappa)$ is equivalent to $\operatorname{Mod}_\infty(A_\bullet)\circ N(\kappa)$.
Since $\kappa$ is initial, Lemma~\ref{lem:cech-indexing-comparison} gives equivalences
\[
\mathcal M(A_\bullet)\simeq\mathcal M(A_\bullet\circ\kappa),
\qquad
\mathcal P(A_\bullet)\simeq\mathcal P(A_\bullet\circ\kappa),
\]
given by the pullback of compatible families along $\kappa$.
All finite intersections of the cover $\{U_1,U_2\}$ are affine.
Corollaries~\ref{cor:geometric-module-reduction} and~\ref{cor:perf-descent-commutative}, which combine Theorem~\ref{thm:ordinary-reduction} with Theorem~\ref{thm:qcoh-local-model} and Corollary~\ref{cor:perf-descent}, therefore give equivalences
\[
\mathcal M(A_\bullet\circ\kappa)\simeq\mathrm{QCoh}_\infty(X),
\qquad
\mathcal P(A_\bullet\circ\kappa)\simeq\mathrm{Perf}_\infty(X).
\]
Composing them with \eqref{eq:two-node-step-one}, we obtain the equivalence $\Phi$, and it restricts to an equivalence $\operatorname{Perf}_\infty(\mathcal W(M))\simeq\mathrm{Perf}_\infty(X)$.
This proves \textup{(a)}.

\emph{Step 4: the local description.}
Each equivalence used above is induced by an equivalence of diagrams, and is therefore compatible with evaluation at the vertices.
Under Theorem~\ref{thm:two-node-descent}, evaluation at $\nu$ is Viterbo restriction to $K_\nu^c$, and the component at $\nu$ of the equivalence of Step~1 is $N\mapsto N(L_\nu)$.
The equivalence of Theorem~\ref{thm:ordinary-reduction} preserves the cohomology of the components, as modules over $R_\nu$, by \eqref{eq:ordinary-reduction-cohomology}.
By \eqref{eq:qcoh-affine-descent-cone}, evaluation at $\nu$ corresponds on $\mathrm{QCoh}_\infty(X)$ to restriction to $U_\nu$ followed by a quasi-inverse of $\Theta_{R_\nu}$, whose effect on cohomology is given by \eqref{eq:affine-sheafification-cohomology}.
This gives the isomorphisms \eqref{eq:two-node-local-cohomology}.
For the Yoneda module of an object $T$ of $\mathcal W_0$, the module $N_\nu$ is the Yoneda module of $T_\nu$, and its value at $L_\nu$ is the complex \eqref{eq:two-node-yoneda-family}, on which $A_\nu$ acts by composition.
This proves \textup{(c)}.

Under the hypothesis of \textup{(d)}, the cohomology of $E^T_{12}$ is also concentrated in degree zero, by \eqref{eq:two-node-local-cohomology}.
Thus the compatible family of Step~2 is vertexwise discrete, and so is its pullback along $\kappa$.
By Corollary~\ref{cor:geometric-module-reduction}, its image in $\mathrm{QCoh}_\infty(X)$ is the quasi-coherent sheaf whose modules of sections over the open sets $U_\nu$ are the modules $H^0(E^T_\nu)=HW^0(L_\nu,T_\nu)$, and whose restriction maps are induced on $H^0$ by the edges, that is, by $\rho_1$ and $\rho_2$.
This proves \textup{(d)}.
For $T=L$, the modules of sections are the rings $H^0(A_\nu)\cong R_\nu$, and the restriction maps are the homomorphisms $H^0(f_i)$, which are the localization maps \eqref{eq:two-chart-ring-maps} by Proposition~\ref{prop:two-node-local-input}\textup{(ii)}.
These are the modules of sections and the restriction maps of the structure sheaf, which proves \textup{(b)}.
\end{proof}

\begin{rem}\label{rem:two-node-strictness}
The role of Theorem~\ref{thm:ordinary-reduction} in the proof is to pass from the cohomological information in Proposition~\ref{prop:two-node-local-input} to an equivalence of diagrams of categories.
The $A_\infty$-algebras $A_\nu$ are only quasi-isomorphic to the rings $R_\nu$, and nothing is assumed about the compatibility of such quasi-isomorphisms with the homomorphisms $f_i$: the theorem uses only the diagram of cohomology rings.
The same construction applies to a cover by more pieces for which Conjecture~\ref{conj:wrapped-descent} holds.
In the model of Subsection~\ref{subsec:wrapped-descent}, the endomorphism algebras of the restrictions of a reference object form a strict diagram of $A_\infty$-algebras indexed by the nonempty subsets of the index set, and no rectification is needed.
\end{rem}

\subsection{The image of the Lagrangian sphere}\label{subsec:two-chart-calculation}

We now compute the image $\Phi(S)=\Phi(\mathcal Y_S)$ of the Lagrangian sphere under the functor of Proposition~\ref{prop:two-node-hms}.
By Proposition~\ref{prop:two-node-local-input}\textup{(iii)}, the module $HW^*(L_{12},S_{12})$ is concentrated in a single degree.
We grade $S$ so that this degree is zero.

\begin{thm}[The mirror of the Lagrangian sphere]\label{thm:sphere-mirror}
With this grading,
\[
\Phi(S)\simeq i_*\mathcal O_E(-1).
\]
More precisely, for $i=1,2$, the graded $R_i$-module $HW^*(L_i,S_i)$ is concentrated in degree zero, where it is isomorphic to $R_i/(y_i)$, and these two modules have generators $a_1$ and $a_2$ whose images $b_1$ and $b_2$ in $HW^0(L_{12},S_{12})$ under Viterbo restriction satisfy $b_2=v^{-1}b_1$.
\end{thm}

The second statement of the theorem implies the first.
Indeed, by Proposition~\ref{prop:two-node-hms}\textup{(d)}, the object $\Phi(S)$ is then the quasi-coherent sheaf glued from the modules $HW^0(L_\nu,S_\nu)$ along the maps induced by Viterbo restriction.
This sheaf is the push-forward of a line bundle on $E$ with the frames $a_1$ and $a_2$ over the two affine charts of $E$, and $b_2=v^{-1}b_1$ is the relation between the standard frames of $\mathcal O_E(-1)$.
Only the cohomology of the wrapped Floer complexes of the pairs $(L_\nu,S_\nu)$ and the maps induced on it by Viterbo restriction enter; no chain-level information about these complexes or about the algebras $A_\nu$ is needed.
We prove the second statement by a direct computation with the Reeb chords of the two tails, in Proposition~\ref{prop:sphere-direct}.
The classes of these chords form bases of the two local modules.
Up to sign, the generators $a_1$ and $a_2$ are the shortest chords, and their restrictions to $T^*T^2$ are the two shortest chords from the cotangent fiber $L_{12}$ to the conormal bundle $S_{12}$, which leave the base point in opposite directions and together form a loop that winds once around the torus (see Figure~\ref{fig:two-chords}).

\subsubsection*{The local modules by Reeb chords}
\begin{figure}[htbp]
\centering
\begin{tikzpicture}[scale=1.15,>=stealth]
  \draw (0,0) circle (1);
  \draw[->,thick] (-6:1) arc (-6:8:1);
  \draw[->,thick] (186:1) arc (186:172:1);
  \fill (0,-1) circle (1.6pt);
  \fill (0,1) circle (1.6pt);
  \node[below=3pt] at (0,-1) {$q$};
  \node[above=3pt] at (0,1) {$C$};
  \node[right=4pt] at (1,0) {$\gamma_0$};
  \node[left=4pt] at (-1,0) {$\gamma_{-1}$};
\end{tikzpicture}
\caption{The circle $\{\theta_2=0\}$ in the zero section of $T^*T^2$, on which $\theta_1$ increases counterclockwise. The lower point is the base point $q$ of the cotangent fiber $L_{12}$, and the upper point is the point in which this circle meets the circle $C$ whose conormal bundle is $S_{12}$. The two arcs represent the classes $\kappa_0$ and $\kappa_{-1}$ of the chords $\gamma_0$ and $\gamma_{-1}$, to which the generators of $HW^0(L_1,S_1)$ and of $HW^0(L_2,S_2)$ restrict. The first arc followed by the inverse of the second winds once around the circle.}\label{fig:two-chords}
\end{figure}
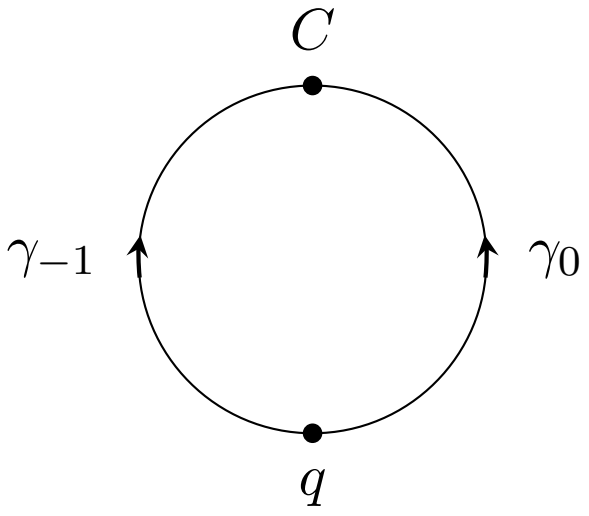

We now compute the modules $HW^*(L_i,S_i)$ and the maps induced on them by Viterbo restriction.
We first index the homotopy classes of paths from $L_\nu$ to $S_\nu$ in $K_\nu^c$, for $\nu\in\{1,2,12\}$.
For $\nu=12$, the Lagrangians $L_{12}$ and $S_{12}$ retract to the base point $q$ of the cotangent fiber and to the circle $C=\{\theta_1=c\}$ in the zero section $T^2$, respectively.
The circle $\{\theta_2=0\}$ in $T^2$ passes through $q$ and meets $C$ in one point, which is different from $q$.
Let $\kappa_0$ be the class of the arc of this circle from $q$ to this point along which $\theta_1$ increases, and, for $k\in\mathbb Z$, let $\kappa_k$ be the class of the path that first winds $k$ times around this circle in the direction of increasing $\theta_1$ and then follows this arc; for negative $k$, this means $|k|$ times in the opposite direction.
Thus $\kappa_{-1}$ is the class of the complementary arc, along which $\theta_1$ decreases; see Figure~\ref{fig:two-chords}.
Every path from $L_{12}$ to $S_{12}$ belongs to exactly one of the classes $\kappa_k$, and we index the chords in the proof of Proposition~\ref{prop:two-node-local-input}\textup{(iii)} so that $\gamma_k$ belongs to $\kappa_k$.
Every class contains paths that lie in $K_{12}$, and a path in $K_{12}$ from $L$ to $S$ is also a path in $K_i^c$ from $L_i$ to $S_i$.
This defines a bijection between the classes for $\nu=12$ and the classes for $\nu=i$.
Indeed, the former are permuted simply transitively by the quotient of $\pi_1(T^2)$ by the class of $C$, which is the class of the vanishing cycle; the latter are permuted simply transitively by $\pi_1(M_{\mathrm{nod}})$, because $L_i$ and $S_i$ are contractible; and the inclusion of a regular fiber identifies these two groups.
We use this bijection to denote the classes for $\nu=i$ by $\kappa_k$ as well.

We use three properties of wrapped Floer cohomology and of Viterbo restriction.
They are the counterparts for chords of properties of periodic orbits that enter the computation of relative symplectic cohomology in \cite{Groman-Varolgunes_closed}.

The first property is the compatibility with homotopy classes; compare \cite[Section~5 and Proposition~8.1]{Groman-Varolgunes_closed}.
A Floer strip gives a homotopy between the chords at its two ends, so the wrapped Floer complex of $(L_\nu,S_\nu)$ is the direct sum of the subcomplexes spanned by the chords in a given class, and $HW^*(L_\nu,S_\nu)$ is the direct sum of the corresponding summands.
Viterbo restriction respects these decompositions: it maps the summand of $HW^*(L_i,S_i)$ of class $\kappa_k$ to the summand of $HW^*(L_{12},S_{12})$ of class $\kappa_k$.

The second property is the description of the generators.
Since $L_\nu$ and $S_\nu$ are disjoint, their wrapped Floer cohomology is computed by a complex that is spanned by the Reeb chords from $L_\nu$ to $S_\nu$ in the boundary of $K_\nu$, provided that these chords are nondegenerate.
For $\nu=i$ this boundary is $\pi_B^{-1}(\partial P_i)$, and for $\nu=12$ it is obtained from $\pi_B^{-1}(\partial(P_1\cap P_2))$ by smoothing the corners, which lie away from the fibers over $\sigma$.
This complex is defined over $\mathbb Z$, with one generator for each chord, which is determined up to sign; by the class of a chord that is a cocycle we mean the class of this generator, which is integral.

The third property concerns the Reeb chords in the common part of the boundaries of $K_i$ and of $K_{12}$.
Let $q_i$ be the point in which the boundary of $P_i$ meets $\sigma$.
It lies in the interior of $P_j$ for $j\neq i$, so the boundaries of $K_i$ and of $K_{12}$ coincide over a neighborhood of $q_i$, and a Reeb chord from $L_i$ to $S_i$ in the fiber over $q_i$ is also a Reeb chord from $L_{12}$ to $S_{12}$.
The property is that Viterbo restriction maps the class of such a chord to the class of the same chord, up to sign.
This is the counterpart for chords of \cite[Proposition~8.5]{Groman-Varolgunes_closed}, and its proof in \cite[Section~8.1]{Groman-Varolgunes_closed} applies, in a simpler form.

On adapted branes, Viterbo restriction agrees with the restriction functor of Abouzaid and Seidel, by the comparison in \cite[Section~2.6]{Sylvan_Viterbo} recalled in Subsection~\ref{subsec:wrapped-descent}, and on Floer cohomology this functor is the open-string version of Viterbo's restriction map \cite{Abouzaid-Seidel_viterbo}.
For symplectic cohomology, Viterbo's restriction maps are identified in \cite[Appendix~A.1]{Sun-Uljarevic-Varolgunes_bigfiber} with the restriction maps of symplectic cohomology with support, which are induced by continuation maps for monotone homotopies; compare \cite[Section~4.2]{Groman-Varolgunes_closed}.
The method of that appendix applies to the chords between adapted branes, because their primitives vanish near the boundaries of the pieces, so that the actions of the chords there are computed as for periodic orbits.
It describes Viterbo restriction by continuation maps for monotone homotopies from Hamiltonians that are small on $K_i$ and grow outside to Hamiltonians that are small on $K_{12}$ and grow outside, followed by the projection to the chords that lie in $K_{12}$ or near its boundary; the other chords of these Hamiltonians do not contribute, because their actions tend to infinity.
The two Hamiltonians can be chosen to coincide near the chord, and the homotopy to be constant there.
The endpoint actions agree, so the energy inequality for the monotone homotopy forces every continuation strip from this chord to itself to have zero geometric energy. The stationary strip therefore contributes \(\pm1\). Continuation preserves the relative path class \(\kappa_k\), and by part (i) this chord is the only generator in that class that survives the projection.
The constant solution then contributes $\pm1$ to the coefficient of the chord in its image, and it is the only solution from the chord to itself, because such a solution has zero energy.
In \cite{Groman-Varolgunes_closed}, the contributions of the other periodic orbits in the same homology class are excluded by an action maximization property.
Here there is nothing to exclude: by the second property and part~\textup{(i)} of the following proposition, the chord is the only generator in its class that survives the projection.

\begin{prop}[The local modules by Reeb chords]\label{prop:sphere-direct}
\leavevmode
\begin{enumerate}[label=\textup{(\roman*)}]
\item There is exactly one Reeb chord from $L_1$ to $S_1$ in each class $\kappa_k$ with $k\geq0$, and there is none in the other classes; these chords lie in the fiber over $q_1$.
There is exactly one Reeb chord from $L_2$ to $S_2$ in each class $\kappa_k$ with $k\leq-1$, and there is none in the other classes; these chords lie in the fiber over $q_2$.
The Reeb chords from $L_{12}$ to $S_{12}$ are the chords of these two families.
\item For $i=1,2$, the Reeb chords from $L_i$ to $S_i$ are cocycles, and their classes form a basis of $HW^*(L_i,S_i)$.
Viterbo restriction maps the class of the chord in $\kappa_k$ to $\pm\gamma_k$.
In particular, it is injective on $HW^*(L_i,S_i)$, and $HW^*(L_i,S_i)$ is concentrated in degree zero.
\item The sign $\varepsilon$ of Proposition~\ref{prop:two-node-local-input}\textup{(iii)} is $-1$.
For $i=1,2$, the $R_i$-module $HW^0(L_i,S_i)$ is isomorphic to $R_i/(y_i)$, and it is generated by the class $a_i$ of the shortest Reeb chord from $L_i$ to $S_i$.
\item Viterbo restriction maps $a_1$ to $b_1=\pm\gamma_0$ and $a_2$ to $b_2=\pm\gamma_{-1}$, and $b_2=\lambda v^{-1}b_1$ for a sign $\lambda\in\{1,-1\}$.
\end{enumerate}
\end{prop}

\begin{proof}
On $\pi_B^{-1}(\partial P_i)$ the Liouville form is $p_1\,d\theta_1+p_2\,d\theta_2$, so the Reeb flow preserves every fiber of $\pi_B$ and translates it in the direction of the outward conormal of $\partial P_i$ at the corresponding point.
The boundary of $P_1$ meets $\sigma$ only in the point $q_1$, which lies to the right of $p$, and the outward conormal at $q_1$ has a positive first component, because $P_1$ is strictly star-shaped with respect to $p$.
In the fiber over $q_1$, $L$ is the point $\theta_1=\theta_2=0$ and $S$ is the circle $\{\theta_1=c\}$, and $S$ does not meet the boundary of $K_1$ in any other fiber.
Hence the Reeb chords from $L_1$ to $S_1$ are the segments in this fiber that start at the point $\theta_1=\theta_2=0$, follow the direction of the conormal, and end on the circle $\{\theta_1=c\}$.
The coordinate $\theta_1$ increases along them, so there is exactly one of them in each class $\kappa_k$ with $k\geq0$, and the shortest one belongs to $\kappa_0$.
The boundary of $P_2$ meets $\sigma$ only in the point $q_2$, which lies to the left of $p$, and the outward conormal at $q_2$ has a negative first component.
The same argument, with $\theta_1$ decreasing, gives exactly one Reeb chord from $L_2$ to $S_2$ in each class $\kappa_k$ with $k\leq-1$, and the shortest one belongs to $\kappa_{-1}$.
Finally, the boundary of $P_1\cap P_2$ meets $\sigma$ in the points $q_1$ and $q_2$, near which it coincides with the boundaries of $P_1$ and of $P_2$, respectively.
All these chords are nondegenerate: the Reeb flow preserves the fibers of $\pi_B$, the Legendrian curve in which $L$ meets each of the three boundaries is a section over the corresponding curve in the base, and the Legendrian circles in which $S$ meets them lie in fibers.
This proves \textup{(i)}.

By \textup{(i)} and the first two properties, the complex that computes $HW^*(L_\nu,S_\nu)$ has at most one generator in each class, for every $\nu$.
Its differential preserves the classes and raises the degree, so it vanishes, and the classes of the Reeb chords form a basis of $HW^*(L_\nu,S_\nu)$.
For $\nu=12$, the summand of class $\kappa_k$ of $HW^*(L_{12},S_{12})_{\mathbb Z}$ is the infinite cyclic group of the chord $\gamma_k$, by the proof of Proposition~\ref{prop:two-node-local-input}\textup{(iii)}, and the Reeb chord in $\kappa_k$ generates the same group, so its class is $\pm\gamma_k$.
By the third property, Viterbo restriction maps the class of the Reeb chord in $\kappa_k$ in $HW^*(L_i,S_i)$ to its class in $HW^*(L_{12},S_{12})$ up to sign, hence to $\pm\gamma_k$.
Thus it maps a basis to a linearly independent family, and it is injective.
It preserves the degree, and $HW^*(L_{12},S_{12})$ is concentrated in degree zero by the choice of the grading of $S$.
This proves \textup{(ii)}.

Viterbo restriction is compatible with the products in wrapped Floer cohomology.
By \textup{(ii)}, it therefore identifies $HW^0(L_1,S_1)$ with the span of the chords $\gamma_k$ with $k\geq0$, on which $R_1$ acts through the homomorphism $R_1\to R$ of \eqref{eq:two-chart-ring-maps}.
In particular, this span is preserved by the images of $x_1$ and of $y_1$.
By the proof of Proposition~\ref{prop:two-node-local-input}\textup{(iii)}, the element $u$ acts on $HW^0(L_{12},S_{12})$ by the sign $\varepsilon$, and $v$ maps $\gamma_k$ to $\pm\gamma_{k+1}$ for all $k$, or to $\pm\gamma_{k-1}$ for all $k$.
The image of $x_1$ is $v$, which preserves the span, so $v$ raises the index.
The image of $y_1$ is $(u+1)v^{-1}$, which maps $\gamma_0$ to $\pm(\varepsilon+1)\gamma_{-1}$.
This element lies in the span only if it vanishes, so $\varepsilon=-1$.
Consequently, $y_1$ annihilates $HW^0(L_1,S_1)$, and this module is free of rank one over $R_1/(y_1)=\K[x_1]$, generated by the class of the Reeb chord in $\kappa_0$, which is the shortest one.
For $i=2$, the image of $x_2$ is $v^{-1}$, which lowers the index, and the image of $y_2$ is $(u+1)v$, which acts by zero.
Hence the span of the chords $\gamma_k$ with $k\leq-1$ is free of rank one over $R_2/(y_2)=\K[x_2]$, generated by $\gamma_{-1}$.
This proves \textup{(iii)}.
The two families of chords are disjoint, and every chord $\gamma_k$ belongs to one of them.
Thus the images of $HW^0(L_1,S_1)$ and of $HW^0(L_2,S_2)$ are complementary subspaces of $HW^0(L_{12},S_{12})$; as we explain after the proof of Theorem~\ref{thm:sphere-mirror}, this reflects the disjointness of $L$ and $S$.

By \textup{(ii)}, we have $b_1=\pm\gamma_0$ and $b_2=\pm\gamma_{-1}$.
Since $v\gamma_{-1}=\pm\gamma_0$, it follows that $vb_2=\pm b_1$, which proves \textup{(iv)}.
\end{proof}

\begin{proof}[Proof of Theorem~\ref{thm:sphere-mirror}]
By Proposition~\ref{prop:sphere-direct}\textup{(ii)} and~\textup{(iii)}, the modules $HW^*(L_i,S_i)$ are concentrated in degree zero, where they are isomorphic to $R_i/(y_i)$ and generated by the classes $a_i$.
After $a_2$ is replaced by $-a_2$ if necessary, the relation in Proposition~\ref{prop:sphere-direct}\textup{(iv)} is the relation $b_2=v^{-1}b_1$.
This proves the second statement of the theorem.
By Proposition~\ref{prop:two-node-hms}\textup{(d)}, which applies to $T=S$, the object $\Phi(S)$ is equivalent to the quasi-coherent sheaf $\mathcal F$ whose module of sections over $U_\nu$ is $HW^0(L_\nu,S_\nu)$, for $\nu\in\{1,2,12\}$, and whose restriction maps from $U_i$ to $U_{12}$ are the maps induced by Viterbo restriction.
The annihilator of $\mathcal F|_{U_i}$ is the ideal $(y_i)$ of $E\cap U_i$, so $\mathcal F=i_*\mathcal G$ for a line bundle $\mathcal G$ on $E$ with the frames $a_1$ and $a_2$ over the two affine charts of $E$, and these frames are related by $a_2=v^{-1}a_1$ over the intersection of the charts.
The standard frames $(1,x_1)$ and $(x_2,1)$ of the tautological bundle $\mathcal O_E(-1)$ over these charts satisfy the same relation, $(x_2,1)=v^{-1}(1,x_1)$.
Therefore $\mathcal G$ is isomorphic to $\mathcal O_E(-1)$, and $\Phi(S)\simeq i_*\mathcal O_E(-1)$.
\end{proof}

In terms of the chords, Viterbo restriction identifies the underlying $\K$-vector spaces of the two local modules with the subspaces
\[
HW^0(L_1,S_1)=\bigoplus_{k\geq0}\K \gamma_k
\qquad\text{and}\qquad
HW^0(L_2,S_2)=\bigoplus_{k\leq-1}\K \gamma_k
\]
of $HW^0(L_{12},S_{12})=\bigoplus_{k\in\mathbb Z}\K \gamma_k$.
The first is $\K[v]\cdot \gamma_0$ and the second is $\K[v^{-1}]\cdot \gamma_{-1}$, inside $\K[v^{\pm1}]\cdot \gamma_0$, and $\gamma_{-1}=\pm v^{-1}\gamma_0$.
Every chord $\gamma_k$ comes from a Reeb chord of exactly one of the two tails: of $S_1$ if $k\geq0$, and of $S_2$ if $k\leq-1$.
These images are complementary $\K$-vector subspaces. Hence the \v{C}ech complex
\[
HW^0(L_1,S_1)\oplus HW^0(L_2,S_2)\longrightarrow HW^0(L_{12},S_{12})
\]
of the sheaf $\Phi(S)$ for the cover $\{U_1,U_2\}$, whose differential is the difference of the two restriction maps, is acyclic.
On the mirror side, this is the vanishing of the cohomology of $\mathcal O_E(-1)$.
On the symplectic side, it is the vanishing of $HW^*(L,S)$: since $\Phi$ is an equivalence and $\Phi(\mathcal Y_L)\simeq\mathcal O_X$ by Proposition~\ref{prop:two-node-hms}\textup{(b)}, the Yoneda lemma identifies the cohomology of the sheaf $\Phi(S)$, which this complex computes, with $HW^*(L,S)$.
The latter vanishes because the compact sphere $S$ is disjoint from $L$: the wrapping Hamiltonians can be chosen to vanish on a neighborhood of $S$, and then there are no chords from $L$ to $S$.

\begin{rem}[An explicit descent datum]\label{rem:sphere-descent-datum}
In the dg model of Theorem~\ref{thm:qcoh-local-model}, the object $\Phi(S)$ is represented by an explicit descent datum for the cover $\{U_1,U_2\}$.
For $i=1,2$, let $F_i$ be the complex of free $R_i$-modules
\[
F_i=\bigl[R_i\cdot\delta_i\longrightarrow R_i\cdot a_i\bigr],
\qquad
\delta_i\longmapsto y_ia_i,
\]
in degrees $-1$ and $0$, a resolution of $R_i/(y_i)$.
Since $y_1=(u+1)v^{-1}$ and $y_2=(u+1)v$ in $R$, the assignment
\[
g_{12}\colon F_1\otimes_{R_1}R\longrightarrow F_2\otimes_{R_2}R,
\qquad
a_1\longmapsto va_2,\quad\delta_1\longmapsto v^{-1}\delta_2,
\]
is an isomorphism of complexes.
Put $g_{21}=g_{12}^{-1}$, and let $g_{11}$ and $g_{22}$ be the identity maps.
For the object $F=(F_1,F_2)$ of $\mathcal H^0$, these four maps are the components of a closed morphism $g_1$ of degree zero in $\mathcal H^1$, from the image of $F$ under the first vertex functor to its image under the last vertex functor of \eqref{eq:boundary-functors}, and they satisfy the cocycle condition on the triple intersections.
The Maurer--Cartan equation \eqref{eq:ainf-tot-MC} for $g=(g_1,0,0,\ldots)$ reduces to this cocycle condition, so $(F,g)$ is an object of $\operatorname{Tot}(\mathcal H_{\mathrm{perf}}^\bullet)$.
The functor $\operatorname{Tot}(s^\bullet)$ of \eqref{eq:qcoh-totalization-comparison} sends it to a descent datum isomorphic to the restriction of the complex of line bundles
\[
\bigl[\pi^*\mathcal O_{\mathbb P^1}(1)\longrightarrow\pi^*\mathcal O_{\mathbb P^1}(-1)\bigr]
\]
on $X$, in degrees $-1$ and $0$, where $\pi\colon X\to\mathbb P^1$ is the projection and the differential is the tautological section of $\pi^*\mathcal O_{\mathbb P^1}(-2)$, which vanishes along $E$.
This complex is a resolution of $i_*\mathcal O_E(-1)$, so $(F,g)$ represents $\Phi(S)$.
On the symplectic side, the complexes $F_i$ correspond to the presentation of $S_i$ as the cone of the endomorphism $y_i\in HW^0(L_i,L_i)$ of $L_i$.
\end{rem}

\begin{rem}\label{rem:sphere-consequences}
Since $HW^*(L,S)$ vanishes, $S$ is a nonzero object orthogonal to $L$, and $L$ does not split-generate $\mathcal W(M)$, although each $L_\nu$ split-generates $\mathcal W(K_\nu^c)$.
On the mirror side, this reflects the fact that $X$ is not affine.
\end{rem}

\subsection{The Liouville form of the two-node manifold}\label{subsec:two-node-liouville}

We prove Lemma~\ref{lem:two-node-liouville}, in the notation of Subsection~\ref{subsec:two-node-setup}: $\omega$ is the symplectic form of $M$, the form $\lambda_0=p_1\,d\theta_1+p_2\,d\theta_2$ is a primitive of $\omega$ over the complement of the two nodal fibers, with Liouville vector field $Z_0$, and $D_0,D_1,D_2\subset B$ are small, pairwise disjoint closed disks centered at $p$, $b_1$, and $b_2$.
The construction has three steps.
We modify $\lambda_0$ near the nodal fibers so that it extends over them, we construct an exhausting function that increases along the flow of the Liouville vector field of the resulting form, and we perturb this form near the fiber $\pi_B^{-1}(p)$, along which its Liouville vector field vanishes.

\begin{proof}[Proof of Lemma~\ref{lem:two-node-liouville}]
We identify functions on $B$ with their pullbacks to $M$ and use the convention $dH=\omega(\,\cdot\,,X_H)$.
Thus, if $Z$ is the Liouville vector field of a primitive $\alpha$, then $ZH=\alpha(X_H)$.
Let $J$ be the Hamiltonian that factors through $B$ so that $X_J$ generates the global circle action with period $2\pi$ and vanishes along the monodromy invariant line. We call objects that are invariant under this circle action simply \emph{invariant}.
The relative de~Rham construction of \cite[Section~1.1]{Varolgunes_affine} and \cite[Section~6.1]{Groman-Varolgunes_closed} gives a primitive $\alpha$ of $\omega$ equal to $\lambda_0$ outside the inverse images of two smaller disks contained in the interiors of $D_1$ and $D_2$.
Averaging over the circle makes $\alpha$ invariant.
On each punctured nodal neighborhood $\pi_B^{-1}(D_i\setminus\{b_i\})$, the form $\alpha-\lambda_0$ is exact, since it is closed and vanishes on an outer collar onto which the punctured neighborhood retracts.

Fix a nodal value $b$, write $F=\pi_B^{-1}(b)$, and let $m$ be the node of $F$.
By the local normal form for a focus--focus singularity \cite[Section~3]{VuNgoc_focus}, there is a smooth function $H$ on a disk $D$ about $b$ such that $(H,J)$ is a coordinate system on $D$ centered at $b$.
There are Darboux coordinates $(Q,P)\in\mathbb R^2\times\mathbb R^2$ centered at $m$ in which $\omega=d(P\cdot dQ)$ and
\[
H\circ\pi_B=\tfrac12\bigl(|P|^2-|Q|^2\bigr),\qquad
J\circ\pi_B=\det(Q,P).
\]
Here the periodic Hamiltonian in the normal form can be taken to be our $J$, since both generate the primitive vanishing cycle with period $2\pi$ and vanish at $b$, so they agree up to sign.
A simultaneous reflection of $Q$ and $P$ changes the sign of the determinant.
The pullback $H\circ\pi_B$ is defined on $\pi_B^{-1}(D)$, and we will use its quadratic expression only in the Darboux chart near $m$.

Separating the two local branches of $F$ at $m$ gives a Lagrangian immersion $\nu\colon S^2\to M$ with image $F$.
Denote the two preimages of $m$ by $a_-$ and $a_+$.
Since $\nu^*\alpha$ is closed, we can write it as $du$.
We take $u$ invariant by averaging.
The image of an arc joining $a_-$ to $a_+$ is a loop generating $H_1(F;\mathbb Z)$, and its $\alpha$-integral is $u(a_+)-u(a_-)$.
This integral is the limit of the actions of cycles on nearby tori that meet the vanishing cycle once \cite[Remark~3.2 and Section~7, \emph{Exact version}]{VuNgoc_focus}.
Along the open segment from $p$ to $b$ we have $J=0$, so the integral of $\lambda_0$ on such a cycle is $\pm 1$ and the two values of $u$ differ by $1$.
Label the preimages so that $u(a_-)<u(a_+)$.

The complement of $m$ in $F$ is a cylinder foliated by the orbits of $X_J$.
Its quotient by the circle is the open interval between $a_-$ and $a_+$ in $S^2/S^1$.
The field $X_H$ induces a nowhere vanishing vector field on this interval, since $X_H$ and $X_J$ span the tangent spaces of the cylinder.
We choose the sign of $H$ so that this field points from $a_-$ to $a_+$.
The displayed normal form still holds after this choice, since the symplectic change $(Q,P)\mapsto(P,-Q)$ reverses the quadratic expression for $H$ and preserves $\det(Q,P)$.
By adding the differential of an invariant function supported near $m$, we may arrange that $\alpha=\lambda_{\mathrm{loc}}:=2P\cdot dQ+Q\cdot dP$ near $m$.
This changes the two endpoint values of $u$ by the same constant.
Since
\[
\lambda_{\mathrm{loc}}(X_H)=2|P|^2+|Q|^2,
\]
$u$ is strictly increasing near both ends of the oriented interval.
Since $u(a_-)<u(a_+)$, we may therefore replace $u$ by a function $\widetilde u$ with positive derivative throughout the interior that agrees with $u$ near both ends.
The difference $\widetilde u-u$ is supported in the embedded cylinder $F\setminus\{m\}$, so it extends to a smooth invariant function $\phi$ supported away from $m$ in the nodal neighborhood.
The primitive $\beta=\alpha+d\phi$ now satisfies $\beta(X_H)>0$ on $F\setminus\{m\}$.
By compactness of $F$ and the formula near $m$, the same inequality holds on a saturated neighborhood of $F$, except at $m$.

On the punctured neighborhood write $\beta-\lambda_0=dk$, with $k$ invariant.
On each regular torus $T$, the vector field $X_H$ is translation invariant, so $X_Hk$ has Haar average zero.
Hence, with $\mu_T$ the Haar measure,
\[
Z_0H=\lambda_0(X_H)=\int_T\beta(X_H)\,d\mu_T>0.
\]
Take a base cutoff $\chi$ equal to one near $b$ and supported in this neighborhood.
The primitive $\lambda_0+d(\chi k)$ extends as $\beta$ near $F$.
Its value on $X_H$ is $(1-\chi)Z_0H+\chi\beta(X_H)$, since $X_H\chi=0$.
Performing this construction at both nodes gives an invariant primitive $\lambda_3$ equal to $\lambda_0$ outside two disks contained in $D_1,D_2$.
Its Liouville vector field $Z_3$ satisfies $Z_3H_i>0$ over each disk away from its node, where $H_i$ denotes the corresponding choice of $H$.
Circle invariance and Cartan's formula give $d(\lambda_3(X_J))=dJ$.
The two functions agree at a node, so $Z_3J=\lambda_3(X_J)=J$ everywhere.

Choose a smooth function $\psi$ on $B$ equal to $\tfrac12p_1^2$ near $p$ and to $\tfrac12+H_i$ on the two disks.
Outside a large strictly star-shaped region, prescribe $\psi=e^{2s}$, where $s$ is the Euler flow time from its boundary.
We may arrange that $Z_0\psi>0$ on the horizontal axis away from $p,b_1,b_2$.
Indeed, the prescribed germs increase outwards along each half-axis.
At regular points near the nodal values this follows from $Z_0H_i>0$.
After shrinking the disks, we can interpolate monotonically between the prescribed values on each half-axis and extend the interpolation off the axis.
Put
\[
\Psi=\psi+AJ^2.
\]
For $A>0$ sufficiently large, $\Psi$ is exhausting and $d\Psi(Z_3)>0$ away from $\pi_B^{-1}(p)$ and the two nodes.
Indeed, $Z_3\Psi=Z_3\psi+2AJ^2$.
Positivity holds near the central fiber, on the nodal neighborhoods, and near infinity by construction.
On the remaining compact region, $Z_3=Z_0$ and the set where $Z_0\psi\leq0$ is disjoint from $J=0$.

Near the central fiber, $Z_3$ is the fiberwise Euler field and $\Psi$ is a positive definite quadratic form in the momenta.
Near each node, $Z_3=2P\partial_P-Q\partial_Q$ is the gradient of $H_i$ for the metric $g_{\mathrm{loc}}=\tfrac12|dP|^2+|dQ|^2$, and hence the gradient of $\Psi$ for $g_{\mathrm{loc}}+2A\,dJ\otimes dJ$.
Thus the nodes are Morse critical points of index two and the central torus is a Morse--Bott minimum.
Away from the critical set the strict inequality $d\Psi(Z_3)>0$ gives local metrics with $g(Z_3,\cdot)=d\Psi$, so a partition of unity gives such a metric globally.

Apply the standard cotangent bundle perturbation at the central torus \cite[Example~11.12(2)]{Cieliebak-Eliashberg_Stein}, with a sufficiently small Morse function on the torus and a cutoff supported in $\pi_B^{-1}(\operatorname{int}D_0)$.
This gives a primitive $\lambda=\lambda_3+d\zeta$ and an exhausting Morse Lyapunov function with finitely many critical points, with $\zeta$ supported in $\pi_B^{-1}(D_0)$.
The resulting Liouville field is complete because it lifts the Euler field outside a compact set.
Thus $(M,\lambda)$ is Weinstein of finite type and $\lambda=\lambda_0+d\zeta$ outside $\pi_B^{-1}(D_1\cup D_2)$, as claimed.
\end{proof}

\begin{rem}\label{rem:liouville-perturbation}
The last step of the proof can be replaced by a general result, which requires no explicit formula for the perturbation and can be useful in more complicated examples.
In \cite{Cieliebak_gradient}, a vector field $Z'$ is called gradient-like for a function $\Psi'$ if $d\Psi'=g(Z',\,\cdot\,)$ for a tensor field $g$ that is positive, in the sense that $g(v,v)>0$ for every nonzero tangent vector $v$, but not necessarily symmetric.
A Weinstein structure in the sense of that note consists of a symplectic form, a Liouville vector field, and an exhausting function for which this vector field is gradient-like; no condition is imposed on the critical points of the function.
By the partition of unity argument of the proof, $Z_3$ is the gradient of $\Psi$ with respect to a Riemannian metric on $M$, so $(\omega,Z_3,\Psi)$ is such a structure.
By \cite[Lemma~6]{Cieliebak_gradient}, for every compact neighborhood $N$ of the fiber $\pi_B^{-1}(p)$ with connected complement there are then a Morse function $\tilde\Psi$ on $M$ that agrees with $\Psi$ outside $N$ and a function $\zeta$ on $M$ with support in $N$, such that the Liouville vector field of $\lambda_3+d\zeta$ is gradient-like for $\tilde\Psi$ in the same sense.
This implies the usual gradient-like condition \cite[Lemma~2(a)]{Cieliebak_gradient}.
\end{rem}

\appendix
\section{Totalization of pseudo-cosimplicial \texorpdfstring{$A_\infty$}{A-infinity}-categories}\label{sec:pseudo-tot}

In this appendix, we prove Theorem~\ref{thm:d} by constructing the totalization of a pseudo-cosimplicial $A_\infty$-category and identifying its image after localization with the limit of the diagram.
We first specify how the composition isomorphisms of the diagram act on morphisms, and use them to construct a strict cosimplicial diagram.
We then define totalization from objects, gluing morphisms, and higher homotopies, and construct the strictification comparison between the two totalizations.
We prove that this functor is a quasi-equivalence, construct the evaluation cone using simplex diagrams, and establish the homotopy-limit property by dg rectification.
The last subsection identifies the full subcategories needed for descent; Appendix~\ref{section:holim} treats the dg case.

\subsection{Pseudo-cosimplicial diagrams and conventions}\label{subsec:tot_defs}

All $A_\infty$-categories in this appendix are uncurved, strictly unital, $\K$-linear, and small in the universes fixed in the introduction.
We begin with the sign conventions and the composition isomorphisms that identify a composite of transition functors with the transition functor assigned to the composite map in $\Delta$.
The compatibility of these isomorphisms with higher operations will allow us to identify morphism spaces whose source and target objects arise from different composites of transition functors.

We use Seidel's convention from \hyperref[subsec:conventions]{Conventions}, with $\|a\|=|a|-1$ and inputs ordered as $a_d,\ldots,a_1$.
For the suspension $s\colon V\to V[1]$, of degree $-1$, the corresponding degree-one bar coderivation is
\begin{equation}\label{eq:tot-suspension}
b_d(sa_d,\ldots,sa_1)
=(-1)^{1+\sum_{i=1}^d\|a_i\|}s\mu^d(a_d,\ldots,a_1),
\qquad b^2=0.
\end{equation}
Tensor products use the Koszul rule.
For an $A_\infty$-functor $F\colon C\to D$, the induced bar coalgebra map has components $f_d(sa_d,\ldots,sa_1)=sF^d(a_d,\ldots,a_1)$ and satisfies $b^Df=fb^C$.
We write $d_Ca=(-1)^{|a|}\mu_C^1(a)$ and $ba=(-1)^{|a|}\mu_C^2(b,a)$, as in \eqref{eq:seidel-dg-convention}; these are the ordinary differential and composition when $C$ is dg.

A strictly unital $A_\infty$-functor $F$ is \emph{strict} if $F^d=0$ for $d\geq2$.
Its linear component then preserves every operation $\mu^d$.
Every transition functor below is strict in this sense.
A strict cosimplicial diagram satisfies the additional requirement that its transition functors compose as equalities, as specified in the following definition.

\begin{defn}\label{defn:pseudo_cosimplicial}
A \emph{normalized pseudo-cosimplicial diagram} considered here consists of $A_\infty$-categories $C^n$, strict, strictly unital transition functors $\sigma_*\colon C^m\to C^n$ for maps $\sigma\colon[m]\to[n]$ in $\Delta$, and \emph{composition isomorphisms} for every composable pair $\sigma\colon[m]\to[n]$, $\tau\colon[n]\to[p]$:
\[
\Phi_{\tau,\sigma}\colon\tau_*\sigma_*\Longrightarrow(\tau\sigma)_*.
\]
Each component $c$ of a composition isomorphism is a closed degree-zero morphism with a two-sided inverse under $\mu^2$, and satisfies
\begin{equation}\label{eq:tot-comparison-vanishing}
\mu^d(a_d,\ldots,c,\ldots,a_1)=0\qquad(d\geq3)
\end{equation}
for all composable inputs.
The composition isomorphisms are natural on homogeneous morphisms: for $a\colon X\to Y$ in $C^m$,
\begin{equation}\label{eq:tot-comparison-naturality}
(\Phi_{\tau,\sigma})_Y\,\tau_*\sigma_*(a)
=(\tau\sigma)_*(a)\,(\Phi_{\tau,\sigma})_X.
\end{equation}
Here and below juxtaposition denotes the product $ba=(-1)^{|a|}\mu^2(b,a)$.
The normalization conditions are
\[
(\mathrm{id}_{[n]})_*=\mathrm{id},\qquad
\Phi_{\mathrm{id},\sigma}=\Phi_{\sigma,\mathrm{id}}=\mathrm{id}.
\]
For every composable triple $\rho,\sigma,\tau$, the composition isomorphisms satisfy the pentagon identity
\begin{equation}\label{eq:pentagon}
\Phi_{\tau\sigma,\rho}(\Phi_{\tau,\sigma}\rho_*)
=\Phi_{\tau,\sigma\rho}(\tau_*\Phi_{\sigma,\rho}).
\end{equation}
The diagram is a \emph{strict cosimplicial diagram} if all composition isomorphisms are identities.
\end{defn}

The composition isomorphisms $\Phi_{\tau,\sigma}$ are part of the given diagram.
We reserve the phrase \emph{strictification comparison} for the functor $\mathcal F$ between totalizations constructed in Definition~\ref{defn:comparison_functor}.

The cochains used in totalization have source and target objects obtained by different composites of transition functors.
The next lemma shows that identifying these objects by components of the composition isomorphisms preserves every $A_\infty$ operation.

\begin{lem}\label{lem:tot-comparison-transport}
Every morphism obtained from components of the composition isomorphisms and strict units by composition, inversion, and application of transition functors is a closed degree-zero isomorphism satisfying \eqref{eq:tot-comparison-vanishing}.
For composable morphisms $a_i\colon X_{i-1}\to X_i$ and isomorphisms $c_i\colon X_i\to Y_i$ obtained in this way, one has
\begin{equation}\label{eq:tot-transport-identity}
\mu^d(c_da_dc_{d-1}^{-1},\ldots,c_1a_1c_0^{-1})
=c_d\mu^d(a_d,\ldots,a_1)c_0^{-1}
\qquad(d\geq1).
\end{equation}
\end{lem}
\begin{proof}
Let $c$ be a closed degree-zero morphism satisfying \eqref{eq:tot-comparison-vanishing}.
The arity-three $A_\infty$ identity gives associativity for every triple containing $c$.
For $d\geq3$, the arity-$(d+1)$ identity gives the balancing identities
\[
\begin{aligned}
\mu^d(\ldots,ac,b,\ldots)&=\mu^d(\ldots,a,cb,\ldots),\\
\mu^d(ca_d,\ldots,a_1)&=c\mu^d(a_d,\ldots,a_1),\\
\mu^d(a_d,\ldots,a_1c)&=\mu^d(a_d,\ldots,a_1)c.
\end{aligned}
\]
The displayed identities carry no additional signs because $c$ has degree zero.
They show that composites of closed degree-zero morphisms satisfying \eqref{eq:tot-comparison-vanishing} again satisfy that condition.
Such products are closed by the Leibniz rule.

If $c$ has a two-sided inverse $u$, then $0=\mu^1(cu)=c\mu^1(u)$.
Multiplying by $u$ and using associativity with $c$ proves that $u$ is closed.
To check the vanishing condition for $u$, suppose first that an input $a$ occurs immediately to its left.
Since $a=(au)c$, balancing gives
\[
\mu^d(\ldots,a,u,\ldots)
=\mu^d(\ldots,au,cu,\ldots)=0.
\]
If $u$ is the leftmost input, the second balancing identity gives
\[
c\mu^d(u,a_{d-1},\ldots,a_1)=\mu^d(cu,a_{d-1},\ldots,a_1)=0,
\]
and cancellation proves the assertion.
Units satisfy the condition by strict unitality.

To treat images under transition functors, we use the pentagon identity~\eqref{eq:pentagon} in the form
\begin{equation}\label{eq:tot-comparison-images}
\tau_*(\Phi_{\sigma,\rho})
=\Phi_{\tau,\sigma\rho}^{-1}\Phi_{\tau\sigma,\rho}
  (\Phi_{\tau,\sigma}\rho_*).
\end{equation}
Thus the image of a component of a composition isomorphism under a transition functor is a composite of components of composition isomorphisms and their inverses.
Since the transition functors are strictly unital and preserve binary compositions and two-sided inverses, every morphism generated by the operations in the statement satisfies the same vanishing condition.

Finally, \eqref{eq:tot-transport-identity} follows from closedness and the Leibniz rule when $d=1$, from associativity with the $c_i$ when $d=2$, and from the balancing identities when $d\geq3$.
In particular, all products in that formula are independent of parentheses.
\end{proof}

\subsection{Strictification}\label{subsec:strictification}

The proof of the homotopy-limit property will use a strict cosimplicial diagram.
To construct one, we replace an object of $C^n$ by a triple recording an object $X\in C^m$ and a map $\sigma\colon[m]\to[n]$.
We use the morphism spaces and operations of the corresponding objects $\sigma_*X$ in $C^n$.
The composition isomorphisms of $C^\bullet$ then define transition functors on these triples that compose as equalities.

\begin{cons}[Strictification]\label{cons:strictification}
Let $C^\bullet$ be a normalized pseudo-cosimplicial diagram as in Definition~\ref{defn:pseudo_cosimplicial}.
An object of $St(C)^n$ is a triple $(m,\sigma,X)$ with $\sigma\colon[m]\to[n]$ and $X\in C^m$.
Set
\[
\Hom_{St(C)^n}((m,\sigma,X),(p,\tau,Y))
=\Hom_{C^n}(\sigma_*X,\tau_*Y),
\]
with every operation inherited from $C^n$.
For $\rho\colon[n]\to[q]$, define the object map and linear component of the transition functor $\rho_\#\colon St(C)^n\to St(C)^q$ by
\begin{align}
\rho_\#(m,\sigma,X)&=(m,\rho\sigma,X),\nonumber\\
\rho_\#(a)&=(\Phi_{\rho,\tau})_Y\,\rho_*(a)
                         (\Phi_{\rho,\sigma})_X^{-1},
\label{eq:strictification-action}
\end{align}
and set its higher Taylor components to zero.
The components of $\Phi_{\rho,\sigma}$ and $\Phi_{\rho,\tau}$ in the second line identify the source and target of $\rho_*(a)$ with the underlying objects of the triples in the first line.
\end{cons}

\begin{lem}\label{prop:strictification}
For the categories $St(C)^n$ of Construction~\ref{cons:strictification}, the transition maps $\rho_\#$ in \eqref{eq:strictification-action} make $St(C)^\bullet$ a strict cosimplicial diagram with strict, strictly unital transition functors.
The strict, strictly unital $A_\infty$-functors
\begin{equation}\label{eq:strictification-functors}
j_n\colon C^n\longrightarrow St(C)^n,
\qquad e_n\colon St(C)^n\longrightarrow C^n,
\end{equation}
given on objects by
\[
j_n(X)=(n,\mathrm{id},X),\qquad e_n(m,\sigma,X)=\sigma_*X,
\]
act identically on the corresponding morphism complexes.
They satisfy $e_nj_n=\mathrm{id}$ and $j_ne_n\cong\mathrm{id}$ by closed degree-zero natural isomorphisms.
The functors $j_n$, together with the isomorphisms $\sigma_\#j_m\Longrightarrow j_n\sigma_*$ in \eqref{eq:strictification-pseudonaturality}, form a pseudonatural equivalence of diagrams.
For each $\sigma\colon[m]\to[n]$ and $X\in C^m$, the component at $X$ is represented by the unit of $\sigma_*X$.
\end{lem}
\begin{proof}
Lemma~\ref{lem:tot-comparison-transport} shows that \eqref{eq:strictification-action} preserves every $A_\infty$ operation; it also preserves units.
For composable $\rho$ and $\lambda$, the object maps satisfy $\lambda_\#\rho_\#=(\lambda\rho)_\#$.
To prove the corresponding equality on morphisms, let $a\colon\sigma_*X\to\tau_*Y$.
At the target of $a$, the pentagon identity~\eqref{eq:pentagon} gives
\[
(\Phi_{\lambda,\rho\tau})_Y\,
\lambda_*\bigl((\Phi_{\rho,\tau})_Y\bigr)
=(\Phi_{\lambda\rho,\tau})_Y
 (\Phi_{\lambda,\rho})_{\tau_*Y},
\]
and gives the corresponding identity at the source.
Substituting these identities into $\lambda_\#\rho_\#(a)$ gives
\[
\begin{aligned}
\lambda_\#\rho_\#(a)
={}&(\Phi_{\lambda\rho,\tau})_Y
 (\Phi_{\lambda,\rho})_{\tau_*Y}\,\lambda_*\rho_*(a)\,
 (\Phi_{\lambda,\rho})_{\sigma_*X}^{-1}
 (\Phi_{\lambda\rho,\sigma})_X^{-1}\\
={}&(\Phi_{\lambda\rho,\tau})_Y
 (\lambda\rho)_*(a)(\Phi_{\lambda\rho,\sigma})_X^{-1}
=(\lambda\rho)_\#(a).
\end{aligned}
\]
The second equality uses the naturality of the composition isomorphism $\Phi_{\lambda,\rho}$, as stated in \eqref{eq:tot-comparison-naturality}.
The normalization conditions in Definition~\ref{defn:pseudo_cosimplicial} give $(\mathrm{id}_{[n]})_\#=\mathrm{id}_{St(C)^n}$.

The assertions about $j_n$ and $e_n$ follow from their definitions.
More explicitly, $(m,\sigma,X)$ and $j_ne_n(m,\sigma,X)$ have the same underlying object $\sigma_*X$ in $C^n$, so its unit gives the corresponding component of $j_ne_n\cong\mathrm{id}$.
Similarly, the unit of $\sigma_*X$ represents the component at $X$ of the pseudonaturality isomorphism
\begin{equation}\label{eq:strictification-pseudonaturality}
\sigma_\#j_m\Longrightarrow j_n\sigma_*
\end{equation}
between $(m,\sigma,X)$ and $(n,\mathrm{id},\sigma_*X)$.
For $\tau\colon[n]\to[p]$, applying $\tau_\#$ to this component represents $(\Phi_{\tau,\sigma})_X^{-1}$.
Compose it first with the unit component of $\tau_\#j_n\Longrightarrow j_p\tau_*$ at $\sigma_*X$, and then with $j_p((\Phi_{\tau,\sigma})_X)$.
The result is the unit representing the component of the pseudonaturality isomorphism $(\tau\sigma)_\#j_m\Longrightarrow j_p(\tau\sigma)_*$.
This proves compatibility of the pseudonaturality isomorphisms with composition in $\Delta$; the normalization conditions give compatibility with identity maps.
\end{proof}

\subsection{The totalization formulas}\label{subsec:tot_alg_ops}

We now define the objects, morphism spaces, and operations of the totalization.
Its cochains are morphisms between the images of objects under the first and last vertex functors.
A Maurer--Cartan element specifies the descent data attached to a base object in $C^0$.
By inserting these descent data into the cochain operations, we obtain the differential and higher compositions on morphisms between totalization objects.

Let $d^j\colon[n-1]\hookrightarrow[n]$ omit $j$, and let $\ell_n,r_n\colon[0]\to[n]$ select $0,n$, respectively.
Define
\begin{equation}\label{eq:boundary-functors}
L_n=(\ell_n)_*,\qquad R_n=(r_n)_*.
\end{equation}
We call $L_n$ and $R_n$ the \emph{first and last vertex functors}.
They are the transition functors assigned to $\ell_n$ and $r_n$ themselves.
For a strict cosimplicial diagram they equal $d^n_*\cdots d^1_*$ and $(d^0_*)^n$, respectively.
For a pseudo-cosimplicial diagram, the composition isomorphisms induce isomorphisms from these iterated coface functors to $L_n$ and $R_n$.

For $X,Y\in C^0$, put
\begin{equation}\label{defn:totalization_space}
\mathcal V^m(X,Y)=\prod_{n\geq0}\Hom_{C^n}^{m-n}(L_nX,R_nY),
\qquad
F^p\mathcal V=\{\alpha:\alpha_0=\cdots=\alpha_{p-1}=0\}.
\end{equation}
Here $p\geq0$, and $F^0\mathcal V=\mathcal V$.
We call the cosimplicial degree $n$ the \emph{length} of the component $\alpha_n$.
Thus a cochain of total degree $m$ has a length-$n$ component of internal degree $m-n$, and the length filtration is complete: $\mathcal V=\varprojlim_p\mathcal V/F^p$.

To transport a cochain component along an injection $\sigma\colon[p]\hookrightarrow[n]$, we apply $\sigma_*$ and identify its source and target by the composition isomorphisms.
For $a\colon L_pX\to R_pY$, this gives
\begin{equation}\label{eq:tot-interval-transport}
T_\sigma(a)=(\Phi_{\sigma,r_p})_Y\,\sigma_*(a)
                                  (\Phi_{\sigma,\ell_p})_X^{-1}.
\end{equation}
The morphism $T_\sigma(a)$ has source $(\sigma\ell_p)_*X$ and target $(\sigma r_p)_*Y$.
For $0\leq i\leq j\leq n$, write $\iota_{[i,j]}\colon[j-i]\hookrightarrow[n]$, $k\mapsto i+k$, for the inclusion of the consecutive interval from $i$ to $j$, including the case $i=j$.

For homogeneous cochains, define the sum over inner cofaces $\delta$ and the unary cochain operation $M_1$ by
\begin{align}
(\delta\alpha)_0&=0,&
(\delta\alpha)_n&=\sum_{j=1}^{n-1}(-1)^{n-j}T_{d^j}(\alpha_{n-1}),
\label{defn:inner_diff}\\
(M_1\alpha)_n&=(-1)^n\mu^1_{C^n}(\alpha_n)+(\delta\alpha)_n.
\label{eq:tot-unary}
\end{align}
Each inner coface $d^j$, with $1\leq j\leq n-1$, preserves the first and last vertices, so $\delta$ takes values in the required morphism spaces.
To define the higher cochain operations, we partition $[n]$ into consecutive intervals and apply an operation in $C^n$ to the transported inputs.
For $d\geq2$, take $X_0,\ldots,X_d\in C^0$ and homogeneous cochains $\alpha_i\in\mathcal V(X_{i-1},X_i)$.
Write $\alpha_{i,n_i}$ for the length-$n_i$ component of $\alpha_i$, put $N_i=n_1+\cdots+n_i$ and $N_0=0$, and set
\begin{equation}\label{eq:tot-all-arities}
\begin{split}
\bigl(M_d(\alpha_d,\ldots,\alpha_1)\bigr)_n
={}&\sum_{\substack{n_1+\cdots+n_d=n\\n_i\geq0}}
(-1)^{\sum_{j<i}n_i|\alpha_j|+\sum_{i=1}^d i n_i}\\[-2pt]
&\quad\cdot\mu^d_{C^n}\bigl(
T_{\iota_{[N_{d-1},N_d]}}(\alpha_{d,n_d}),\ldots,
T_{\iota_{[0,N_1]}}(\alpha_{1,n_1})\bigr).
\end{split}
\end{equation}
The transported inputs have matching source and target objects at the vertices $N_i$, so every operation $\mu^d_{C^n}$ in the sum has composable arguments.
The operation $M_d$ has degree $2-d$ and adds filtration degrees.
We refer to the operations $M_d$ as the \emph{untwisted cochain operations}; the operations on morphisms in the totalization will also depend on the descent data of their source and target objects.

\begin{defn}\label{def:tot}
An object of $\operatorname{Tot}(C^\bullet)$ is a pair $(X,x)$ with $X\in C^0$ and $x\in F^1\mathcal V^1(X,X)$ satisfying
\begin{equation}\label{eq:ainf-tot-MC}
\sum_{d\geq1}M_d(x,\ldots,x)=0,
\qquad [x_1]\text{ invertible in }H^0(C^1).
\end{equation}
We call $x$ the \emph{descent data} of $(X,x)$, and $x_n$ its length-$n$ descent component.
The graded morphism space from $(X,x)$ to $(Y,y)$ is $\mathcal V(X,Y)$.
For objects $(X_i,x^{(i)})$ and homogeneous morphisms $\alpha_i$ from $(X_{i-1},x^{(i-1)})$ to $(X_i,x^{(i)})$, define, for $k\geq1$,
\begin{equation}\label{eq:tot-insertion}
\begin{split}
\mu^k_{\operatorname{Tot}}(\alpha_k,\ldots,\alpha_1)
={}&\sum_{r_0,\ldots,r_k\geq0}
M_{k+|r|}\bigl((x^{(k)})^{\otimes r_k},\alpha_k,
(x^{(k-1)})^{\otimes r_{k-1}},\ldots,\alpha_1,
(x^{(0)})^{\otimes r_0}\bigr),\\
|r|={}&\sum_{j=0}^k r_j.
\end{split}
\end{equation}
The underlying morphism differential is $D\alpha=(-1)^{|\alpha|}\mu^1_{\operatorname{Tot}}(\alpha)$, which we call the \emph{twisted differential} to indicate its dependence on the two descent data $x$ and $y$.
The unit at $(X,x)$ is $(e_X,0,\ldots)$.
For a strict cosimplicial diagram, we also write $\operatorname{Tot}_{st}(C^\bullet)$.
\end{defn}

Since every descent cochain belongs to $F^1\mathcal V$, at length $n$ the Maurer--Cartan sum in \eqref{eq:ainf-tot-MC} has $d\leq n$, and the insertion sum in \eqref{eq:tot-insertion} has $|r|\leq n$.
For each resulting arity, there are finitely many decompositions of $n$ into nonnegative input lengths, so both sums are finite componentwise for arbitrary morphism complexes in the categories $C^n$.

The length-one and length-two Maurer--Cartan equations explain the role of the first descent components.
For a strict cosimplicial diagram, write $x_{i_0\cdots i_r}=(\iota_{i_0,\ldots,i_r})_*x_r$, where $\iota_{i_0,\ldots,i_r}\colon[r]\hookrightarrow[n]$ includes the indicated face.
Then
\[
\mu^1(x_{01})=0,\qquad
\mu^1(x_{012})=x_{02}-\mu^2(x_{12},x_{01}).
\]
Thus $x_1\colon L_1X\to R_1X$ is closed, and the second condition in \eqref{eq:ainf-tot-MC} requires it to represent an isomorphism in $H^0(C^1)$, while $x_2$ gives a homotopy between the composite along two edges and the morphism along the remaining edge.
At length three, the equation is
\begin{equation}\label{eq:tot-length-three}
\begin{split}
0={}&\mu^1(x_{0123})-x_{023}+x_{013}
+\mu^2(x_{23},x_{012})+\mu^2(x_{123},x_{01})\\
&+\mu^3(x_{23},x_{12},x_{01}).
\end{split}
\end{equation}
This equation expresses the compatibility of the length-two homotopies with the ternary operation $\mu^3_{C^3}$.
The totalization uses the coface maps and imposes no additional equations involving codegeneracy maps.
Subsection~\ref{subsec:ainfty-homotopy-limits} identifies these coface formulas with an ordinary end over the injective simplex maps.

The morphism spaces between the first and last vertex images of $j_0X$ in the strictified diagram are the same as the corresponding spaces for $X$ in the original diagram.
This identification defines the strictification comparison below.
We then verify the $A_\infty$ identities for the totalization operations and prove that this functor preserves them.

\begin{defn}\label{defn:comparison_functor}
For $St(C)^\bullet$ from Construction~\ref{cons:strictification}, the \emph{strictification comparison}
\[
\mathcal F\colon\operatorname{Tot}(C^\bullet)
\longrightarrow\operatorname{Tot}_{st}(St(C)^\bullet)
\]
is defined by
\begin{equation}\label{eq:totalization-comparison}
\mathcal F(X,x)=(j_0X,x),\qquad
\mathcal F^1(\alpha)_n=\alpha_n,\qquad \mathcal F^d=0\quad(d\geq2).
\end{equation}
The first and last vertex images of $j_0X$ in $St(C)^n$ are $(0,\ell_n,X)$ and $(0,r_n,X)$, whose underlying objects in $C^n$ are $L_nX$ and $R_nX$.
\end{defn}

\begin{prop}\label{prop:associativity}
The operations \eqref{eq:tot-insertion} make $\operatorname{Tot}(C^\bullet)$ a strictly unital $A_\infty$-category.
The functor $\mathcal F$ is a strict $A_\infty$-functor inducing isomorphisms on all morphism complexes.
\end{prop}
\begin{proof}
We first verify the $A_\infty$ identities for a strict cosimplicial diagram, using the bar construction underlying the $A_\infty$-functor operations in \cite[Proposition~3.8.3]{Arkhipov_Orsted_Ainf}.
We then identify the operations for a pseudo-cosimplicial diagram $C^\bullet$ with the corresponding operations for $St(C)^\bullet$ from Construction~\ref{cons:strictification}.

For the ordered simplex $[n]$, consider the graded cocategory of increasing strings $c_{i_0\cdots i_r}$, of degree $-r$, from $i_0$ to $i_r$.
Include the length-zero strings $c_i$, and define
\[
\partial c_{i_0\cdots i_r}
=\sum_{j=1}^{r-1}(-1)^{r-j}c_{i_0\cdots\widehat{i_j}\cdots i_r},
\qquad
\Delta c_{i_0\cdots i_r}
=\sum_{j=0}^r c_{i_j\cdots i_r}\otimes c_{i_0\cdots i_j}.
\]
The differential deletes only interior vertices and hence preserves endpoints; the coproduct cuts a string at each vertex.
Deleting two vertices in either order proves $\partial^2=0$, and making two cuts proves coassociativity.
For the identity
\[
\Delta\partial=(\partial\otimes1+1\otimes\partial)\Delta,
\]
fix a cut at $i_j$ and a deleted interior vertex $i_k$, with $k\ne j$.
If $k>j$, the differential on the left factor contributes $(-1)^{r-k}$.
If $k<j$, the differential on the right factor contributes $(-1)^{j-k}$ and the tensor differential contributes $(-1)^{r-j}$, again giving $(-1)^{r-k}$.
These are exactly the corresponding terms in $\Delta\partial$.

Evaluate a suspended cochain on a string by
\[
\varphi_\alpha(c_{i_0\cdots i_r})
=s(\iota_{i_0,\ldots,i_r})_*(\alpha_r).
\]
Its degree is $|\alpha|-1$.
The equalities between composites of transition functors make these evaluations compatible with face inclusions, and their values on the full strings recover the cochain components $\alpha_r$.
Writing $\Delta^{(d)}$ for the $d$-fold iterated coproduct, the convolution operations
\[
B_1\varphi=b_1\varphi-(-1)^{|\varphi|}\varphi\partial,
\qquad
B_d(\varphi_d,\ldots,\varphi_1)
=b_d(\varphi_d\otimes\cdots\otimes\varphi_1)\Delta^{(d)}
\quad(d\geq2)
\]
therefore restrict to these compatible cochains.
These convolution operations satisfy the bar identities.
Terms involving only the suspended operations $b_d$ in $C^n$ cancel by $b^2=0$; terms involving only the differential $\partial$ on increasing strings cancel by $\partial^2=0$; and the mixed terms cancel by the displayed compatibility between $\partial$ and $\Delta$.
Unsuspension gives \eqref{eq:tot-unary} and \eqref{eq:tot-all-arities}.
In the latter formula, the tensor evaluation and the change from internal to total degrees contribute the sign
\[
\sum_{j<i}n_i\|\alpha_j\|+\sum_i n_i
=\sum_{j<i}n_i|\alpha_j|+\sum_i i n_i\pmod2.
\]

We next insert the descent data.
In suspended notation, each $sx^{(i)}$ has degree zero.
Expand the bar identities after inserting arbitrary strings of these elements between the specified morphisms.
The bar identities for the convolution operations $B_d$ cancel all terms except those in which an inner operation contains only inserted descent cochains; the remaining terms vanish by the Maurer--Cartan equation~\eqref{eq:ainf-tot-MC}.
All expansions and regroupings are finite in each length because the descent cochains belong to $F^1\mathcal V$.
In \eqref{eq:tot-suspension}, the suspension sign depends on the sum of the reduced input degrees, which is unchanged by inserting descent cochains of degree one.
Unsuspension therefore gives \eqref{eq:tot-insertion} with the displayed coefficients.

The family $e=(e_X,0,\ldots)$ satisfies $M_1(e)=0$, $M_2(\alpha,e)=\alpha$, and $M_2(e,\alpha)=(-1)^{|\alpha|}\alpha$; every higher operation containing $e$ vanishes.
In $\mu^1_{\operatorname{Tot}}(e)$, the two additional terms are $M_2(x,e)+M_2(e,x)=x-x$.
In arity two, only the term without descent insertions survives when one input is $e$; in higher arities, every term containing $e$ vanishes by strict unitality in the categories $C^n$.
This proves strict unitality of the totalization.

Finally, on the first and last vertex images $(0,\ell_n,X)$ and $(0,r_n,Y)$, the strictified transition formula~\eqref{eq:strictification-action} is exactly the transport formula~\eqref{eq:tot-interval-transport}.
Thus the operations for $C^\bullet$ agree with the operations in $\operatorname{Tot}_{st}(St(C)^\bullet)$ on objects whose base object has the form $j_0X$.
They therefore satisfy the $A_\infty$ identities, and $\mathcal F$ preserves every operation while acting identically on all morphism complexes.
\end{proof}

\begin{thm}\label{thm:quasi_iso}
The functor $\mathcal F$ is a quasi-equivalence.
It induces an isomorphism on every morphism complex, and every object of $\operatorname{Tot}_{st}(St(C)^\bullet)$ is isomorphic to an object in its image by mutually inverse closed degree-zero morphisms, whose binary composites equal the units.
In the dg case, $\mathcal F$ is a dg equivalence.
\end{thm}
\begin{proof}
Proposition~\ref{prop:associativity} proves the assertion on morphism complexes.
To prove essential surjectivity in the stated stronger form, let $(Z,z)$ be an object of $\operatorname{Tot}_{st}(St(C)^\bullet)$ and put $X=e_0(Z)$.
Lemma~\ref{prop:strictification} gives an isomorphism $c\colon Z\to j_0X$ represented by the unit $e_X$.

In this proof, $L_n$ and $R_n$ denote the first and last vertex functors of the strictified diagram $St(C)^\bullet$.
If $Z=(m,\sigma,W)$ and $v\colon[0]\to[n]$ is any vertex map, then under the identifications of morphism spaces,
\[
v_\#(c)=(\Phi_{v,\sigma})_W^{-1}.
\]
Thus the image of $c$, and of its inverse, under every vertex functor satisfies \eqref{eq:tot-comparison-vanishing}.
In particular, Lemma~\ref{lem:tot-comparison-transport} applies to $L_n(c)$ and $R_n(c)$.
Transport the descent data by
\begin{equation}\label{eq:transport-descent}
x_n=R_n(c)\,z_n\,L_n(c)^{-1}.
\end{equation}
Equation~\eqref{eq:tot-transport-identity}, together with the strict composition law for the transition functors of $St(C)^\bullet$, shows that these components satisfy the Maurer--Cartan equation, and $[x_1]$ is invertible because $[z_1]$ is.
Proposition~\ref{prop:associativity} identifies the operations on these cochains with those for $C^\bullet$.
Hence the cochains $x_n$ define an object $(X,x)$ of $\operatorname{Tot}(C^\bullet)$, whose image under $\mathcal F$ has base object $j_0X$.

The family $(c,0,\ldots)$ gives a morphism from $(Z,z)$ to $\mathcal F(X,x)$.
Its length-zero differential is zero because $c$ is closed, and its length-$n$ differential for $n\geq1$ is
\[
x_nL_n(c)-R_n(c)z_n=0.
\]
All terms involving an operation of arity at least three vanish by condition~\eqref{eq:tot-comparison-vanishing} for the images of $c$ under vertex functors.
The same argument makes $(c^{-1},0,\ldots)$ closed.
Their binary composites are the units: the length-zero terms are $cc^{-1}$ and $c^{-1}c$, and every term with a descent insertion vanishes by that same condition.
Thus $(c,0,\ldots)$ and $(c^{-1},0,\ldots)$ are the required mutually inverse closed degree-zero morphisms.
\end{proof}

\begin{rem}[Dg specialization]\label{rem:tot-dg-specialization}
When the categories $C^n$ are dg, condition~\eqref{eq:tot-comparison-vanishing} is automatic and the untwisted cochain operations $M_d$ vanish for $d\geq3$.
Write $(d_{\mathrm{int}}\alpha)_n=d_{C^n}(\alpha_n)$, $\beta\circ\alpha=(-1)^{|\alpha|}M_2(\beta,\alpha)$, and $D\alpha=(-1)^{|\alpha|}\mu^1_{\operatorname{Tot}}(\alpha)$.
For an object $(X,x)$ and a morphism $\alpha\colon(X,x)\to(Y,y)$, the formulas become
\begin{align}
d_{\mathrm{int}}x+x\circ x-\delta x&=0,\label{eq:tot-MC}\\
D\alpha&=d_{\mathrm{int}}\alpha+y\circ\alpha
-(-1)^{|\alpha|}\alpha\circ x+(-1)^{|\alpha|}\delta\alpha,
\label{defn:twisted_diff}
\end{align}
and $\mu^k_{\operatorname{Tot}}=0$ for $k\geq3$.
For a strict cosimplicial diagram, the binary composition is
\begin{equation}\label{defn:total_composition}
(\beta\circ\alpha)_n
=\sum_{i=0}^n(-1)^{|\alpha|(n-i)}
(d^0_*)^i(\beta_{n-i})\circ(d^n_*\cdots d^{i+1}_*)(\alpha_i).
\end{equation}
These are the dg totalization formulas of \cite[Proposition~4.0.2, equations~(4.0.1)--(4.0.3)]{Arkhipov_Orsted_Ainf}.

For a pseudo-cosimplicial diagram, the composition isomorphisms identify the iterated coface functors with $L_n$ and $R_n$, independently of parenthesization by \eqref{eq:pentagon}.
By \eqref{eq:tot-transport-identity}, transport along these isomorphisms identifies the descent equations and morphism operations written using iterated cofaces with those written using the vertex functors $L_n$ and $R_n$.
\end{rem}

A \emph{strict map of pseudo-cosimplicial diagrams} $F^\bullet\colon C^\bullet\to D^\bullet$ consists of strict, strictly unital $A_\infty$-functors $F^n\colon C^n\to D^n$ that commute with every transition functor as equalities and preserve the composition isomorphisms.
Explicitly, for $\sigma\colon[m]\to[n]$, $\tau\colon[n]\to[p]$, and $X\in C^m$, these conditions are
\[
F^n\sigma_*^C=\sigma_*^D F^m,
\qquad
(F^p)^1\bigl((\Phi^C_{\tau,\sigma})_X\bigr)
=(\Phi^D_{\tau,\sigma})_{F^mX}.
\]
The induced strict $A_\infty$-functor on totalizations is given on objects and on the linear component by
\begin{equation}\label{eq:strict-map-totalization}
\begin{aligned}
\operatorname{Tot}(F^\bullet)(X,x)
&=\bigl(F^0X,((F^n)^1(x_n))_{n\geq1}\bigr),\\
\bigl(\operatorname{Tot}(F^\bullet)^1(\alpha)\bigr)_n
&=(F^n)^1(\alpha_n).
\end{aligned}
\end{equation}
Its higher Taylor components vanish.
Compatibility with the transition functors and composition isomorphisms makes these formulas commute with the transport maps~\eqref{eq:tot-interval-transport} and preserve every untwisted cochain operation $M_d$.
They therefore preserve the Maurer--Cartan equations and the operations obtained by descent insertion.
The class of the length-one descent component remains invertible in $H^0(D^1)$ because the induced functor $H^0(C^1)\to H^0(D^1)$ preserves isomorphisms.

If each $F^n$ induces isomorphisms on all morphism complexes, then so does $\operatorname{Tot}(F^\bullet)$, by \eqref{eq:strict-map-totalization}.

\subsection{The homotopy-limit property}\label{subsec:ainfty-homotopy-limits}

We first express the totalization of a strict cosimplicial diagram as an ordinary end and use its projections to construct a cone in $\mathsf{Cat}_{A_\infty,\K}$.
To prove that this is a limit cone, we compare it with the cone for a diagram of dg categories by lifting descent data along the quasi-equivalences supplied by dg rectification.

\subsubsection*{Simplex diagrams}

Let $\Delta_{\mathrm{inj}}\subset\Delta$ be the subcategory of injective maps.
For an $A_\infty$-category $C$, we define the $A_\infty$-category $C^{\Delta^n}$ of coherent diagrams on $\Delta^n$ as follows.
An object consists of vertex objects $X_0,\ldots,X_n$ and morphisms
\[
x_{i_0\cdots i_r}\in\Hom_C^{1-r}(X_{i_0},X_{i_r}),
\qquad 0\leq i_0<\cdots<i_r\leq n,\quad r\geq1,
\]
satisfying the Maurer--Cartan equation on every increasing string of vertices, with every edge class $[x_{ij}]$ invertible in $H^0(C)$.
For two such objects $X=(X_i,x)$ and $Y=(Y_i,y)$, set
\begin{equation}\label{eq:simplex-morphisms}
\Hom_{C^{\Delta^n}}^q(X,Y)
=\prod_{r=0}^n\ \prod_{0\leq i_0<\cdots<i_r\leq n}
\Hom_C^{q-r}(X_{i_0},Y_{i_r}).
\end{equation}
We define the Maurer--Cartan equations and morphism operations by applying \eqref{eq:tot-unary}, \eqref{eq:tot-all-arities}, and \eqref{eq:tot-insertion} to each string.
In these formulas, passage to a face selects the corresponding substring, and every $\mu^d$ is an operation in $C$.
In particular, the operator $\delta$ deletes interior vertices:
\[
(\delta\alpha)_{i_0\cdots i_r}
=\sum_{j=1}^{r-1}(-1)^{r-j}
\alpha_{i_0\cdots\widehat{i_j}\cdots i_r}.
\]
We apply the convolution and insertion argument in the proof of Proposition~\ref{prop:associativity} to these finite families to obtain the $A_\infty$ identities.
If $\K[n]$ denotes the $\K$-linearization of the ordered category $[n]$, then $C^{\Delta^n}$ identifies with the $A_\infty$-category of strictly unital $A_\infty$-functors $\K[n]\to C$ that send every edge to a morphism whose class is invertible in $H^0(C)$, with normalized premorphisms.
Under the functor convention following \eqref{eq:tot-suspension}, the components of such a functor $F$ are
\begin{equation}\label{eq:simplex-functor-components}
x_{i_0\cdots i_r}=F^r(a_r,\ldots,a_1),\qquad r\geq1,
\end{equation}
where $a_j\colon i_{j-1}\to i_j$ is the unique arrow.
Likewise, a normalized bar premorphism $t$ of degree $q-1$ corresponds to a degree-$q$ morphism with components $\alpha_{i_0\cdots i_r}=s^{-1}t_r(sa_r,\ldots,sa_1)$, including the vertex components at $r=0$.
Normalization means that every positive-arity premorphism component vanishes when an input is an identity morphism.

Restricting to faces gives strict $A_\infty$-functors $C^{\Delta^n}\to C^{\Delta^m}$ for injections $[m]\hookrightarrow[n]$.
These face-restriction functors make $C^{\Delta^\bullet}$ a semi-simplicial object, functorial in strict, strictly unital $A_\infty$-functors $C\to D$.
The constant-simplex functor
\[
c_n\colon C\longrightarrow C^{\Delta^n}
\]
repeats an object at every vertex, assigns its unit to every edge and zero to all longer strings, and sends a morphism to the same morphism at every vertex, with all positive-length components zero.
It is a strict $A_\infty$-functor: every nonzero descent insertion for a constant simplex is a unit, so strict unitality removes the higher insertion terms, and the two endpoint terms in the morphism differential cancel.

We first record how to detect isomorphisms in $H^0(C^{\Delta^n})$.

\begin{lem}\label{lem:simplex-equivalences}
A closed degree-zero morphism $a$ in $C^{\Delta^n}$ represents an isomorphism in $H^0(C^{\Delta^n})$ if and only if every vertex component $a_i$ represents an isomorphism in $H^0(C)$.
\end{lem}
\begin{proof}
Vertex evaluation proves necessity.
For sufficiency, write $a\colon X\to Y$ and filter the morphism complexes by string length.
The filtration is finite, its associated graded differential is the internal differential, and postcomposition by $a$ acts on the component of a string $i_0<\cdots<i_r$ by postcomposition with $a_{i_r}$.
This is a quasi-isomorphism because $[a_{i_r}]$ is invertible.
Hence postcomposition by $a$ gives a quasi-isomorphism from $\Hom(Z,X)$ to $\Hom(Z,Y)$ for every test object $Z$.
Taking $Z=Y$, surjectivity on $H^0$ gives a closed degree-zero morphism $b\colon Y\to X$ with $[a][b]=1_Y$.
Taking $Z=X$, injectivity on $H^0$ and the equality $[a]([b][a]-1_X)=0$ give $[b][a]=1_X$.
\end{proof}

\begin{lem}\label{lem:simplex-resolution}
The constant-simplex functors $c_n\colon C\to C^{\Delta^n}$ are quasi-equivalences.
\end{lem}
\begin{proof}
We first prove that $c_n$ is quasi-fully faithful.
Between objects in the image of $c_n$, strict unitality removes every term in the morphism differential involving an operation $\mu^d_C$ with $d\geq3$.
If $|\alpha|=q$ and $I=(i_0<\cdots<i_r)$, the differential is
\[
(D\alpha)_I=d\alpha_I+
(-1)^{q+r}\sum_{j=0}^r(-1)^j\alpha_{I\setminus i_j},
\]
where the sum is zero for $r=0$.
Evaluation at vertex zero is a left inverse to $c_n$ on these complexes.
Define a degree-minus-one map by
\begin{equation}\label{eq:simplex-contraction}
(H\alpha)_I=
\begin{cases}
(-1)^{q+r}\alpha_{0i_0\cdots i_r},&i_0>0,\\
0,&i_0=0.
\end{cases}
\end{equation}
The internal differential terms in $DH+HD$ cancel.
In the face terms, deleting a vertex of $I$ before or after prepending zero also cancels; the remaining terms give
\[
DH+HD=\mathrm{id}-c_n\operatorname{ev}_0.
\]
Thus $c_n$ induces a homotopy equivalence on each morphism complex.

For essential surjectivity, let $X=(X_i,x)$ be an object of $C^{\Delta^n}$.
Define a degree-zero morphism $a\colon c_n(X_0)\to X$ by
\begin{equation}\label{eq:simplex-constant-equivalence}
a_{(0)}=e_{X_0},\qquad
a_{i_0\cdots i_r}=
\begin{cases}
(-1)^r x_{0i_0\cdots i_r},&i_0>0,\\
0,&i_0=0,\ r>0.
\end{cases}
\end{equation}
For $i_0>0$, the equation $(Da)_I=0$ is $(-1)^{r+1}$ times the Maurer--Cartan equation on the string $(0,i_0,\ldots,i_r)$.
When $i_0=0$ and $r>0$, strict unitality leaves two terms, $x_I$ and $-x_I$.
At the vertices, the equations say that the unit and the edge morphisms are closed.
Hence $a$ is closed.
Its vertex components are the unit and the edge morphisms $x_{0i}$, whose classes are invertible in $H^0(C)$.
Lemma~\ref{lem:simplex-equivalences} therefore shows that $a$ represents an isomorphism in $H^0(C^{\Delta^n})$.
\end{proof}

Put $I=\Delta_{\mathrm{inj}}$.
For a strict cosimplicial diagram $C^\bullet$, face restriction identifies the totalization with the ordinary end
\begin{equation}\label{eq:ainf-fat-totalization-end}
\operatorname{Tot}_{st}(C^\bullet)=\int_{[n]\in I}(C^n)^{\Delta^n}
\qquad\text{in }\mathsf{A_\infty Cat}_{\mathrm{str},\K}.
\end{equation}
Indeed, a compatible family is determined by a base object $X\in C^0$ and the components $x_r$ on the full strings.
On a face $\sigma\colon[r]\hookrightarrow[n]$, the corresponding component is $\sigma_*x_r$.
The simplex equations are precisely \eqref{eq:ainf-tot-MC}, and the edge condition on the simplex diagrams is equivalent to the invertibility of $[x_1]$.
The same restriction rule for morphisms identifies their spaces with \eqref{defn:totalization_space} and their operations with \eqref{eq:tot-insertion}.
Write $\operatorname{pr}_n$ for the projection of this end to $(C^n)^{\Delta^n}$.

\begin{defn}[Evaluation cone]\label{def:evaluation-cone}
Let $C^\bullet$ be a strict cosimplicial diagram.
For each $\sigma\colon[p]\hookrightarrow[q]$ in $I$, the end condition gives a strict functor
\[
\operatorname{Tot}_{st}(C^\bullet)\longrightarrow (C^q)^{\Delta^p},
\qquad \sigma_*\operatorname{pr}_p=\sigma^*\operatorname{pr}_q,
\]
where $\sigma^*$ denotes restriction to the face $\sigma$ and $\sigma_*$ acts on the local category.
These functors form a cone over the twisted arrow category $\operatorname{Tw}(I)$: a morphism from $\sigma\colon[p]\to[q]$ to $\sigma'\colon[p']\to[q']$ consists of maps $u\colon[p']\to[p]$ and $v\colon[q]\to[q']$ with $\sigma'=v\sigma u$.
The corresponding transition on simplex diagrams is restriction along $u$ and application of $v_*$.
After localization, the constant-simplex functors $c_p$ give a natural equivalence from the diagram $\sigma\mapsto[C^q]$ to the diagram $\sigma\mapsto[(C^q)^{\Delta^p}]$, by Lemma~\ref{lem:simplex-resolution}.
We transport the cone along this equivalence.

Both the target projection $t\colon\operatorname{Tw}(I)\to I$ and the inclusion $I\hookrightarrow\Delta$ are homotopy initial.
Composition gives a retraction $t/[n]\to (I/[n])^{\mathrm{op}}$ sending $([p]\xrightarrow{f}[q]\xrightarrow{g}[n])$ to $gf$, with section $h\mapsto(h,\mathrm{id}_{[n]})$.
The arrows $(f,g)\to(gf,\mathrm{id}_{[n]})$, induced by $\mathrm{id}_{[p]}$ and $g$, give a natural transformation from the identity to the section composed with the retraction.
Since $(I/[n])^{\mathrm{op}}$ has initial object $\mathrm{id}_{[n]}$, the nerve of $t/[n]$ is contractible.
For $I\hookrightarrow\Delta$, the comma category over $[n]$ consists of nonempty weakly increasing strings in $[n]$, with morphisms given by injective maps over $[n]$.
As in the contraction in the proof of Lemma~\ref{lem:cech-indexing-comparison}, prepending zero gives an endofunctor receiving natural transformations from the identity and the constant functor with value $(0)$, so the nerve is contractible.
By the homotopy-initiality criterion \cite[Theorem~4.1.3.1, dual form]{Lurie_HTT}, restriction along these functors induces equivalences on the spaces of cones with a given vertex.
The cone over $\sigma\mapsto[C^q]$ therefore determines a cone over $[C^\bullet]$ up to contractible choice, naturally in strict maps of diagrams.
We call it the \emph{evaluation cone}.
Its component at $[n]$ is
\begin{equation}\label{eq:evaluation-cone}
\operatorname{ev}_n=[c_n]^{-1}\circ[\operatorname{pr}_n]\colon
[\operatorname{Tot}_{st}(C^\bullet)]\longrightarrow[C^n].
\end{equation}
Evaluation of a simplex diagram at its initial vertex is a strict functor $(C^n)^{\Delta^n}\to C^n$ that is left inverse to $c_n$.
Hence $\operatorname{ev}_n$ is represented by the strict functor
\begin{equation}\label{eq:evaluation-cone-functor}
\operatorname{Tot}_{st}(C^\bullet)\longrightarrow C^n,
\qquad
(X,x)\longmapsto L_nX,
\qquad
\alpha\longmapsto L_n(\alpha_0).
\end{equation}
For a normalized pseudo-cosimplicial diagram $C^\bullet$, the evaluation cone of $\operatorname{Tot}(C^\bullet)$ is obtained from that of $\operatorname{Tot}_{st}(St(C)^\bullet)$ by composition with $[\mathcal F]$ and with the inverses $[e_n]$ of the equivalences $[j_n]$ of \eqref{eq:strictification-functors}.
Its components are again represented by the strict functors \eqref{eq:evaluation-cone-functor}, because $e_n(\ell_n)_\#j_0=(\ell_n)_*$.
\end{defn}

\subsubsection*{Dg rectification}

To compare totalizations before and after rectification, we use strict quasi-equivalences that are surjective on objects and on morphism complexes.
We first recall a form of operadic rectification that gives such functors.
Let $\iota\colon\widehat{\mathsf{dgCat}}_\K\to\mathsf{A_\infty Cat}_{\mathrm{str},\K}$ be the inclusion.

\begin{lem}[Dg rectification]\label{lem:dg-rectification}
There are functors $Q\colon\mathsf{A_\infty Cat}_{\mathrm{str},\K}\to\mathsf{A_\infty Cat}_{\mathrm{str},\K}$ and $S\colon\mathsf{A_\infty Cat}_{\mathrm{str},\K}\to\widehat{\mathsf{dgCat}}_\K$ and natural transformations
\[
C\xleftarrow{q_C}QC\xrightarrow{\eta_{QC}}\iota SQC
\]
whose components are strict quasi-equivalences, surjective on objects and in every degree on each morphism complex.
Moreover, $\iota$ and $SQ$ induce mutually inverse equivalences between the localizations at quasi-equivalences.
\end{lem}
\begin{proof}
Let $\mathcal O$ be the nonsymmetric dg operad governing uncurved, strictly unital $A_\infty$-algebras, and let $\mathsf{Ass}^{u}$ denote the unital associative operad.
The canonical morphism $\mathcal O\to\mathsf{Ass}^{u}$ is an aritywise quasi-isomorphism: in positive arities the underlying complexes of $\mathcal O$ are the cellular complexes of the associahedra, and in arity zero the map identifies the units.
In particular, it is an isomorphism in arities zero and two.
With the change of signs from \eqref{eq:tot-suspension} and \eqref{eq:seidel-dg-convention}, categories over these operads are the $A_\infty$-categories and dg categories used here, with strict functors as their morphisms.

With a fixed set of objects, the transferred model structures detect weak equivalences and fibrations on the morphism complexes.
The change-of-operad adjunction along $\mathcal O\to\mathsf{Ass}^{u}$ is a Quillen equivalence by \cite[Theorems~1.2 and~1.3 and Section~10]{Muro2011}, with the correction \cite{Muro2017Correction}; see also \cite[Section~3.1]{Horel2015}.
Indeed, over $\K$ all complexes are cofibrant, and direct sums and tensor products preserve quasi-isomorphisms; the entrywise model structure on dg graphs is therefore left proper, has cofibrant tensor unit and satisfies the monoid axiom for the matrix tensor product.
Restriction along the operad morphism preserves weak equivalences.

Apply the functorial small object argument to the map from the empty category to $C$, using the generating maps for the weak factorization system in \cite[Section~3.1, Propositions~3.3 and~3.4]{Horel2015}.
It gives $q_C\colon QC\to C$ surjective on objects and inducing a surjective quasi-isomorphism on each morphism complex, with $QC$ cofibrant in the transferred model structure with its set of objects fixed.

The left adjoint $S$ to $\iota$ sends an $A_\infty$-category $A$ to its quotient by the differential $A_\infty$-ideal generated by the values of $\mu^d$ for $d\geq3$, with the same objects and with the dg conventions of \eqref{eq:seidel-dg-convention}.
Every strict functor from $A$ to a dg category factors uniquely through this quotient, so the adjunction unit $\eta_A\colon A\to\iota SA$ is the identity on objects and is surjective on each morphism complex in every degree.
Since $QC$ is cofibrant and all dg categories are fibrant in the model structures with fixed objects, the Quillen equivalence makes $\eta_{QC}$ a quasi-equivalence.

Naturality of $q$ and $\eta$, together with the two-out-of-three property, shows that $SQ$ preserves quasi-equivalences.
The displayed zigzag induces a natural equivalence from the identity to $\iota SQ$ after localization.
For a dg category $D$, the morphism $SQ\iota D\to D$ adjoint to $q_{\iota D}$ is a dg quasi-equivalence.
Indeed, its image under $\iota$, precomposed with $\eta_{Q\iota D}$, equals $q_{\iota D}$.
This gives the other natural equivalence after localization, as in \cite[Theorem~3.14]{Horel2015}.
\end{proof}

The following lemma applies to the two arrows of the rectification zigzag.

\begin{lem}\label{lem:tot-surjective-quasiequivalences}
Let $P^\bullet\colon B^\bullet\to E^\bullet$ be a strict map of strict cosimplicial $A_\infty$-categories.
Suppose that each $P^n$ is surjective on objects and induces a degreewise surjective quasi-isomorphism on each morphism complex.
Then the induced strict functor
\[
\operatorname{Tot}_{st}(P^\bullet)\colon\operatorname{Tot}_{st}(B^\bullet)\longrightarrow\operatorname{Tot}_{st}(E^\bullet)
\]
has the same properties.
\end{lem}
\begin{proof}
Let $(Y,y)$ be an object of $\operatorname{Tot}_{st}(E^\bullet)$ and choose $X\in B^0$ with $P^0X=Y$.
We construct descent data $x$ on $X$ such that $P^n(x_n)=y_n$ for every $n\geq1$.
Suppose that $x_1,\ldots,x_{n-1}$ have been constructed and satisfy the Maurer--Cartan equation in cosimplicial degrees less than $n$.
Choose a lift $x_n$ of $y_n$ and, using zero for the components of length greater than $n$, set
\[
\omega_n=\left(\sum_{d\geq1}M_d(x,\ldots,x)\right)_n\in\Hom_{B^n}^{2-n}(L_nX,R_nX).
\]
Since $P^\bullet$ preserves the operations $M_d$ and $y$ satisfies the Maurer--Cartan equation, $\omega_n$ lies in the kernel of the map of complexes
\[
\Hom_{B^n}(L_nX,R_nX)\longrightarrow\Hom_{E^n}(L_nY,R_nY).
\]
This kernel is acyclic.
The suspended $A_\infty$-identities for the operations $M_d$ in the proof of Proposition~\ref{prop:associativity} give the curvature identity by inserting the Maurer--Cartan expression among copies of $x$.
In cosimplicial degree $n$, only the internal differential of $\omega_n$ survives: the curvature components of smaller length vanish and $x\in F^1\mathcal V$.
Thus $d\omega_n=0$.
Choose an element $h$ of degree $1-n$ in the kernel with $dh=\omega_n$.
By \eqref{eq:tot-unary} and \eqref{eq:seidel-dg-convention}, replacing $x_n$ by $x_n+h$ changes $\omega_n$ by $(-1)^n\mu^1(h)=-dh$ and leaves the Maurer--Cartan equations in smaller cosimplicial degrees unchanged.
This completes the inductive step without changing $P^n(x_n)$.
The resulting family $x=(x_n)_{n\geq1}$ satisfies the full Maurer--Cartan equation because each component involves only finitely many terms.
The functor $H^0(P^1)$ is fully faithful, so $[x_1]$ is invertible because $[y_1]$ is invertible.
We have therefore lifted $(Y,y)$ to the object $(X,x)$.

By \eqref{defn:totalization_space} and \eqref{eq:strict-map-totalization}, the maps on morphism complexes are degreewise surjective.
For the kernel $K$ of such a map, the associated graded complexes for the length filtration are the acyclic kernels of the local morphism maps, with degrees reindexed by cosimplicial degree.
By induction using the short exact sequences of successive quotients, each $K/F^nK$ is acyclic.
The filtration is complete and the transition maps of these quotients are degreewise surjective, so
\[
K=\varprojlim_n K/F^nK
\]
is acyclic by \cite[Tag~0AAT]{stacks-project}, as in the proof of Proposition~\ref{prop:rect-hproj}.
Thus the maps on morphism complexes are quasi-isomorphisms.
\end{proof}

\subsubsection*{Proof of the limit theorem}

\begin{thm}\label{thm:ainf-totalization-limit}
For a normalized pseudo-cosimplicial diagram satisfying Definition~\ref{defn:pseudo_cosimplicial}, the evaluation cone induces an equivalence
\begin{equation}\label{eq:ainf-totalization-limit}
[\operatorname{Tot}(C^\bullet)]
\simeq\lim_{[n]\in\Delta}[C^n]
\quad\text{in }\mathsf{Cat}_{A_\infty,\K}.
\end{equation}
The diagram on the right is obtained from $[St(C)^\bullet]$ by transport along the equivalences $[j_n]$ induced by the functors in \eqref{eq:strictification-functors}.
\end{thm}
\begin{proof}
First suppose that $C^\bullet$ is strict.
Applying Lemma~\ref{lem:dg-rectification} in each cosimplicial degree gives a zigzag of strict maps of diagrams
\[
C^\bullet\xleftarrow{\sim}QC^\bullet\xrightarrow{\sim}\iota SQC^\bullet.
\]
Both maps are surjective on objects and on morphism complexes in each cosimplicial degree.
By Lemma~\ref{lem:tot-surjective-quasiequivalences}, their totalizations give a zigzag of quasi-equivalences
\[
\operatorname{Tot}_{st}(C^\bullet)\xleftarrow{\sim}\operatorname{Tot}_{st}(QC^\bullet)
\xrightarrow{\sim}\iota\operatorname{Tot}_{st}(SQC^\bullet),
\]
where the identification on the right follows from Remark~\ref{rem:tot-dg-specialization}.
By Theorem~\ref{thm:bhw-tot}, the evaluation cone for the dg diagram $SQC^\bullet$ is a limit cone in the localization of dg categories at quasi-equivalences.
Lemma~\ref{lem:dg-rectification} carries this limit cone to $\mathsf{Cat}_{A_\infty,\K}$.
By naturality of the evaluation cone in Definition~\ref{def:evaluation-cone}, the two arrows of the zigzag identify the evaluation cone for $C^\bullet$ with this limit cone.

For a normalized pseudo-cosimplicial diagram $C^\bullet$, apply the strict case to $St(C)^\bullet$ from Construction~\ref{cons:strictification}.
By Theorem~\ref{thm:quasi_iso} and Lemma~\ref{prop:strictification}, the functor $\mathcal F$ and the functors $j_n$ induce equivalences after localization.
Transporting the strict limit cone along these equivalences gives the evaluation cone for $\operatorname{Tot}(C^\bullet)$ by Definition~\ref{def:evaluation-cone}.
\end{proof}

Proposition~\ref{prop:associativity}, Theorem~\ref{thm:quasi_iso}, and Theorem~\ref{thm:ainf-totalization-limit} together prove Theorem~\ref{thm:d}.

\subsection{Full subcategories}\label{subsec:fully_faithful}

The totalization of a diagram of full subcategories is used in the descent statements for perfect and bounded coherent objects.

\begin{cor}\label{cor:tot-full-sub}
If $C^n\subset D^n$ are full strictly unital $A_\infty$-subcategories preserved by every transition functor of $D^\bullet$, and $C^\bullet$ carries the restricted composition isomorphisms, then $\operatorname{Tot}(C^\bullet)$ is the full subcategory of $\operatorname{Tot}(D^\bullet)$ on objects $(X,x)$ with $X\in C^0$.
In particular, this holds for full dg subcategories.
\end{cor}
\begin{proof}
Since the transition functors preserve $C^\bullet$, all vertex images of $X\in C^0$ lie in $C^n$.
Fullness identifies the descent cochains, their Maurer--Cartan equations, and the morphism spaces and operations in the two totalizations.
Moreover, $H^0(C^1)\to H^0(D^1)$ is fully faithful and therefore reflects invertibility of $[x_1]$.
Thus the objects with base object in $C^0$ are exactly those of $\operatorname{Tot}(C^\bullet)$, and the inclusion is full.
\end{proof}

\section{Homotopy limits}\label{section:holim}

In this appendix, we apply the totalization of Appendix~\ref{sec:pseudo-tot} to dg categories and identify it with the Dwyer--Kan homotopy limit.
We then explain how this identification applies to the functors used in descent and describe the \v{C}ech subcategory.

Throughout this appendix, the categories and transition functors are dg.
We use the totalization of Definition~\ref{def:tot}, whose differential and composition in the dg case are given in Remark~\ref{rem:tot-dg-specialization}.

\subsection{Totalization and homotopy limits}\label{subsec:strict-homotopy-limits}

Write $\mathsf{dgCat}_{\mathrm{DK}}$ for $\widehat{\mathsf{dgCat}}_\K$ equipped with the Dwyer--Kan model structure, whose weak equivalences are dg quasi-equivalences \cite[Theorem~2.1 and Remark~1]{Tabuada2005}.
Write $\operatorname{holim}^{\mathrm{DK}}_J$ for the homotopy limit of a strict diagram indexed by a small category $J$.
Objectwise quasi-equivalences induce equivalences on these homotopy limits; see \cite[Propositions~A.2.8.2 and~A.2.8.7(2)]{Lurie_HTT}.
For a pseudo-cosimplicial dg category $C^\bullet$, we compute the homotopy limit using the strict cosimplicial diagram $St(C)^\bullet$ of Construction~\ref{cons:strictification}.

\begin{thm}[Dg totalization; compare {\cite[Proposition~4.0.2]{Arkhipov_Orsted_Ainf}}]\label{thm:bhw-tot}
For every strict cosimplicial dg category $C^\bullet$, there is an equivalence
\begin{equation}\label{eq:dg-totalization-holim}
\operatorname{Tot}_{st}(C^\bullet)
\simeq_{\mathrm{DK}}\operatorname{holim}^{\mathrm{DK}}_{\Delta}C^\bullet,
\end{equation}
natural for strict maps of cosimplicial dg categories.
Under this equivalence, the cone of the homotopy limit is the evaluation cone of Definition~\ref{def:evaluation-cone}, formed in the localization of $\mathsf{dgCat}_{\mathrm{DK}}$ at dg quasi-equivalences.
Its component at $[n]$ is represented by the dg functor \eqref{eq:evaluation-cone-functor}.
\end{thm}
\begin{proof}
By the dg simplex-resolution theorem of Holstein \cite[Section~3]{Holstein_resolutions} and Arkhipov--Poliakova \cite{Arkhipov_Poliakova_Holstein}, recalled in \cite[Theorem~4.0.1]{Arkhipov_Orsted_Ainf}, the functor categories identified in \eqref{eq:simplex-functor-components} form an injectively fibrant semi-simplicial resolution, with replacement maps $c_n$ as in Lemma~\ref{lem:simplex-resolution}.
The fat-totalization formula \cite[Example~5.4]{Arkhipov_Orsted_Ends} thus computes the homotopy limit by the dg end \eqref{eq:ainf-fat-totalization-end}, which is $\operatorname{Tot}_{st}(C^\bullet)$.
Naturality follows from \eqref{eq:strict-map-totalization}, and the limit cone is obtained by localizing the end projections and inverting the maps $c_n$, exactly as in Definition~\ref{def:evaluation-cone}.
\end{proof}

\subsection{Maps of diagrams and augmentations}\label{subsec:holim-functoriality}

A strict augmentation gives a specified dg functor into the homotopy limit.
We first identify this functor and then treat the maps of diagrams used in descent.

\begin{lem}\label{lem:augmentation-totalization}
Let $\mathcal A$ be a dg category and $C^\bullet$ a strict cosimplicial dg category.
A strict augmentation $a^\bullet\colon\mathcal A\to C^\bullet$ consists of dg functors $a^n\colon\mathcal A\to C^n$ satisfying $\sigma_*a^m=a^n$ for every $\sigma\colon[m]\to[n]$ in $\Delta$.
It defines a dg functor
\begin{equation}\label{eq:augmentation-totalization-functor}
a_{\mathrm{Tot}}\colon\mathcal A\longrightarrow\operatorname{Tot}_{st}(C^\bullet)
\end{equation}
by sending $X$ to $(a^0(X),x)$, where
\[
x_1=\operatorname{id}_{a^1(X)},\qquad x_n=0\quad(n\geq2),
\]
and a homogeneous morphism $f$ to the family with length-zero component $a^0(f)$ and all positive-length components zero.
Under \eqref{eq:dg-totalization-holim}, this functor represents the map to the homotopy limit determined by the augmentation $a^\bullet$.
Moreover, the composite of $a_{\mathrm{Tot}}$ with the dg functor \eqref{eq:evaluation-cone-functor} is $a^n$.
\end{lem}
\begin{proof}
The strict augmentation factors through a dg functor $\bar a\colon\mathcal A\to\lim_\Delta C^\bullet$, where the limit is formed in the ordinary category of dg categories.
The constant-simplex functors are natural in $C^n$ and compatible with face restrictions, so they induce a dg functor
\[
c\colon\lim_\Delta C^\bullet\longrightarrow\int_{[n]\in\Delta_{\mathrm{inj}}}(C^n)^{\Delta^n}=\operatorname{Tot}_{st}(C^\bullet).
\]
The composite $c\circ\bar a$ has the component formulas in the statement, so it equals $a_{\mathrm{Tot}}$ and is a dg functor.
In the proof of Theorem~\ref{thm:bhw-tot}, the fibrant-replacement maps are the constant-simplex functors $c_n$; hence $c$, which they induce, represents the canonical map from the ordinary limit to the homotopy limit.
Consequently $a_{\mathrm{Tot}}$ represents the map determined by the augmentation cone.
Its composite with \eqref{eq:evaluation-cone-functor} is $a^n$ on objects and morphisms by strict compatibility.
\end{proof}

\subsection{Strictification and the dg nerve}\label{subsec:pseudo-dg-nerve}

The extension-of-scalars functors in Subsection~\ref{subsec:ordered-qcoh-descent} compose up to the specified tensor isomorphisms.
Theorem~\ref{thm:quasi_iso} allows us to apply the strict dg result to these diagrams.
We also need to identify the functor on totalizations induced by a pseudonatural map, since affine sheafification gives such a map.

For normalized pseudo-cosimplicial dg categories $D^\bullet,E^\bullet$, a normalized pseudonatural map $G^\bullet\colon D^\bullet\to E^\bullet$ consists of dg functors $G_n\colon D^n\to E^n$ and invertible dg-natural transformations
\[
\eta_\sigma\colon\sigma_*^E G_m\Longrightarrow G_n\sigma_*^D,
\qquad \sigma\colon[m]\to[n],
\]
with $\eta_{\mathrm{id}}=\mathrm{id}$ and
\begin{equation}\label{eq:pseudonatural-coherence}
\eta_{\tau\sigma}\circ(\Phi^E_{\tau,\sigma}G_m)
=(G_p\Phi^D_{\tau,\sigma})\circ
 (\eta_\tau\sigma_*^D)\circ(\tau_*^E\eta_\sigma)
\end{equation}
for $\tau\colon[n]\to[p]$.
The endpoint transformations determine its action on cochains:
\begin{equation}\label{eq:pseudonatural-totalization-map}
\bigl(\operatorname{Tot}(G^\bullet)(\alpha)\bigr)_n
=(\eta_{r_n})_Y^{-1}\circ G_n(\alpha_n)\circ(\eta_{\ell_n})_X.
\end{equation}
For an object $(X,x)$, the image has base object $G_0X$ and descent components given by the same formula with $\alpha=x$ and $Y=X$.
We verify below that these formulas define a dg functor.

\begin{prop}\label{prop:pseudo-totalization-limit}
Let $C^\bullet$ be a normalized pseudo-cosimplicial dg category, and let
\[
C_\infty^\bullet\colon N(\Delta)\longrightarrow\mathsf{Cat}_\infty
\]
be the diagram obtained from $N_{\mathrm{dg}}(St(C)^\bullet)$ by transport along the equivalences $N_{\mathrm{dg}}(j_n)$ induced by the functors in \eqref{eq:strictification-functors}.
Then:
\begin{enumerate}[label=(\roman*)]
\item There is a natural equivalence
\begin{equation}\label{eq:pseudo-totalization-limit}
N_{\mathrm{dg}}\bigl(\operatorname{Tot}(C^\bullet)\bigr)
\simeq\lim_{N(\Delta)}C_\infty^\bullet
\end{equation}
compatible with the evaluation cone: its composite with the projection of the limit to $C_\infty^n=N_{\mathrm{dg}}(C^n)$ is equivalent to the dg nerve of the functor \eqref{eq:evaluation-cone-functor}.
When $C^\bullet$ is strict, the functors $e_n$ of \eqref{eq:strictification-functors} form a strict map $St(C)^\bullet\to C^\bullet$ of levelwise quasi-equivalences, so $C_\infty^\bullet$ is equivalent to the diagram $N_{\mathrm{dg}}(C^\bullet)$, and the functor $a_{\mathrm{Tot}}$ of \eqref{eq:augmentation-totalization-functor} induced by a strict augmentation $a^\bullet$ corresponds to the cone of $a^\bullet$.
\item If $G^\bullet\colon D^\bullet\to E^\bullet$ is a strict map of strict cosimplicial dg categories and every $G^n$ is a dg quasi-equivalence, then the componentwise dg functor $\operatorname{Tot}_{st}(G^\bullet)$ of \eqref{eq:strict-map-totalization} is a dg quasi-equivalence.
\item Formula~\eqref{eq:pseudonatural-totalization-map} defines a dg functor for every normalized pseudonatural map $G^\bullet$.
If each $G_n$ is a dg quasi-equivalence, then $\operatorname{Tot}(G^\bullet)$ is a dg quasi-equivalence.
\end{enumerate}
\end{prop}
\begin{proof}
For \textup{(i)}, apply Theorem~\ref{thm:bhw-tot} to the strict diagram $St(C)^\bullet$ and use Theorem~\ref{thm:quasi_iso} to obtain
\[
\operatorname{Tot}(C^\bullet)
\xrightarrow{\ \mathcal F\ }
\operatorname{Tot}_{st}(St(C)^\bullet)
\simeq_{\mathrm{DK}}\operatorname{holim}^{\mathrm{DK}}_\Delta St(C)^\bullet.
\]
By Lemma~\ref{lem:right-quillen}, the dg nerve preserves this homotopy limit.
It follows that
\[
N_{\mathrm{dg}}\bigl(\operatorname{Tot}(C^\bullet)\bigr)
\simeq\lim_{[n]\in\Delta}N_{\mathrm{dg}}(St(C)^n).
\]
Transport along the pseudonatural equivalence $j_n$ gives \eqref{eq:pseudo-totalization-limit}.

Theorem~\ref{thm:bhw-tot} and Lemma~\ref{lem:right-quillen} identify the strictified limit cone with the dg nerve of its evaluation cone.
Transport along $\mathcal F$ and $j_n$, as in Definition~\ref{def:evaluation-cone}, gives the asserted compatibility with \eqref{eq:evaluation-cone-functor}.

If $C^\bullet$ is strict, all composition isomorphisms are identities, so $\rho_*e_n=e_q\rho_\#$ for every $\rho\colon[n]\to[q]$, and the functors $e_n$ form a strict map of strict diagrams.
They are quasi-equivalences by Lemma~\ref{prop:strictification}, and $e_nj_n=\mathrm{id}$, so the equivalence of diagrams $N_{\mathrm{dg}}(e_\bullet)$ is inverse to the transport along the functors $N_{\mathrm{dg}}(j_n)$.
Lemma~\ref{lem:augmentation-totalization} identifies the functor $a_{\mathrm{Tot}}$ in \eqref{eq:augmentation-totalization-functor} with the cone of $a^\bullet$.

For \textup{(ii)}, naturality in Theorem~\ref{thm:bhw-tot} identifies the specified dg functor $\operatorname{Tot}_{st}(G^\bullet)$, in the localization at dg quasi-equivalences, with the map on homotopy limits induced by $G^\bullet$.
This map is an equivalence because $G^\bullet$ is an objectwise weak equivalence.
A morphism in a model category is a weak equivalence whenever its image in the localization is invertible, so $\operatorname{Tot}_{st}(G^\bullet)$ is a dg quasi-equivalence.

For \textup{(iii)}, first define a map between the strictifications by
\begin{align}
St(G)^n(m,\sigma,X)&=(m,\sigma,G_mX),\nonumber\\
St(G)^n(f)&=(\eta_\tau)_Y^{-1}\circ G_n(f)\circ(\eta_\sigma)_X,
\label{eq:strictification-pseudonatural-map}
\end{align}
where $\sigma\colon[m]\to[n]$, $\tau\colon[l]\to[n]$, and $f\colon\sigma_*^D X\to\tau_*^D Y$.
Conjugation by the closed degree-zero isomorphisms makes $St(G)^n$ a dg functor.
For $\rho\colon[n]\to[q]$, substituting \eqref{eq:strictification-action} into the two composites gives
\[
St(G)^q\rho_\#^D=\rho_\#^E St(G)^n:
St(D)^n\longrightarrow St(E)^q.
\]
On objects this is immediate.
On morphisms, apply \eqref{eq:pseudonatural-coherence} to the pairs $(\rho,\sigma)$ and $(\rho,\tau)$ to rewrite the factors involving $\Phi^D$, $\Phi^E$, and $\eta$ at the source and target of $f$.
Dg-naturality of $\eta_\rho$ then identifies the two composites.
Thus $St(G)^\bullet$ is a strict map of strict dg diagrams.

Normalization gives $St(G)^n j_n^D=j_n^E G_n$.
At cosimplicial level zero, this shows that $\operatorname{Tot}_{st}(St(G)^\bullet)$ takes objects in the image of $\mathcal F_D$ to objects in the image of $\mathcal F_E$.
On their endpoint cochains, \eqref{eq:strictification-pseudonatural-map} is precisely \eqref{eq:pseudonatural-totalization-map}.
Since $\mathcal F_D$ and $\mathcal F_E$ identify all the relevant morphism complexes and dg operations, the proposed formulas define a dg functor and satisfy
\begin{equation}\label{eq:pseudonatural-totalization-square}
\mathcal F_E\operatorname{Tot}(G^\bullet)
=\operatorname{Tot}_{st}(St(G)^\bullet)\mathcal F_D.
\end{equation}

If each $G_n$ is a quasi-equivalence, then so is each $St(G)^n$, by the equality $St(G)^n j_n^D=j_n^E G_n$ and two-out-of-three.
Part~\textup{(ii)} applies to $St(G)^\bullet$.
Equation~\eqref{eq:pseudonatural-totalization-square} and Theorem~\ref{thm:quasi_iso} then show that the specified functor $\operatorname{Tot}(G^\bullet)$ is a quasi-equivalence.
\end{proof}

When $E^\bullet$ is strict, the evaluation functors $e_n^E\colon St(E)^n\to E^n$ form a strict map of diagrams.
Composing $e_n^E$ with \eqref{eq:strictification-pseudonatural-map} gives a strict map from $St(D)^\bullet$ to $E^\bullet$; its induced functor on totalizations, precomposed with $\mathcal F_D$, is $\operatorname{Tot}(G^\bullet)$ by \eqref{eq:pseudonatural-totalization-map}.
For the affine sheafification map $s^\bullet\colon\mathcal H^\bullet\to\mathcal G^\bullet$, that formula becomes \eqref{eq:qcoh-sheafification-cochains}, so the resulting functor is precisely $\operatorname{Tot}(s^\bullet)$ in \eqref{eq:qcoh-totalization-comparison}.
Thus part~\textup{(iii)} applies to that particular functor and to its restrictions to the full subcategories used in coherent descent.

\subsection{The \v{C}ech subcategory}\label{subsec:cech-subcategory}

Suppose now that $C^\bullet$ is a strict cosimplicial dg category with a common set of objects $\mathcal O$, and that every transition functor is the identity on objects.
Each label $X\in\mathcal O$ then determines canonical descent data
\[
\Delta(X)=(X,x),\qquad
x_1=\operatorname{id}_X,\qquad x_n=0\quad(n\geq2).
\]
The only nonzero terms in the Maurer--Cartan equation are $(x\circ x)_2=(\delta x)_2=-\operatorname{id}_X$.
Hence $\Delta(X)$ is an object of $\operatorname{Tot}_{st}(C^\bullet)$.

\begin{defn}\label{def:cechsubcategory}
The \emph{\v{C}ech subcategory} $C_{\text{\v{C}ech}}$ is the full dg subcategory of $\operatorname{Tot}_{st}(C^\bullet)$ on the objects $\Delta(X)$, $X\in\mathcal O$.
\end{defn}

The common object labels make $\Hom_{C^\bullet}(X,Y)$ a cosimplicial complex.
The next computation identifies its product total complex with the morphisms between the corresponding canonical descent objects.

\begin{prop}\label{prop:cechfullyfaithful}
For $X,Y\in\mathcal O$, the morphism complex from $\Delta(X)$ to $\Delta(Y)$ is the unnormalized product total complex of $\Hom_{C^\bullet}(X,Y)$.
More explicitly, its degree-$m$ part is
\[
\prod_{n\geq0}\Hom_{C^n}^{m-n}(X,Y),
\]
and its differential in the convention of this paper is
\begin{equation}\label{eq:cech-total-differential}
(D\alpha)_n=d_{\mathrm{int}}\alpha_n
 +(-1)^{m+n}\sum_{k=0}^{n}(-1)^k d^k_*(\alpha_{n-1}),
\end{equation}
where the sum is zero for $n=0$.
\end{prop}
\begin{proof}
The graded space follows from \eqref{defn:totalization_space}.
Substitute the canonical descent data into \eqref{defn:twisted_diff}.
For $n\geq1$, the term $y\circ\alpha$ contributes $(-1)^m d^n_*(\alpha_{n-1})$, and the term $-(-1)^m\alpha\circ x$ contributes $(-1)^{m+n}d^0_*(\alpha_{n-1})$.
The remaining coface terms come from $(-1)^m\delta\alpha$.
Combining them gives \eqref{eq:cech-total-differential}.

Write $\delta_{\check C}$ for the alternating sum of all cofaces.
On a component of internal degree $q$, our horizontal differential is $(-1)^{q+1}\delta_{\check C}$.
Multiplication of the length-$n$ component by $(-1)^n$ is therefore a chain isomorphism to the convention $d_{\mathrm{int}}+(-1)^q\delta_{\check C}$.
\end{proof}

\section{The dg nerve and quasi-equivalences}\label{section:dgnerveconservative}

The dg nerve preserves homotopy limits, providing the comparison in Proposition~\ref{prop:pseudo-totalization-limit}\textup{(i)}.
A dg functor whose nerve is an equivalence is a quasi-equivalence whenever its source admits shifts; this is the criterion used for the restriction functor $r$ in Proposition~\ref{prop:qcohdescentinfinity}.

We use the field $\K$, cohomological grading, and universe conventions fixed in \hyperref[subsec:conventions]{the introduction}.
The notation $\mathsf{dgCat}_{\mathrm{DK}}$ and $\operatorname{holim}^{\mathrm{DK}}$ is as in Subsection~\ref{subsec:strict-homotopy-limits}.

\subsection{Preservation of homotopy limits}\label{subsec:dg-nerve-homotopy-limits}

\begin{lem}\label{lem:right-quillen}
The dg nerve
\[
N_{\mathrm{dg}}\colon\mathsf{dgCat}_{\mathrm{DK}}
\longrightarrow\mathsf{sSet}_{\mathrm{Joyal}}
\]
is a right Quillen functor.
For every strict diagram $\mathcal C_\bullet\colon J\to\mathsf{dgCat}_{\mathrm{DK}}$ indexed by a small category $J$, there is a natural equivalence
\[
N_{\mathrm{dg}}\!\left(\operatorname{holim}^{\mathrm{DK}}_J\mathcal C_\bullet\right)
\simeq
\lim_{N(J)}N_{\mathrm{dg}}(\mathcal C_\bullet)
\]
in $\mathsf{Cat}_\infty$, compatible with the limit cones.
On the left, we take the dg nerve of a dg-category model for the homotopy limit.
\end{lem}
\begin{proof}
The right Quillen assertion is \cite[Proposition~1.3.1.20]{Lurie_HA}, for the model structure of \cite[Proposition~1.3.1.19]{Lurie_HA}.
Since all dg categories are fibrant, $N_{\mathrm{dg}}$ represents its derived right adjoint, which preserves limit cones.
This gives the stated comparison.
\end{proof}

\subsection{Mapping spaces and equivalences}\label{subsec:dg-nerve-mapping-spaces}

Using the good truncation of Definition~\ref{def:good-truncation}, the mapping space from $X$ to $Y$ in $N_{\mathrm{dg}}(\mathcal C)$ is naturally equivalent to the Dold--Kan simplicial abelian group associated with
\[
\tau_{\leq0}\Hom_{\mathcal C}(X,Y),
\]
viewed as a nonnegative chain complex by reversing the grading; see \cite[Remark~1.3.1.12 and Proposition~1.3.1.17]{Lurie_HA}.
Thus
\begin{equation}\label{eq:dg-nerve-mapping-groups}
\pi_r\operatorname{Map}_{N_{\mathrm{dg}}(\mathcal C)}(X,Y)
\cong H^{-r}\Hom_{\mathcal C}(X,Y),\qquad r\geq0.
\end{equation}
For $r=0$, this is an identification of components; for $r>0$, we use the zero morphism as basepoint.
Translation in the simplicial abelian group gives the same description at every other basepoint.
These identifications are natural in dg functors.
In particular, the homotopy category of the dg nerve satisfies
\[
hN_{\mathrm{dg}}(\mathcal C)\cong H^0(\mathcal C).
\]

\begin{lem}\label{lem:partial_conservativity}
For a dg functor $F\colon\mathcal C\to\mathcal D$, the following conditions are equivalent:
\begin{enumerate}[label=(\roman*)]
\item $N_{\mathrm{dg}}(F)$ is an equivalence of $\infty$-categories;
\item $H^0(F)$ is essentially surjective, and for every $X,Y\in\mathcal C$ and $q\leq0$, the induced map
\[
H^q\Hom_{\mathcal C}(X,Y)
\longrightarrow H^q\Hom_{\mathcal D}(FX,FY)
\]
is an isomorphism.
\end{enumerate}
\end{lem}
\begin{proof}
By \eqref{eq:dg-nerve-mapping-groups} and $hN_{\mathrm{dg}}\cong H^0$, condition \textup{(ii)} is precisely essential surjectivity and full faithfulness of $N_{\mathrm{dg}}(F)$, hence is equivalent to \textup{(i)}.
\end{proof}

If the morphism complexes of $\mathcal C$ and $\mathcal D$ have no positive cohomology, Lemma~\ref{lem:partial_conservativity} shows that a dg functor $F\colon\mathcal C\to\mathcal D$ is a dg quasi-equivalence if and only if $N_{\mathrm{dg}}(F)$ is an equivalence: isomorphisms on nonpositive cohomology then detect quasi-isomorphisms of the entire morphism complexes.

\begin{rem}\label{rem:global_conservativity_failure}
For an arbitrary dg functor, an equivalence of dg nerves need not imply a dg quasi-equivalence.
Regard the dg algebras $\K$ and
\[
B=\K\oplus\K\epsilon,
\qquad |\epsilon|=1,\quad d\epsilon=0,\quad\epsilon^2=0,
\]
as dg categories with one object.
The unit inclusion $\K\to B$ identifies the good nonpositive truncations of their morphism complexes, so it induces an equivalence of dg nerves.
It is not a quasi-isomorphism, since $H^1(B)=\K\epsilon$ whereas $H^1(\K)=0$.
\end{rem}

\subsection{Shifts and conservativity}\label{subsec:pretriangulated-conservativity}

For the dg categories used in descent, shifts allow us to recover positive-degree morphism cohomology as degree-zero cohomology between a different pair of objects.
We formulate the required hypothesis through representable dg modules.

\begin{defn}\label{def:pretriangulated}
For a dg category $\mathcal C$, write $h_X:=\Hom_{\mathcal C}(-,X)$ for the right dg module represented by $X$.
We say that $\mathcal C$ \emph{admits shifts} if, for every $Y\in\mathcal C$ and $n\in\mathbb Z$, there are an object $Y[n]$ and a homotopy equivalence of dg modules
\[
h_{Y[n]}\simeq h_Y[n].
\]
Equivalently, the essential image of the dg Yoneda embedding in the homotopy category of right dg $\mathcal C$-modules is closed under shifts.
The dg category $\mathcal C$ is \emph{pretriangulated} if this essential image contains a zero object and is closed under shifts and mapping cones of closed degree-zero morphisms.
\end{defn}

With the cohomological shift convention of the introduction, evaluating the chosen module equivalences gives isomorphisms natural in $X$,
\[
H^q\Hom_{\mathcal C}(X,Y[n])
\cong H^{q+n}\Hom_{\mathcal C}(X,Y).
\]
These choices determine shift functors on $H^0(\mathcal C)$ up to natural isomorphism.
The proof below shows that the displayed identifications can be used compatibly with any dg functor out of $\mathcal C$.

\begin{thm}\label{thm:conservativity_pretriangulated}
Let $\mathcal C$ be a dg category that admits shifts, and let $\mathcal D$ be any dg category.
A dg functor $F\colon\mathcal C\to\mathcal D$ is a dg quasi-equivalence if and only if $N_{\mathrm{dg}}(F)$ is an equivalence.
In particular, the dg nerve reflects dg quasi-equivalences between pretriangulated dg categories.
\end{thm}
\begin{proof}
A dg quasi-equivalence induces an equivalence of dg nerves by Lemma~\ref{lem:partial_conservativity}.
Conversely, suppose that $N_{\mathrm{dg}}(F)$ is an equivalence.
The same lemma gives essential surjectivity of $H^0(F)$ and isomorphisms on morphism cohomology in nonpositive degrees.
It remains to prove that $F$ induces these isomorphisms in positive degrees.

Fix $X,Y\in\mathcal C$ and $n>0$.
The cohomology groups of the morphism complexes form a graded category $H^*(\mathcal C)$, with composition induced by dg composition.
Combine a homotopy inverse pair for $h_{Y[n]}\simeq h_Y[n]$ with the mutually inverse closed homogeneous shift maps between $h_Y$ and $h_Y[n]$.
Full faithfulness of the dg Yoneda embedding then gives classes
\begin{equation}\label{eq:homogeneous-shift-classes}
s_Y\in H^{-n}\Hom_{\mathcal C}(Y,Y[n]),
\qquad
t_Y\in H^n\Hom_{\mathcal C}(Y[n],Y)
\end{equation}
such that $t_Ys_Y=1_Y$ and $s_Yt_Y=1_{Y[n]}$ in $H^*(\mathcal C)$.
Postcomposition with $s_Y$ therefore identifies $H^n\Hom_{\mathcal C}(X,Y)$ with $H^0\Hom_{\mathcal C}(X,Y[n])$.

The dg functor $F$ preserves composition and identities, so $F(s_Y)$ and $F(t_Y)$ satisfy the same inverse identities in $H^*(\mathcal D)$.
We obtain the commutative square
\begin{equation}\label{eq:functorial-shift-square}
\begin{tikzcd}[column sep=large,row sep=large]
H^n\Hom_{\mathcal C}(X,Y)
  \arrow[r,"H^n(F)"] \arrow[d,"s_Y\circ-"',"\cong"]
& H^n\Hom_{\mathcal D}(FX,FY)
  \arrow[d,"F(s_Y)\circ-","\cong"'] \\
H^0\Hom_{\mathcal C}(X,Y[n])
  \arrow[r,"H^0(F)"']
& H^0\Hom_{\mathcal D}(FX,F(Y[n])).
\end{tikzcd}
\end{equation}
Both vertical maps are isomorphisms, with inverses given by postcomposition with $t_Y$ and $F(t_Y)$, respectively.
The lower horizontal map is an isomorphism by Lemma~\ref{lem:partial_conservativity}, applied to $X$ and $Y[n]$.
Hence the upper horizontal map, which is the map induced by $F$ in degree $n$, is an isomorphism as well.

This proves that every morphism map of $F$ is a quasi-isomorphism.
Together with essential surjectivity on $H^0$, it proves that $F$ is a dg quasi-equivalence.
\end{proof}

For pretriangulated dg categories $\mathcal C$ and $\mathcal D$, their dg nerves are stable $\infty$-categories, and every dg functor $F\colon\mathcal C\to\mathcal D$ induces an exact functor $N_{\mathrm{dg}}(F)$.
The identifications $hN_{\mathrm{dg}}(\mathcal C)\cong H^0(\mathcal C)$ and $hN_{\mathrm{dg}}(\mathcal D)\cong H^0(\mathcal D)$ respect the usual triangulated structures \cite[Theorem~2.2]{DrewVerdierQuotients2015}.

\bibliographystyle{alpha}
\bibliography{hmsgs}

\end{document}